\documentclass[11pt]{article}

\usepackage[T1]{fontenc}
\usepackage[utf8]{inputenc}
\usepackage[american]{babel}
\usepackage{amsmath,amssymb,amsthm}
\usepackage{tikz}
\usepackage{tikz-cd}
\usepackage[all]{xy}
\usepackage[active]{srcltx}
\usepackage{hyperref}
\usepackage{array,longtable}

\theoremstyle{plain}
\newtheorem{teo}{Theorem}[section]
\newtheorem{prop}[teo]{Proposition}
\newtheorem{lema}[teo]{Lemma}
\newtheorem{cor}[teo]{Corollary}
\newtheorem{setup}[teo]{Setup}

\newenvironment{funding}
{\section*{Funding}}
{\par}

\theoremstyle{definition}
\newtheorem{deff}[teo]{Definition}
\newtheorem{obs}[teo]{Remark}
\newtheorem{exem}[teo]{Example}

\newtheorem*{deff*}{Definition}
\newtheorem*{teo*}{Theorem}

\newcommand{\Z}{\mathbb{Z}}
\newcommand{\edg}{\color{green}}
\newcommand{\edr}{\color{black}}
\newcommand{\edb}{\color{blue}}

\newcommand\Strat{\operatorname{Strat}}
\newcommand\Top{\operatorname{Top}}
\newcommand\Preord{\operatorname{PreOrd}}
\newcommand\Alex{\operatorname{Alex}}
\newcommand\Cl{\operatorname{Cl}}
\newcommand\Op{\operatorname{Op}}
\newcommand\Sh{\operatorname{Sh}}
\newcommand\Sop{\operatorname{SM}}
\newcommand\CH{\operatorname{NF}}
\newcommand\NF{\operatorname{NF}}
\newcommand\pNF{\operatorname{pConf}}
\newcommand\cNF{\operatorname{pConf}}
\newcommand\Torf{\operatorname{Torf}}
\newcommand\Tors{\operatorname{Tors}}
\newcommand\torf{\operatorname{torf}}
\newcommand\tors{\operatorname{tors}}
\newcommand\suc{\operatorname{suc}}
\newcommand\pred{\operatorname{pred}}
\newcommand\ress{\operatorname{res'}}
\newcommand\res{\operatorname{res}}
\newcommand\Rep{\operatorname{Conf}}
\newcommand\Hom{\operatorname{Hom}}
\newcommand\GR{\operatorname{Gr}}
\newcommand\Ext{\operatorname{Ext}}
\newcommand\End{\operatorname{End}}
\newcommand\modd{\operatorname{mod}}
\newcommand\Mod{\operatorname{Mod}}
\newcommand\Fac{\operatorname{Fac}}
\newcommand\Sub{\operatorname{Sub}}
\newcommand\add{\operatorname{add}}
\newcommand\keer{\operatorname{ker}}
\newcommand\coker{\operatorname{coker}}
\newcommand\Keer{\operatorname{Ker}}
\newcommand\Subob{\operatorname{SubOb}}
\newcommand\Coker{\operatorname{Coker}}
\newcommand\Ind{\operatorname{Ind}}
\newcommand{\leqt}{\preceq}
\newcommand{\geqt}{\succeq}
\newcommand{\leet}{\prec}
\newcommand{\geet}{\succ}
\newcommand{\jo}{\mathbin{\vee}}
\newcommand{\me}{\mathbin{\wedge}}

\numberwithin{equation}{section}

\title{A Topological Approach to Torsion Theory with Applications to Homological Systems}

\author{
	Edson Ribeiro Alvares\thanks{Department of Mathematics, Federal University of Paraná, Curitiba, Brazil. Email: rolo@ufpr.br; rolo1rolo@gmail.com}
	\and
	Eduardo do Nascimento Marcos\thanks{Department of Mathematics, University of São Paulo, São Paulo, Brazil. Email: enmarcos@ime.usp.br}
	\and
	Matheus Vinicius dos Santos\thanks{Department of Mathematics, Federal University of Paraná, Curitiba, Brazil. Email: matheussucla@ufpr.br; umchazazibalo@gmail.com}
}

\date{}

\usepackage{imakeidx}
\makeindex[title=Index, intoc]

\begin{document}
	
	\maketitle
	
	\begin{center}
		
		\vspace{0.5em}
		
	\end{center}
	
	\begin{abstract}
		We study nested families of torsion pairs indexed by arbitrary pre-ordered sets in the setting of skeletally small abelian length categories. Using the Alexandrov topology on the indexing set, we identify these families with sheaves valued in the lattice of torsion-free classes. This description allows us to define mutations of nested families and to study how configurations behave under changes of index. For a fixed stratification map and a stratified object, we describe the compatible nested families as explicit intervals. We also construct stratum and substratum functors that assign to each semicompatible object its largest compatible quotient and subobject, respectively.
		
		We apply this theory to homological systems. We give criteria for constructing pre-homological systems from strata and substrata and show that every pre-homological system admits both realizations. For a pre-homological system indexed by a pre-ordered set $P$, the T-induced family embeds the $T_0$ quotient of $P$ into the lattice of torsion-free classes. We also describe the intersections of compatible torsion and torsion-free classes with the category of filtered objects in terms of their filtration factors. Consequently, exact equivalences that identify the indexed systems preserve these intersections.
	\end{abstract}
	
	\clearpage
	\tableofcontents
	\clearpage
	
	\section{Introduction}
	
	Torsion theory provides a framework for studying abelian categories through orthogonal pairs of subcategories and their associated canonical decompositions. Introduced by S. Dickson as a generalization of the classical notion of torsion for abelian groups \cite{ref001}, it has become closely connected with several aspects of the representation theory of finite-dimensional algebras. In classical tilting theory, S. Brenner and M. Butler \cite{ref052} established equivalences between the torsion class on each side of a tilting module and the torsion-free class on the other. More recently, the correspondence between basic support $\tau$-tilting modules and functorially finite torsion classes established by T. Adachi, O. Iyama, and I. Reiten \cite{ref002} relates module-theoretic constructions and mutations to the inclusion order on torsion classes. Further connections involve bricks, lattice structures, wide subcategories, and stability conditions \cite{ref003,ref004,ref005,ref006}.
	
	The scope of torsion theory also extends beyond abelian categories. In higher homological algebra, torsion classes have been introduced in $d$-abelian categories \cite{ref007} and studied in relation to torsion classes in the ambient abelian category \cite{ref008,ref009}. Further developments connect higher torsion classes with $\tau_d$-rigid pairs and silting complexes \cite{ref010}. Torsion classes, their lattice structures, and versions of $\tau$-tilting theory have also been investigated in extriangulated length categories \cite{ref011}. These developments illustrate how torsion-theoretic constructions extend to different homological settings.
	
	Within this theory, the relations between torsion pairs are themselves important objects of study. Ordered collections of torsion classes occur in maximal green sequences \cite{ref005}, chains of torsion classes \cite{ref006}, twin torsion pairs \cite{ref012}, and nested families of torsion pairs \cite{ref013}. Chains of higher torsion classes also give rise to Harder--Narasimhan filtrations in $d$-abelian categories \cite{ref008}. Although these constructions address different questions, they share the use of inclusion relations to organize several torsion pairs simultaneously. This suggests studying nested families as structures in their own right, together with the objects, maps, and constructions that respect their order.
	
	A related source of motivation comes from the theory of quasi-hereditary algebras and highest weight categories developed by E. Cline, B. Parshall, and L. Scott \cite{ref014}, and from the work of V. Dlab and C. Ringel \cite{ref015,ref016}. In this setting, an order on the simple modules determines standard modules, and each indecomposable projective module admits a filtration with standard modules as its successive quotients. The category of standardly filtered modules is therefore a central object of study. C. Ringel \cite{ref017} proved that this category is functorially finite. Since it is closed under extensions and direct summands, it consequently has relative almost split sequences by a theorem of M. Auslander and S. Smal{\o} \cite{ref034}. Ringel also constructed the characteristic tilting module underlying Ringel duality \cite{ref017}. The standardization process of V. Dlab and C. Ringel characterizes categories of standardly filtered modules over quasi-hereditary algebras in terms of suitable ordered families of objects \cite{ref016}.
	
	Standardly stratified algebras generalize the notion of a quasi-hereditary algebra by demanding that projective modules admit standard filtrations while allowing standard modules to have endomorphism rings that are not division rings. This approach was developed by V. Dlab \cite{ref018} and I. \'Agoston, V. Dlab, and E. Luk\'acs \cite{ref032}. E. Cline, B. Parshall, and L. Scott developed a theory of stratified algebras and studied stratified structures on endomorphism algebras, motivated by Schur algebras, representations of symmetric groups, and the Bernstein--Gelfand--Gelfand category $\mathcal{O}$ \cite{ref019}. The role of filtered modules and tilting constructions persists in this broader setting: I. \'Agoston, D. Happel, E. Luk\'acs, and L. Unger extended the theory of characteristic tilting modules and Ringel duality to standardly stratified algebras \cite{ref020}. More recently, T. Conde and J. K\"ulshammer studied the compatibility of standardly stratified structures and exact Borel subalgebras with idempotent subalgebras and quotients, relating this compatibility to the order on the simple modules \cite{ref021}.
	
	Stratifying systems allow us to study analogous filtration and orthogonality properties inside module categories without assuming that the ambient algebra is standardly stratified. K. Erdmann and C. S\'aenz introduced stratifying systems and related them to standardly stratified endomorphism algebras \cite{ref022}. E. Marcos, O. Mendoza, and C. S\'aenz subsequently developed their description through relative simple and relative projective modules \cite{ref023,ref024}. These results connect ordered families satisfying Hom- and $\Ext^1$-vanishing conditions with the structure of their filtered categories and with standardization constructions.
	
	Homological systems, introduced by O. Mendoza, C. S\'aenz, and C. Xi \cite{ref025}, extend this approach from linearly ordered indexing sets to pre-ordered sets. Their theory includes the study of filtered categories, relative homological dimensions, and tilting theory for pre-standardly stratified algebras. More recent work relates homological systems to bocses and exact Borel subalgebras \cite{ref026}, and establishes a tame--wild dichotomy for categories filtered by finite homological systems \cite{ref027}. These connections make the construction of homological systems and the study of their filtered categories relevant beyond the original setting of standard modules.
	
	Stratifying systems have also been studied beyond module categories. V. Santiago developed their theory in exact categories and related the resulting filtered categories to standardly filtered module categories \cite{ref028}. T. Br\"ustle, S. Hassoun, A. Shah, and A. Tattar subsequently studied stratifying systems in extriangulated categories and established conditions under which their filtered categories satisfy the Jordan--H\"older property \cite{ref029}.
	
	The main purpose of this paper is to develop a general framework for nested families of torsion pairs indexed by arbitrary pre-ordered sets and to use it in the study of homological systems. We use Alexandrov spaces to describe the indexing sets and sheaves to organize the torsion-theoretic data. This leads to spaces of configurations, operations on nested families, and functors that construct objects compatible with those configurations. The framework is developed for skeletally small abelian length categories. Its applications relate the Hom- and $\Ext^1$-vanishing conditions of homological systems to constructions using torsion subobjects and torsion-free quotients.
	
	Our starting point is the classical correspondence between pre-orders and Alexandrov topologies: upper sets are open, and order-preserving maps are precisely the continuous maps. This correspondence allows us to express conditions on indices through open and closed subsets, minimal neighborhoods, and $T_0$ quotients. The resulting topological description brings several constructions into a common setting, where families can be studied through their associated sheaves and their behavior under continuous maps.
	
	For an Alexandrov space $\mathcal{P}$ and a skeletally small abelian length category $\mathcal{A}$, we consider the space $\NF(\mathcal{P},\mathcal{A})$ of nested families of torsion pairs indexed by $\mathcal{P}$. We show that it is a complete lattice and relate it to the space of continuous maps from $\mathcal{P}$ to the space of torsion-free classes in $\mathcal{A}$ (Theorem \ref{atyytqt} and Proposition \ref{swoko}). A central feature of this description is its sheaf interpretation. To a nested family
	$\Gamma=\{(\mathcal{T}_k,\mathcal{F}_k)\}_{k\in\mathcal{P}}$,
	we associate the sheaf
	$$
	\mathcal{G}_{\Gamma}(U)
	=
	\bigcap_{k\in U}\mathcal{F}_k
	$$
	on the open subsets of $\mathcal{P}$, with values in the category defined by the inclusion order on torsion-free classes. Proposition \ref{wski} identifies the corresponding spaces of nested families and sheaves, with their specified orders. Dually, intersections of torsion classes define a sheaf on $\mathcal{P}^{\mathrm{op}}$. These descriptions allow us to work with the torsion-theoretic data over subsets of the indexing space, as well as at individual points.
	
	We next introduce stratification maps (Definition \ref{cdbcdg}). A stratification map assigns to each point $k$ a closed subset $\delta(k)$ that does not contain $k$. This assignment is continuous. The dual construction uses open subsets, ordered by reverse inclusion. Combining these maps with nested families gives configuration spaces and dual configuration spaces (Definition \ref{conf}). Evaluating the associated sheaves on the subsets selected by these maps produces new nested families, which we call mutations (Definition \ref{mutmut}). As an application, Theorem \ref{localiza} shows that these operations locate support $\tau$-tilting mutations along a chosen maximal chain of torsion-free classes: at a functorially finite class $M^\bot$, the resulting class either remains unchanged or equals $N^\bot$ for a left or right mutation $N$ of $M$.
	
	The same language provides a way to study families of objects in $\mathcal{A}$. We regard a proper graded object $M_{\bullet}=(M_k)_{k\in\mathcal{P}}$ as an assignment of a non-zero object to each point of $\mathcal{P}$. A stratification map $\delta$ specifies forbidden regions for morphisms by imposing
	$$
	\Hom_{\mathcal{A}}(M_k,M_j)=0
	\qquad\text{whenever }j\in\delta(k).
	$$
	This gives the notion of a $\delta$-stratified object. We define compatibility and semicompatibility with configurations and study the spaces of configurations associated with a fixed graded object. Conversely, every $\delta$-stratified object induces nested families with which it is compatible (Theorem \ref{galo2}). Thus, the framework relates configurations and graded objects in both directions.
	
	The stratum and substratum functors provide a central link between these constructions. For a dual configuration, the stratum functor sends semicompatible objects to compatible objects by taking the torsion-free quotients determined by the mutated family, component by component. Dually, the substratum functor uses the corresponding torsion subobjects. We prove that the stratum functor is left adjoint to the inclusion of the subcategory of compatible objects into that of semicompatible objects, while the substratum functor is right adjoint to the analogous inclusion. They therefore produce the largest compatible quotient and subobject, respectively. The resulting endofunctors are idempotent up to natural isomorphism. These constructions extend the universal properties of a torsion decomposition to families of objects indexed by an Alexandrov space.
	
	The framework also behaves naturally under changes of indexing space. Continuous maps induce pullbacks of configurations, making the configuration spaces contravariant functors (Theorem \ref{ngiyaphila}). When these maps preserve the attached objects up to isomorphism, pullback also preserves semicompatibility and compatibility. The corresponding spaces therefore define subfunctors of the configuration functors. Moreover, identifying topologically equivalent indices carrying isomorphic objects preserves these spaces up to homeomorphism. These results allow nested families and compatible objects to be compared across different presentations of their indexing spaces.
	
	We apply this framework to the construction of homological systems. One source of motivation is the result of O. Mendoza and H. Treffinger that TF-admissible decompositions of $\tau$-rigid modules produce stratifying systems through torsion-free functors \cite{ref031}. Previous work \cite{ref013} used nested families of torsion pairs to extend this approach beyond $\tau$-rigid modules and recover stratifying systems within torsion theory. Here, we extend that perspective to homological systems, whose indexing sets are pre-ordered rather than totally ordered.
	
	For these applications, we work in $\Bbbk$-linear, Hom-finite abelian length categories over an algebraically closed field $\Bbbk$, and allow systems of infinite size. We introduce pre-homological systems by retaining the Hom- and $\Ext^1$-vanishing conditions of a homological system without requiring indecomposability or pairwise non-isomorphism. Their characteristic objects are precisely the $\delta_M$-stratified objects satisfying the additional degree-one vanishing condition, where $\delta_M$ is the total stratification map. Taking indecomposable direct summands yields objects in the category of stratified objects, from which homological systems are obtained through morphisms and reductions (Theorem \ref{homological-systems-reduction}).
	
	Theorem \ref{teoprincipal} gives sufficient conditions under which the strata of a semicompatible object form a pre-homological system. These conditions involve $\Ext^1$-vanishing between the original components and their strata, together with Hom-vanishing involving the kernels of the corresponding torsion-free quotients. A dual criterion applies to substrata. Conversely, every pre-homological system is obtained by both constructions, using its characteristic object and suitable induced nested families. In particular, the framework recovers every homological system in the setting considered here. When the $T_0$ quotient of the indexing space is totally ordered, the additional Hom-vanishing follows from the nesting condition, yielding a direct extension of the construction from $\tau$-rigid modules.
	
	{\edr Further applications concern filtered categories and the recovery of stratifying systems from $\tau$-rigid modules. For a nested family compatible with a homological system, we identify the intersections of its torsion and torsion-free classes with the filtered category. These intersections are determined by the indexed system and are preserved by exact equivalences identifying the systems through a homeomorphism of their indexing spaces. The same description applies to the values of the associated sheaves on closed and open subsets. For finite intersections, we prove that the resulting inclusion orders are described by the finite Hoare and Smyth spaces of the quotient indexing space, with the appropriate reversal of order. These results do not require the Jordan--H\"older property. We also give direct proofs of consequences of the bijection between TF-ordered $\tau$-rigid modules and unsigned $\tau$-exceptional sequences formulated by A. Buan, M. Kaipel, and H. Terland \cite[Theorem 2.14]{ref033}, based on \cite{ref030,ref031}: every stratifying system over a hereditary algebra arises from the Mendoza--Treffinger construction (Theorem \ref{part1}), and an ordered system obtained by this construction determines its TF-admissible decomposition up to componentwise isomorphism (Theorem \ref{reconstrucao}). These proofs use Ext-projective stratifying systems and torsion classes, and recover the corresponding bijection in the hereditary case.}
	
	We conclude by showing that every pre-ordered set can occur as the indexing set of a homological system consisting of all simple objects of a suitable abelian length category. Every object of that category is filtered by the system. An infinite example also shows that such a filtered category may have no non-zero Ext-projective or Ext-injective objects. These applications illustrate both the scope of arbitrary pre-ordered indexing and the limits of results inherited from the finite setting. Throughout the paper, the common structure is supplied by nested torsion pairs, their associated sheaves, and the objects compatible with them, providing a framework for further constructions in torsion theory.
	
	\subsection{Outline of the paper}
	
	We begin in Section \ref{seccc2} by fixing notation and recalling the necessary background on abelian categories, torsion pairs, $\tau$-tilting theory, stratifying systems, and homological systems. Section \ref{nayeon} reviews the correspondence between pre-orders and Alexandrov spaces and establishes the topological conventions used throughout the paper.
	
	In Section \ref{seccc4}, we introduce nested families of torsion pairs indexed by arbitrary pre-ordered sets. We establish their complete lattice structure and describe them through continuous maps and sheaves. Section \ref{seccc5} introduces stratification maps, configuration spaces, and mutations of nested families through evaluations of the associated sheaves. We also show how these mutations locate support $\tau$-tilting mutations along maximal chains of torsion-free classes.
	
	Section \ref{123654789} develops the theory of $\delta$-stratified objects and their compatibility with configurations. We show that every such object induces compatible nested families and study the spaces of compatible and semicompatible configurations. In Section \ref{1593572468}, we construct the stratum and substratum functors, establish their adjunctions and universal properties, and examine their behavior under comparisons of configurations.
	
	In Section \ref{seccc8}, we introduce the category of stratified objects, allowing the indexing space to vary. We study pullbacks of configurations, prove the functoriality of the associated configuration spaces, and show that these spaces are preserved under reductions.
	
	Section \ref{seccc9} develops constructions of homological systems from stratified objects. We give criteria for constructing pre-homological systems from strata and substrata, prove that every pre-homological system arises from both constructions, and give applications to $\tau$-rigid modules.
	
	Section \ref{subsec:filtered-objects} studies the filtered category associated with a homological system. We identify its intersections with the torsion and torsion-free classes of a compatible nested family and show that exact equivalences identifying the indexed systems preserve these intersections. For finite intersections, we describe the resulting inclusion orders in terms of the finite Hoare and Smyth spaces of the quotient indexing space.
	
	In Section \ref{seccc10}, we realize the defining sequences of projective and injective systems associated with finite homological systems as canonical torsion sequences. We give a direct proof that every stratifying system over a hereditary algebra arises from a TF-admissible decomposition of a $\tau$-rigid module. We also reconstruct this decomposition from the resulting ordered system over arbitrary finite-dimensional algebras. Together, these arguments recover the known bijection in the hereditary case, expressed in terms of stratifying systems.

	Finally, Section \ref{seccc11} realizes every pre-ordered set as the indexing set of a homological system consisting of all simple objects of a suitable abelian length category. We conclude with an infinite example whose filtered category has no non-zero Ext-projective or Ext-injective objects.
	
	\section{Setting and Background}\label{seccc2}
	
	\subsection{Abelian Categories and Notation}
	
	Throughout this paper, unless otherwise stated, $\mathcal{A}$ denotes a skeletally small abelian length category.
	
	Recall that a category is {\bfseries abelian}\index{abelian category|textbf} if it is additive, every morphism has a kernel and a cokernel, every monomorphism is the kernel of its cokernel, and every epimorphism is the cokernel of its kernel. Here, additivity means that the morphism sets are abelian groups, composition is bilinear, and finite biproducts exist. We write these biproducts as direct sums. These properties allow us to work with subobjects, quotients, and exact sequences as in a category of modules.
	
	A non-zero object is called {\bfseries simple}\index{simple object|textbf} if it has no non-zero proper subobjects. An object $M$ has {\bfseries finite length} if it admits a finite filtration
	$$
	0=M_0\subsetneq M_1\subsetneq\cdots\subsetneq M_n=M
	$$
	whose successive quotients are simple. An abelian category is a {\bfseries length category}\index{abelian category!abelian length category|textbf} if every object has finite length. It is {\bfseries skeletally small}\index{skeletally small category|textbf} if there is a set of objects containing exactly one representative of each isomorphism class. The full subcategory on such a set is called a {\bfseries small skeleton}\index{skeletally small category!small skeleton|textbf}.
	
	For objects $X,Y\in\mathcal{A}$, we interpret $\Ext_{\mathcal{A}}^1(X,Y)$ as the Yoneda extension group, whose elements are equivalence classes of short exact sequences
	$$
	0\longrightarrow Y\longrightarrow E\longrightarrow X\longrightarrow0.
	$$
	Its zero element is represented by the split sequence. Thus, $\Ext_{\mathcal{A}}^1(X,Y)=0$ if and only if every such sequence splits. This interpretation does not require $\mathcal{A}$ to have enough projective or injective objects.
	
	For a class $\mathcal{C}$ of objects of $\mathcal{A}$, let $\mathcal{F}(\mathcal{C})$ denote the full subcategory consisting of the zero object and all objects $M$ admitting a finite filtration
	$$
	0=M_0\subsetneq M_1\subsetneq\cdots\subsetneq M_n=M
	$$
	such that every quotient $M_i/M_{i-1}$ is isomorphic to an object of $\mathcal{C}$. Such an object is called {\bfseries $\boldsymbol{\mathcal{C}}$-filtered}\index{filtered objects|textbf}. The category $\mathcal{F}(\mathcal{C})$ is closed under extensions and finite direct sums.
	
	We use $\add(\mathcal{C})$ to denote the full subcategory of objects isomorphic to direct summands of finite direct sums of objects of $\mathcal{C}$. For a single object $M$, we write $\add M$ instead of $\add(\{M\})$. In particular, $\add 0$ is the full subcategory of zero objects. We write $X\vert M$ to indicate that $X$ is isomorphic to a direct summand of $M$. For each positive integer $n$, let $\mathbb{I}_n:=\{1,\ldots,n\}$ with its natural order.
	
	For a class $\mathcal{C}$ of objects of $\mathcal{A}$, define
	\begin{eqnarray*}
		\mathcal{C}^{\bot}
		&:=&
		\{M\in\mathcal{A}\mid
		\Hom_{\mathcal{A}}(C,M)=0
		\text{ for every }C\in\mathcal{C}\},\\
		{}^{\bot}\mathcal{C}
		&:=&
		\{M\in\mathcal{A}\mid
		\Hom_{\mathcal{A}}(M,C)=0
		\text{ for every }C\in\mathcal{C}\}.
	\end{eqnarray*}
	We regard these classes as full subcategories of $\mathcal{A}$. For $\mathcal{C}=\{M\}$, we write $M^{\bot}$ and ${}^{\bot}M$ instead of $\{M\}^{\bot}$ and ${}^{\bot}\{M\}$, respectively.
	
	An object $M\in\mathcal{C}$ is called {\bfseries Ext-projective in $\boldsymbol{\mathcal{C}}$}\index{Ext-projective object|textbf} if
	$$
	\Ext_{\mathcal{A}}^1(M,C)=0
	\qquad\text{for every }C\in\mathcal{C}.
	$$
	Dually, it is called {\bfseries Ext-injective in $\boldsymbol{\mathcal{C}}$}\index{Ext-injective object|textbf} if
	$$
	\Ext_{\mathcal{A}}^1(C,M)=0
	\qquad\text{for every }C\in\mathcal{C}.
	$$
	
	For $M\in\mathcal{A}$, define
	\begin{eqnarray*}
		\Fac(M)
		&:=&
		\{X\in\mathcal{A}\mid
		M^n\twoheadrightarrow X
		\text{ for some } n\geq 0\},\\
		\Sub(M)
		&:=&
		\{X\in\mathcal{A}\mid
		X\hookrightarrow M^n
		\text{ for some } n\geq 0\},
	\end{eqnarray*}
	where $M^n$ denotes the direct sum of $n$ copies of $M$, with $M^0=0$, and we use the conventions $\hookrightarrow$ and $\twoheadrightarrow$ to denote monomorphisms and epimorphisms, respectively. We also regard $\Fac(M)$ and $\Sub(M)$ as full subcategories of $\mathcal{A}$.
	
	For a family $\{\mathcal{C}_k\}_{k\in X}$ of full subcategories of $\mathcal{A}$, we use
	$$
	\bigcup_{k\in X}\mathcal{C}_k
	\qquad\text{and}\qquad
	\bigcap_{k\in X}\mathcal{C}_k
	$$
	to denote the full subcategories whose objects belong to at least one $\mathcal{C}_k$ and to every $\mathcal{C}_k$, respectively. For an empty indexing set, the union has no objects and the intersection is $\mathcal{A}$.
	
	\subsection{Torsion Pairs}
	
	The facts recalled below can be found in \cite[Chapter VI]{ref035} and \cite{ref001}.
	
	A pair $(\mathcal{T},\mathcal{F})$ of full subcategories of $\mathcal{A}$, closed under isomorphisms, is called a {\bfseries torsion pair in $\boldsymbol{\mathcal{A}}$}\index{torsion pair|textbf} if
	$$
	\Hom_{\mathcal{A}}(T,F)=0
	\qquad\text{for all }T\in\mathcal{T}
	\text{ and }F\in\mathcal{F},
	$$
	and every object $M\in\mathcal{A}$ admits a short exact sequence
	$$
	0\longrightarrow t(M)\longrightarrow M\longrightarrow f(M)\longrightarrow0
	$$
	with $t(M)\in\mathcal{T}$ and $f(M)\in\mathcal{F}$. The subcategories $\mathcal{T}$ and $\mathcal{F}$ are called the {\bfseries torsion class}\index{torsion pair!torsion class|textbf} and the {\bfseries torsion-free class}\index{torsion pair!torsion-free class|textbf}, respectively. They determine one another through the identities
	$$
	\mathcal{T}={}^{\bot}\mathcal{F}
	\qquad\text{and}\qquad
	\mathcal{F}=\mathcal{T}^{\bot}.
	$$
	
	The displayed sequence is unique up to a unique isomorphism inducing the identity on $M$, and is called the {\bfseries canonical torsion sequence}\index{torsion pair!canonical torsion sequence|textbf} of $M$. Its terms define additive functors $t,f:\mathcal{A}\longrightarrow\mathcal{A}$, called the {\bfseries torsion functor}\index{torsion pair!torsion functor|textbf} and the {\bfseries torsion-free functor}\index{torsion pair!torsion-free functor|textbf}, respectively.
	
	More precisely, $t(M)$ is the largest subobject of $M$ belonging to $\mathcal{T}$: every morphism from an object of $\mathcal{T}$ to $M$ factors uniquely through $t(M)\longrightarrow M$. Dually, every morphism from $M$ to an object of $\mathcal{F}$ factors uniquely through $M\longrightarrow f(M)$. In particular, every quotient of $M$ belonging to $\mathcal{F}$ is a quotient of $f(M)$.
	
	The class $\mathcal{T}$ is closed under quotients and extensions, whereas $\mathcal{F}$ is closed under subobjects and extensions. Both are closed under finite direct sums and direct summands. Moreover,
	$$
	\mathcal{T}\cap\mathcal{F}=\add 0.
	$$
	For two torsion pairs $(\mathcal{T},\mathcal{F})$ and $(\mathcal{T}',\mathcal{F}')$, we have
	$$
	\mathcal{T}\subseteq\mathcal{T}'
	\quad\Longleftrightarrow\quad
	\mathcal{F}'\subseteq\mathcal{F}.
	$$
	
	We also recall the approximation terminology used below. Let $\mathcal{C}$ be a full subcategory of $\mathcal{A}$. A {\bfseries right $\boldsymbol{\mathcal{C}}$-approximation}\index{approximation|textbf}\index{approximation!right approximation|textbf} of an object $M$ is a morphism $u:C_M\longrightarrow M$, with $C_M\in\mathcal{C}$, through which every morphism from an object of $\mathcal{C}$ to $M$ factors. Left $\mathcal{C}$-approximations\index{approximation!left approximation|textbf} are defined dually. The subcategory $\mathcal{C}$ is called {\bfseries contravariantly finite}\index{contravariantly finite subcategory|textbf} if every object admits a right $\mathcal{C}$-approximation, {\bfseries covariantly finite}\index{covariantly finite subcategory|textbf} if every object admits a left $\mathcal{C}$-approximation, and {\bfseries functorially finite}\index{functorially finite subcategory|textbf} if both conditions hold.
	
	For a torsion pair $(\mathcal{T},\mathcal{F})$, the canonical maps $t(M)\longrightarrow M$ and $M\longrightarrow f(M)$ are a right $\mathcal{T}$-approximation and a left $\mathcal{F}$-approximation, respectively. Thus, $\mathcal{T}$ is contravariantly finite and $\mathcal{F}$ is covariantly finite.
	
	If $\Fac(M)$ is a torsion class for some $M\in\mathcal{A}$, its associated torsion-free class is $M^{\bot}$. Dually, if $\Sub(M)$ is a torsion-free class, its associated torsion class is ${}^{\bot}M$.
	
	Since $\mathcal{A}$ is a length category, every class $\mathcal{C}$ of objects generates a smallest torsion class and a smallest torsion-free class, given by
	$$
	\mathsf{T}(\mathcal{C}):={}^{\bot}(\mathcal{C}^{\bot})
	\qquad\text{and}\qquad
	\mathsf{F}(\mathcal{C}):=({}^{\bot}\mathcal{C})^{\bot},
	$$
	respectively. These yield the torsion pairs
	$$
	(\mathsf{T}(\mathcal{C}),\mathcal{C}^{\bot})
	\qquad\text{and}\qquad
	({}^{\bot}\mathcal{C},\mathsf{F}(\mathcal{C})).
	$$
	Thus, if a torsion class $\mathcal{T}$ contains $\mathcal{C}$, then $\mathsf{T}(\mathcal{C})\subseteq\mathcal{T}$; dually, if a torsion-free class $\mathcal{F}$ contains $\mathcal{C}$, then $\mathsf{F}(\mathcal{C})\subseteq\mathcal{F}$. In particular,
	$$
	\mathsf{T}(\varnothing)=\mathsf{F}(\varnothing)=\add 0.
	$$
	
	We distinguish $\mathcal{F}(\mathcal{C})$, the category of $\mathcal{C}$-filtered objects, from $\mathsf{F}(\mathcal{C})$, the torsion-free class generated by $\mathcal{C}$. For a single object $M$, we write $\mathsf{T}(M)$ and $\mathsf{F}(M)$ instead of $\mathsf{T}(\{M\})$ and $\mathsf{F}(\{M\})$, respectively.
	
	\subsection{\texorpdfstring{$\tau$}{τ}-Tilting Theory}
	
	Whenever we work with module categories, $A$ denotes a finite-dimensional, basic, connected algebra over an algebraically closed field $\Bbbk$, and $\modd A$ denotes the category of finitely generated right $A$-modules. We recall below the notions and results from $\tau$-tilting theory used in this paper.
	
	For $M\in\modd A$, let $\vert M\vert$ denote the number of isomorphism classes of indecomposable direct summands of $M$. The module $M$ is called {\bfseries basic}\index{basic object|textbf} if its indecomposable summands in a Krull--Schmidt decomposition are pairwise non-isomorphic. Thus, $\vert A_A\vert$ is the number of isomorphism classes of simple $A$-modules. We denote the Auslander--Reiten translations by $\tau$ and $\tau^{-}$, and the standard duality by $D=\Hom_{\Bbbk}(-,\Bbbk)$.
	
	An $A$-module $M$ is called {\bfseries $\boldsymbol{\tau}$-rigid}\index{$\tau$-rigid|textbf} if
	$$
	\Hom_A(M,\tau M)=0.
	$$
	Dually, it is called {\bfseries $\boldsymbol{\tau^{-}}$-rigid}\index{$\tau$-rigid!$\tau^{-}$-rigid|textbf} if
	$$
	\Hom_A(\tau^{-}M,M)=0.
	$$
	Every $\tau$-rigid or $\tau^{-}$-rigid module $M$ satisfies $\vert M\vert\leq\vert A_A\vert$ \cite[Proposition 1.3]{ref002}.
	
	A pair $(M,P)$, where $M\in\modd A$ and $P$ is projective, is called a {\bfseries $\boldsymbol{\tau}$-rigid pair}\index{$\tau$-rigid!$\tau$-rigid pair|textbf} if $M$ is $\tau$-rigid and $\Hom_A(P,M)=0$. It is called a {\bfseries support $\boldsymbol{\tau}$-tilting pair}\index{$\tau$-rigid!support $\tau$-tilting pair|textbf} if, in addition,
	$$
	\vert M\vert+\vert P\vert=\vert A_A\vert.
	$$
	A module $M$ is called {\bfseries support $\boldsymbol{\tau}$-tilting}\index{$\tau$-rigid!support $\tau$-tilting module|textbf} if it occurs as the first component of such a pair. A $\tau$-rigid module $M$ is called {\bfseries $\boldsymbol{\tau}$-tilting}\index{$\tau$-rigid!$\tau$-tilting module|textbf} if $\vert M\vert=\vert A_A\vert$.
	
	We denote by $\mathrm{s}\tau\text{-}\mathrm{tilt}\,A$ the set of isomorphism classes of basic support $\tau$-tilting $A$-modules, and freely identify its elements with representatives. For each such module $M$, the basic projective module $P$ completing it to a support $\tau$-tilting pair is unique up to isomorphism \cite[Proposition 2.3]{ref002}.
	
	To define mutation, we use direct sums of pairs componentwise. A $\tau$-rigid pair $(U,Q)$ is called {\bfseries almost complete}\index{$\tau$-rigid!almost complete support $\tau$-tilting pair|textbf} if
	$$
	\vert U\vert+\vert Q\vert=\vert A_A\vert-1.
	$$
	A pair is basic if both components are basic. Every basic almost complete $\tau$-rigid pair is a direct summand of exactly two basic support $\tau$-tilting pairs, up to isomorphism \cite[Theorem 2.18]{ref002}. These two pairs are called {\bfseries mutations}\index{$\tau$-rigid!mutation|textbf} of each other, as are their corresponding support $\tau$-tilting modules.
	
	If $M$ and $N$ are mutations of each other, then $N$ is a {\bfseries left mutation}\index{$\tau$-rigid!left mutation|textbf} of $M$ when $\Fac(N)\subsetneq\Fac(M)$, and a {\bfseries right mutation}\index{$\tau$-rigid!right mutation|textbf} of $M$ when $\Fac(M)\subsetneq\Fac(N)$ \cite[Theorem 2.33]{ref002}.
	
	The following properties relate $\tau$-rigidity to torsion theory.
	
	\begin{prop}\cite[Theorem 5.10]{ref034}\label{rigidoextproj}
		Let $M\in\modd A$ be $\tau$-rigid. Then $\Fac(M)$ is a functorially finite torsion class, and $M$ is Ext-projective in $\Fac(M)$.
	\end{prop}
	
	Both assertions are also stated in \cite[Proposition 1.2(b)]{ref002}. More generally, the assignment $M\mapsto\Fac(M)$ gives a bijection between $\mathrm{s}\tau\text{-}\mathrm{tilt}\,A$ and the functorially finite torsion classes in $\modd A$ \cite[Theorem 2.7]{ref002}. Its inverse assigns to a torsion class the basic module obtained by taking one representative of each isomorphism class of its indecomposable Ext-projective objects.
	
	An algebra $A$ is called {\bfseries $\boldsymbol{\tau}$-tilting finite}\index{$\tau$-tilting finite algebra|textbf} if there are only finitely many isomorphism classes of basic $\tau$-tilting $A$-modules. This is equivalent to finiteness of $\mathrm{s}\tau\text{-}\mathrm{tilt}\,A$, and also to finiteness of the set of torsion classes in $\modd A$ \cite[Definition 1.1, Theorem 3.8 and Proposition 3.9]{ref003}.
	
	The next result establishes the existence of suitable mutations of a basic support $\tau$-tilting module whenever its associated torsion class is strictly comparable with another torsion class, which need not be functorially finite.
	
	\begin{teo}[\cite{ref003}, Theorem 3.1]\label{agua}
		Let $M$ be a basic support $\tau$-tilting $A$-module. The following statements hold:
		\begin{enumerate}
			\item If $\mathcal{T}$ is a torsion class in $\modd A$ such that $\mathcal{T}\subsetneq\Fac(M)$, then there exists a left mutation $N$ of $M$ such that
			$$
			\mathcal{T}\subseteq\Fac(N)\subsetneq\Fac(M).
			$$
			
			\item If $\mathcal{T}$ is a torsion class in $\modd A$ such that $\Fac(M)\subsetneq\mathcal{T}$, then there exists a right mutation $L$ of $M$ such that
			$$
			\Fac(M)\subsetneq\Fac(L)\subseteq\mathcal{T}.
			$$
		\end{enumerate}
	\end{teo}
	
	\subsection{Stratifying Systems}
	
	Stratifying systems were introduced by K. Erdmann and C. S\'aenz in \cite{ref022} as a generalization of standard modules. Subsequent characterizations by E. Marcos, O. Mendoza, and C. S\'aenz describe these systems through Hom- and Ext-vanishing conditions and through associated Ext-projective objects \cite{ref023,ref024}.
	
	We recall the finite versions used below. All comparisons between indices in this subsection are taken in $\mathbb{I}_n$ with its natural order.
	
	\begin{deff}\label{SS}
		Let $\Theta=\{\Theta(j)\}_{j\in\mathbb{I}_n}$ be a family of non-zero $A$-modules. The pair $(\Theta,\leq)$ is called a {\bfseries stratifying system of size $\boldsymbol{n}$}\index{stratifying system|textbf} if the following conditions hold:
		\begin{enumerate}
			\item $\Theta(j)$ is indecomposable for every $j\in\mathbb{I}_n$.
			\item $\Hom_A(\Theta(k),\Theta(j))=0$ whenever $k>j$.
			\item $\Ext_A^1(\Theta(k),\Theta(j))=0$ whenever $k\geq j$.
		\end{enumerate}
	\end{deff}
	
	The Hom-vanishing condition implies that the modules $\Theta(j)$ are pairwise non-isomorphic. As above, $\mathcal{F}(\Theta)$ denotes the category of $\Theta$-filtered modules.
	
	\begin{deff}\label{EPSS}\index{stratifying system!Ext-projective stratifying system|textbf}
		Let $\Theta=\{\Theta(j)\}_{j\in\mathbb{I}_n}$ be a family of non-zero $A$-modules, and let $\mathbb{W}=\{W(j)\}_{j\in\mathbb{I}_n}$ be a family of indecomposable $A$-modules. The triple $(\Theta,\mathbb{W},\leq)$ is called an {\bfseries Ext-projective stratifying system of size $\boldsymbol{n}$} (EPSS, for short) if the following conditions hold:
		\begin{enumerate}
			\item $\Hom_A(\Theta(k),\Theta(j))=0$ whenever $k>j$.
			
			\item For every $i\in\mathbb{I}_n$, there is a short exact sequence
			\begin{equation}\label{seqexact}
				0\longrightarrow K(i)\longrightarrow W(i)
				\longrightarrow\Theta(i)\longrightarrow0
			\end{equation}
			with
			$$
			K(i)\in\mathcal{F}(\{\Theta(j)\mid j>i\}).
			$$
			
			\item $\Ext_A^1(W,L)=0$ for every $L\in\mathcal{F}(\Theta)$, where
			$$
			W=\bigoplus_{j=1}^{n}W(j).
			$$
		\end{enumerate}
	\end{deff}
	
	In particular, every $W(i)$ belongs to $\mathcal{F}(\Theta)$ and is Ext-projective in this category. The following result relates the two definitions.
	
	\begin{prop}[\cite{ref024}, Corollary 2.15]\label{cor}
		Let $\Theta=\{\Theta(j)\}_{j\in\mathbb{I}_t}$ be a family of non-zero $A$-modules. The following conditions are equivalent:
		\begin{enumerate}
			\item $(\Theta,\leq)$ is a stratifying system.
			\item There exists a family $\mathbb{W}=\{W(j)\}_{j\in\mathbb{I}_t}$ such that $(\Theta,\mathbb{W},\leq)$ is an Ext-projective stratifying system.
		\end{enumerate}
		When these conditions hold, $\mathbb{W}$ is uniquely determined up to componentwise isomorphism.
	\end{prop}
	
	Dually, an {\bfseries Ext-injective stratifying system}\index{stratifying system!Ext-injective stratifying system|textbf} associated with $(\Theta,\leq)$ is a triple $(\Theta,\mathbb{Y},\leq)$, where $\mathbb{Y}=\{Y(i)\}_{i\in\mathbb{I}_n}$ is a family of indecomposable modules such that, for every $i\in\mathbb{I}_n$, there is a short exact sequence
	$$
	0\longrightarrow\Theta(i)\longrightarrow Y(i)\longrightarrow Z(i)\longrightarrow0
	$$
	with
	$$
	Z(i)\in\mathcal{F}(\{\Theta(j)\mid j<i\}),
	$$
	and
	$$
	\Ext_A^1(L,Y)=0
	\qquad\text{for every }L\in\mathcal{F}(\Theta),
	\qquad
	Y:=\bigoplus_{i=1}^{n}Y(i).
	$$
	Every finite stratifying system admits such an associated system, unique up to componentwise isomorphism. This follows by applying Proposition \ref{cor} to the dual modules with the reversed order.
	
	We shall also use the following consequences of the defining sequences of an Ext-projective stratifying system.
	
	\begin{lema}[\cite{ref024}, Lemma 2.6]\label{EPSSlemma2.6}
		Let $(\Theta,\mathbb{W},\leq)$ be an Ext-projective stratifying system of size $t$, with the sequences \eqref{seqexact}. For all $i,j\in\mathbb{I}_t$ such that $j\geq i$, the following statements hold:
		\begin{enumerate}
			\item $\Hom_A(K(j),\Theta(i))=0$.
			\item The epimorphism $W(j)\longrightarrow\Theta(j)$ induces an isomorphism
			$$
			\Hom_A(\Theta(j),\Theta(i))
			\cong
			\Hom_A(W(j),\Theta(i)).
			$$
		\end{enumerate}
	\end{lema}
	
	In particular, the modules $W(j)$ are pairwise non-isomorphic, so $W$ is basic. Indeed, if $j>i$, the lemma gives $\Hom_A(W(j),\Theta(i))=0$, whereas the defining epimorphism $W(i)\longrightarrow\Theta(i)$ is non-zero.
	
	Exceptional sequences originated in the study of vector bundles on $\mathbb{P}^2$ \cite{ref038}. We use the following module-theoretic formulation \cite{ref039,ref040}.
	
	\begin{deff}\label{ES}\index{exceptional sequence|textbf}
		Let $\mathcal{X}=\{X(j)\}_{j\in\mathbb{I}_n}$ be a family of $A$-modules. The ordered family $(\mathcal{X},\leq)$ is called an {\bfseries exceptional sequence of length $\boldsymbol{n}$} if the following conditions hold:
		\begin{enumerate}
			\item $\End_A(X(j))\cong\Bbbk$ for every $j\in\mathbb{I}_n$.
			\item $\Hom_A(X(k),X(j))=0$ whenever $k>j$.
			\item $\Ext_A^l(X(k),X(j))=0$ whenever $k\geq j$ and $l\geq1$.
		\end{enumerate}
	\end{deff}
	
	Every module in an exceptional sequence is non-zero and indecomposable. Over a hereditary algebra, stratifying systems coincide with exceptional sequences \cite{ref037}.
	
	Recall that an $A$-module $T$ is called {\bfseries partial tilting}\index{partial tilting module|textbf} if its projective dimension is at most one and $\Ext_A^1(T,T)=0$. The following is the Ext-projective version of \cite[Lemma 3.1]{ref037}; the statement for an algebra that is not connected follows by considering its connected components.
	
	\begin{lema}\label{tilting}
		Let $A$ be a hereditary algebra, and let $(\Theta,\mathbb{W},\leq)$ be an Ext-projective stratifying system of size $t$, where $\mathbb{W}=\{W(j)\}_{j\in\mathbb{I}_t}$. Then
		$$
		W=\bigoplus_{j=1}^{t}W(j)
		$$
		is a basic partial tilting module. In particular,
		$$
		t\leq\vert A_A\vert.
		$$
	\end{lema}
	
	Indeed, $W\in\mathcal{F}(\Theta)$, so its Ext-projectivity gives $\Ext_A^1(W,W)=0$. Since $A$ is hereditary, $W$ has projective dimension at most one. It is basic by Lemma \ref{EPSSlemma2.6} and the observation following it. Thus $W$ is partial tilting and hence $\tau$-rigid, so $t=\vert W\vert\leq\vert A_A\vert$ by \cite[Proposition 1.3]{ref002}.
	
	We conclude with the construction of stratifying systems from $\tau$-rigid modules due to O. Mendoza and H. Treffinger \cite{ref031}.
	
	\begin{deff}
		Let $M\in\modd A$ be a non-zero basic $\tau$-rigid module. An ordered decomposition into indecomposable modules
		$$
		M=\bigoplus_{i=1}^{t}M_i
		$$
		is called {\bfseries torsion-free admissible}\index{torsion-free admissible decomposition|textbf} (TF-admissible, for short) if
		$$
		M_i\notin\Fac\left(\bigoplus_{j>i}M_j\right)
		\qquad\text{for every }i\in\mathbb{I}_t.
		$$
	\end{deff}
	
	\begin{teo}[\cite{ref031}, Theorem 3.4]\label{afqrsgwt}
		Let $M$ be a non-zero basic $\tau$-rigid module with a TF-admissible decomposition
		$$
		M=\bigoplus_{j=1}^{t}M_j.
		$$
		For each $1\leq k\leq t+1$, let $f_k$ denote the torsion-free functor associated with the torsion pair
		$$
		\left(
		\Fac\left(\bigoplus_{j=k}^{t}M_j\right),
		\left(\bigoplus_{j=k}^{t}M_j\right)^{\bot}
		\right).
		$$
		Here, the sum is zero when $k=t+1$, so $f_{t+1}$ is naturally isomorphic to the identity functor. Then
		$$
		\Delta_M=\{\Delta_k:=f_{k+1}(M_k)\}_{k\in\mathbb{I}_t},
		$$
		with the natural order on $\mathbb{I}_t$, is a stratifying system of size $t$.
	\end{teo}
	
	We call $\Delta_M$ the {\bfseries $\boldsymbol{M}$-standard system}\index{$M$-standard system|textbf} associated with the given TF-admissible decomposition. This terminology refers to the ordered decomposition, not merely to the module $M$.
	
	\begin{prop}[\cite{ref031}, Corollary 3.6]\label{abcabc}
		Let $M\in\modd A$ be a non-zero basic $\tau$-rigid module, and let $\Delta_M$ be the $M$-standard system associated with a TF-admissible decomposition of $M$. Then
		$$
		\mathsf{T}(\Delta_M)=\Fac(M).
		$$
	\end{prop}
	
	Suppose that the TF-admissible decomposition
	$$
	M=\bigoplus_{j=1}^{t}M_j
	$$
	induces the system $\Delta_M=\{\Theta(j)\}_{j\in\mathbb{I}_t}$. For each $k\in\mathbb{I}_t$, the ordered decomposition
	$$
	N=\bigoplus_{j=k}^{t}M_j
	$$
	is again TF-admissible and induces the system $\{\Theta(j)\}_{k\leq j\leq t}$, with the inherited order. Indeed, the torsion-free functor used at each remaining position is unchanged. Consequently, Proposition \ref{abcabc} gives
	$$
	\mathsf{T}(\{\Theta(j)\mid k\leq j\leq t\})
	=
	\Fac\left(\bigoplus_{j=k}^{t}M_j\right).
	$$
	
	\subsection{Homological Systems}
	
	O. Mendoza, C. S\'aenz, and C. Xi introduced homological systems over pre-ordered sets as a generalization of stratifying systems over totally ordered sets \cite{ref025}. We briefly recall their original module-theoretic setting. Let $(\mathcal{P},\leq)$ be a finite pre-ordered set, and write $i<j$ whenever $i\leq j$ and $j\nleq i$. The expressions $i\nleq j$ and $i\nless j$ denote the negations of the relations $i\leq j$ and $i<j$, respectively. By definition, $i\nless j$ if and only if $i\nleq j$ or $j\leq i$. In particular, if $i$ and $j$ are incomparable, then both $i\nleq j$ and $i\nless j$ hold. On the other hand, if $i$ and $j$ are equivalent, then both $i\leq j$ and $i\nless j$ hold, even when $i\neq j$.
	\begin{deff}
		Let $\Delta=\{\Delta(i)\}_{i\in\mathcal{P}}$ be a family of non-zero $A$-modules. The triple $(\Delta,\mathcal{P},\leq)$ is called a {\bfseries homological system} if the following conditions hold:
		\begin{enumerate}
			\item The modules $\Delta(i)$ are indecomposable and pairwise non-isomorphic.
			\item $\Hom_A(\Delta(i),\Delta(j))=0$ whenever $i\nleq j$.
			\item $\Ext_A^1(\Delta(i),\Delta(j))=0$ unless $i<j$.
		\end{enumerate}
	\end{deff}
	
	\begin{deff}

		Let $(\Delta,\mathcal{P},\leq)$ be a homological system in $\modd A$. A {\bfseries projective system associated with $\boldsymbol{\Delta}$} is a family $\mathbb{W}=\{W(i)\}_{i\in\mathcal{P}}$ of indecomposable $A$-modules satisfying the following conditions:
		\begin{enumerate}
			\item For every $i\in\mathcal{P}$, there is a short exact sequence
			$$
			0\longrightarrow K(i)\longrightarrow W(i)\longrightarrow\Delta(i)\longrightarrow 0
			$$
			with $K(i)\in\mathcal{F}(\{\Delta(j)\mid i<j\})$.
			\item $\Ext_A^1(W(i),L)=0$ for every $i\in\mathcal{P}$ and every $L\in\mathcal{F}(\Delta)$.
		\end{enumerate}
	\end{deff}
	
	Dually, an {\bfseries injective system associated with $\boldsymbol{\Delta}$} is a family $\mathbb{Y}=\{Y(i)\}_{i\in\mathcal{P}}$ of indecomposable $A$-modules such that $\Ext_A^1(L,Y(i))=0$ for every $L\in\mathcal{F}(\Delta)$ and every $i\in\mathcal{P}$, and there is a short exact sequence
	$$
	0\longrightarrow\Delta(i)\longrightarrow Y(i)\longrightarrow C(i)\longrightarrow 0
	$$
	with $C(i)\in\mathcal{F}(\{\Delta(j)\mid j<i\})$ for every $i\in\mathcal{P}$.
	
	Every finite homological system in $\modd A$ admits an associated projective system and an associated injective system \cite[Theorem~3.12 and Corollary~3.19]{ref025}.
	
	\section{Pre-orders and Alexandrov-discrete Spaces}\label{nayeon}
	
	In this section, we recall the correspondence between pre-orders and Alexandrov topologies and collect the basic facts used throughout the paper. An Alexandrov-discrete space (or Alexandrov space, for short) is a topological space in which arbitrary intersections of open sets are open \cite{ref041}. There is a bijective correspondence between Alexandrov topologies and pre-orders on a fixed set \cite{ref041, ref051}: each pre-order determines a topology whose open sets are precisely its upper sets, and each Alexandrov topology determines a specialization pre-order. Note that the convention adopted here is opposite to that used in \cite{ref051}, where open subsets are lower sets.
	
	This correspondence allows us to view structures indexed by pre-ordered sets as structures over topological spaces. Alexandrov spaces also occur in digital topology, where they provide models for digital images using spaces constructed from the Khalimsky line \cite{ref044}, in theoretical computer science \cite[Sections 3.6 and 3.7]{ref045}, and in mathematical logic, through their connections with interior algebras and modal logic \cite{ref042,ref045}. More generally, the interplay between order and topology plays a fundamental role in domain theory and programming language semantics \cite{ref046}.
	
	\begin{deff}
		A {\bfseries pre-ordered set}\index{pre-order|textbf}\index{pre-order!pre-ordered set|textbf} $(\mathcal{P}, \leq)$ is a non-empty set equipped with a relation $\leq$, called a {\bfseries pre-order}, satisfying the following conditions:
		
		\begin{enumerate}
			\item (reflexivity) $x \leq x$ for every $x \in \mathcal{P}$.
			\item (transitivity) if $x \leq y$ and $y \leq z$, then $x \leq z$ for all $x, y, z \in \mathcal{P}$.
		\end{enumerate}
		
		If, in addition, the relation $\leq$ is antisymmetric, that is, $x \leq y \text{ and } y \leq x \Rightarrow x = y$,
		then $(\mathcal{P}, \leq)$ is called a {\bfseries partially ordered set}\index{partially ordered set|textbf} (or {\bfseries poset})\index{poset|textbf}.
	\end{deff}
	
	In a pre-ordered set, distinct elements may satisfy both $x \leq y$ and $y \leq x$. We call $x$ and $y$ equivalent, and write $x \sim y$, if both inequalities hold. This defines an equivalence relation. We write $x < y$ to indicate that $x \leq y$ and $x \nsim y$. An element $x\in\mathcal{P}$ is called {\bfseries maximal}\index{maximal element|textbf} if there is no $y\in\mathcal{P}$ such that $x<y$, and {\bfseries minimal}\index{minimal element|textbf} if there is no $y\in\mathcal{P}$ such that $y<x$. The quotient set $\overline{\mathcal{P}} := \mathcal{P}/\sim$ is partially ordered by declaring that $\bar{x} \leq \bar{y}$ in $\overline{\mathcal{P}}$ if and only if $x \leq y$ in $\mathcal{P}$, where $\bar{x}$ denotes the equivalence class of $x \in \mathcal{P}$.
	
	For $x,y\in\mathcal P$ with $x\leq y$, the {\bfseries interval}\index{interval|textbf} from $x$ to $y$ is the subset
	$$
	[x,y]:=\{z\in\mathcal P\mid x\leq z\leq y\},
	$$
	equipped with the induced pre-order. In particular, $[x,x]$ is the equivalence class of $x$. A subset $E\subseteq\mathcal P$ is an {\bfseries antichain}\index{antichain|textbf} if its distinct elements are pairwise incomparable, that is, if $x\nleq y$ and $y\nleq x$ for all distinct $x,y\in E$. The empty set is an antichain.
	
	\begin{exem}
		The set $\{1, 2, 3\}$ equipped with the relation $\leq$ consisting of the reflexive relations together with $1 \leq 2$, $1 \leq 3$, $2 \leq 3$, and $3 \leq 2$ is a pre-ordered set. Note that $2 \sim 3$ but $2 \neq 3$.
		
		Another example is $\mathbb{R}^2$, with the pre-order defined by $x \leq y$ if and only if $\vert x \vert \leq \vert y \vert$, where the absolute value notation denotes the Euclidean norm. In this case, $x \sim y$ if and only if $x$ and $y$ have the same distance from $(0, 0)$.
		
		More generally, any function $f:X \longrightarrow \mathbb{R}$ on a non-empty set induces a pre-order $\leqt$ on $X$ defined by
		$x \leqt y \Leftrightarrow f(x) \leq f(y).$
	\end{exem}
	
	\begin{deff}
		A partially ordered set $(\mathcal{P}, \leq)$ is called {\bfseries totally ordered}\index{totally ordered set|textbf} if, for all $x,y \in \mathcal{P}$, either $x \leq y$ or $y \leq x$.
		
		Let $(\mathcal{P}, \leq)$ be a partially ordered set and let $S \subseteq \mathcal{P}$. An element $u \in \mathcal{P}$ is an {\bfseries upper bound}\index{upper bound|textbf} of $S$ if $s \leq u$ for every $s \in S$. The {\bfseries supremum}\index{supremum|textbf} of $S$, when it exists, is its least upper bound and is denoted by $\bigvee S$. Dually, an element $l \in \mathcal{P}$ is a {\bfseries lower bound}\index{lower bound|textbf} of $S$ if $l \leq s$ for every $s \in S$. The {\bfseries infimum}\index{infimum|textbf} of $S$, when it exists, is its greatest lower bound and is denoted by $\bigwedge S$.
		
		A partially ordered set is called a {\bfseries lattice}\index{lattice|textbf} if every pair of elements has a supremum and an infimum. It is called a {\bfseries complete lattice}\index{lattice!complete lattice|textbf} if every subset has a supremum and an infimum, including the empty subset. In particular, every complete lattice has a least element $\bigvee \varnothing$ and a greatest element $\bigwedge \varnothing$.
	\end{deff}
	
	\begin{deff}
		Let $\Preord$ denote the category whose objects are pre-ordered sets $(\mathcal{P}, \leq)$ and whose morphisms are monotone maps. Explicitly, if $(\mathcal{P}, \leq)$ and $(\mathcal{Q}, \preceq)$ are pre-ordered sets, then
		$$
		\Hom_{\Preord}(\mathcal{P}, \mathcal{Q})
		=
		\left\{
		f:\mathcal{P}\longrightarrow\mathcal{Q}
		\;\middle|\;
		x\leq y \Rightarrow f(x)\preceq f(y)
		\right\}.
		$$
	\end{deff}
	
	\begin{deff}
		Let $(\mathcal{P},\leq)$ be a pre-ordered set. A subset $U \subseteq \mathcal{P}$ is called an {\bfseries upper set}\index{upper set|textbf} if
		$$
		x \in U \text{ and } x \leq y \Rightarrow y \in U.
		$$
		
		Dually, a subset $F \subseteq \mathcal{P}$ is called a {\bfseries lower set}\index{lower set|textbf} if
		$$
		x \in F \text{ and } y \leq x \Rightarrow y \in F.
		$$
	\end{deff}
	
	We now describe the correspondence between pre-ordered sets and Alexandrov spaces.
	
	\begin{deff}
		A topological space $(X,\tau)$ is called an {\bfseries Alexandrov space}\index{Alexandrov space|textbf} if arbitrary intersections of open subsets are open; that is, for every family $\{U_i\}_{i \in I}$ of open subsets of $X$, one has
		$$
		\bigcap_{i \in I} U_i \in \tau.
		$$
	\end{deff}
	
	Equivalently, arbitrary unions of closed subsets are closed. Moreover, every point $x \in X$ has a smallest open neighborhood with respect to inclusion, namely, the intersection of all open subsets containing $x$. These smallest open neighborhoods form a basis for the topology.
	
	\begin{deff}
		Let $\Alex$ denote the full subcategory of $\Top$ whose objects are non-empty Alexandrov spaces.
	\end{deff}
	
	The collection of all upper sets of a pre-ordered set $(\mathcal{P},\leq)$ defines an Alexandrov topology on $\mathcal{P}$, whose closed subsets are precisely the lower sets. In this topology, the smallest open subset containing $x$ is
	$$
	\mathrm{U}_x := \{y \in \mathcal{P} \mid x \leq y\},
	$$
	while the smallest closed subset containing $x$ is
	$$
	\mathrm{F}_x := \{y \in \mathcal{P} \mid y \leq x\}.
	$$
	
	Conversely, let $(X,\tau)$ be a topological space. The {\bfseries specialization pre-order}\index{pre-order!specialization pre-order|textbf} on $X$ is defined by
	$$
	x \leq y \Leftrightarrow x \in \overline{\{y\}}.
	$$
	Thus, $x \leq y$ if and only if every open subset containing $x$ also contains $y$. We say that $x$ is a {\bfseries specialization}\index{pre-order!specialization|textbf} of $y$, and that $y$ is a {\bfseries generalization}\index{pre-order!generalization|textbf} of $x$.
	
	If $X$ is an Alexandrov space, its open subsets are precisely the upper sets for its specialization pre-order. Thus, the topology is completely determined by this pre-order, and the two constructions above are mutually inverse.
	
	\begin{prop}\label{continua}
		Let $(\mathcal{P},\leq)$ and $(\mathcal{Q},\leqt)$ be pre-ordered sets endowed with their Alexandrov topologies. A map
		$$
		f : \mathcal{P} \longrightarrow \mathcal{Q}
		$$
		is continuous if and only if it is monotone, that is, if and only if
		$$
		x \leq y \Rightarrow f(x) \leqt f(y).
		$$
	\end{prop}
	
	\begin{teo}
		The categories $\Preord$ and $\Alex$ are isomorphic.
		
		Let $\Top_{\ne\varnothing}$ denote the full subcategory of $\Top$ consisting of non-empty spaces. The functor $F$ assigns to each such space its specialization pre-order, and $G$ assigns to each pre-ordered set its Alexandrov topology of upper sets. Both functors leave the underlying maps unchanged.
		$$
		
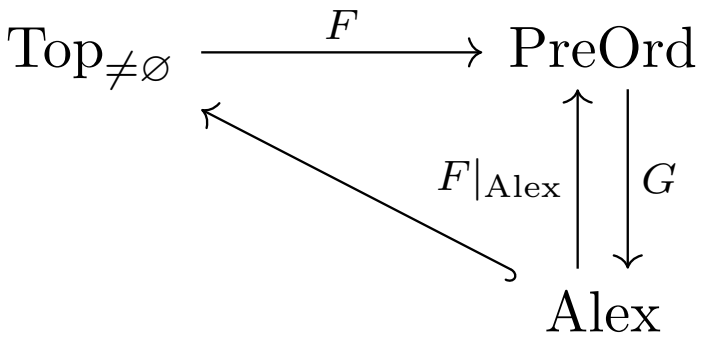
\begin{tikzcd}[row sep=large, column sep=huge]
			\Top_{\ne\varnothing} \arrow[r, "F"]
			& \Preord \arrow[d, shift left=1ex, "G"] \\
			& \Alex \arrow[ul, hook] \arrow[u, shift left=1ex, "F|_{\Alex}"]
		\end{tikzcd}
		$$
		The diagonal arrow is the inclusion, and the functors $F|_{\Alex}$ and $G$ are mutually inverse.
	\end{teo}
	
	Throughout the paper, we identify pre-ordered sets with their associated Alexandrov spaces and use the two descriptions interchangeably. Under this identification, monotone maps are precisely continuous maps. Unless otherwise stated, the pre-order on an Alexandrov space is its specialization pre-order.
	
	An Alexandrov space is $\boldsymbol{T_0}$\index{$T_0$-space|textbf} if and only if its specialization pre-order is antisymmetric. More generally, two points satisfy $x \sim y$ if and only if they belong to exactly the same open subsets. Thus, the equivalence classes in $\overline{\mathcal{P}}$ consist precisely of the topologically indistinguishable points of $\mathcal{P}$.
	
	The canonical projection \index{canonical projection $\pi_{\mathcal{P}}$|textbf}
	$$
	\pi_{\mathcal{P}}:\mathcal{P}\longrightarrow\overline{\mathcal{P}},
	\qquad
	x\mapsto \bar{x},
	$$
	is continuous, open, and closed with respect to the associated Alexandrov topologies. In particular, it is a quotient map, and $\overline{\mathcal{P}}$ is the $T_0$-quotient of $\mathcal{P}$.
	
	Every open or closed subset of $\mathcal{P}$ is a union of equivalence classes. Consequently, direct image and inverse image under $\pi_{\mathcal{P}}$ give mutually inverse, inclusion-preserving bijections between the open subsets of $\mathcal{P}$ and those of $\overline{\mathcal{P}}$, and likewise between their closed subsets.
	
	Every continuous map $f:\mathcal{P}\longrightarrow\mathcal{Q}$ preserves equivalence of points and therefore induces a unique continuous map
	$$
	\bar{f}:\overline{\mathcal{P}}\longrightarrow\overline{\mathcal{Q}},
	\qquad
	\bar{f}(\bar{x})=\overline{f(x)},
	$$
	such that
	$$
	\bar{f}\circ\pi_{\mathcal{P}}=\pi_{\mathcal{Q}}\circ f.
	$$
	
	If a continuous map $f: \mathcal{P} \longrightarrow \mathcal{Q}$ is constant on the fibers of $\pi_{\mathcal{P}}: \mathcal{P} \longrightarrow \overline{\mathcal{P}}$, the universal property of the quotient gives a unique continuous map $f': \overline{\mathcal{P}} \longrightarrow \mathcal{Q}$ such that $f' \circ \pi_{\mathcal{P}} = f$ \cite[Theorem 22.2]{ref043}. This condition holds automatically when $\mathcal{Q}$ is $T_0$. To simplify notation, we shall also denote $f'$ by $f$. The domain will be clear from the context: $f: \mathcal{P} \longrightarrow \mathcal{Q}$ is evaluated at elements $j, k, l \in \mathcal{P}$, whereas $f: \overline{\mathcal{P}} \longrightarrow \mathcal{Q}$ is evaluated at equivalence classes $\bar{j}, \bar{k}, \bar{l} \in \overline{\mathcal{P}}$.
	
	Let $\mathcal{P}$ be an Alexandrov space with specialization pre-order $\leq$. We denote by $\mathcal{P}^{\mathrm{op}}$ the same underlying set equipped with the opposite pre-order, that is, $x \leq^{\mathrm{op}} y$ in $\mathcal{P}^{\mathrm{op}}$ if and only if $y \leq x$ in $\mathcal{P}$. Equivalently, the open subsets of $\mathcal{P}^{\mathrm{op}}$ are precisely the closed subsets of $\mathcal{P}$. Note that $\overline{\mathcal{P}^{\mathrm{op}}} = \overline{\mathcal{P}}^{\mathrm{op}}$. 
	
	Every pre-ordered set $\mathcal P$ can be regarded as a category whose objects are the elements of $\mathcal P$ and in which there is a unique morphism $x\longrightarrow y$ if $x\leq y$, and no such morphism otherwise. Reflexivity provides the identity morphisms, and transitivity defines composition. Since $x\leq^{\mathrm{op}} y$ if and only if $y\leq x$, the category associated with $\mathcal P^{\mathrm{op}}$ is precisely the opposite of the category associated with $\mathcal P$. This explains the notation $\mathcal P^{\mathrm{op}}$.
	
	For Alexandrov spaces $\mathcal{P}$ and $\mathcal{Q}$, we equip
	$\Hom_{\Alex}(\mathcal{P},\mathcal{Q})$ with the pointwise pre-order
	$$
	f\leq g
	\quad\Longleftrightarrow\quad
	f(x)\leq g(x) \text{ in } \mathcal{Q}
	\text{ for every } x\in\mathcal{P},
	$$
	and with the associated Alexandrov topology. If $\mathcal{Q}$ is $T_0$, this pre-order is a partial order.
	
	For any Alexandrov spaces $\mathcal{P}$ and $\mathcal{Q}$, we have the equality of Hom-sets
	$$
	\Hom_{\Alex}(\mathcal{P},\mathcal{Q}) = \Hom_{\Alex}(\mathcal{P}^{\mathrm{op}},\mathcal{Q}^{\mathrm{op}}).
	$$
	Indeed, reversing both pre-orders preserves monotonicity. We shall therefore use the same notation for $f: \mathcal{P} \longrightarrow \mathcal{Q}$ and $f: \mathcal{P}^{\mathrm{op}} \longrightarrow \mathcal{Q}^{\mathrm{op}}$, passing between these interpretations without further comment.
	
	Although these Hom-sets coincide as sets, their pointwise pre-orders are opposite. Thus, the identity on the underlying set induces a homeomorphism
	$$
	\Hom_{\Alex}(\mathcal{P},\mathcal{Q})^{\mathrm{op}}
	\longrightarrow
	\Hom_{\Alex}(\mathcal{P}^{\mathrm{op}},\mathcal{Q}^{\mathrm{op}}).
	$$
	
	A map $\sigma: \mathcal{P} \longrightarrow \mathcal{Q}$ between Alexandrov spaces is a homeomorphism if and only if $\sigma$ is a bijection such that, for all $x,y \in \mathcal{P}$, $x \leq y$ in $\mathcal{P}$ if and only if $\sigma(x) \leq \sigma(y)$ in $\mathcal{Q}$. Equivalently, $\sigma$ is an isomorphism of pre-ordered sets.
	
	Every subspace of an Alexandrov space is Alexandrov, and its specialization pre-order is the restriction of the ambient pre-order. Finite products of Alexandrov spaces are also Alexandrov, with the coordinatewise specialization pre-order:
	$$
	(p,q)\leq(p',q')
	\quad\Longleftrightarrow\quad
	p\leq p' \text{ in } \mathcal{P}
	\text{ and } q\leq q' \text{ in } \mathcal{Q}.
	$$
	Moreover, every quotient space of an Alexandrov space is Alexandrov.
	
	The lattice properties of a poset also admit a topological description. Let $\mathcal{P}$ be a $T_0$ Alexandrov space. Then $\mathcal{P}$ is a lattice if and only if, for every $x,y\in\mathcal{P}$, the intersection $\mathrm{U}_x\cap\mathrm{U}_y$ is the smallest open neighborhood of some point, and the intersection $\mathrm{F}_x\cap\mathrm{F}_y$ is the closure of some point. These points are necessarily unique and are, respectively, the supremum and the infimum of $x$ and $y$. Thus,
	$$
	\mathrm{U}_{x\vee y}=\mathrm{U}_x\cap\mathrm{U}_y,
	\qquad
	\mathrm{F}_{x\wedge y}=\mathrm{F}_x\cap\mathrm{F}_y.
	$$
	
	Similarly, $\mathcal{P}$ is a complete lattice if and only if these properties hold for arbitrary families, including the empty family. In that case, for every subset $A\subseteq\mathcal{P}$,
	$$
	\mathrm{U}_{\bigvee A}=\bigcap_{a\in A}\mathrm{U}_a,
	\qquad
	\mathrm{F}_{\bigwedge A}=\bigcap_{a\in A}\mathrm{F}_a.
	$$
	For the empty family, both intersections are understood to be $\mathcal{P}$.
	
	The following lemma will be used repeatedly throughout the paper. For related topological properties of $T_0$ Alexandrov spaces, see \cite[Theorem 2.8]{ref047}. Recall that a topological space $\mathcal{P}$ is called {\bfseries separable}\index{separable space|textbf} if it contains a countable dense subset $X \subseteq \mathcal{P}$, and {\bfseries irreducible}\index{irreducible|textbf} if it is non-empty and every pair of non-empty open subsets has non-empty intersection.
	
	\begin{lema}\label{eliminacaonoruega}
		Let $\mathcal{P}$ be an Alexandrov space.
		\begin{enumerate}
			\item If $\mathcal{P}$ has an element $m$ such that $m \leq k$ for every $k \in \mathcal{P}$, then $\mathcal{P}$ is compact.
			\item If $\mathcal{P}$ has an element $M$ such that $k \leq M$ for every $k \in \mathcal{P}$, then $\mathcal{P}$ is separable and irreducible.
		\end{enumerate}
	\end{lema}
	
	\begin{proof}
		(1) Let $\mathcal{H} = \{\mathcal{U}_i\}_{i \in I}$ be an open cover of $\mathcal{P}$. Choose $j \in I$ such that $m \in \mathcal{U}_j$. Since $\mathcal{U}_j$ is an upper set containing $m$, we have $\mathcal{U}_j = \mathcal{P}$. Thus, $\{\mathcal{U}_j\}$ is a finite subcover, so $\mathcal{P}$ is compact.
		
		(2) Let $\mathcal{U}$ be a non-empty open subset of $\mathcal{P}$, and choose $j \in \mathcal{U}$. Since $\mathcal{U}$ is an upper set and $j \leq M$, we have $M \in \mathcal{U}$. Hence, $\{M\}$ meets every non-empty open subset and is therefore dense in $\mathcal{P}$. This proves separability. Moreover, any two non-empty open subsets contain $M$, so their intersection is non-empty. Thus, $\mathcal{P}$ is irreducible.
	\end{proof}
	
	\begin{setup}
		Unless otherwise stated, $\mathcal{P}$ denotes a non-empty Alexandrov space with specialization pre-order $\leq$, and $\overline{\mathcal{P}}$ denotes its $T_0$-quotient. We use the same symbol $\leq$ for the pre-order on $\mathcal{P}$ and the induced partial order on $\overline{\mathcal{P}}$.
	\end{setup}
	
	For each $k \in \mathcal{P}$, we use the following notation:
	\begin{eqnarray*}
		\mathrm{U}_k &:=& \{j \in \mathcal{P} \mid k \leq j\},\\
		\mathrm{G}_k &:=& \{j \in \mathcal{P} \mid k < j\},\\
		\mathrm{F}_k &:=& \{j \in \mathcal{P} \mid k \geq j\},\\
		\mathrm{S}_k &:=& \{j \in \mathcal{P} \mid k > j\}.
	\end{eqnarray*}
	
	The sets $\mathrm{U}_k$ and $\mathrm{F}_k$ consist of the {\bfseries generalizations}\index{generalizations of $k$|textbf} and {\bfseries specializations}\index{specializations of $k$|textbf} of $k \in \mathcal{P}$, respectively. The sets $\mathrm{G}_k$ and $\mathrm{S}_k$ consist of its {\bfseries proper generalizations}\index{generalizations of $k$!proper generalizations of $k$|textbf} and {\bfseries proper specializations}\index{specializations of $k$!proper specializations of $k$|textbf}, respectively, where ``proper'' excludes all points equivalent to $k$.
	
	The subsets $\mathrm{U}_k$ and $\mathrm{G}_k$ are open in $\mathcal{P}$, whereas $\mathrm{F}_k$ and $\mathrm{S}_k$ are closed. Moreover, $\mathrm{U}_k$ is the smallest open subset containing $k$, and $\mathrm{F}_k$ is the smallest closed subset containing $k$. Equivalently, they are the closures of $\{k\}$ in $\mathcal{P}^{\mathrm{op}}$ and $\mathcal{P}$, respectively.
	
	The set $\mathrm{G}_k$ is the largest open subset of $\mathcal{P}$ contained in $\mathrm{U}_k$ and not containing $k$. Dually, $\mathrm{S}_k$ is the largest closed subset of $\mathcal{P}$ contained in $\mathrm{F}_k$ and not containing $k$. If $\mathcal{P}$ is $T_0$, then $\mathrm{G}_k = \mathrm{U}_k \setminus \{k\}$ and $\mathrm{S}_k = \mathrm{F}_k \setminus \{k\}$. Finally, $\mathrm{G}_k = \varnothing$ if and only if $k$ is maximal in $\mathcal{P}$, and $\mathrm{S}_k = \varnothing$ if and only if $k$ is minimal in $\mathcal{P}$.
	
	For finite pre-ordered sets, we use Hasse diagrams to represent the induced partial order on the set of equivalence classes. We also use an expanded version of these diagrams to display the individual elements of each class.
	
	\begin{deff}
		Let $\mathcal{P}$ be a finite pre-ordered set. The {\bfseries Hasse diagram}\index{Hasse diagram|textbf} of $\overline{\mathcal{P}}$ has one vertex for each equivalence class. There is an arrow from $\bar{x}$ to $\bar{y}$ if $\bar{x}<\bar{y}$ and there is no $\bar{z}\in\overline{\mathcal{P}}$ such that
		$$
		\bar{x}<\bar{z}<\bar{y}.
		$$
		In this case, we say that $\bar{y}$ {\bfseries covers}\index{Hasse diagram!$\bar{y}$ covers $\bar{x}$|textbf} $\bar{x}$.
		
		An {\bfseries expanded Hasse diagram}\index{Hasse diagram!expanded Hasse diagram|textbf} of $\mathcal{P}$ has one vertex for each element of $\mathcal{P}$. Within each equivalence class, draw pairs of opposite arrows so that the vertices of the class form a connected subgraph. Whenever $\bar{y}$ covers $\bar{x}$ in $\overline{\mathcal{P}}$, at least one arrow is drawn from an element of $\bar{x}$ to an element of $\bar{y}$. Every arrow between distinct classes points from the lower class to a class covering it.
	\end{deff}
	
	For a poset, the expanded diagram coincides with the usual Hasse diagram after identifying each element with its equivalence class.
	
	The equivalence classes can be arranged in horizontal layers by successively removing maximal elements of $\overline{\mathcal{P}}$. More precisely, set
	$$
	R_0:=\overline{\mathcal{P}},
	\qquad
	L_r:=\operatorname{Max}(R_{r-1}),
	\qquad
	R_r:=R_{r-1}\setminus L_r
	\quad (r\geq 1),
	$$
	where $\operatorname{Max}(R_{r-1})$ denotes the set of maximal elements of $R_{r-1}$ with its induced order. Place $L_1$ at the top, $L_2$ immediately below it, and so on, until no vertices remain. 
	
	In an expanded diagram, all elements of the same equivalence class are placed on the same horizontal layer. Arrows between distinct classes point upwards, whereas arrows within a class run in both directions. The arrows between classes are determined by the covering relations, independently of the layers; in particular, an arrow may connect vertices in non-consecutive layers.
	
	The pre-order on $\mathcal{P}$ can be recovered from its expanded diagram: $x \leq y$ if and only if there is a directed path from $x$ to $y$, allowing paths of length zero. In particular, $x \sim y$ if and only if there are directed paths in both directions.
	
	\begin{exem}\label{ex:alexandrov-three-spaces}
		Let $\mathcal{P}_1, \mathcal{P}_2$ and $\mathcal{P}_3$ be the finite Alexandrov spaces represented by the following expanded Hasse diagrams:
		
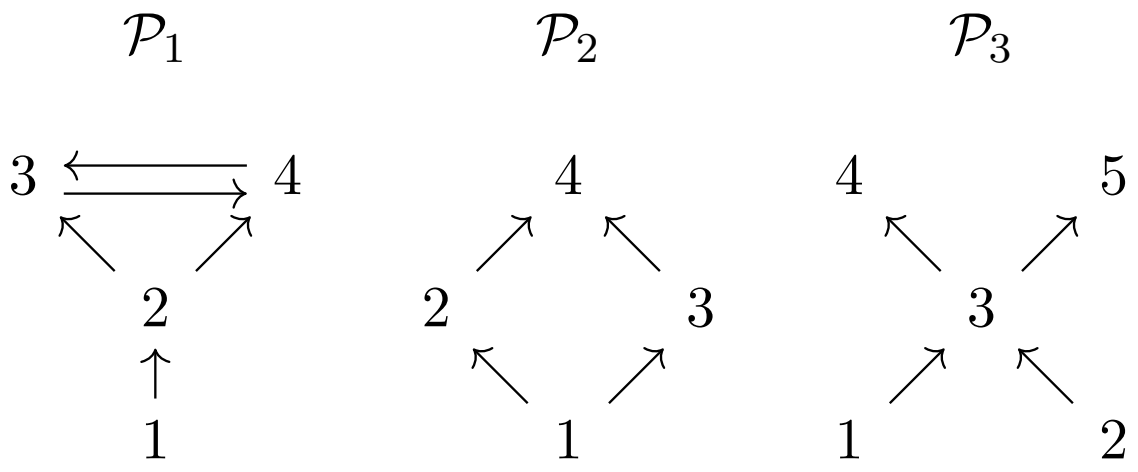
\[\begin{tikzcd}[column sep=tiny,row sep=small]
			& {\mathcal{P}_1} &&&& {\mathcal{P}_2} &&&& {\mathcal{P}_3} & \\
			3 && 4 &&& 4 &&& 4 && 5 \\
			& 2 &&& 2 && 3 &&& 3 \\
			& 1 &&&& 1 &&& 1 && 2
			\arrow[shift right, from=2-1, to=2-3]
			\arrow[shift right, from=2-3, to=2-1]
			\arrow[from=3-2, to=2-1]
			\arrow[from=3-2, to=2-3]
			\arrow[from=3-5, to=2-6]
			\arrow[from=3-7, to=2-6]
			\arrow[from=3-10, to=2-9]
			\arrow[from=3-10, to=2-11]
			\arrow[from=4-2, to=3-2]
			\arrow[from=4-6, to=3-5]
			\arrow[from=4-6, to=3-7]
			\arrow[from=4-9, to=3-10]
			\arrow[from=4-11, to=3-10]
		\end{tikzcd}\]
		
		In these diagrams, $k > j$ if and only if there is a directed path from $j$ to $k$ but none from $k$ to $j$. In $\mathcal{P}_1$, we have $3 \sim 4$ but $3 \neq 4$, so $\mathcal{P}_1$ is not $T_0$. In contrast, $\mathcal{P}_2$ and $\mathcal{P}_3$ are $T_0$, and their diagrams are ordinary Hasse diagrams.
	\end{exem}
	
	The following table summarizes the correspondence between pre-orders and Alexandrov spaces. Throughout, $\mathcal{P}$ and $\mathcal{Q}$ are non-empty Alexandrov spaces, equipped with their specialization pre-orders. Each row gives equivalent descriptions of the same condition or construction. All topological properties refer to the Alexandrov topologies. The characterizations of density, compactness, and irreducibility in the table below follow from the basis of smallest open neighborhoods. A subset is dense if and only if it meets every $\mathrm{U}_x$. If $\mathcal{P}$ is compact, the cover $\{\mathrm{U}_x\}_{x\in\mathcal{P}}$ has a finite subcover. Conversely, if finitely many smallest open neighborhoods cover $\mathcal{P}$, then any open cover has a finite subcover, obtained by choosing one member containing the distinguished point of each of these neighborhoods. Finally, irreducibility is equivalent to requiring that $\mathrm{U}_x\cap\mathrm{U}_y$ be non-empty for every pair of points.
	
	\begingroup
	\small
	\renewcommand{\arraystretch}{1.25}
	\begin{longtable}{|>{\raggedright\arraybackslash}p{0.44\textwidth}|>{\raggedright\arraybackslash}p{0.44\textwidth}|}
		\caption{A dictionary between pre-orders and Alexandrov spaces.}
		\label{tab:preorders-alexandrov}\\
		\hline
		\textbf{Pre-orders} & \textbf{Alexandrov spaces}\\
		\hline
		\endfirsthead
		
		\hline
		\textbf{Pre-orders} & \textbf{Alexandrov spaces}\\
		\hline
		\endhead
		
		\multicolumn{2}{r}{\emph{Continued on the next page.}}\\
		\endfoot
		
		\endlastfoot
		
		$x \leq y$.
		&
		$x \in \overline{\{y\}}$; equivalently, every open subset containing $x$ contains $y$.
		\\ \hline
		
		$x \sim y$.
		&
		$x$ and $y$ belong to exactly the same open subsets.
		\\ \hline
		
		$U \subseteq \mathcal{P}$ is an upper set.
		&
		$U$ is open.
		\\ \hline
		
		$F \subseteq \mathcal{P}$ is a lower set.
		&
		$F$ is closed.
		\\ \hline
		
		$\mathrm{U}_k = \{j \in \mathcal{P} \mid k \leq j\}$.
		&
		The smallest open neighborhood of $k$.
		\\ \hline
		
		$\mathrm{F}_k = \{j \in \mathcal{P} \mid j \leq k\}$.
		&
		The closure of $\{k\}$.
		\\ \hline
		
		$\mathrm{G}_k = \{j \in \mathcal{P} \mid k < j\}$.
		&
		The largest open subset contained in $\mathrm{U}_k$ and not containing $k$.
		\\ \hline
		
		$\mathrm{S}_k = \{j \in \mathcal{P} \mid j < k\}$.
		&
		The largest closed subset contained in $\mathrm{F}_k$ and not containing $k$.
		\\ \hline
		
		$\{x \in \mathcal{P} \mid x \leq a \text{ for some } a \in A\}$, where $A \subseteq \mathcal{P}$.
		&
		The closure of $A$.
		\\ \hline
		
		$\{x \in \mathcal{P} \mid \mathrm{U}_x \subseteq A\}$, where $A \subseteq \mathcal{P}$.
		&
		The interior of $A$.
		\\ \hline
		
		The restriction of the pre-order to a non-empty subset $A \subseteq \mathcal{P}$.
		&
		The subspace topology on $A$.
		\\ \hline
		
		The opposite pre-order on $\mathcal{P}^{\mathrm{op}}$.
		&
		The topology whose open subsets are the closed subsets of $\mathcal{P}$.
		\\ \hline
		
		The quotient poset $\overline{\mathcal{P}}$.
		&
		The $T_0$-quotient of $\mathcal{P}$.
		\\ \hline
		
		$\mathcal{P}$ is partially ordered.
		&
		$\mathcal{P}$ is $T_0$.
		\\ \hline
		
		$x \leq y$ holds only when $x=y$.
		&
		$\mathcal{P}$ is discrete; equivalently, $\mathcal{P}$ is $T_1$.
		\\ \hline
		
		$x \leq y$ for all $x,y \in \mathcal{P}$.
		&
		$\mathcal{P}$ is indiscrete.
		\\ \hline
		
		The relation $\leq$ is an equivalence relation.
		&
		The $T_0$-quotient $\overline{\mathcal{P}}$ is discrete.
		\\ \hline
		
		For all $x,y \in \mathcal{P}$, either $x \leq y$ or $y \leq x$.
		&
		For any open subsets $U,V \subseteq \mathcal{P}$, either $U \subseteq V$ or $V \subseteq U$.
		\\ \hline
		
		$\mathcal{P}$ is totally ordered.
		&
		$\mathcal{P}$ is $T_0$, and its open subsets are totally ordered by inclusion.
		\\ \hline
		
		$\mathcal{P}$ is a lattice.
		&
		$\mathcal{P}$ is $T_0$; every intersection of two smallest open neighborhoods is a smallest open neighborhood, and every intersection of two point closures is a point closure.
		\\ \hline
		
		$\mathcal{P}$ is a complete lattice.
		&
		$\mathcal{P}$ is $T_0$; arbitrary intersections of smallest open neighborhoods are smallest open neighborhoods, and arbitrary intersections of point closures are point closures, including empty intersections.
		\\ \hline
		
		$m \leq k$ for every $k \in \mathcal{P}$.
		&
		The only open subset containing $m$ is $\mathcal{P}$.
		\\ \hline
		
		$k \leq M$ for every $k \in \mathcal{P}$.
		&
		$\{M\}$ is dense in $\mathcal{P}$.
		\\ \hline
		
		$k$ is maximal in $\mathcal{P}$.
		&
		$\mathrm{G}_k = \varnothing$; equivalently, the equivalence class of $k$ is open.
		\\ \hline
		
		$k$ is minimal in $\mathcal{P}$.
		&
		$\mathrm{S}_k = \varnothing$; equivalently, the equivalence class of $k$ is closed.
		\\ \hline
		
		For every $x \in \mathcal{P}$, there exists $d \in D$ such that $x \leq d$, where $D \subseteq \mathcal{P}$.
		&
		$D$ is dense in $\mathcal{P}$.
		\\ \hline
		
		There exists a countable subset $D \subseteq \mathcal{P}$ such that every $x \in \mathcal{P}$ satisfies $x \leq d$ for some $d \in D$.
		&
		$\mathcal{P}$ is separable.
		\\ \hline
		
		There exists a finite subset $A \subseteq \mathcal{P}$ such that every $x \in \mathcal{P}$ satisfies $a \leq x$ for some $a \in A$.
		&
		$\mathcal{P}$ is compact.
		\\ \hline
		
		Every pair of elements of $\mathcal{P}$ has a common upper bound.
		&
		$\mathcal{P}$ is irreducible.
		\\ \hline
		
		$f:\mathcal{P}\longrightarrow\mathcal{Q}$ is monotone.
		&
		$f:\mathcal{P}\longrightarrow\mathcal{Q}$ is continuous.
		\\ \hline
		
		$f:\mathcal{P}\longrightarrow\mathcal{Q}$ is an isomorphism of pre-ordered sets.
		&
		$f:\mathcal{P}\longrightarrow\mathcal{Q}$ is a homeomorphism.
		\\ \hline
		
		$f:\mathcal{P}\longrightarrow\mathcal{Q}$ is injective, and $x \leq y$ if and only if $f(x) \leq f(y)$.
		&
		$f:\mathcal{P}\longrightarrow\mathcal{Q}$ is a topological embedding.
		\\ \hline
	\end{longtable}
	\endgroup	
	
	\section{Nested Families of Torsion Pairs}\label{seccc4}
	
	Torsion theory in abelian categories was introduced by S. Dickson as a generalization of the classical notion of torsion for abelian groups \cite{ref001}. Ordered collections of torsion pairs provide a way to study the structure of abelian categories. Examples include maximal green sequences \cite[Definition 4.8]{ref005}, chains of torsion classes \cite[Definition 1.1]{ref006}, twin torsion pairs \cite[Section 3]{ref012}, and nested families of torsion pairs \cite[Definition 3.1]{ref013}.
	
	In this section, we extend the notion of a nested family of torsion pairs to families indexed by arbitrary pre-ordered sets. This will allow us to extend the constructions of stratifying systems in \cite{ref013} to homological systems. We use the language of Alexandrov spaces to express these families and the constructions that follow in topological terms.
	
	\subsection{Nested Families and Continuous Maps}
	
	To make the size conventions explicit, we assume that there is a small skeleton $\mathcal{S}$ of $\mathcal{A}$, which we fix, and set $S:=\operatorname{Ob}(\mathcal{S})$. Every full subcategory $\mathcal{C}$ of $\mathcal{A}$ that is closed under isomorphisms is completely determined by the subset
	$$
	S_{\mathcal{C}}:=\{X\in S\mid X\in\mathcal{C}\}.
	$$
	In particular, torsion and torsion-free classes can be represented by subsets of $S$. We denote the sets of representing subsets by $\tors(\mathcal{A})$ and $\torf(\mathcal{A})$, respectively, and identify their elements with the corresponding classes. Under this identification, inclusion of representing subsets is equivalent to inclusion of classes.
	
	Ordered by inclusion, $\tors(\mathcal{A})$ and $\torf(\mathcal{A})$ are complete lattices \cite{ref004}. We regard them as $T_0$ Alexandrov spaces with respect to these orders.
	
	We now define nested families indexed by an arbitrary Alexandrov space $\mathcal{P}$, equipped with its specialization pre-order $\leq$.
	
	\begin{deff}\label{nested2}
		A {\bfseries nested family of torsion pairs in $\boldsymbol{\mathcal{A}}$ indexed by $\boldsymbol{\mathcal{P}}$}\index{nested family of torsion pairs|textbf} (nested family, for short) is an indexed family $\Gamma = \{(\mathcal{T}_k, \mathcal{F}_k)\}_{k \in \mathcal{P}}$ of torsion pairs in $\mathcal{A}$ satisfying $\mathcal{F}_j \subseteq \mathcal{F}_k$ whenever $j \leq k$.
		
		We denote by $t_k$ and $f_k$ the torsion and torsion-free functors associated with the torsion pair $(\mathcal{T}_k, \mathcal{F}_k)$, respectively.
	\end{deff}
	
	Equivalently, a nested family satisfies $\mathcal{T}_j \supseteq \mathcal{T}_k$ whenever $j \leq k$. In particular, if $j \sim k$, then $\mathcal{F}_j = \mathcal{F}_k$ and $\mathcal{T}_j = \mathcal{T}_k$, so equivalent indices correspond to the same torsion pair. The converse need not hold: distinct, non-equivalent indices may also correspond to the same torsion pair. For example, the equality $\mathcal{F}_k = \mathcal{F}_j$ may hold when $j$ and $k$ are incomparable in $\mathcal{P}$, that is, when $j\nleq k$ and $k\nleq j$.
	
	When $(\mathcal{P},\leq)$ is totally ordered, this definition gives a decreasing chain of torsion classes, in accordance with the monotonicity condition in \cite[Definition 1.1]{ref006}. In contrast to the definition in \cite[Definition 3.1]{ref013}, our definition does not require the inclusions of torsion classes to be proper. We denote by $\NF(\mathcal{P},\mathcal{A})$ the set of nested families of torsion pairs in $\mathcal{A}$ indexed by $\mathcal{P}$. This is a set because each family is determined by a function from $\mathcal{P}$ to $\torf(\mathcal{A})$.
	
	We equip $\NF(\mathcal{P},\mathcal{A})$ with the pointwise order induced by inclusion of torsion-free classes.
	
	\begin{deff}\label{EWEWE}
		Let $\Gamma = \{(\mathcal{T}_k, \mathcal{F}_k)\}_{k \in \mathcal{P}}$ and $\Gamma' = \{(\mathcal{T}'_k, \mathcal{F}'_k)\}_{k \in \mathcal{P}}$ be nested families of torsion pairs in $\mathcal{A}$ indexed by $\mathcal{P}$. We write $\Gamma \leq \Gamma'$ if $\mathcal{F}_k \subseteq \mathcal{F}'_k$ for every $k \in \mathcal{P}$, or equivalently, if $\mathcal{T}'_k \subseteq \mathcal{T}_k$ for every $k \in \mathcal{P}$. In this case, we say that {\bfseries $\boldsymbol{\Gamma}$ is coarser than $\boldsymbol{\Gamma'}$}\index{nested family of torsion pairs!coarser nested family|textbf}, or equivalently, that {\bfseries $\boldsymbol{\Gamma'}$ is finer than $\boldsymbol{\Gamma}$}\index{nested family of torsion pairs!finer nested family|textbf}.
	\end{deff}
	
	This order is opposite to the one used in \cite[Definition 6.1]{ref013}, while the meanings of ``coarser'' and ``finer'' remain unchanged. We regard $\NF(\mathcal{P},\mathcal{A})$ as an Alexandrov space with respect to this partial order.
	
	If $\sigma:\mathcal{P}' \longrightarrow \mathcal{P}$ is a homeomorphism, reindexing induces a homeomorphism $(-)^{\sigma}:\NF(\mathcal{P},\mathcal{A}) \longrightarrow \NF(\mathcal{P}',\mathcal{A})$. For $\Gamma = \{(\mathcal{T}_k, \mathcal{F}_k)\}_{k \in \mathcal{P}} \in \NF(\mathcal{P},\mathcal{A})$, it is given by $(\Gamma)^{\sigma} := \{(\mathcal{T}_{\sigma(k)}, \mathcal{F}_{\sigma(k)})\}_{k \in \mathcal{P}'}$, and its inverse is $(-)^{\sigma^{-1}}:\NF(\mathcal{P}',\mathcal{A}) \longrightarrow \NF(\mathcal{P},\mathcal{A})$.
	
	The following theorem shows that $\NF(\mathcal{P},\mathcal{A})$ is also a complete lattice, with joins and meets computed pointwise.
	
	\begin{teo}\label{atyytqt}
		Let $\mathcal{P}$ be an Alexandrov space, and let $$\{\Gamma^{\alpha} = \{(\mathcal{T}_k^{\alpha}, \mathcal{F}_k^{\alpha})\}_{k \in \mathcal{P}}\}_{\alpha \in I} \subseteq \NF(\mathcal{P},\mathcal{A})$$ be a non-empty family of nested families. Then
		\begin{eqnarray*}
			\bigvee\limits_{\alpha \in I} \Gamma^{\alpha} &=& \{(\bigcap\limits_{\alpha \in I} \mathcal{T}_{k}^{\alpha}, \mathsf{F}(\bigcup\limits_{\alpha \in I} \mathcal{F}_{k}^{\alpha}))\}_{k \in \mathcal{P}},\\
			\bigwedge\limits_{\alpha \in I} \Gamma^{\alpha} &=& \{(\mathsf{T}(\bigcup\limits_{\alpha \in I} \mathcal{T}_{k}^{\alpha}), \bigcap\limits_{\alpha \in I} \mathcal{F}_{k}^{\alpha})\}_{k \in \mathcal{P}}.
		\end{eqnarray*}
		In particular, $\NF(\mathcal{P},\mathcal{A})$ is a complete lattice.
	\end{teo}
	
	\begin{proof}
		We first prove the formula for the meet. Set
		$$
		\Gamma := \{(\mathsf{T}(\bigcup\limits_{\alpha \in I} \mathcal{T}_{k}^{\alpha}), \bigcap\limits_{\alpha \in I} \mathcal{F}_{k}^{\alpha})\}_{k \in \mathcal{P}}.
		$$
		For every $k \in \mathcal{P}$, the displayed pair is a torsion pair: the torsion-free class associated with the torsion class generated by the union is the intersection of the corresponding torsion-free classes.
		
		If $j \leq k$, then $\mathcal{F}_j^{\alpha} \subseteq \mathcal{F}_k^{\alpha}$ for every $\alpha \in I$. Hence,
		$$
		\bigcap\limits_{\alpha \in I} \mathcal{F}_j^{\alpha} \subseteq \bigcap\limits_{\alpha \in I} \mathcal{F}_k^{\alpha},
		$$
		so $\Gamma$ is a nested family.
		
		For every $\alpha \in I$ and $k \in \mathcal{P}$, we have
		$$
		\bigcap\limits_{\alpha' \in I} \mathcal{F}_k^{\alpha'} \subseteq \mathcal{F}_k^{\alpha}.
		$$
		Thus, $\Gamma \leq \Gamma^{\alpha}$ for every $\alpha \in I$. If $\Gamma' = \{(\mathcal{T}'_k, \mathcal{F}'_k)\}_{k \in \mathcal{P}}$ satisfies $\Gamma' \leq \Gamma^{\alpha}$ for every $\alpha \in I$, then $\mathcal{F}'_k \subseteq \mathcal{F}_k^{\alpha}$ for every $k \in \mathcal{P}$ and $\alpha \in I$. Consequently,
		$$
		\mathcal{F}'_k \subseteq \bigcap\limits_{\alpha \in I} \mathcal{F}_k^{\alpha}
		$$
		for every $k \in \mathcal{P}$, so $\Gamma' \leq \Gamma$. Therefore, $\Gamma = \bigwedge\limits_{\alpha \in I} \Gamma^{\alpha}$.
		
		For the join, the torsion-free class generated by $\bigcup\limits_{\alpha \in I} \mathcal{F}_k^{\alpha}$ is the join of the classes $\mathcal{F}_k^{\alpha}$ in $\torf(\mathcal{A})$, and its associated torsion class is $\bigcap\limits_{\alpha \in I} \mathcal{T}_k^{\alpha}$. Since taking the generated torsion-free class preserves inclusion, these pairs form a nested family. The pointwise least-upper-bound property then gives
		$$
		\bigvee\limits_{\alpha \in I} \Gamma^{\alpha} = \{(\bigcap\limits_{\alpha \in I} \mathcal{T}_{k}^{\alpha}, \mathsf{F}(\bigcup\limits_{\alpha \in I} \mathcal{F}_{k}^{\alpha}))\}_{k \in \mathcal{P}}.
		$$
		
		Finally, the constant families $\{(\mathcal{A},\mathrm{add}(0))\}_{k \in \mathcal{P}}$ and $\{(\mathrm{add}(0),\mathcal{A})\}_{k \in \mathcal{P}}$ are the least and greatest elements, respectively, and hence give the join and meet of the empty family. Therefore, $\NF(\mathcal{P},\mathcal{A})$ is a complete lattice.
	\end{proof}
	
	The following proposition records some topological properties of $\torf(\mathcal{A})$ and $\tors(\mathcal{A})$.
	
	\begin{prop}\label{gfar}
		Let $\torf(\mathcal{A})$ and $\tors(\mathcal{A})$ be the Alexandrov spaces of torsion-free classes and torsion classes in $\mathcal{A}$, respectively. The following statements hold:
		
		\begin{enumerate}
			\item $\torf(\mathcal{A})$ and $\tors(\mathcal{A})$ are compact, separable, and irreducible.
			\item The following spaces are homeomorphic:
			$$
			\torf(\mathcal{A}), \qquad
			\tors(\mathcal{A})^{\mathrm{op}}, \qquad
			\tors(\mathcal{A}^{\mathrm{op}}).
			$$
		\end{enumerate}
	\end{prop}
	
	\begin{proof}
		(1) Both spaces are complete lattices and therefore have least and greatest elements. The conclusion follows from Lemma \ref{eliminacaonoruega}.
		
		(2) Consider the maps
		\begin{eqnarray*}
			\alpha&:&\torf(\mathcal{A}) \longrightarrow \tors(\mathcal{A})^{\mathrm{op}} \hspace{1cm} \alpha(\mathcal{F}) = {}^{\bot}\mathcal{F},\\
			\beta&:&\tors(\mathcal{A})^{\mathrm{op}} \longrightarrow \torf(\mathcal{A}) \hspace{1cm} \beta(\mathcal{T}) = \mathcal{T}^{\bot}.
		\end{eqnarray*}
		Since a torsion pair is determined by either of its classes, we have $\beta \circ \alpha = 1_{\torf(\mathcal{A})}$ and $\alpha \circ \beta = 1_{\tors(\mathcal{A})^{\mathrm{op}}}$. Both orthogonal operations reverse inclusion. Thus, $\alpha$ and $\beta$ preserve the indicated orders, where $\torf(\mathcal{A})$ is ordered by inclusion and $\tors(\mathcal{A})^{\mathrm{op}}$ by reverse inclusion. They are therefore mutually inverse order isomorphisms, and hence homeomorphisms.
		
		Moreover, a pair $(\mathcal{T}, \mathcal{F})$ is a torsion pair in $\mathcal{A}$ if and only if $(\mathcal{F}^{\mathrm{op}}, \mathcal{T}^{\mathrm{op}})$ is a torsion pair in $\mathcal{A}^{\mathrm{op}}$. Consequently, the assignment $\mathcal{F} \mapsto \mathcal{F}^{\mathrm{op}}$ is an order isomorphism from $\torf(\mathcal{A})$ to $\tors(\mathcal{A}^{\mathrm{op}})$, and hence a homeomorphism.
	\end{proof}
	
	Taking opposite orders in item (2), we also obtain a homeomorphism between $\tors(\mathcal{A})$ and $\torf(\mathcal{A})^{\mathrm{op}}$.
	
	Nested families indexed by $\mathcal{P}$ can be identified with continuous maps from $\mathcal{P}$ to $\torf(\mathcal{A})$. The next proposition makes this identification explicit and gives the corresponding description in terms of torsion classes. As in Section \ref{nayeon}, the spaces of continuous maps are equipped with the Alexandrov topologies associated with their pointwise orders.
	
	\begin{prop}\label{swoko}
		Let $\mathcal{P}$ be an Alexandrov space.
		
		\begin{enumerate}
			\item There exists a homeomorphism
			$$
			\Phi: \Hom_{\Alex}(\mathcal{P},\torf(\mathcal{A})) \longrightarrow \NF(\mathcal{P},\mathcal{A})
			$$
			given by
			\begin{eqnarray*}
				\Phi(f) &:=& \Gamma_f = \{({}^{\bot}(f(k)),f(k))\}_{k \in \mathcal{P}},\\
				\Phi^{-1}(\Gamma) &:=& f_{\Gamma}:\mathcal{P} \longrightarrow \torf(\mathcal{A})\\
				&& f_{\Gamma}(k)=\mathcal{F}_k.
			\end{eqnarray*}
			
			\item There exists a homeomorphism
			$$
			\Phi_{op}: \Hom_{\Alex}(\mathcal{P}^{\mathrm{op}},\tors(\mathcal{A})) \longrightarrow \NF(\mathcal{P},\mathcal{A})^{\mathrm{op}}
			$$
			given by
			\begin{eqnarray*}
				\Phi_{op}(f) &:=& \Gamma_f = \{(f(k),f(k)^{\bot})\}_{k \in \mathcal{P}},\\
				\Phi^{-1}_{op}(\Gamma) &:=& f_{\Gamma}:\mathcal{P}^{\mathrm{op}} \longrightarrow \tors(\mathcal{A})\\
				&& f_{\Gamma}(k)=\mathcal{T}_k.
			\end{eqnarray*}
		\end{enumerate}
		Here, $\Gamma = \{(\mathcal{T}_k, \mathcal{F}_k)\}_{k \in \mathcal{P}}$.
	\end{prop}
	
	\begin{proof}
		(1) Let $f: \mathcal{P} \longrightarrow \torf(\mathcal{A})$ be continuous and consider the indexed family
		$$
		\Gamma_f = \{({}^{\bot}(f(k)), f(k))\}_{k \in \mathcal{P}}.
		$$
		By Proposition \ref{continua}, if $j \leq k$ in $\mathcal{P}$, then $f(j) \leq f(k)$ in $\torf(\mathcal{A})$. Since this order is inclusion, $\Gamma_f$ is a nested family.
		
		Conversely, let $\Gamma = \{(\mathcal{T}_k, \mathcal{F}_k)\}_{k \in \mathcal{P}}$ be a nested family and define $f_{\Gamma}: \mathcal{P} \longrightarrow \torf(\mathcal{A})$ by $f_{\Gamma}(k) := \mathcal{F}_k$. The defining condition $\mathcal{F}_j \subseteq \mathcal{F}_k$ whenever $j \leq k$ says precisely that this map is monotone. It is therefore continuous by Proposition \ref{continua}.
		
		These constructions are mutually inverse. Moreover, for $$f, f' \in \Hom_{\Alex}(\mathcal{P},\torf(\mathcal{A})),$$ we have
		$$
		f \leq f' \Leftrightarrow f(k) \subseteq f'(k) \ \forall k \in \mathcal{P} \Leftrightarrow \Gamma_f \leq \Gamma_{f'}.
		$$
		Thus, $\Phi$ is an order isomorphism, and hence a homeomorphism.
		
		(2) A map $f:\mathcal{P}^{\mathrm{op}} \longrightarrow \tors(\mathcal{A})$ is continuous if and only if $f(j) \supseteq f(k)$ whenever $j \leq k$ in $\mathcal{P}$. This is precisely the condition for $$\Gamma_f = \{(f(k),f(k)^{\bot})\}_{k \in \mathcal{P}}$$ to be a nested family. Thus, the displayed assignments define mutually inverse maps $\Phi_{op}$ and $\Phi^{-1}_{op}$. For $f,f' \in \Hom_{\Alex}(\mathcal{P}^{\mathrm{op}},\tors(\mathcal{A}))$, we have
		$$
		f \leq f' \Leftrightarrow f(k) \subseteq f'(k) \ \forall k \in \mathcal{P} \Leftrightarrow \Gamma_{f'} \leq \Gamma_f \text{ in } \NF(\mathcal{P},\mathcal{A}).
		$$
		Therefore, $\Phi_{op}$ is an order isomorphism onto $\NF(\mathcal{P},\mathcal{A})^{\mathrm{op}}$, and hence a homeomorphism.
	\end{proof}
	
	\begin{cor}\label{embape}
		Let $\Gamma = \{(\mathcal{T}_k, \mathcal{F}_k)\}_{k \in \mathcal{P}}$ be a nested family of torsion pairs, and let $f: L \longrightarrow \mathcal{P}$ be a continuous map between Alexandrov spaces. Then $\Gamma' = \{(\mathcal{T}_{f(k)}, \mathcal{F}_{f(k)})\}_{k \in L}$ is a nested family of torsion pairs.
	\end{cor}
	
	\begin{proof}
		By Proposition \ref{swoko}, there is a unique continuous map $g:\mathcal{P}\longrightarrow \torf(\mathcal{A})$ such that $\Gamma = \{({}^{\bot}(g(k)),g(k))\}_{k \in \mathcal{P}}$. Since the composite $g \circ f \in \Hom_{\Alex}(L,\torf(\mathcal{A}))$ is continuous, another application of Proposition \ref{swoko} shows that
		$$
		\Gamma' = \{({}^{\bot}(g\circ f(k)),g\circ f(k))\}_{k \in L} = \{(\mathcal{T}_{f(k)}, \mathcal{F}_{f(k)})\}_{k \in L}
		$$
		is a nested family.
	\end{proof}
	
	\subsection{Sheaves Associated with Nested Families}
	
	We now describe nested families in terms of sheaves with values in the category associated with the poset $\torf(\mathcal{A})$.
	
	Recall the fixed small skeleton $\mathcal{S}$ of $\mathcal{A}$ and the set $S=\operatorname{Ob}(\mathcal{S})$. For a torsion-free class $\mathcal{F}$, we call its representing subset $S_{\mathcal{F}}=\{X\in S\mid X\in\mathcal{F}\}$ a {\bfseries torsion-free set}\index{torsion-free set|textbf}. As before, we use the same notation $\mathcal{F}$ for the class and its representing subset.
	
	We define $\Torf(\mathcal{A})$ to be the small category whose objects are torsion-free sets and whose morphisms are inclusions. Explicitly,
	$$
	\Hom_{\Torf(\mathcal{A})}(\mathcal{F},\mathcal{F}')
	=
	\begin{cases}
		\{\mathcal{F} \longrightarrow \mathcal{F}'\}, & \text{if } \mathcal{F} \subseteq \mathcal{F}',\\
		\varnothing, & \text{otherwise}.
	\end{cases}
	$$
	Thus, $\Torf(\mathcal{A})$ is the category associated with the poset $\torf(\mathcal{A})$. Inclusion of torsion-free sets corresponds exactly to inclusion of the associated torsion-free classes.
	
	Let $\mathbf{O}(\mathcal{P})$ denote the category whose objects are the open subsets of $\mathcal{P}$ and whose morphisms are inclusions. Explicitly,
	$$
	\Hom_{\mathbf{O}(\mathcal{P})}(U,V)
	=
	\begin{cases}
		\{U \longrightarrow V\}, & \text{if } U \subseteq V,\\
		\varnothing, & \text{otherwise}.
	\end{cases}
	$$
	
	We denote by $\Sh(\mathcal{P}, \mathcal{A})$ the set of sheaves
	$\mathcal{G}: \mathbf{O}(\mathcal{P})^{\mathrm{op}} \longrightarrow \Torf(\mathcal{A})$,
	where the sheaf condition is understood in the category $\Torf(\mathcal{A})$.
	An element of $\Sh(\mathcal{P}, \mathcal{A})$ is called a
	{\bfseries torsion-free-valued sheaf}\index{torsion-free-valued sheaf|textbf}. Since the target is a complete lattice viewed as a category, this condition is equivalent to
	$$
	\mathcal{G}(W)=\bigcap\limits_{i\in I}\mathcal{G}(V_i)
	$$
	for every open cover $(V_i)_{i\in I}$ of $W$. Indeed, products in $\Torf(\mathcal{A})$ are intersections, and the compatibility conditions on overlaps are automatic because there is at most one morphism between any two objects. In particular, the empty cover requires the value at the empty set to be the terminal object, represented by $S$. Under our identification of representing sets with classes, this is written as $\mathcal{G}(\varnothing)=\mathcal{A}$.
	
	These sheaves form a set because both $\mathbf{O}(\mathcal{P})$ and $\Torf(\mathcal{A})$ are small categories. We equip $\Sh(\mathcal{P}, \mathcal{A})$ with the partial order defined by $\mathcal{G} \leq \mathcal{G}'$ whenever there exists a morphism of sheaves $\varphi: \mathcal{G} \longrightarrow \mathcal{G}'$. Equivalently, $\mathcal{G}(U)\subseteq\mathcal{G}'(U)$ for every open subset $U$ of $\mathcal{P}$. Such inclusions automatically commute with the restriction morphisms. We regard $\Sh(\mathcal{P}, \mathcal{A})$ as an Alexandrov space with respect to this order.
	
	The use of torsion-free sets serves only to make the size conventions explicit. From now on, we describe the values of these sheaves as torsion-free classes, with restriction morphisms given by inclusions. Formally, each value is represented by a subset of the fixed small skeleton. We use the same convention for torsion classes when considering torsion-valued sheaves.
	
	{\edr The following proposition identifies nested families with these sheaves. It specializes the standard correspondence between functors on a pre-ordered set and sheaves on its Alexandrov space; see \cite[Corollary 3.5]{ref050} for the poset formulation. Here, the target is the complete lattice $\torf(\mathcal{A})$, viewed as a category, and the relevant limits are intersections of torsion-free classes. We include the proof to make the correspondence and its compatibility with the orders explicit.}
	
	\begin{prop}\label{wski}
		Let $\mathcal{P}$ be an Alexandrov space. There exists a homeomorphism
		$$
		\Xi: \NF(\mathcal{P},\mathcal{A}) \longrightarrow \Sh(\mathcal{P}, \mathcal{A}).
		$$
	\end{prop}
	
	\begin{proof}
		Let $\Gamma = \{(\mathcal{T}_k, \mathcal{F}_k)\}_{k \in \mathcal{P}}$ be a nested family of torsion pairs in $\mathcal{A}$. For each open subset $U$ of $\mathcal{P}$, define
		$$
		\mathcal{G}_{\Gamma}(U) := \bigcap\limits_{k \in U} \mathcal{F}_k.
		$$
		
		If $U \subseteq V$, let $\res_{U}^V: \mathcal{G}_{\Gamma}(V) \longrightarrow \mathcal{G}_{\Gamma}(U)$ be the inclusion of $\bigcap\limits_{k \in V} \mathcal{F}_k$ into $\bigcap\limits_{k \in U} \mathcal{F}_k$. These inclusions satisfy $\res_U^U=1_{\mathcal{G}_{\Gamma}(U)}$ and $\res_W^U \circ \res_U^V = \res_W^V$ whenever $W \subseteq U \subseteq V$. Thus, $\mathcal{G}_{\Gamma}$ is a presheaf.
		
		For every open cover $(V_i)_{i \in I}$ of $W$, we have
		$$
		\mathcal{G}_{\Gamma}(W)
		=
		\bigcap\limits_{k \in W}\mathcal{F}_k
		=
		\bigcap\limits_{i \in I}\bigcap\limits_{k \in V_i}\mathcal{F}_k
		=
		\bigcap\limits_{i \in I}\mathcal{G}_{\Gamma}(V_i).
		$$
		This also holds for the empty cover, since $\mathcal{G}_{\Gamma}(\varnothing)=\mathcal{A}$. Hence, $\mathcal{G}_{\Gamma}$ is a sheaf with values in $\Torf(\mathcal{A})$, and the assignment $\Gamma\mapsto\mathcal{G}_{\Gamma}$ defines a map $\Xi: \NF(\mathcal{P},\mathcal{A}) \longrightarrow \Sh(\mathcal{P}, \mathcal{A})$.
		
		Moreover, $\mathcal{G}_{\Gamma}(\mathrm{U}_k) = \mathcal{F}_k$, where $\mathrm{U}_k = \{j \in \mathcal{P} \mid j \geq k\}$. Indeed, $k\in\mathrm{U}_k$ and $\mathcal{F}_k\subseteq\mathcal{F}_j$ for every $j\in\mathrm{U}_k$.
		
		Conversely, let $\mathcal{G}:\mathbf{O}(\mathcal{P})^{\mathrm{op}} \longrightarrow \Torf(\mathcal{A})$ be a sheaf. Define $\Gamma_{\mathcal{G}} = \{({}^{\bot}\mathcal{F}_k, \mathcal{F}_k)\}_{k \in \mathcal{P}}$, where $\mathcal{F}_k$ is the torsion-free class associated with $\mathcal{G}(\mathrm{U}_k)$. If $j \leq k$ in $\mathcal{P}$, then $\mathrm{U}_j \supseteq \mathrm{U}_k$, so the restriction morphism gives $\mathcal{G}(\mathrm{U}_j) \subseteq \mathcal{G}(\mathrm{U}_k)$. Thus, $\mathcal{F}_j \subseteq \mathcal{F}_k$, and $\Gamma_{\mathcal{G}}$ is a nested family.
		
		Every open subset $U$ is covered by the sets $\mathrm{U}_k$ with $k\in U$. The sheaf condition therefore gives
		$$
		\mathcal{G}(U)
		=
		\bigcap\limits_{k\in U}\mathcal{G}(\mathrm{U}_k)
		=
		\mathcal{G}_{\Gamma_{\mathcal{G}}}(U).
		$$
		Since all restriction morphisms are inclusions, this equality shows that $\mathcal{G}_{\Gamma_{\mathcal{G}}}=\mathcal{G}$. Together with $\mathcal{G}_{\Gamma}(\mathrm{U}_k)=\mathcal{F}_k$, this shows that the two constructions are mutually inverse.
		
		Finally, let $\Gamma = \{(\mathcal{T}_k, \mathcal{F}_k)\}_{k \in \mathcal{P}}$ and $\Gamma' = \{(\mathcal{T}'_k, \mathcal{F}'_k)\}_{k \in \mathcal{P}}$. If $\Gamma' \leq \Gamma$, then $\mathcal{F}'_k \subseteq \mathcal{F}_k$ for every $k \in \mathcal{P}$, and hence
		$$
		\mathcal{G}_{\Gamma'}(U)
		=
		\bigcap\limits_{k \in U} \mathcal{F}'_k
		\subseteq
		\bigcap\limits_{k \in U} \mathcal{F}_k
		=
		\mathcal{G}_{\Gamma}(U)
		$$
		for every open subset $U$. These inclusions define a morphism of sheaves because they commute with the restriction morphisms. Conversely, evaluating a morphism $\mathcal{G}_{\Gamma'}\longrightarrow\mathcal{G}_{\Gamma}$ at $\mathrm{U}_k$ gives $\mathcal{F}'_k\subseteq\mathcal{F}_k$ for every $k$. Thus,
		$$
		\Gamma' \leq \Gamma
		\Leftrightarrow
		\Xi(\Gamma') \leq \Xi(\Gamma).
		$$
		Therefore, $\Xi$ is an order isomorphism, and hence a homeomorphism.
	\end{proof}
	
	\begin{cor}
		Let $\mathcal{P}$ be an Alexandrov space. Then
		$$
		\NF(\mathcal{P},\mathcal{A}), \Sh(\mathcal{P}, \mathcal{A}), \Hom_{\Alex}(\mathcal{P},\torf(\mathcal{A})) \hbox{ and } \Hom_{\Alex}(\mathcal{P}^{\mathrm{op}},\tors(\mathcal{A}))^{\mathrm{op}}
		$$
		are homeomorphic spaces.
	\end{cor}
	
	\begin{proof}
		This follows directly from Propositions \ref{swoko} and \ref{wski}.
	\end{proof}
	
	Similarly, a {\bfseries torsion set}\index{torsion set|textbf} is the subset of the fixed small skeleton representing a torsion class. We define $\Tors(\mathcal{A})$ to be the small category whose objects are torsion sets and whose morphisms are inclusions. The assignment $\mathcal{T}\mapsto\mathcal{T}^{\bot}$ defines an equivalence between $\Tors(\mathcal{A})$ and $\Torf(\mathcal{A})^{\mathrm{op}}$.
	
	We denote by $\Sh^{\mathrm{op}}(\mathcal{P}, \mathcal{A})$ the set of sheaves $\mathcal{G}: \mathbf{O}(\mathcal{P})^{\mathrm{op}} \longrightarrow \Tors(\mathcal{A})$, ordered by the existence of morphisms of sheaves and equipped with the associated Alexandrov topology. An element of $\Sh^{\mathrm{op}}(\mathcal{P}, \mathcal{A})$ is called a
	{\bfseries torsion-valued sheaf}\index{torsion-valued sheaf|textbf}. Here, the superscript $\mathrm{op}$ distinguishes torsion-valued sheaves from torsion-free-valued sheaves; it does not denote the opposite order on $\Sh(\mathcal{P}, \mathcal{A})$. As above, the sheaf condition is understood in the target category and is expressed by intersections over open covers.
	
	The construction in Proposition \ref{wski}, applied to torsion classes, gives a homeomorphism
	$$
	\NF(\mathcal{P}^{\mathrm{op}},\mathcal{A})^{\mathrm{op}}
	\longrightarrow
	\Sh^{\mathrm{op}}(\mathcal{P}, \mathcal{A}).
	$$
	Explicitly, a nested family $\Gamma = \{(\mathcal{T}_k,\mathcal{F}_k)\}_{k\in\mathcal{P}^{\mathrm{op}}}$ determines the sheaf
	$$
	U\longmapsto\bigcap\limits_{k\in U}\mathcal{T}_k,
	$$
	where $U$ is open in $\mathcal{P}$. Indeed, if $k\leq j$ in $\mathcal{P}$, then $\mathcal{T}_k\subseteq\mathcal{T}_j$. Thus, the value of this sheaf on the smallest open neighborhood of $k$ in $\mathcal{P}$ is $\mathcal{T}_k$. The inverse construction evaluates a sheaf on these smallest open neighborhoods. Since the order on nested families is given by inclusion of torsion-free classes, this correspondence reverses the order, which accounts for the opposite order in the displayed homeomorphism.
	
	The correspondence
	$$
	\Gamma\longmapsto\Gamma^{\mathrm{op}}
	:=
	\{(\mathcal{F}_k^{\mathrm{op}},\mathcal{T}_k^{\mathrm{op}})\}_{k\in\mathcal{P}}
	$$
	reverses the order between $\NF(\mathcal{P}^{\mathrm{op}},\mathcal{A})$ and $\NF(\mathcal{P},\mathcal{A}^{\mathrm{op}})$. Together with Proposition \ref{wski}, it therefore yields a homeomorphism
	$$
	\Sh^{\mathrm{op}}(\mathcal{P}, \mathcal{A})
	\cong
	\Sh(\mathcal{P}, \mathcal{A}^{\mathrm{op}}).
	$$
	Equivalently, this homeomorphism is induced directly by the order isomorphism $\tors(\mathcal{A})\longrightarrow\torf(\mathcal{A}^{\mathrm{op}})$ given by $\mathcal{T}\mapsto\mathcal{T}^{\mathrm{op}}$.
	
	In particular, a nested family $\Gamma$ indexed by $\mathcal{P}$ determines a torsion-valued sheaf $\mathcal{G}_{\Gamma}^{\mathrm{op}}$ on $\mathcal{P}^{\mathrm{op}}$, given by
	$$
	\mathcal{G}_{\Gamma}^{\mathrm{op}}(V)
	=
	\bigcap\limits_{k\in V}\mathcal{T}_k
	$$
	for every open subset $V$ of $\mathcal{P}^{\mathrm{op}}$, or equivalently, every closed subset of $\mathcal{P}$.
	
	\section{Stratification Maps and Mutations on Nested Families}\label{seccc5}
	
	{\edr In this section, we introduce stratification maps and use them to construct mutations of nested families of torsion pairs. A stratification map (Definition \ref{cdbcdg}) assigns to each point of an Alexandrov space $\mathcal{P}$ a closed subset that does not contain that point. The assignment satisfies a continuity condition. These maps can equivalently be described as irreflexive ideal relations on the underlying pre-order; see \cite[Examples 3.5 and 3.11]{ref049} for the general description of ideal relations and distributors. Indeed, the relation defined by $xR_{\delta}y$ if and only if $x\in\delta(y)$ satisfies
		$$
		x'\leq x,\quad xR_{\delta}y,\quad y\leq y'
		\quad\Longrightarrow\quad
		x'R_{\delta}y',
		$$
		and $xR_{\delta}x$ never holds. Conversely, these conditions ensure that $\delta(y)=\{x\in\mathcal{P}\mid xR_{\delta}y\}$ defines a stratification map. Dually, a dual stratification map assigns an open subset to each point. These subsets will specify where morphisms between indexed objects must vanish, leading to the notion of a $\delta$-stratified object in Section \ref{123654789}.}
	
	Configuration spaces (Definition \ref{conf}) combine these maps with nested families of torsion pairs. The associated sheaves provide the main construction: evaluating the torsion-valued sheaf on the closed subsets selected by a stratification map produces new torsion classes, while evaluating the torsion-free-valued sheaf on the open subsets selected by a dual stratification map produces new torsion-free classes. These evaluations define the mutation maps introduced in Definition \ref{mutmut}.
	
	As an application, we use these maps to localize mutations of support $\tau$-tilting modules (Theorem \ref{localiza}). They also provide the torsion pairs used to define the stratum and substratum functors in Section \ref{1593572468}.
	
	We denote by $\Op(\mathcal{P})$ and $\Cl(\mathcal{P})$ the sets of open and closed subsets of $\mathcal{P}$, respectively, both ordered by inclusion and equipped with the associated Alexandrov topologies. These are complete lattices, with suprema given by unions and infima by intersections. The complement map $(-)^{C}:\Cl(\mathcal{P}) \longrightarrow \Op(\mathcal{P})^{\mathrm{op}}$ is a homeomorphism, and $\Op(\mathcal{P}) = \Cl(\mathcal{P}^{\mathrm{op}})$.
	
	\subsection{Stratification Maps}
	
	\begin{deff}\label{cdbcdg}
		A continuous map $\delta: \mathcal{P} \longrightarrow \Cl(\mathcal{P})$ is called a {\bfseries stratification map}\index{stratification map|textbf} if $k \notin \delta(k)$ for every $k \in \mathcal{P}$. Analogously, a continuous map $\theta: \mathcal{P} \longrightarrow \Op(\mathcal{P})^{\mathrm{op}}$ is called a {\bfseries dual stratification map}\index{stratification map!dual stratification map|textbf} if $k \notin \theta(k)$ for every $k \in \mathcal{P}$.
	\end{deff}
	
	We denote by $\Sop(\mathcal{P}) \subseteq \Hom_{\Alex}(\mathcal{P}, \Cl(\mathcal{P}))$ the subspace of stratification maps and by $\Sop^*(\mathcal{P}) \subseteq \Hom_{\Alex}(\mathcal{P}, \Op(\mathcal{P})^{\mathrm{op}})$ the subspace of dual stratification maps, both equipped with the induced orders. The order on $\Sop(\mathcal{P})$ is pointwise inclusion, whereas the order on $\Sop^*(\mathcal{P})$ is reverse pointwise inclusion: $\theta \leq \theta'$ if and only if $\theta(k) \supseteq \theta'(k)$ for every $k \in \mathcal{P}$.
	
	The two notions are related by interchanging the roles of the indexing point and the points of its assigned subset. Given a stratification map $\delta: \mathcal{P} \longrightarrow \Cl(\mathcal{P})$, define
	$$\delta^{*}(k) = \{l \in \mathcal{P} \mid k\in \delta(l)\}.$$
	For every $k \in \mathcal{P}$, the subset $\delta^{*}(k)$ is open. Indeed, if $l \leq j$ and $l \in \delta^{*}(k)$, then $k \in \delta(l) \subseteq \delta(j)$ by continuity of $\delta$, so $j \in \delta^{*}(k)$.
	
	Moreover, the map $\delta^{*}: \mathcal{P} \longrightarrow \Op(\mathcal{P})^{\mathrm{op}}$ is continuous. To see this, suppose that $j \leq k$. For any $y \in \mathcal{P}$,
	$$
	y \in \delta^{*}(k) \Leftrightarrow k \in \delta(y).
	$$
	If these conditions hold, then $j \in \delta(y)$ because $\delta(y)$ is closed and $j \leq k$. Hence, $y \in \delta^{*}(j)$, and therefore
	$$
	\delta^{*}(k) \subseteq \delta^{*}(j) \Rightarrow \delta^{*}(j) \subseteq^{\mathrm{op}} \delta^{*}(k),
	$$
	where the latter comparison is taken in $\Op(\mathcal{P})^{\mathrm{op}}$. Thus, $\delta^{*}$ is monotone, and hence continuous. Finally, $k \notin \delta^{*}(k)$ follows from $k \notin \delta(k)$, so $\delta^{*}$ is a dual stratification map.
	
	Conversely, given a dual stratification map $\theta: \mathcal{P} \longrightarrow \Op(\mathcal{P})^{\mathrm{op}}$, define
	$$\theta^{*}(k) = \{l \in \mathcal{P} \mid k \in \theta(l)\}.$$
	For every $k \in \mathcal{P}$, the subset $\theta^{*}(k)$ is closed. Indeed, if $j \leq l$ and $l \in \theta^{*}(k)$, then $k \in \theta(l) \subseteq \theta(j)$ by continuity of $\theta$ into the oppositely ordered space, so $j \in \theta^{*}(k)$.
	
	The map $\theta^{*}: \mathcal{P} \longrightarrow \Cl(\mathcal{P})$ is also continuous. If $j \leq k$ and $y \in \theta^{*}(j)$, then $j \in \theta(y)$. Since $\theta(y)$ is open, we have $k \in \theta(y)$, and hence $y \in \theta^{*}(k)$. Thus, $\theta^{*}(j) \subseteq \theta^{*}(k)$, which proves continuity. Moreover, $k \notin \theta^{*}(k)$ follows from $k \notin \theta(k)$, so $\theta^{*}$ is a stratification map.
	
	These constructions define maps
	$$
	(-)^{*}: \Sop(\mathcal{P}) \longrightarrow \Sop^*(\mathcal{P})^{\mathrm{op}}
	\quad \text{and} \quad
	(-)^{*}: \Sop^*(\mathcal{P})^{\mathrm{op}} \longrightarrow \Sop(\mathcal{P}).
	$$
	
	The following stratification maps will be used throughout the paper:
	\begin{eqnarray*}
		\delta_{\varnothing} & \text{given by} & \delta_{\varnothing}(k)\hspace{0.03cm} = \varnothing \hspace{0.16cm} \text{ for every } k \in \mathcal{P}, \\
		\delta_{S} & \text{given by} & \delta_{S}(k) \hspace{0.1cm}= \mathrm{S}_k \hspace{0.08cm} \text{ for every } k \in \mathcal{P},\\
		\delta_{M} & \text{given by} & \delta_{M}(k) = \mathrm{U}_k^{\mathrm{C}} \text{ for every } k \in \mathcal{P}.
	\end{eqnarray*}
	The maps $\delta_{\varnothing}$, $\delta_{S}$, and $\delta_{M}$ are called the {\bfseries trivial map}\index{stratification map!trivial map|textbf}, the {\bfseries specialization map}\index{stratification map!specialization map|textbf}, and the {\bfseries total stratification map}\index{stratification map!total stratification map|textbf}, respectively. Their duals satisfy $\delta^{*}_{\varnothing}(k) = \varnothing$, $\delta^{*}_{S}(k) = \mathrm{G}_k$, and $\delta^{*}_{M}(k) = \mathrm{F}_k^{\mathrm{C}}$ for every $k \in \mathcal{P}$.

	\begin{prop}\label{vozinha}
		Let $\mathcal{P}$ be an Alexandrov space. With respect to the orders on $\Sop(\mathcal{P})$ and $\Sop^*(\mathcal{P})$, the two operations $(-)^*$ are mutually inverse order-reversing bijections. In particular, they define a homeomorphism
		$$
		(-)^*: \Sop(\mathcal{P}) \longrightarrow \Sop^*(\mathcal{P})^{\mathrm{op}},
		$$
		whose inverse is given by $(-)^*:\Sop^*(\mathcal{P})^{\mathrm{op}}\longrightarrow\Sop(\mathcal{P})$.
	\end{prop}
	
	\begin{proof}
		For every $\delta \in \Sop(\mathcal{P})$ and every $j,k \in \mathcal{P}$, we have
		$$
		j \in (\delta^{*})^{*}(k) \Leftrightarrow k \in \delta^{*}(j) \Leftrightarrow j \in \delta(k).
		$$
		Thus, $(\delta^{*})^{*} = \delta$. The same argument shows that $(\theta^{*})^{*} = \theta$ for every $\theta \in \Sop^*(\mathcal{P})$. Hence, the two operations are mutually inverse bijections.
		
		For $\delta, \delta' \in \Sop(\mathcal{P})$, the defining formula gives
		$$
		\delta(j) \subseteq \delta'(j) \text{ for every } j \in \mathcal{P}
		\quad \Longleftrightarrow \quad
		\delta^{*}(k) \subseteq \delta'^{*}(k) \text{ for every } k \in \mathcal{P}.
		$$
		Since $\Sop^*(\mathcal{P})$ is ordered by reverse pointwise inclusion, this is equivalent to
		$$
		\delta \leq \delta' \quad \Longleftrightarrow \quad \delta'^{*} \leq \delta^{*},
		$$
		where the inequalities are taken in $\Sop(\mathcal{P})$ and $\Sop^*(\mathcal{P})$, respectively. Therefore, $(-)^{*}$ is an order isomorphism from $\Sop(\mathcal{P})$ to $\Sop^*(\mathcal{P})^{\mathrm{op}}$, and hence a homeomorphism.
	\end{proof}
	
	\begin{prop}\label{atyytqt2}
		Let $\mathcal{P}$ be an Alexandrov space. The following statements hold:
		
		\begin{enumerate}
			\item $\Sop(\mathcal{P})$ is a complete lattice.
			\item $\Sop(\mathcal{P})$ is compact, separable, and irreducible.
			\item $\delta_{\varnothing} = \delta_{S}$ if and only if $\overline{\mathcal{P}}$ is a discrete space.
			\item $\delta_{S} = \delta_{M}$ if and only if $\overline{\mathcal{P}}$ is totally ordered.
		\end{enumerate}
	\end{prop}
	
	\begin{proof}
		(1) First, $\delta_{\varnothing}$ and $\delta_M$ are the least and greatest elements of $\Sop(\mathcal{P})$, respectively. Indeed, $\varnothing$ is the smallest closed subset not containing $k$, and $\mathrm{U}_k^{C}$ is the largest: any closed subset $F$ not containing $k$ is disjoint from $\mathrm{U}_k$, since $F$ is a lower set.
		
		Let $\{\delta_i\}_{i \in I}$ be a non-empty family of stratification maps in $\Sop(\mathcal{P})$. We claim that $\bigvee\limits_{i \in I} \delta_i$ is given by $k \mapsto \bigcup\limits_{i \in I} \delta_i(k)$. Since $\mathcal{P}$ is Alexandrov, the subset $\bigcup\limits_{i \in I} \delta_i(k)$ is closed for every $k \in \mathcal{P}$. It does not contain $k$, since $k \notin \delta_i(k)$ for every $i \in I$. Moreover, if $j \leq k$, then $\delta_i(j) \subseteq \delta_i(k)$ for every $i \in I$, and hence
		$$
		\bigvee\limits_{i \in I} \delta_i(j) = \bigcup\limits_{i \in I} \delta_i(j) \subseteq \bigcup\limits_{i \in I} \delta_i(k) = \bigvee\limits_{i \in I} \delta_i(k).
		$$
		Thus, the pointwise union is continuous and is therefore a stratification map.
		
		By construction, $\delta_i \leq \bigvee\limits_{i \in I} \delta_i$ for every $i \in I$. If $\delta \in \Sop(\mathcal{P})$ satisfies $\delta_i \leq \delta$ for every $i \in I$, then
		$\bigvee\limits_{i \in I} \delta_i(k) = \bigcup\limits_{i \in I} \delta_i(k) \subseteq \delta(k)$ for every $k \in \mathcal{P}$.
		Consequently, $\bigvee\limits_{i \in I} \delta_i \leq \delta$, proving that the pointwise union is the join.
		
		Similarly, $\bigwedge\limits_{i \in I} \delta_i$, defined by $k \mapsto \bigcap\limits_{i \in I} \delta_i(k)$, is a stratification map and is the meet of the family $\{\delta_i\}_{i \in I}$.
		
		For the empty family, the join is $\delta_{\varnothing}$ and the meet is $\delta_M$. Thus, $\Sop(\mathcal{P})$ is a complete lattice.
		
		(2) This follows from the existence of least and greatest elements and Lemma \ref{eliminacaonoruega}.
		
		(3) Since $\delta_S(k) = \mathrm{S}_k$ for every $k \in \mathcal{P}$, the equality $\delta_{\varnothing} = \delta_{S}$ holds precisely when there are no strict comparisons in $\mathcal{P}$. This is equivalent to the induced partial order on $\overline{\mathcal{P}}$ being equality, and hence to $\overline{\mathcal{P}}$ being discrete.
		
		(4) We have $\delta_{S} = \delta_{M}$ if and only if $\mathrm{S}_k = \mathrm{U}^{\mathrm{C}}_k$ for every $k \in \mathcal{P}$. The set $\mathrm{S}_k$ is always contained in $\mathrm{U}^{\mathrm{C}}_k$. The reverse inclusion holds precisely when every point outside $\mathrm{U}_k$ is strictly smaller than $k$. Requiring this for every $k$ is equivalent to requiring that $j \leq k$ or $k \leq j$ for all $j, k \in \mathcal{P}$, which is equivalent to $\overline{\mathcal{P}}$ being totally ordered.
	\end{proof}
	
	\begin{cor}\label{vozinha2}
		Let $\mathcal{P}$ be an Alexandrov space. The map $(-)^{*}: \Sop(\mathcal{P}) \longrightarrow \Sop(\mathcal{P}^{\mathrm{op}})$ given by $(\delta)^{*} = \delta^{*}$ is a homeomorphism. Moreover, the following statements hold:
		
		\begin{enumerate}
			\item $\Sop^*(\mathcal{P})$ is a complete lattice.
			\item $\Sop^*(\mathcal{P})$ is compact, separable, and irreducible.
			\item $\delta^*_{\varnothing} = \delta^*_{S}$ if and only if $\overline{\mathcal{P}}$ is a discrete space.
			\item $\delta^*_{S} = \delta^*_{M}$ if and only if $\overline{\mathcal{P}}$ is totally ordered.
		\end{enumerate}
	\end{cor}
	
	\begin{proof}
		Since $\Op(\mathcal{P}) = \Cl(\mathcal{P}^{\mathrm{op}})$, dual stratification maps on $\mathcal{P}$ can be viewed as stratification maps on $\mathcal{P}^{\mathrm{op}}$. Under this identification, the pointwise orders are opposite. Thus,
		$$
		\Sop^*(\mathcal{P})^{\mathrm{op}} \cong \Sop(\mathcal{P}^{\mathrm{op}})
		$$
		as Alexandrov spaces, and Proposition \ref{vozinha} gives the asserted homeomorphism.
		
		Assertion (1) follows from Proposition \ref{atyytqt2}(1) and Proposition \ref{vozinha}, since the opposite of a complete lattice is complete. Assertion (2) follows from Lemma \ref{eliminacaonoruega}, since every complete lattice has least and greatest elements. Finally, assertions (3) and (4) follow from the injectivity of $(-)^*$ and the corresponding assertions of Proposition \ref{atyytqt2}.
	\end{proof}
	
	The quotient map $\pi_{\mathcal{P}}: \mathcal{P} \to \overline{\mathcal{P}}$ induces an order isomorphism
	$$
	\gamma:\Cl(\mathcal{P}) \longrightarrow \Cl(\overline{\mathcal{P}}), \qquad
	F \longmapsto \pi_{\mathcal{P}}(F),
	$$
	with inverse $G \longmapsto \pi_{\mathcal{P}}^{-1}(G)$. In particular, $\gamma$ is a homeomorphism. Since $\Cl(\mathcal{P})$ is $T_0$, every stratification map is constant on the fibers of $\pi_{\mathcal{P}}$. Consequently, the assignment
	$$
	\delta \longmapsto \overline{\delta}
	$$
	defines a homeomorphism
	$$
	\Sop(\mathcal{P}) \longrightarrow \Sop(\overline{\mathcal{P}}),
	$$
	where, for each $\delta \in \Sop(\mathcal{P})$, the map
	$\overline{\delta}:\overline{\mathcal{P}}\to\Cl(\overline{\mathcal{P}})$
	is the unique continuous map satisfying
	$$
	\overline{\delta}\circ\pi_{\mathcal{P}}
	=
	\gamma\circ\delta.
	$$
	Indeed, closed subsets are unions of equivalence classes, so the condition that a point does not belong to its assigned subset is preserved under passage to the quotient. The inverse assignment sends a stratification map $\varepsilon$ on $\overline{\mathcal{P}}$ to $\gamma^{-1}\circ\varepsilon\circ\pi_{\mathcal{P}}$, and both assignments preserve pointwise inclusion. As before, we shall denote $\overline{\delta}$ simply by $\delta$.
	
	A homeomorphism $\sigma:\mathcal P\longrightarrow\mathcal Q$ induces a homeomorphism
	$$
	\sigma_{\mathrm{Cl}}:\Cl(\mathcal P)\longrightarrow\Cl(\mathcal Q),
	\qquad F\longmapsto\sigma(F).
	$$
	Consequently, the assignment
	$$
	\delta\longmapsto\sigma_{\mathrm{Cl}}\circ\delta\circ\sigma^{-1}
	$$
	defines a homeomorphism from $\Sop(\mathcal{P})$ to $\Sop(\mathcal{Q})$.
	
	\subsection{Configurations and Mutations on Nested Families}
	
	\begin{deff}\label{conf}
		Let $\mathcal{P}$ be an Alexandrov space. We define the {\bfseries configuration space for $\boldsymbol{\mathcal{P}}$\index{configuration space|textbf} in $\boldsymbol{\mathcal{A}}$} to be the space
		$$
		\Rep(\mathcal{P}, \mathcal{A}) := \Sop(\mathcal{P})\times \NF(\mathcal{P},\mathcal{A})
		$$
		equipped with the product topology. A pair $(\delta, \Gamma)\in \Rep(\mathcal{P}, \mathcal{A})$ is called a {\bfseries configuration in $\boldsymbol{\mathcal{P}}$ over $\boldsymbol{\mathcal{A}}$}. Dually, we define the {\bfseries dual configuration space for $\boldsymbol{\mathcal{P}}$ in $\boldsymbol{\mathcal{A}}$}\index{configuration space!dual configuration space|textbf} to be the space
		$$
		\Rep^*(\mathcal{P}, \mathcal{A}) := \Sop^*(\mathcal{P})^{\mathrm{op}}\times \NF(\mathcal{P},\mathcal{A})^{\mathrm{op}}
		$$
		equipped with the product topology. A pair $(\theta, \Gamma)\in \Rep^*(\mathcal{P}, \mathcal{A})$ is called a {\bfseries dual configuration in $\boldsymbol{\mathcal{P}}$ over $\boldsymbol{\mathcal{A}}$}.
	\end{deff}
	
	When $\mathcal{P}$ and $\mathcal{A}$ are clear from the context, we simply refer to configurations and dual configurations. By Theorem \ref{atyytqt}, Proposition \ref{atyytqt2}, and Corollary \ref{vozinha2}, both configuration spaces are complete lattices. In particular, they have least and greatest elements, so Lemma \ref{eliminacaonoruega} shows that they are compact, separable, and irreducible.
	
	A subset $\mathcal{U} \subseteq \Rep(\mathcal{P}, \mathcal{A})$ is open if and only if it is an upper set for the product order: whenever $(\delta, \Gamma) \in \mathcal{U}$, $\delta \leq \delta'$ in $\Sop(\mathcal{P})$, and $\Gamma \leq \Gamma'$ in $\NF(\mathcal{P},\mathcal{A})$, we have $(\delta', \Gamma') \in \mathcal{U}$. Similarly, a subset $\mathcal{U} \subseteq \Rep^*(\mathcal{P}, \mathcal{A})$ is open if and only if, whenever $(\theta, \Gamma) \in \mathcal{U}$, $\theta' \leq \theta$ in $\Sop^*(\mathcal{P})$, and $\Gamma' \leq \Gamma$ in $\NF(\mathcal{P},\mathcal{A})$, we have $(\theta', \Gamma') \in \mathcal{U}$.
	
	Recall from Proposition \ref{wski} that a nested family $\Gamma$ determines a torsion-free-valued sheaf $\mathcal{G}_\Gamma$ on $\mathcal{P}$, given by $\mathcal{G}_\Gamma(U) = \bigcap_{k \in U} \mathcal{F}_k$ for each open subset $U \subseteq \mathcal{P}$. As established at the end of Section \ref{seccc4}, it also determines a torsion-valued sheaf $\mathcal{G}_{\Gamma}^{\mathrm{op}}$ on $\mathcal{P}^{\mathrm{op}}$, given by
	$$
	\mathcal{G}_{\Gamma}^{\mathrm{op}}(V)=\bigcap_{k\in V}\mathcal{T}_k
	$$
	for every open subset $V$ of $\mathcal{P}^{\mathrm{op}}$, or equivalently, every closed subset of $\mathcal{P}$. In both cases, restriction morphisms are inclusions.
	
	A stratification map $\delta$ selects a closed subset $\delta(k)$ at each point, while a dual stratification map $\theta$ selects an open subset $\theta(k)$. We define mutations by evaluating the corresponding sheaves on these subsets and taking the torsion pairs determined by their values.
	
	\begin{deff}\label{mutmut}
		Let $\mathcal{P}$ be an Alexandrov space, and let $\Gamma = \{(\mathcal{T}_k, \mathcal{F}_k)\}_{k\in \mathcal{P}}$ be a nested family of torsion pairs. We define the {\bfseries mutation map}\index{mutation map|textbf} $\mu: \Rep(\mathcal{P}, \mathcal{A}) \to \NF(\mathcal{P},\mathcal{A})$ by
		$$
		(\delta, \Gamma) \mapsto \mu_{\delta}(\Gamma) := \{(\overline{\mathcal{T}_k}, \overline{\mathcal{F}_k})\}_{k\in \mathcal{P}},
		$$
		where
		$$
		\overline{\mathcal{T}_k} := \mathcal{G}_{\Gamma}^{\mathrm{op}}(\delta(k)) = \bigcap\limits_{l \in \delta(k)} \mathcal{T}_l
		\hspace{0.3cm} \hbox{ and } \hspace{0.3cm}
		\overline{\mathcal{F}_k} := (\overline{\mathcal{T}_k})^{\bot} = \mathsf{F}\left( \bigcup\limits_{l \in \delta(k)} \mathcal{F}_l \right).
		$$
		
		We define the {\bfseries dual mutation map}\index{mutation map!dual mutation map|textbf} $\mu^*: \Rep^*(\mathcal{P}, \mathcal{A}) \to \NF(\mathcal{P},\mathcal{A})^{\mathrm{op}}$ by
		$$
		(\theta, \Gamma) \mapsto \mu^*_{\theta}(\Gamma) := \{(\overline{\mathcal{T}_k}, \overline{\mathcal{F}_k})\}_{k\in \mathcal{P}},
		$$
		where
		$$
		\overline{\mathcal{F}_k} := \mathcal{G}_{\Gamma}(\theta(k)) = \bigcap\limits_{l \in \theta(k)} \mathcal{F}_l
		\hspace{0.3cm} \hbox{ and } \hspace{0.3cm}
		\overline{\mathcal{T}_k} := {}^{\bot}(\overline{\mathcal{F}_k}) = \mathsf{T}\left( \bigcup\limits_{l \in \theta(k)} \mathcal{T}_l \right).
		$$
	\end{deff}
	
	We call {\bfseries $\boldsymbol{\mu_{\delta}(\Gamma)}$ the mutation of $\boldsymbol{\Gamma}$ through $\boldsymbol{\delta}$}, and {\bfseries $\boldsymbol{\mu^*_{\theta}(\Gamma)}$ the dual mutation of $\boldsymbol{\Gamma}$ through $\boldsymbol{\theta}$}. When the stratification map is clear from the context, we simply refer to the mutation or dual mutation of $\Gamma$.
	
	\begin{lema}\label{mut}
		Let $\mathcal{P}$ be an Alexandrov space. The maps
		$$
		\mu: \Rep(\mathcal{P}, \mathcal{A}) \longrightarrow \NF(\mathcal{P},\mathcal{A})
		\quad \text{and} \quad
		\mu^*: \Rep^*(\mathcal{P}, \mathcal{A}) \longrightarrow \NF(\mathcal{P},\mathcal{A})^{\mathrm{op}}
		$$
		are well defined and continuous. Moreover, for every nested family $\Gamma$ indexed by $\mathcal{P}$, if $\delta_S^* \leq \theta$ in $\Sop^*(\mathcal{P})$, then $\Gamma \leq \mu_{\theta}^*(\Gamma)$ in $\NF(\mathcal{P},\mathcal{A})$. Similarly, if $\delta \leq \delta_S$ in $\Sop(\mathcal{P})$, then $\mu_{\delta}(\Gamma) \leq \Gamma$ in $\NF(\mathcal{P},\mathcal{A})$.
	\end{lema}
	
	\begin{proof}
		We first verify that the maps are well defined. If $j \leq k$ in $\mathcal{P}$, then $\delta(j)\subseteq\delta(k)$, so the restriction morphism of the torsion-valued sheaf gives
		$$
		\mathcal{G}_{\Gamma}^{\mathrm{op}}(\delta(k))
		\subseteq
		\mathcal{G}_{\Gamma}^{\mathrm{op}}(\delta(j)).
		$$
		Thus, the torsion classes defining $\mu_{\delta}(\Gamma)$ form a decreasing family. Similarly, $\theta(j)\supseteq\theta(k)$, and the restriction morphism of the torsion-free-valued sheaf gives
		$$
		\mathcal{G}_{\Gamma}(\theta(j))
		\subseteq
		\mathcal{G}_{\Gamma}(\theta(k)).
		$$
		Hence, the torsion-free classes defining $\mu_{\theta}^*(\Gamma)$ form an increasing family. Both constructions therefore give nested families.
		
		To prove continuity of $\mu^*$, let $(\theta, \Gamma), (\theta', \Gamma') \in \Rep^*(\mathcal{P}, \mathcal{A})$ satisfy $(\theta, \Gamma) \leq (\theta', \Gamma')$ in $\Rep^*(\mathcal{P}, \mathcal{A})$. By definition, $\theta' \leq \theta$ in $\Sop^*(\mathcal{P})$ and $\Gamma' \leq \Gamma$ in $\NF(\mathcal{P},\mathcal{A})$. Thus, $\theta(k) \subseteq \theta'(k)$ for every $k \in \mathcal{P}$, and Proposition \ref{wski} gives a morphism of sheaves $\mathcal{G}_{\Gamma'}\longrightarrow\mathcal{G}_{\Gamma}$. Evaluating this morphism and then applying a restriction morphism yields
		$$
		\mathcal{G}_{\Gamma'}(\theta'(k))
		\subseteq
		\mathcal{G}_{\Gamma}(\theta'(k))
		\subseteq
		\mathcal{G}_{\Gamma}(\theta(k)).
		$$
		These are precisely the inclusions between the torsion-free classes of the two dual mutations. Consequently,
		$$
		\mu_{\theta'}^*(\Gamma')\leq\mu_{\theta}^*(\Gamma)
		\quad\text{in }\NF(\mathcal{P},\mathcal{A}),
		$$
		so $\mu^*$ is monotone with values in $\NF(\mathcal{P},\mathcal{A})^{\mathrm{op}}$, and hence continuous.
		
		Similarly, suppose that $(\delta,\Gamma)\leq(\delta',\Gamma')$ in $\Rep(\mathcal{P},\mathcal{A})$. Then $\delta(k)\subseteq\delta'(k)$ for every $k$, and $\Gamma\leq\Gamma'$ implies inclusion of the torsion classes of $\Gamma'$ in those of $\Gamma$. Therefore,
		$$
		\mathcal{G}_{\Gamma'}^{\mathrm{op}}(\delta'(k))
		\subseteq
		\mathcal{G}_{\Gamma}^{\mathrm{op}}(\delta'(k))
		\subseteq
		\mathcal{G}_{\Gamma}^{\mathrm{op}}(\delta(k)).
		$$
		These inclusions give $\mu_{\delta}(\Gamma)\leq\mu_{\delta'}(\Gamma')$ in $\NF(\mathcal{P},\mathcal{A})$, proving continuity of $\mu$.
		
		Now suppose that $\delta_S^* \leq \theta$ in $\Sop^*(\mathcal{P})$, set $\Gamma = \{(\mathcal{T}_k, \mathcal{F}_k)\}_{k\in \mathcal{P}} \in \NF(\mathcal{P},\mathcal{A})$, and consider the dual mutation
		$\mu^*_{\theta}(\Gamma) = \{(\overline{\mathcal{T}_k}, \overline{\mathcal{F}_k})\}_{k\in \mathcal{P}}$. Fix $k \in \mathcal{P}$. If $l \in \theta(k)$, then $l \in \delta_S^*(k) = \mathrm{G}_k$, so $k < l$. Hence, $\mathcal{F}_k \subseteq \mathcal{F}_l$, and therefore
		$$
		\mathcal{F}_k \subseteq \bigcap\limits_{l \in \theta(k)} \mathcal{F}_l = \overline{\mathcal{F}_k}.
		$$
		This proves that $\Gamma\leq\mu_{\theta}^*(\Gamma)$ in $\NF(\mathcal{P},\mathcal{A})$.
		
		Finally, if $\delta \leq \delta_S$ and $\mu_{\delta}(\Gamma) = \{(\widetilde{\mathcal{T}_k}, \widetilde{\mathcal{F}_k})\}_{k\in \mathcal{P}}$, then every $l\in\delta(k)$ satisfies $l<k$, so $\mathcal{T}_k\subseteq\mathcal{T}_l$. Thus,
		$$
		\mathcal{T}_k\subseteq\bigcap\limits_{l\in\delta(k)}\mathcal{T}_l
		=
		\widetilde{\mathcal{T}_k},
		$$
		which gives $\mu_{\delta}(\Gamma)\leq\Gamma$ in $\NF(\mathcal{P},\mathcal{A})$.
	\end{proof}
	
	\subsection{Maximal Chains and Support \texorpdfstring{$\tau$}{τ}-Tilting Mutations}
	
	Let $\mathcal{P}$ be an Alexandrov space. A subset $I \subseteq \mathcal{P}$ is called a {\bfseries chain}\index{chain|textbf} if it is totally ordered by the induced relation: whenever $x, y \in I$ with $x \neq y$, we have $x < y$ or $y < x$. A chain $I$ is called a {\bfseries maximal chain}\index{chain!maximal chain|textbf} if, for every chain $J$ such that $I \subseteq J$, we have $I = J$.
	
	Given a chain $I \subseteq \mathcal{P}$, define the stratification map $\delta_I$ by
	$$
	\delta_I(k) := \bigcup_{\substack{l \in I \\ l < k}} \mathrm{F}_l.
	$$
	Similarly, define the dual stratification map $\theta_I$ by
	$$
	\theta_I(k) := \bigcup_{\substack{l \in I \\ l > k}} \mathrm{U}_l.
	$$
	These satisfy $\delta_I(k)\subseteq\mathrm{S}_k$ and $\theta_I(k)\subseteq\mathrm{G}_k$ for every $k$. The first assignment is increasing with respect to inclusion, whereas the second is decreasing, so they are indeed a stratification map and a dual stratification map, respectively.
	
	The next theorem relates mutations of nested families to mutations of support $\tau$-tilting modules. Let $I \subseteq \torf(\modd A)$ be a maximal chain containing $M^{\bot}$, where $M$ is a basic support $\tau$-tilting module. Consider the nested family $\Gamma=\{({}^{\bot}\mathcal{F},\mathcal{F})\}_{\mathcal{F}\in \mathcal{P}}$, where $\mathcal{P} = \torf(\modd A)$. At the index $\mathcal{F}_0=M^{\bot}$, mutation of $\Gamma$ through $\delta_I$ and dual mutation of $\Gamma$ through $\theta_I$ each produce a torsion-free class $\mathcal{F}_1$ in $\modd A$. In both cases, $\mathcal{F}_1$ belongs to the same chain $I$: it is either $M^{\bot}$ itself or $N^{\bot}$ for a mutation $N$ of $M$ in the sense of T. Adachi, O. Iyama, and I. Reiten \cite{ref002}. More precisely, a change under dual mutation through $\theta_I$ gives a left mutation of $M$, whereas a change under mutation through $\delta_I$ gives a right mutation. Thus, whenever the class changes, the construction identifies the corresponding support $\tau$-tilting mutation whose torsion-free class lies on the chosen chain.
	
	\begin{teo}\label{localiza}
		Let $\mathcal{P} = \torf(\modd A)$, let $I \subseteq \mathcal{P}$ be a maximal chain, and consider the nested family of torsion pairs in $\modd A$ given by	$\Gamma = \{({}^{\bot}\mathcal{F}, \mathcal{F})\}_{\mathcal{F} \in \mathcal{P}}$.
		Fix a functorially finite torsion-free class $\mathcal{F}_M = M^{\bot} \in I$, where $M$ is a basic support $\tau$-tilting module. Then the following statements hold:
		\begin{enumerate}
			\item Let $\mu^*_{\theta_I}(\Gamma) = \{(\overline{{}^{\bot}\mathcal{F}}, \overline{\mathcal{F}})\}_{\mathcal{F} \in \mathcal{P}}$ be the dual mutation of $\Gamma$ through $\theta_I$. Then $\overline{\mathcal{F}_M}$ is functorially finite,
			$$
			\mathcal{F}_M \subseteq \overline{\mathcal{F}_M}
			\qquad\text{and}\qquad
			\overline{\mathcal{F}_M}\in I.
			$$
			Moreover, this inclusion is strict if and only if $\overline{\mathcal{F}_M} = N^{\bot}$ for a support $\tau$-tilting module $N$ that is a left mutation of $M$.
			
			\item Let $\mu_{\delta_I}(\Gamma) = \{(\overline{{}^{\bot}\mathcal{F}}, \overline{\mathcal{F}})\}_{\mathcal{F} \in \mathcal{P}}$ be the mutation of $\Gamma$ through $\delta_I$. Then $\overline{\mathcal{F}_M}$ is functorially finite,
			$$
			\overline{\mathcal{F}_M} \subseteq \mathcal{F}_M
			\qquad\text{and}\qquad
			\overline{\mathcal{F}_M}\in I.
			$$
			Moreover, this inclusion is strict if and only if $\overline{\mathcal{F}_M} = N^{\bot}$ for a support $\tau$-tilting module $N$ that is a right mutation of $M$.
		\end{enumerate}
	\end{teo}
	
	\begin{proof}
		(1) Since $\theta_I(k) \subseteq \mathrm{G}_k$ for every $k \in \mathcal{P}$, we have $\theta_I \geq \delta_S^*$ in $\Sop^*(\mathcal{P})$. Applying Lemma \ref{mut} gives $\Gamma\leq\mu_{\theta_I}^*(\Gamma)$ in $\NF(\mathcal{P},\modd A)$. Consequently,
		$$
		\mathcal{F}_M \subseteq \overline{\mathcal{F}_M}.
		$$
		
		By definition,
		$$
		\overline{\mathcal{F}_M}
		=
		\bigcap\limits_{\mathcal{F} \in \theta_I(\mathcal{F}_M)} \mathcal{F}
		=
		\bigcap_{\substack{\mathcal{F}'\in I\\\mathcal{F}_M\subsetneq\mathcal{F}'}}\mathcal{F}'.
		$$
		Each $\mathcal{F}'\in I$ with $\mathcal{F}_M\subsetneq\mathcal{F}'$ belongs to $\theta_I(\mathcal{F}_M)$, and each $\mathcal{F}\in\theta_I(\mathcal{F}_M)$ contains such a class $\mathcal{F}'$. These observations give both inclusions in the second equality. The equality also holds when the indexing sets are empty.
		
		We claim that $\overline{\mathcal{F}_M} \in I$. Since $I$ is a chain containing $\mathcal{F}_M$, every $\mathcal{F}'\in I$ either satisfies
		$$
		\mathcal{F}'\subseteq\mathcal{F}_M\subseteq\overline{\mathcal{F}_M}
		$$
		or satisfies $\mathcal{F}_M\subsetneq\mathcal{F}'$. In the latter case, the displayed expression for $\overline{\mathcal{F}_M}$ gives $\overline{\mathcal{F}_M}\subseteq\mathcal{F}'$. Hence, $J := I \bigcup \{\overline{\mathcal{F}_M}\}$ is a chain, and maximality of $I$ gives $\overline{\mathcal{F}_M} \in I$.
		
		If $\mathcal{F}_M=\overline{\mathcal{F}_M}$, then $\overline{\mathcal{F}_M}$ is functorially finite by assumption. Suppose that $\mathcal{F}_M\subsetneq\overline{\mathcal{F}_M}$. Taking left orthogonals gives
		$$
		{}^{\bot}\bigl(\overline{\mathcal{F}_M}\bigr)
		\subsetneq
		{}^{\bot}\mathcal{F}_M
		=
		\Fac(M).
		$$
		Theorem \ref{agua} provides a support $\tau$-tilting module $N$, obtained by a left mutation of $M$, such that
		$$
		{}^{\bot}\bigl(\overline{\mathcal{F}_M}\bigr)
		\subseteq
		\Fac(N)
		\subsetneq
		\Fac(M).
		$$
		Taking right orthogonals yields
		$$
		\mathcal{F}_M\subsetneq N^{\bot}\subseteq\overline{\mathcal{F}_M}.
		$$
		Every element of $I$ is either contained in $\mathcal{F}_M$ or contains $\overline{\mathcal{F}_M}$. Thus, $N^{\bot}$ is comparable with every element of $I$, and maximality gives $N^{\bot}\in I$. The expression for $\overline{\mathcal{F}_M}$ as an intersection then yields $\overline{\mathcal{F}_M}\subseteq N^{\bot}$, so
		$$
		\overline{\mathcal{F}_M}=N^{\bot}.
		$$
		In particular, $\overline{\mathcal{F}_M}$ is functorially finite.
		
		Conversely, if $\overline{\mathcal{F}_M}=N^{\bot}$ for a left mutation $N$ of $M$, then $\Fac(N)\subsetneq\Fac(M)$ by the definition of left mutation. Taking right orthogonals yields $\mathcal{F}_M\subsetneq\overline{\mathcal{F}_M}$.
		
		(2) The argument is analogous, using
		$$
		\overline{\mathcal{F}_M}
		=
		\bigvee_{\substack{\mathcal{F}'\in I\\\mathcal{F}'\subsetneq\mathcal{F}_M}}\mathcal{F}',
		$$
		where the join is taken in $\torf(\modd A)$, together with the right-mutation statement of Theorem \ref{agua}.
	\end{proof}
	
		\begin{obs}
		Under the correspondence between nested families and continuous maps into $\torf(\modd A)$ established in Proposition \ref{swoko}, the family $\Gamma$ corresponds to the identity map
		$$
		\mathrm{Id}_{\mathcal{P}}:\mathcal{P}\longrightarrow\mathcal{P},
		\qquad
		\mathcal{F}\longmapsto\mathcal{F}.
		$$
	\end{obs}
	
	\section{\texorpdfstring{$\boldsymbol{\delta}$}{δ}-Stratified Objects}
	\label{123654789}
	
	In this section, we study $\delta$-stratified objects: proper graded objects $M_{\bullet}$ of the abelian category $\mathcal{A}$ indexed by an Alexandrov space $\mathcal{P}$, with vanishing conditions on morphisms prescribed by a stratification map $\delta$ (Definition \ref{cdbcdg}). Geometrically, each point carries a non-zero object, and the closed subset assigned to that point specifies the forbidden targets of non-zero morphisms from the object assigned to that point.
	
	We also study subcategories consisting of graded objects compatible with configurations and dual configurations (Definition \ref{compatibility2}), and introduce proper and improper configurations according to the existence of suitable non-zero compatible objects. Finally, we construct nested families of torsion pairs from $\delta$-stratified objects, providing configurations with which these objects are compatible.
	
	\subsection{Graded and Stratified Objects}
	
	Let $X$ be a set. We denote by $\GR_X(\mathcal{A})$ the additive category of $X$-graded objects over $\mathcal{A}$. Its objects $M_{\bullet} = (M_j)_{j \in X}\in \GR_X(\mathcal{A})$ are families of objects of $\mathcal{A}$ indexed by $X$, with $M_j \in \mathcal{A}$ for all $j \in X$. An object of $\GR_X(\mathcal{A})$ is called an {\bfseries $\boldsymbol{X}$-graded object}\index{graded object|textbf}, or simply a graded object when the indexing set is clear from the context.
	
	For $M_{\bullet} = (M_j)_{j \in X}$ and $N_{\bullet} = (N_j)_{j \in X}$ in $\GR_X(\mathcal{A})$, a morphism $f : M_{\bullet} \longrightarrow N_{\bullet}$ is a family $f = (f_j)_{j \in X}$ of morphisms $f_j : M_j \longrightarrow N_j$ in $\mathcal{A}$. Composition is defined componentwise: if $g: N_{\bullet} \longrightarrow P_{\bullet}$ is given by $g = (g_j)_{j\in X}$, then $(g \circ f) := (g_j \circ f_j)_{j\in X}$.
	
	Throughout this paper, whenever a subcategory of $\GR_X(\mathcal{A})$ is defined by including the zero graded object, we understand that it contains every object isomorphic to $0_{\bullet}$.
	
	An object $M_{\bullet} = (M_j)_{j \in X} \in \GR_X(\mathcal{A})$ is called {\bfseries proper}\index{graded object!proper graded object|textbf} if $M_j \neq 0$ for every $j \in X$, and {\bfseries improper}\index{graded object!improper graded object|textbf} otherwise.
	
	\begin{deff}\label{agragr}
		Let $\delta \in \Sop(\mathcal{P})$ be a stratification map. A proper $\mathcal{P}$-graded object $M_{\bullet} = (M_k)_{k \in \mathcal{P}} \in \GR_{\mathcal{P}}(\mathcal{A})$ is called a {\bfseries $\boldsymbol{\delta}$-stratified object}\index{stratified object|textbf} if
		$$
		\Hom_{\mathcal{A}}(M_k, M_j) = 0 \hbox{ if } j \in \delta(k)
		$$
		for every $k \in \mathcal{P}$.
	\end{deff}
	
	This definition allows distinct indices to carry isomorphic objects. However, if $M_{\bullet}$ is a $\delta_M$-stratified object, then $M_j \ncong M_k$ whenever $j \nsim k$. Indeed, if $M_j \cong M_k$, there are isomorphisms $f \in \Hom_{\mathcal{A}}(M_j, M_k)$ and $f^{-1} \in \Hom_{\mathcal{A}}(M_k, M_j)$. Both are non-zero because the components are non-zero. The defining vanishing conditions therefore give $j \in \mathrm{U}_k$ and $k \in \mathrm{U}_j$, so $j \sim k$. We call a proper $\mathcal{P}$-graded object $M_{\bullet}$ {\bfseries reduced}\index{graded object!reduced graded object|textbf} if $M_k \ncong M_j$ whenever $j \sim k$ with $j \neq k$.
	
	To interpret the definition geometrically, view an object $M_{\bullet}=(M_k)_{k\in\mathcal P}$ of $\GR_{\mathcal P}(\mathcal A)$ as assigning an object $M_k$ to each point $k$. The closed subset $\delta(k)$ specifies the forbidden targets of non-zero morphisms from $M_k$:
	$$
	\operatorname{Hom}_{\mathcal A}(M_k, M_j) = 0 \quad \text{for every } j \in \delta(k).
	$$
	Equivalently, for each fixed target $j$, the open subset $\delta^{*}(j)$ specifies the forbidden sources:
	$$
	\operatorname{Hom}_{\mathcal A}(M_k, M_j) = 0 \quad \text{for every } k \in \delta^{*}(j).
	$$
	Continuity makes these subsets compatible with the specialization pre-order: if $j \leq k$, then $\delta(j) \subseteq \delta(k)$. Thus, the sets of forbidden target positions increase along the pre-order.
	
	At one extreme, a $\delta_{\varnothing}$-stratified object is simply a proper graded object $M_{\bullet} $, since no vanishing conditions are imposed. At the other extreme, $\delta_M$ imposes the strongest vanishing conditions among all stratification maps: a non-zero morphism from $M_k$ to $M_j$ can exist only if $k \leq j$, that is, only if $j$ is a generalization of $k$. This includes the case of equivalent indices. The condition does not require a non-zero morphism to exist whenever the indices are comparable.
	
	Finally, if $M_{\bullet}$ is a $\delta$-stratified object and $\delta' \leq \delta$, then $M_{\bullet}$ is also a $\delta'$-stratified object.
	
	\begin{exem}\label{hp}
		Consider the Nakayama algebra $A=\Bbbk Q/J^2$, where $Q$ is the quiver
		\[\begin{tikzcd}
			1 & 2 & 3
			\arrow[from=1-2, to=1-1]
			\arrow[from=1-3, to=1-2]
		\end{tikzcd}\]
		and $J$ is the ideal of $\Bbbk Q$ generated by the arrows of $Q$. For each vertex $i$, let $S(i)$ denote the corresponding simple module and $P(i)$ its indecomposable projective cover. In particular,
		$$
		P(1)\cong S(1),\qquad
		\operatorname{rad}P(2)\cong S(1),\qquad
		\operatorname{rad}P(3)\cong S(2).
		$$
		The Auslander--Reiten quiver of $A$ is given by the following diagram, where solid arrows represent irreducible morphisms and dashed arrows indicate the Auslander--Reiten translation: 
		
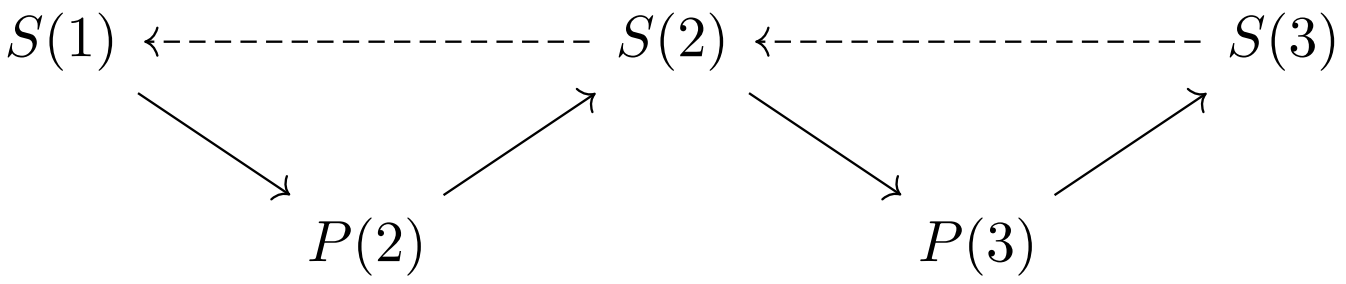
\[\begin{tikzcd}
			{S(1)} && {S(2)} && {S(3)} \\
			& {P(2)} && {P(3)}
			\arrow[from=1-1, to=2-2]
			\arrow[dashed, from=1-3, to=1-1]
			\arrow[from=1-3, to=2-4]
			\arrow[dashed, from=1-5, to=1-3]
			\arrow[from=2-2, to=1-3]
			\arrow[from=2-4, to=1-5]
		\end{tikzcd}\]

		Let $\mathcal{P}_1$, $\mathcal{P}_2$, and $\mathcal{P}_3$ be the Alexandrov spaces from Example \ref{ex:alexandrov-three-spaces}. Consider the following proper graded objects, indexed by these spaces, respectively:
		
		\begin{eqnarray*}
			M_{\bullet}^1 &=& (M_1^1 = S(1), M_2^1 = S(2), M_3^1 = S(3), M_4^1 = S(3))_{k \in \mathcal{P}_1},\\
			M_{\bullet}^2 &=& (M_1^2 = P(3), M_2^2 = S(2), M_3^2 = S(2), M_4^2 = P(2))_{k \in \mathcal{P}_2},\\
			M_{\bullet}^3 &=& (M_1^3 = S(1), M_2^3 = P(2), M_3^3 = S(2), M_4^3 = P(3), M_5^3 = S(3))_{k \in \mathcal{P}_3}.
		\end{eqnarray*}
		These graded objects can be displayed by labeling each vertex with its assigned module. The arrows record the pre-orders on the indexing spaces, not morphisms between the modules:
		
		
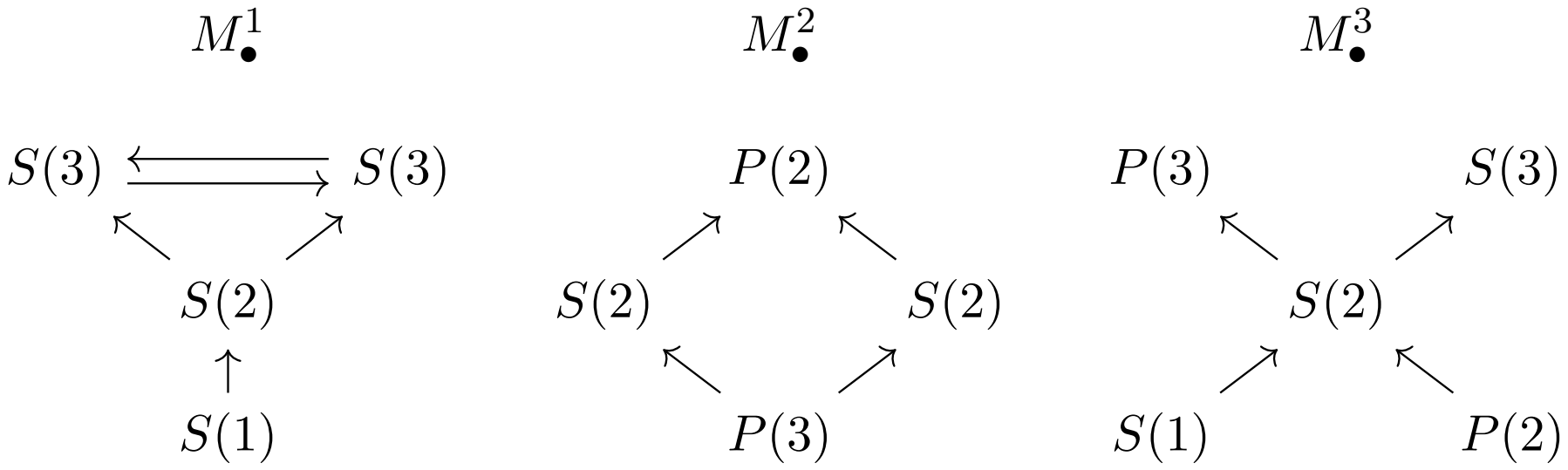
\[\begin{tikzcd}[column sep=tiny,row sep=small]
			& {M_{\bullet}^1} &&&& {M_{\bullet}^2} &&&& {M_{\bullet}^3} & \\
			{S(3)} && {S(3)} &&& {P(2)} &&& {P(3)} && {S(3)} \\
			& {S(2)} &&& {S(2)} && {S(2)} &&& {S(2)} \\
			& {S(1)} &&&& {P(3)} &&& {S(1)} && {P(2)}
			\arrow[shift right, from=2-1, to=2-3]
			\arrow[shift right, from=2-3, to=2-1]
			\arrow[from=3-2, to=2-1]
			\arrow[from=3-2, to=2-3]
			\arrow[from=3-5, to=2-6]
			\arrow[from=3-7, to=2-6]
			\arrow[from=3-10, to=2-9]
			\arrow[from=3-10, to=2-11]
			\arrow[from=4-2, to=3-2]
			\arrow[from=4-6, to=3-5]
			\arrow[from=4-6, to=3-7]
			\arrow[from=4-9, to=3-10]
			\arrow[from=4-11, to=3-10]
		\end{tikzcd}\]
		
		The object $M_{\bullet}^1$ is $\delta_M$-stratified but not reduced, since the same module $S(3)$ is assigned to the distinct equivalent points $3$ and $4$ of $\mathcal{P}_1$.
		
		The object $M_{\bullet}^2$ is reduced and $\delta_{\varnothing}$-stratified. It is not $\delta$-stratified for any other $\delta\in\Sop(\mathcal{P}_2)$. Indeed, every component admits a non-zero morphism to the component $P(3)$ at the point $1$, and every non-empty closed subset of $\mathcal{P}_2$ contains $1$. Thus, any non-empty value of $\delta$ violates the required vanishing condition. Although the same module $S(2)$ is assigned to the points $2$ and $3$, these points are incomparable, so reducedness is not violated.
		
		Finally, $M_{\bullet}^3$ is reduced and $\delta_S$-stratified, but it is not $\delta_M$-stratified: there are non-zero morphisms from the component at $1$ to the component at $2$, and from the component at $4$ to the component at $5$, although each of these pairs consists of incomparable indices.
	\end{exem}
	
	\subsection{Compatibility with Configurations}
	
	We now define compatibility between graded objects and configurations. For a dual configuration, the relevant conditions compare the original torsion classes with those obtained by dual mutation. For a configuration, the dual conditions compare the corresponding torsion-free classes.
	
	\begin{deff}\label{compatibility2}
		Let $(\theta, \Gamma)\in \Rep^*(\mathcal{P}, \mathcal{A})$, with $\Gamma = \{(\mathcal{T}_k, \mathcal{F}_k)\}_{k\in \mathcal{P}}$, and consider the dual mutation
		$\mu^*_{\theta}(\Gamma) = \{(\overline{\mathcal{T}_k}, \overline{\mathcal{F}_k})\}_{k\in \mathcal{P}}$. We define $\mathcal{M}_{\theta}(\Gamma)$ to be the full subcategory of $\GR_{\mathcal{P}}(\mathcal{A})$ consisting of $0_{\bullet}$ and the objects $M_{\bullet} = (M_k)_{k \in \mathcal{P}}$ satisfying the following conditions for every $k \in \mathcal{P}$:
		\begin{enumerate}
			\item[t1.] $M_k \in \mathcal{A}$ is non-zero;
			\item[t2.] $M_k \in \mathcal{T}_k$;
			\item[t3.] $M_k \notin \overline{\mathcal{T}_k}$.
		\end{enumerate}
		We define $\mathcal{M}_{\theta}^{*}(\Gamma)$ to be the full subcategory of $\mathcal{M}_{\theta}(\Gamma)$ consisting of $0_{\bullet}$ and the objects $M_{\bullet} = (M_k)_{k \in \mathcal{P}}\in\mathcal{M}_{\theta}(\Gamma)$ such that $M_k \in \overline{\mathcal{F}_k}$ for every $k \in \mathcal{P}$.
		
		An object $M_{\bullet} \in \mathcal{M}_{\theta}(\Gamma)$ is called {\bfseries semicompatible with $\boldsymbol{(\theta, \Gamma)}$}, and an object $M_{\bullet} \in \mathcal{M}_{\theta}^{*}(\Gamma)$ is called {\bfseries compatible with $\boldsymbol{(\theta, \Gamma)}$}\index{compatible with $(\theta, \Gamma)$|textbf} \index{compatible with $(\theta, \Gamma)$!semicompatible with $(\theta, \Gamma)$|textbf}.
	\end{deff}
	
	Definition \ref{compatibility2} recovers \cite[Definition 3.3]{ref013} when $\mathcal{P}$ is totally ordered, $\theta = \delta^*_S$ is the dual of the specialization map, and $\Gamma$ satisfies $\mathcal{F}_i \subsetneq \mathcal{F}_j$ whenever $i < j$. To see this, fix $k \in \mathcal{P}$. If there are indices strictly greater than $k$, the classes $\mathcal{T}_j$ with $j>k$ form a non-empty chain under inclusion. Their union is closed under quotients and extensions, and hence is a torsion class because $\mathcal{A}$ is a length category. Therefore,
	$$
	\overline{\mathcal{T}_k}
	=
	\mathsf{T}\left(\bigcup_{j>k}\mathcal{T}_j\right)
	=
	\bigcup_{j>k}\mathcal{T}_j.
	$$
	Thus, condition t3 is equivalent to requiring that $M_k \notin \mathcal{T}_j$ for every $j>k$. If there is no such index, then $\overline{\mathcal{T}_k}=\mathrm{add}(0)$, so t3 follows from t1, in agreement with the vacuous condition in \cite[Definition 3.3]{ref013}. Likewise,
	$$
	\overline{\mathcal{F}_k}
	=
	\bigcap\limits_{j \in \delta_S^{*}(k)} \mathcal{F}_j
	=
	\bigcap\limits_{j > k} \mathcal{F}_j,
	$$
	so the additional condition defining $\mathcal{M}_{\theta}^{*}(\Gamma)$ agrees with the one in that definition.
	
	The dual construction gives the subcategories $\mathcal{N}_{\delta}(\Gamma)$ and $\mathcal{N}_{\delta}^{*}(\Gamma)$.
	
	\begin{deff}
		Let $(\delta, \Gamma)\in \Rep(\mathcal{P}, \mathcal{A})$, with $\Gamma = \{(\mathcal{T}_k, \mathcal{F}_k)\}_{k\in \mathcal{P}}$, and consider the mutation
		$\mu_{\delta}(\Gamma) = \{(\overline{\mathcal{T}_k}, \overline{\mathcal{F}_k})\}_{k\in \mathcal{P}}$. We define $\mathcal{N}_{\delta}(\Gamma)$ to be the full subcategory of $\GR_{\mathcal{P}}(\mathcal{A})$ consisting of $0_{\bullet}$ and the objects $N_{\bullet} = (N_k)_{k \in \mathcal{P}}$ satisfying the following conditions for every $k \in \mathcal{P}$:
		\begin{enumerate}
			\item[f1.] $N_k \in \mathcal{A}$ is non-zero;
			\item[f2.] $N_k \in \mathcal{F}_k$;
			\item[f3.] $N_k \notin \overline{\mathcal{F}_k}$.
		\end{enumerate}
		We define $\mathcal{N}_{\delta}^{*}(\Gamma)$ to be the full subcategory of $\mathcal{N}_{\delta}(\Gamma)$ consisting of $0_{\bullet}$ and the objects $N_{\bullet} = (N_k)_{k \in \mathcal{P}} \in \mathcal{N}_{\delta}(\Gamma)$ such that $N_k \in \overline{\mathcal{T}_k}$ for every $k \in \mathcal{P}$.
		
		An object $N_{\bullet} \in \mathcal{N}_{\delta}(\Gamma)$ is called {\bfseries semicompatible with $\boldsymbol{(\delta, \Gamma)}$}, and an object $N_{\bullet} \in \mathcal{N}_{\delta}^{*}(\Gamma)$ is called {\bfseries compatible with $\boldsymbol{(\delta, \Gamma)}$} \index{compatible with $(\delta, \Gamma)$|textbf} \index{compatible with $(\delta, \Gamma)$!semicompatible with $(\delta, \Gamma)$|textbf}.
	\end{deff}
	
	The next lemma expresses the duality between the two configuration spaces by passing simultaneously to the opposite indexing space and the opposite abelian category.
	
	\begin{lema}\label{olx159}
		Let $\mathcal{P}$ be an Alexandrov space. Then there is a homeomorphism
		\begin{eqnarray*}
			\Rep^*(\mathcal{P}, \mathcal{A})&\cong& \Rep(\mathcal{P}^{\mathrm{op}}, \mathcal{A}^{\mathrm{op}})\\
			(\theta,\Gamma) &\mapsto& (\theta, \Gamma^{\mathrm{op}}).
		\end{eqnarray*}
	\end{lema}
	
	\begin{proof}
		Let $\Gamma = \{(\mathcal{T}_k, \mathcal{F}_k)\}_{k \in \mathcal{P}}$ be a nested family. Since $(\mathcal{F}_k^{\mathrm{op}}, \mathcal{T}_k^{\mathrm{op}})$ is a torsion pair in $\mathcal{A}^{\mathrm{op}}$, the family
		$$
		\Gamma^{\mathrm{op}} := \{(\mathcal{F}_k^{\mathrm{op}}, \mathcal{T}^{\mathrm{op}}_k)\}_{k \in \mathcal{P}^{\mathrm{op}}}
		$$
		consists of torsion pairs in $\mathcal{A}^{\mathrm{op}}$. It is nested because $j\leq^{\mathrm{op}}k$ in $\mathcal{P}^{\mathrm{op}}$ means $k\leq j$ in $\mathcal{P}$, which gives $\mathcal{T}_j\subseteq\mathcal{T}_k$. These are precisely the inclusions required between its torsion-free classes.
		
		For two nested families $\Gamma$ and $\Gamma'$, the definition of the order gives
		$$
		\Gamma\leq\Gamma'
		\text{ in }\NF(\mathcal{P},\mathcal{A})
		\quad\Longleftrightarrow\quad
		\mathcal{T}'_k\subseteq\mathcal{T}_k
		\text{ for every }k\in\mathcal{P}.
		$$
		Since the torsion-free classes of $\Gamma^{\mathrm{op}}$ are the classes $\mathcal{T}_k^{\mathrm{op}}$, this is equivalent to
		$$
		\Gamma'^{\mathrm{op}}\leq\Gamma^{\mathrm{op}}
		\text{ in }\NF(\mathcal{P}^{\mathrm{op}},\mathcal{A}^{\mathrm{op}}).
		$$
		Taking opposites twice recovers the original family. Thus, this correspondence gives an order isomorphism
		$$
		\NF(\mathcal{P},\mathcal{A})^{\mathrm{op}}
		\longrightarrow
		\NF(\mathcal{P}^{\mathrm{op}},\mathcal{A}^{\mathrm{op}}).
		$$
		
		For the other factor, the same set-valued map $\theta$ can be viewed either as a dual stratification map on $\mathcal{P}$ or as a stratification map on $\mathcal{P}^{\mathrm{op}}$. This gives an order isomorphism
		$$
		\Sop^*(\mathcal{P})^{\mathrm{op}}
		\longrightarrow
		\Sop(\mathcal{P}^{\mathrm{op}}),
		$$
		because both spaces are ordered by pointwise inclusion.
		
		Combining these two order isomorphisms gives the asserted map between configuration spaces. Explicitly,
		$$
		\begin{aligned}
			(\theta,\Gamma)\leq(\theta',\Gamma')
			&\text{ in }\Rep^*(\mathcal{P},\mathcal{A})\\
			\Longleftrightarrow\quad
			\theta'\leq\theta
			&\text{ in }\Sop^*(\mathcal{P})
			\quad\text{and}\quad
			\Gamma'\leq\Gamma
			\text{ in }\NF(\mathcal{P},\mathcal{A})\\
			\Longleftrightarrow\quad
			\theta\leq\theta'
			&\text{ in }\Sop(\mathcal{P}^{\mathrm{op}})
			\quad\text{and}\quad
			\Gamma^{\mathrm{op}}\leq\Gamma'^{\mathrm{op}}
			\text{ in }\NF(\mathcal{P}^{\mathrm{op}},\mathcal{A}^{\mathrm{op}})\\
			\Longleftrightarrow\quad
			(\theta,\Gamma^{\mathrm{op}})\leq(\theta',\Gamma'^{\mathrm{op}})
			&\text{ in }\Rep(\mathcal{P}^{\mathrm{op}},\mathcal{A}^{\mathrm{op}}).
		\end{aligned}
		$$
		Therefore, the map is an order isomorphism, and hence a homeomorphism.
	\end{proof}
	
	\begin{cor}\label{olx1592}
		Let $\mathcal{P}$ be an Alexandrov space. Then there is a homeomorphism
		\begin{eqnarray*}
			\Rep(\mathcal{P}, \mathcal{A})&\cong& \Rep^*(\mathcal{P}^{\mathrm{op}}, \mathcal{A}^{\mathrm{op}})\\
			(\delta,\Gamma) &\mapsto& (\delta, \Gamma^{\mathrm{op}}).
		\end{eqnarray*}
	\end{cor}
	
	\begin{proof}
		Apply Lemma \ref{olx159} to $\mathcal{P}^{\mathrm{op}}$ and $\mathcal{A}^{\mathrm{op}}$, and take the inverse of the resulting homeomorphism. Taking opposites twice recovers the original space, category, and nested family, so the inverse has the stated formula.
	\end{proof}
	
	For a graded object $M_{\bullet} = (M_k)_{k \in \mathcal{P}} \in \GR_{\mathcal{P}}(\mathcal{A})$, we write
	$$M^{\mathrm{op}}_{\bullet} = (M_k)_{k \in \mathcal{P}^{\mathrm{op}}} \in \GR_{\mathcal{P}^{\mathrm{op}}}(\mathcal{A}^{\mathrm{op}})$$
	for the same family of objects, viewed in the opposite category and indexed by the opposite space. Taking each component morphism to its opposite defines a contravariant equivalence between these categories of graded objects.
	
	\begin{prop}\label{duality5}
		Let $(\delta, \Gamma)\in \Rep(\mathcal{P}, \mathcal{A})$ and $(\theta, \Gamma)\in \Rep^*(\mathcal{P}, \mathcal{A})$, with $\Gamma = \{(\mathcal{T}_k, \mathcal{F}_k)\}_{k\in \mathcal{P}}$. The following statements hold:
		
		\begin{enumerate}
			\item $\mathcal{M}_{\theta}(\Gamma)$, $\mathcal{M}_{\theta}^{*}(\Gamma)$,
			$\mathcal{N}_{\delta}(\Gamma)$ and $\mathcal{N}_{\delta}^{*}(\Gamma)$ are additive
			subcategories of $\GR_{\mathcal{P}}(\mathcal{A})$.
			
			\item The categories in each of the following pairs are dual:
			\begin{eqnarray*}
				(\mathcal{M}_{\theta}(\Gamma), \mathcal{N}_{\theta}(\Gamma^{\mathrm{op}})), (\mathcal{N}_{\delta}(\Gamma), \mathcal{M}_{\delta}(\Gamma^{\mathrm{op}})),\\
				(\mathcal{M}_{\theta}^{*}(\Gamma), \mathcal{N}^{*}_{\theta}(\Gamma^{\mathrm{op}})), (\mathcal{N}_{\delta}^{*}(\Gamma), \mathcal{M}^{*}_{\delta}(\Gamma^{\mathrm{op}})).
			\end{eqnarray*}
			The categories involving $\Gamma^{\mathrm{op}}$ are taken in $\GR_{\mathcal{P}^{\mathrm{op}}}(\mathcal{A}^{\mathrm{op}})$. In every case, the duality is given by $M_{\bullet} \mapsto M^{\mathrm{op}}_{\bullet}$ and $f_{\bullet} \mapsto f_{\bullet}^{\mathrm{op}}$, where
			$$
			f_{\bullet} \in \Hom_{\GR_{\mathcal{P}}(\mathcal{A})}(M_{\bullet}, N_{\bullet})
			\hbox{ and }
			f^{\mathrm{op}}_{\bullet} \in \Hom_{\GR_{\mathcal{P}^{\mathrm{op}}}(\mathcal{A}^{\mathrm{op}})}(N^{\mathrm{op}}_{\bullet}, M^{\mathrm{op}}_{\bullet}).
			$$
		\end{enumerate}
	\end{prop}
	
	\begin{proof}
		(1) We prove the assertion for $\mathcal{M}_{\theta}(\Gamma)$ and $\mathcal{M}_{\theta}^{*}(\Gamma)$; the other two cases are analogous. Since these are full subcategories of an additive category and contain the zero object, it suffices to check closure under binary direct sums.
		
		Let $M_{\bullet}=(M_{k})_{k\in\mathcal{P}}$ and $N_{\bullet}=(N_{k})_{k\in\mathcal{P}}$ be non-zero objects of $\mathcal{M}_{\theta}(\Gamma)$, and write
		$\mu^*_{\theta}(\Gamma) = \{(\overline{\mathcal{T}_k}, \overline{\mathcal{F}_k})\}_{k\in \mathcal{P}}$.
		Since $\mathcal{T}_k$ is closed under finite direct sums, $M_{k}\oplus N_{k}\in\mathcal{T}_k$ for every $k\in\mathcal{P}$. Moreover, $M_{k}\oplus N_{k}\neq 0$ and $M_{k}\oplus N_{k}\notin\overline{\mathcal{T}_k}$: otherwise, closure of $\overline{\mathcal{T}_k}$ under direct summands would imply that both summands belong to it. Thus,
		$$
		M_{\bullet}\oplus N_{\bullet}
		=
		(M_{k}\oplus N_{k})_{k\in\mathcal{P}}
		\in
		\mathcal{M}_{\theta}(\Gamma).
		$$
		Direct sums involving the zero object also belong to this subcategory. Hence, $\mathcal{M}_{\theta}(\Gamma)$ is additive.
		
		If $M_{\bullet}=(M_{k})_{k\in\mathcal{P}}$ and $N_{\bullet}=(N_{k})_{k\in\mathcal{P}}$ belong to $\mathcal{M}_{\theta}^{*}(\Gamma)$, their components also belong to $\overline{\mathcal{F}_k}$. Since torsion-free classes are closed under finite direct sums, $M_k \oplus N_k$ belongs to $\overline{\mathcal{F}_k}$ for every $k$. Together with the preceding argument, this gives
		$$
		M_{\bullet}\oplus N_{\bullet}\in\mathcal{M}_{\theta}^{*}(\Gamma).
		$$
		Therefore, $\mathcal{M}_{\theta}^{*}(\Gamma)$ is additive as well.
		
		(2) By Lemma \ref{olx159}, the dual configuration $(\theta,\Gamma)$ determines a configuration $(\theta,\Gamma^{\mathrm{op}})$ on $\mathcal{P}^{\mathrm{op}}$ in $\mathcal{A}^{\mathrm{op}}$. Write
		$$
		\mu^*_{\theta}(\Gamma)
		=
		\{(\overline{\mathcal{T}_k},\overline{\mathcal{F}_k})\}_{k\in\mathcal{P}},
		\qquad
		\mu_{\theta}(\Gamma^{\mathrm{op}})
		=
		\{(\overline{\mathcal{F}_k^{\mathrm{op}}},\overline{\mathcal{T}_k^{\mathrm{op}}})\}_{k\in\mathcal{P}^{\mathrm{op}}}.
		$$
		The definitions of mutation give
		$$
		\overline{\mathcal{F}_k^{\mathrm{op}}}
		=
		\bigcap_{j\in\theta(k)}\mathcal{F}_j^{\mathrm{op}}
		=
		(\overline{\mathcal{F}_k})^{\mathrm{op}},
		\qquad
		\overline{\mathcal{T}_k^{\mathrm{op}}}
		=
		(\overline{\mathcal{T}_k})^{\mathrm{op}}.
		$$
		The second equality follows from the first by taking orthogonals: left orthogonals in $\mathcal{A}$ correspond to right orthogonals in $\mathcal{A}^{\mathrm{op}}$.
		
		The zero object is preserved by the ambient contravariant equivalence. For a non-zero graded object $M_{\bullet}$, the conditions defining membership in $\mathcal{M}_{\theta}(\Gamma)$ are
		$$
		M_k\neq 0,\qquad
		M_k\in\mathcal{T}_k,\qquad
		M_k\notin\overline{\mathcal{T}_k}
		\quad\text{for every }k\in\mathcal{P}.
		$$
		Viewed in $\mathcal{A}^{\mathrm{op}}$, these are precisely the conditions defining membership of $M_{\bullet}^{\mathrm{op}}$ in $\mathcal{N}_{\theta}(\Gamma^{\mathrm{op}})$: the original torsion-free class is $\mathcal{T}_k^{\mathrm{op}}$, and the mutated torsion-free class is $(\overline{\mathcal{T}_k})^{\mathrm{op}}$. Thus, the ambient contravariant equivalence restricts to a duality between these full subcategories.
		
		The additional condition $M_k \in \overline{\mathcal{F}_k}$ is equivalent, in the opposite category, to $M_k \in \overline{\mathcal{F}^{\mathrm{op}}_k}$. Hence, this duality restricts to a duality between $\mathcal{M}_{\theta}^{*}(\Gamma)$ and $\mathcal{N}^{*}_{\theta}(\Gamma^{\mathrm{op}})$.
		
		The remaining dualities follow by applying the same argument to the dual configuration $(\delta,\Gamma^{\mathrm{op}})$ on $\mathcal{P}^{\mathrm{op}}$ in $\mathcal{A}^{\mathrm{op}}$, supplied by Corollary \ref{olx1592}, and then taking the inverse dualities.
	\end{proof}
	
	\begin{obs}
		Proposition \ref{duality5} relates the categories of semicompatible and compatible objects by passing to opposite categories. In particular, statements about $\mathcal{N}_{\delta}(\Gamma)$ and $\mathcal{N}_{\delta}^{*}(\Gamma)$ can be deduced from the corresponding statements about $\mathcal{M}_{\delta}(\Gamma^{\mathrm{op}})$ and $\mathcal{M}_{\delta}^{*}(\Gamma^{\mathrm{op}})$ over $\mathcal{P}^{\mathrm{op}}$ in $\mathcal{A}^{\mathrm{op}}$. To avoid repeating arguments, we shall prove the results for $\mathcal{M}_{\theta}(\Gamma)$ and $\mathcal{M}_{\theta}^{*}(\Gamma)$ and state their dual versions without separate proofs.
	\end{obs}
	
	A dual configuration $(\theta, \Gamma) \in \Rep^*(\mathcal{P}, \mathcal{A})$ need not admit a non-zero compatible object. For example, if one of the torsion classes in $\Gamma$ contains only zero objects, then $\mathcal{M}_{\theta}(\Gamma)$, and hence $\mathcal{M}_{\theta}^{*}(\Gamma)$, contains only zero objects. The following definition characterizes when non-zero compatible objects exist.
	
	\begin{deff}
		Let $\Gamma = \{(\mathcal{T}_k, \mathcal{F}_k)\}_{k \in \mathcal{P}}$ be a nested family of torsion pairs.
		
		A configuration $(\delta, \Gamma) \in \Rep(\mathcal{P}, \mathcal{A})$, with mutation
		$$
		\mu_{\delta}(\Gamma)
		=
		\{(\overline{\mathcal{T}_k}, \overline{\mathcal{F}_k})\}_{k \in \mathcal{P}},
		$$
		is called {\bfseries proper}\index{configuration space!proper configuration|textbf} if
		$$
		\mathcal{F}_k \nsubseteq \overline{\mathcal{F}_k}
		\quad \text{for every } k \in \mathcal{P},
		$$
		and {\bfseries improper}\index{configuration space!improper configuration|textbf} otherwise.
		
		Similarly, a dual configuration $(\theta, \Gamma) \in \Rep^*(\mathcal{P}, \mathcal{A})$, with dual mutation
		$$
		\mu^*_{\theta}(\Gamma)
		=
		\{(\overline{\mathcal{T}_k}, \overline{\mathcal{F}_k})\}_{k \in \mathcal{P}},
		$$
		is called {\bfseries proper}\index{configuration space!proper dual configuration|textbf} if
		$$
		\mathcal{T}_k \nsubseteq \overline{\mathcal{T}_k}
		\quad \text{for every } k \in \mathcal{P},
		$$
		and {\bfseries improper}\index{configuration space!improper dual configuration|textbf} otherwise.
	\end{deff}
	
	Thus, properness requires, at each index, an object in the original torsion-free class but outside the mutated torsion-free class for a configuration, and an object in the original torsion class but outside the mutated torsion class for a dual configuration.
	
	\begin{prop}\label{jihyo}
		Let $(\theta, \Gamma) \in \Rep^*(\mathcal{P}, \mathcal{A})$ and $(\delta, \Gamma) \in \Rep(\mathcal{P}, \mathcal{A})$. The following statements are equivalent:
		\begin{enumerate}
			\item $(\theta, \Gamma)$ is improper (resp. $(\delta, \Gamma)$ is improper).
			\item $\mathcal{M}_{\theta}(\Gamma) = \add 0_{\bullet}$ (resp. $\mathcal{N}_{\delta}(\Gamma) = \add 0_{\bullet}$).
			\item $\mathcal{M}^{*}_{\theta}(\Gamma) = \add 0_{\bullet}$ (resp. $\mathcal{N}^{*}_{\delta}(\Gamma) = \add 0_{\bullet}$).
		\end{enumerate}
	\end{prop}
	
	\begin{proof}
		We prove the assertions for the dual configuration $(\theta, \Gamma)$. Write
		$$
		\Gamma = \{(\mathcal{T}_k, \mathcal{F}_k)\}_{k \in \mathcal{P}}
		\quad \text{and} \quad
		\mu^*_{\theta}(\Gamma)
		=
		\{(\overline{\mathcal{T}_k}, \overline{\mathcal{F}_k})\}_{k \in \mathcal{P}}.
		$$
		
		To prove (1) $\Rightarrow$ (2), suppose that $(\theta, \Gamma)$ is improper. Then there exists $k \in \mathcal{P}$ such that $\mathcal{T}_k \subseteq \overline{\mathcal{T}_k}$. A non-zero object $M_{\bullet}$ of $\mathcal{M}_{\theta}(\Gamma)$ would satisfy both $M_k \in \mathcal{T}_k$ and $M_k \notin \overline{\mathcal{T}_k}$, which is impossible. Hence, $\mathcal{M}_{\theta}(\Gamma) = \add 0_{\bullet}$.
		
		The implication (2) $\Rightarrow$ (3) follows from the inclusion
		$\mathcal{M}_{\theta}^{*}(\Gamma) \subseteq \mathcal{M}_{\theta}(\Gamma)$.
		
		We prove (3) $\Rightarrow$ (1) by contraposition. Suppose that $(\theta, \Gamma)$ is proper. For every $k \in \mathcal{P}$, the order-reversing correspondence between torsion and torsion-free classes gives
		$$
		\mathcal{T}_k \nsubseteq \overline{\mathcal{T}_k}
		\quad \Longleftrightarrow \quad
		\overline{\mathcal{F}_k} \nsubseteq \mathcal{F}_k.
		$$
		Choose an object $X_k \in \overline{\mathcal{F}_k} \setminus \mathcal{F}_k$ for each $k \in \mathcal{P}$, and set $M_k := t_k(X_k)$. We claim that $M_{\bullet} = (M_k)_{k \in \mathcal{P}}$ is a non-zero object of $\mathcal{M}_{\theta}^{*}(\Gamma)$.
		
		Indeed, $X_k \notin \mathcal{F}_k$ implies that $M_k \neq 0$, and $M_k \in \mathcal{T}_k$ by definition of the torsion functor $t_k$. Moreover, $M_k$ is a subobject of $X_k$, so $M_k \in \overline{\mathcal{F}_k}$ because torsion-free classes are closed under subobjects. Since the only objects belonging to both classes of a torsion pair are zero objects, we also have $M_k \notin \overline{\mathcal{T}_k}$. Thus, $M_{\bullet} \in \mathcal{M}_{\theta}^{*}(\Gamma)$ and $M_{\bullet} \neq 0_{\bullet}$. This proves (3) $\Rightarrow$ (1).
		
		The assertions for $(\delta, \Gamma)$ follow by duality.
	\end{proof}
	
	\begin{cor}
		Let $\pNF(\mathcal{P},\mathcal{A})$ and
		$\pNF^*(\mathcal{P},\mathcal{A})$ be the subspaces of
		$\Rep(\mathcal{P},\mathcal{A})$ and
		$\Rep^*(\mathcal{P},\mathcal{A})$ consisting of proper configurations
		and proper dual configurations, respectively. The map
		$$
		\gamma: \pNF^*(\mathcal{P}, \mathcal{A})
		\longrightarrow
		\pNF(\mathcal{P}^{\mathrm{op}}, \mathcal{A}^{\mathrm{op}}),
		\qquad
		\gamma(\theta, \Gamma) = (\theta, \Gamma^{\mathrm{op}}),
		$$
		is a homeomorphism.
	\end{cor}
	
	\begin{proof}
		By Proposition \ref{jihyo}, a dual configuration $(\theta, \Gamma)$ is proper if and only if $\mathcal{M}_{\theta}(\Gamma)$ contains a non-zero object. By Proposition \ref{duality5}, this is equivalent to $\mathcal{N}_{\theta}(\Gamma^{\mathrm{op}})$ containing a non-zero object, which, again by Proposition \ref{jihyo}, is equivalent to $(\theta, \Gamma^{\mathrm{op}})$ being proper. Therefore, the homeomorphism of Lemma \ref{olx159} restricts to the asserted homeomorphism between the subspaces of proper configurations.
	\end{proof}
	
	Every non-zero compatible object determines a stratified object. More precisely, let $(\theta, \Gamma)$ be a dual configuration and let
	$M_{\bullet} = (M_k)_{k \in \mathcal{P}} \in \mathcal{M}_{\theta}^{*}(\Gamma)$
	with $M_{\bullet} \neq 0_{\bullet}$. Then $M_{\bullet}$ is a $\theta^*$-stratified object.
	
	Indeed, write
	$$
	\Gamma = \{(\mathcal{T}_k, \mathcal{F}_k)\}_{k \in \mathcal{P}}
	\quad \text{and} \quad
	\mu^*_{\theta}(\Gamma)
	=
	\{(\overline{\mathcal{T}_k}, \overline{\mathcal{F}_k})\}_{k \in \mathcal{P}}.
	$$
	By compatibility, $M_k \neq 0$ and $M_k \in \mathcal{T}_k$ for every $k \in \mathcal{P}$. If $j \in \theta^*(k)$, then $k \in \theta(j)$, so
	$$
	M_j \in \overline{\mathcal{F}_j}
	=
	\bigcap\limits_{l \in \theta(j)} \mathcal{F}_l
	\subseteq \mathcal{F}_k.
	$$
	Consequently, $\Hom_{\mathcal{A}}(M_k, M_j) = 0$, as required.
	
	\subsection{Induced Nested Families and Spaces of Configurations}
	
	We shall show that the converse also holds: every $\theta^*$-stratified object $M_{\bullet}$ is compatible with a dual configuration $(\theta, \Gamma)$ for a suitable nested family $\Gamma$. To construct such families, we introduce the following terminology.
	
	Let $M_{\bullet} = (M_k)_{k \in \mathcal{P}}$ be a proper graded object in $\GR_{\mathcal{P}}(\mathcal{A})$, and let $\Gamma$ be a nested family of torsion pairs indexed by $\mathcal{P}$. We say that {\bfseries $M_{\bullet}$ T-induces the nested family $\boldsymbol{\Gamma}$}\index{T-induces $\Gamma$|textbf}\index{T-induces $\Gamma$!F-induces $\Gamma$|textbf} if
	$$
	\Gamma = \{\,(\mathsf{T}(\{M_j \mid j \in \mathrm{U}_k\}), (\{M_j \mid j \in \mathrm{U}_k\})^{\bot})\,\}_{k \in \mathcal{P}}.
	$$
	Similarly, we say that {\bfseries $M_{\bullet}$ F-induces the nested family $\boldsymbol{\Gamma}$} if
	$$
	\Gamma = \{\,({}^{\bot}(\{M_j \mid j \in \mathrm{F}_k\}), \mathsf{F}(\{M_j \mid j \in \mathrm{F}_k\}))\,\}_{k \in \mathcal{P}}.
	$$
	
	\begin{teo}\label{galo2}
		Let $M_{\bullet} = (M_k)_{k \in \mathcal{P}}$ be a $\delta$-stratified object of $\GR_{\mathcal{P}}(\mathcal{A})$. Then the following statements hold:
		
		\begin{enumerate}
			\item $M_{\bullet}$ T-induces the nested family
			$$
			\Gamma = \{\,(\mathsf{T}(\{M_j \mid j \in \mathrm{U}_k\}), (\{M_j \mid j \in \mathrm{U}_k\})^{\bot})\,\}_{k \in \mathcal{P}}.
			$$
			
			\item $M_{\bullet}$ F-induces the nested family
			$$
			\Gamma' = \{\,({}^{\bot}(\{M_j \mid j \in \mathrm{F}_k\}), \mathsf{F}(\{M_j \mid j \in \mathrm{F}_k\}))\,\}_{k \in \mathcal{P}}.
			$$
			
			\item $\Gamma$ and $\Gamma'$ are distinct nested families of torsion pairs.
			
			\item $M_{\bullet}$ belongs to
			$\mathcal{M}_{\delta^*}^{*}(\Gamma) \bigcap \mathcal{N}_{\delta}^{*}(\Gamma')$.
		\end{enumerate}
	\end{teo}
	
	\begin{proof}
		(1) Define
		$$
		\mathcal{T}_k := \mathsf{T}(\{M_j \mid j \in \mathrm{U}_k\})
		\quad \text{and} \quad
		\mathcal{F}_k := (\{M_j \mid j \in \mathrm{U}_k\})^{\bot}.
		$$
		If $i \leq k$ in $\mathcal{P}$, then $\mathrm{U}_k \subseteq \mathrm{U}_i$, so
		$$
		\{M_j \mid j \in \mathrm{U}_k\}
		\subseteq
		\{M_j \mid j \in \mathrm{U}_i\}.
		$$
		Consequently, $\mathcal{T}_k \subseteq \mathcal{T}_i$, or equivalently, $\mathcal{F}_i \subseteq \mathcal{F}_k$. Thus, $\Gamma$ is a nested family.
		
		(2) If $i \leq k$ in $\mathcal{P}$, then $\mathrm{F}_i \subseteq \mathrm{F}_k$. Hence,
		$$
		\mathsf{F}(\{M_j \mid j \in \mathrm{F}_i\})
		\subseteq
		\mathsf{F}(\{M_j \mid j \in \mathrm{F}_k\}),
		$$
		which shows that $\Gamma'$ is a nested family.
		
		(3) For every $k \in \mathcal{P}$, the object $M_k$ belongs to the torsion class
		$$\mathsf{T}(\{M_j \mid j \in \mathrm{U}_k\}).$$
		However, it does not belong to
		${}^{\bot}(\{M_j \mid j \in \mathrm{F}_k\})$,
		since $k \in \mathrm{F}_k$ and the identity morphism of the non-zero object $M_k$ is non-zero. Thus, the torsion pairs of $\Gamma$ and $\Gamma'$ differ at every index, and in particular $\Gamma \neq \Gamma'$.
		
		(4) We first show that $M_{\bullet} \in \mathcal{M}_{\delta^*}^{*}(\Gamma)$. For every $k \in \mathcal{P}$, we have $M_k \neq 0$ and $M_k \in \mathcal{T}_k$.
		
		Fix $i \in \delta^*(k)$, so that $k \in \delta(i)$. If $j \in \mathrm{U}_i$, then $i \leq j$ in $\mathcal{P}$, and the continuity of $\delta$ gives $\delta(i) \subseteq \delta(j)$. Hence, $k \in \delta(j)$, and the $\delta$-stratification condition implies
		$$
		\Hom_{\mathcal{A}}(M_j, M_k) = 0.
		$$
		Therefore, $M_k \in \mathcal{F}_i$ for every $i \in \delta^*(k)$, and consequently
		$$
		M_k \in \overline{\mathcal{F}_k}
		:=
		\bigcap\limits_{i \in \delta^*(k)} \mathcal{F}_i.
		$$
		Here, $\overline{\mathcal{F}_k}$ is the torsion-free class at index $k$ in $\mu^*_{\delta^*}(\Gamma)$. Since $M_k$ is non-zero, it cannot also belong to the corresponding torsion class $\overline{\mathcal{T}_k}$. Thus, all the conditions for $M_{\bullet} \in \mathcal{M}_{\delta^*}^{*}(\Gamma)$ are satisfied.
		
		The inclusion $M_{\bullet} \in \mathcal{N}_{\delta}^{*}(\Gamma')$ follows by duality.
	\end{proof}
	
	Given a proper graded object $M_{\bullet}$, let $\mathbf{M}(M_{\bullet})$ and $\mathbf{M}^*(M_{\bullet})$ be the sets of dual configurations with which $M_{\bullet}$ is semicompatible and compatible, respectively. Likewise, let $\mathbf{N}(M_{\bullet})$ and $\mathbf{N}^*(M_{\bullet})$ be the corresponding sets of configurations. Thus,
	\begin{eqnarray*}
		(\theta, \Gamma) \in \mathbf{M}(M_{\bullet}) &\Leftrightarrow& M_{\bullet} \in \mathcal{M}_{\theta}(\Gamma),\\
		(\delta, \Gamma) \in \mathbf{N}(M_{\bullet}) &\Leftrightarrow& M_{\bullet} \in \mathcal{N}_{\delta}(\Gamma),\\
		(\theta, \Gamma) \in \mathbf{M}^*(M_{\bullet}) &\Leftrightarrow& M_{\bullet} \in \mathcal{M}^*_{\theta}(\Gamma),\\
		(\delta, \Gamma) \in \mathbf{N}^*(M_{\bullet}) &\Leftrightarrow& M_{\bullet} \in \mathcal{N}^*_{\delta}(\Gamma).
	\end{eqnarray*}
	
	We equip $\mathbf{M}(M_{\bullet})$ and $\mathbf{M}^*(M_{\bullet})$ with the subspace topologies inherited from $\Rep^*(\mathcal{P}, \mathcal{A})$, and $\mathbf{N}(M_{\bullet})$ and $\mathbf{N}^*(M_{\bullet})$ with the subspace topologies inherited from $\Rep(\mathcal{P}, \mathcal{A})$.
	
	By Proposition \ref{duality5}, the homeomorphisms of Lemma \ref{olx159} and Corollary \ref{olx1592} restrict to homeomorphisms
	$$
	\mathbf{M}(M_{\bullet}) \cong \mathbf{N}(M_{\bullet}^{\mathrm{op}}),
	\hspace*{0.2cm}
	\mathbf{N}(M_{\bullet}) \cong \mathbf{M}(M_{\bullet}^{\mathrm{op}}),
	$$
	$$
	\mathbf{M}^*(M_{\bullet}) \cong \mathbf{N}^*(M_{\bullet}^{\mathrm{op}}),
	\hspace*{0.2cm}
	\mathbf{N}^*(M_{\bullet}) \cong \mathbf{M}^*(M_{\bullet}^{\mathrm{op}}).
	$$
	These maps send $(\theta, \Gamma)$ to $(\theta, \Gamma^{\mathrm{op}})$ and $(\delta, \Gamma)$ to $(\delta, \Gamma^{\mathrm{op}})$, respectively.
	
	The next theorem gives an extremal characterization of the nested families in Theorem \ref{galo2}. For a fixed dual stratification map, the T-induced family is the finest family with which the given object is semicompatible, provided such a family exists. Dually, the F-induced family is the coarsest family with the corresponding property for a fixed stratification map.
	
	\begin{teo}
		Let $M_{\bullet} = (M_k)_{k \in \mathcal{P}}$ be a proper graded object, and let $\Gamma' = \{(\mathcal{T}'_k, \mathcal{F}'_k)\}_{k \in \mathcal{P}}$ be a nested family of torsion pairs.
		
		\begin{enumerate}
			\item Let $\theta\in\Sop^*(\mathcal{P})$. Suppose that $M_{\bullet}$ T-induces $\Gamma$ and that $(\theta, \Gamma') \in \mathbf{M}(M_{\bullet})$. Then $(\theta, \Gamma) \in \mathbf{M}(M_{\bullet})$ and
			$$
			\Gamma' \leq \Gamma
			\quad \text{in } \NF(\mathcal{P},\mathcal{A}).
			$$
			Thus, $\Gamma$ is the {\bfseries finest} nested family $\Lambda$ such that $(\theta, \Lambda) \in \mathbf{M}(M_{\bullet})$.
			
			\item Let $\delta\in\Sop(\mathcal{P})$. Suppose that $M_{\bullet}$ F-induces $\Gamma$ and that $(\delta, \Gamma') \in \mathbf{N}(M_{\bullet})$. Then $(\delta, \Gamma) \in \mathbf{N}(M_{\bullet})$ and
			$$
			\Gamma \leq \Gamma'
			\quad \text{in } \NF(\mathcal{P},\mathcal{A}).
			$$
			Thus, $\Gamma$ is the {\bfseries coarsest} nested family $\Lambda$ such that $(\delta, \Lambda) \in \mathbf{N}(M_{\bullet})$.
		\end{enumerate}
	\end{teo}
	
	\begin{proof}
		(1) Write $\Gamma = \{(\mathcal{T}_k, \mathcal{F}_k)\}_{k \in \mathcal{P}}$. Suppose that $M_{\bullet} \in \mathcal{M}_{\theta}(\Gamma')$. If $j \in \mathrm{U}_k$, then $k \leq j$ in $\mathcal{P}$, so
		$$
		M_j \in \mathcal{T}'_j \subseteq \mathcal{T}'_k.
		$$
		Since $\mathcal{T}_k = \mathsf{T}(\{M_j \mid j \in \mathrm{U}_k\})$ is the smallest torsion class containing these objects, we obtain
		$$
		\mathcal{T}_k \subseteq \mathcal{T}'_k
		\quad \text{for every } k \in \mathcal{P}.
		$$
		Equivalently, $\mathcal{F}'_k \subseteq \mathcal{F}_k$ for every $k$, which means that $\Gamma' \leq \Gamma$ in $\NF(\mathcal{P},\mathcal{A})$.
		
		It remains to show that $(\theta, \Gamma) \in \mathbf{M}(M_{\bullet})$. Write
		$$
		\mu^*_{\theta}(\Gamma)
		=
		\{(\overline{\mathcal{T}_k}, \overline{\mathcal{F}_k})\}_{k \in \mathcal{P}},
		\qquad
		\mu^*_{\theta}(\Gamma')
		=
		\{(\overline{\mathcal{T}'_k}, \overline{\mathcal{F}'_k})\}_{k \in \mathcal{P}}.
		$$
		The inclusions $\mathcal{T}_j \subseteq \mathcal{T}'_j$ imply
		$$
		\overline{\mathcal{T}_k}
		=
		\mathsf{T}\left(\bigcup\limits_{j \in \theta(k)} \mathcal{T}_j\right)
		\subseteq
		\mathsf{T}\left(\bigcup\limits_{j \in \theta(k)} \mathcal{T}'_j\right)
		=
		\overline{\mathcal{T}'_k}.
		$$
		By assumption, $M_k \notin \overline{\mathcal{T}'_k}$, so $M_k \notin \overline{\mathcal{T}_k}$. Moreover, $M_k \neq 0$ and $M_k \in \mathcal{T}_k$ by construction. Hence, $M_{\bullet} \in \mathcal{M}_{\theta}(\Gamma)$.
		
		(2) This follows by duality.
	\end{proof}
	
	For a fixed stratification map, the following theorem describes all nested families with which a given stratified object is compatible.
	
	\begin{teo}\label{compatible-families-intervals}
		Let $M_{\bullet} = (M_k)_{k \in \mathcal{P}}$ be a $\delta$-stratified object, and let $\Gamma$ and $\Gamma'$ be the nested families T-induced and F-induced by $M_{\bullet}$, respectively. Consider the nested families
		$$
		\Gamma_{\delta}^{-}
		=
		\{\,(
		{}^{\bot}(\{M_j \mid j \in \delta(k)\}),
		\mathsf{F}(\{M_j \mid j \in \delta(k)\})
		)\,\}_{k \in \mathcal{P}}
		$$
		and
		$$
		\Gamma_{\delta}^{+}
		=
		\{\,(
		\mathsf{T}(\{M_j \mid j \in \delta^*(k)\}),
		(\{M_j \mid j \in \delta^*(k)\})^{\bot}
		)\,\}_{k \in \mathcal{P}}.
		$$
		Then the following statements hold:
		\begin{enumerate}
			\item $\Gamma_{\delta}^{-} \leq \Gamma$ and
			$$
			\{\Gamma'' \in \NF(\mathcal{P},\mathcal{A})
			\mid
			(\delta^*,\Gamma'') \in \mathbf{M}^*(M_{\bullet})\}
			=
			[\Gamma_{\delta}^{-},\Gamma].
			$$
			
			\item $\Gamma' \leq \Gamma_{\delta}^{+}$ and
			$$
			\{\Gamma'' \in \NF(\mathcal{P},\mathcal{A})
			\mid
			(\delta,\Gamma'') \in \mathbf{N}^*(M_{\bullet})\}
			=
			[\Gamma',\Gamma_{\delta}^{+}].
			$$
		\end{enumerate}
		Here, both intervals are taken with respect to the order on $\NF(\mathcal{P},\mathcal{A})$. Moreover, the corresponding spaces of configurations, equipped with their subspace topologies, satisfy
		$$
		\begin{aligned}
			\{(\delta^*,\Lambda)\in\mathbf{M}^*(M_{\bullet})\}
			&\cong [\Gamma_{\delta}^{-},\Gamma]^{\mathrm{op}},\\
			\{(\delta,\Lambda)\in\mathbf{N}^*(M_{\bullet})\}
			&\cong [\Gamma',\Gamma_{\delta}^{+}].
		\end{aligned}
		$$
		In particular, both spaces are non-empty complete lattices.
	\end{teo}
	
	\begin{proof}
		The continuity of $\delta$ and $\delta^*$ ensures that $\Gamma_{\delta}^{-}$ and $\Gamma_{\delta}^{+}$ are nested families.
		
		We prove (1); the proof of (2) is dual. Let
		$$
		\Gamma'' = \{(\mathcal{T}''_k,\mathcal{F}''_k)\}_{k \in \mathcal{P}}
		\in \NF(\mathcal{P},\mathcal{A}).
		$$
		Since every component of $M_{\bullet}$ is non-zero, we have
		$$
		(\delta^*,\Gamma'') \in \mathbf{M}^*(M_{\bullet})
		$$
		if and only if, for every $k \in \mathcal{P}$,
		$$
		M_k \in \mathcal{T}''_k
		\quad \text{and} \quad
		M_k \in \bigcap\limits_{j \in \delta^*(k)} \mathcal{F}''_j.
		$$
		By the nesting condition and the definition of the T-induced family, the first condition is equivalent to $\Gamma'' \leq \Gamma$. On the other hand, we have
		$$
		\begin{aligned}
			& M_k \in \mathcal{F}''_j
			\text{ for all } k,j\in\mathcal{P}
			\text{ such that } j\in\delta^*(k)\\
			\Longleftrightarrow\;&
			M_j \in \mathcal{F}''_k
			\text{ for all } k,j\in\mathcal{P}
			\text{ such that } j\in\delta(k)\\
			\Longleftrightarrow\;&
			\mathsf{F}(\{M_j\mid j\in\delta(k)\})
			\subseteq\mathcal{F}''_k
			\text{ for every } k\in\mathcal{P}.
		\end{aligned}
		$$ Thus,
		$$
		(\delta^*,\Gamma'') \in \mathbf{M}^*(M_{\bullet})
		\quad \Leftrightarrow \quad
		\Gamma_{\delta}^{-} \leq \Gamma'' \leq \Gamma.
		$$
		By Theorem \ref{galo2}, we have $(\delta^*,\Gamma) \in \mathbf{M}^*(M_{\bullet})$, so $\Gamma_{\delta}^{-} \leq \Gamma$.
		
		The last assertion follows from the fact that every non-empty interval in a complete lattice is itself a complete lattice under the induced order, whereas the asserted homeomorphisms arise from the product orders on $\Rep^*(\mathcal{P},\mathcal{A})$ and $\Rep(\mathcal{P},\mathcal{A})$.
	\end{proof}
	
	Let $M_{\bullet}$ be a proper graded object and consider the subspace
	$$
	\delta(M_{\bullet}) =
	\{\delta \in \Sop(\mathcal{P})
	\mid M_{\bullet} \text{ is } \delta\text{-stratified}\}.
	$$
	Since $M_{\bullet}$ is $\delta_{\varnothing}$-stratified, the space $\delta(M_{\bullet})$ is non-empty. Moreover, $\delta(M_{\bullet})$ is closed in $\Sop(\mathcal{P})$, since, whenever $\delta \in \delta(M_{\bullet})$ and $\delta' \leq \delta$, we have $\delta' \in \delta(M_{\bullet})$.
	
	Set
	$$
	\delta_{\max} := \bigvee\limits_{\delta \in \delta(M_{\bullet})} \delta.
	$$
	Since
	$$
	\delta_{\max}(k)
	=
	\bigcup\limits_{\delta \in \delta(M_{\bullet})} \delta(k)
	$$
	for every $k \in \mathcal{P}$, the object $M_{\bullet}$ is $\delta_{\max}$-stratified. Consequently, $\delta_{\max}$ is the greatest element of $\delta(M_{\bullet})$ and
	$$
	\delta(M_{\bullet}) = [\delta_{\varnothing},\delta_{\max}].
	$$
	In particular, $\delta(M_{\bullet})$ is a complete lattice.
	
	Together with Theorem \ref{galo2} and the fact that compatibility implies stratification, this shows that the projections of $\mathbf{M}^*(M_{\bullet})$ and $\mathbf{N}^*(M_{\bullet})$ onto their first coordinates are precisely
	$$
	[\delta_{\varnothing}^*,\delta_{\max}^*]
	\subseteq \Sop^*(\mathcal{P})^{\mathrm{op}}
	\quad \text{and} \quad
	[\delta_{\varnothing},\delta_{\max}]
	\subseteq \Sop(\mathcal{P}),
	$$
	respectively.
	
	We conclude this section by showing that, for a fixed proper graded object, compatible configurations form a non-empty closed subspace of the space of semicompatible configurations.
	
	\begin{prop}\label{tkajasf}
		Let $M_{\bullet} = (M_k)_{k \in \mathcal{P}}$ be a proper graded object.
		\begin{enumerate}
			\item $\mathbf{M}^*(M_{\bullet})$ is a non-empty closed subset of $\mathbf{M}(M_{\bullet})$.
			\item $\mathbf{N}^*(M_{\bullet})$ is a non-empty closed subset of $\mathbf{N}(M_{\bullet})$.
		\end{enumerate}
	\end{prop}
	
	\begin{proof}
		(1) Since closed subsets of an Alexandrov space are precisely its lower sets, it suffices to show that $\mathbf{M}^*(M_{\bullet})$ is a lower set in $\mathbf{M}(M_{\bullet})$ with its induced order.
		
		Let $(\theta, \Gamma) \in \mathbf{M}(M_{\bullet})$ and $(\theta', \Gamma') \in \mathbf{M}^*(M_{\bullet})$ satisfy
		$$
		(\theta, \Gamma) \leq (\theta', \Gamma')
		\quad \text{in } \Rep^*(\mathcal{P}, \mathcal{A}).
		$$
		Recall that
		$$
		\Rep^*(\mathcal{P}, \mathcal{A})
		=
		\Sop^*(\mathcal{P})^{\mathrm{op}}
		\times
		\NF(\mathcal{P},\mathcal{A})^{\mathrm{op}}.
		$$
		Thus, the displayed inequality means that $\theta' \leq \theta$ in $\Sop^*(\mathcal{P})$ and $\Gamma' \leq \Gamma$ in $\NF(\mathcal{P},\mathcal{A})$. Writing
		$$
		\Gamma = \{(\mathcal{T}_k, \mathcal{F}_k)\}_{k \in \mathcal{P}}
		\quad \text{and} \quad
		\Gamma' = \{(\mathcal{T}'_k, \mathcal{F}'_k)\}_{k \in \mathcal{P}},
		$$
		these conditions are equivalent to
		$$
		\theta(k) \subseteq \theta'(k)
		\quad \text{and} \quad
		\mathcal{F}'_k \subseteq \mathcal{F}_k
		\quad \text{for every } k \in \mathcal{P}.
		$$
		
		Set
		$$
		\mu^*_{\theta}(\Gamma)
		=
		\{(\overline{\mathcal{T}_k}, \overline{\mathcal{F}_k})\}_{k \in \mathcal{P}},
		\qquad
		\mu^*_{\theta'}(\Gamma')
		=
		\{(\overline{\mathcal{T}'_k}, \overline{\mathcal{F}'_k})\}_{k \in \mathcal{P}}.
		$$
		For every $k \in \mathcal{P}$, the preceding inclusions give
		$$
		\overline{\mathcal{F}'_k}
		=
		\bigcap\limits_{j \in \theta'(k)} \mathcal{F}'_j
		\subseteq
		\bigcap\limits_{j \in \theta'(k)} \mathcal{F}_j
		\subseteq
		\bigcap\limits_{j \in \theta(k)} \mathcal{F}_j
		=
		\overline{\mathcal{F}_k}.
		$$
		Since $(\theta', \Gamma') \in \mathbf{M}^*(M_{\bullet})$, we have $M_k \in \overline{\mathcal{F}'_k}$, and hence $M_k \in \overline{\mathcal{F}_k}$. Together with $(\theta, \Gamma) \in \mathbf{M}(M_{\bullet})$, this proves that $(\theta, \Gamma) \in \mathbf{M}^*(M_{\bullet})$. Therefore, $\mathbf{M}^*(M_{\bullet})$ is closed in $\mathbf{M}(M_{\bullet})$.
		
		Finally, every proper graded object is $\delta_{\varnothing}$-stratified. Applying Theorem \ref{galo2} to $M_{\bullet}$ therefore gives a dual configuration $(\delta_{\varnothing}^{*}, \Gamma)$ with which $M_{\bullet}$ is compatible. Hence, $\mathbf{M}^*(M_{\bullet})$ is non-empty.
		
		(2) This follows from (1) under the homeomorphism
		$\mathbf{N}(M_{\bullet}) \cong \mathbf{M}(M_{\bullet}^{\mathrm{op}})$,
		which identifies $\mathbf{N}^*(M_{\bullet})$ with $\mathbf{M}^*(M_{\bullet}^{\mathrm{op}})$.
	\end{proof}
	
	\section{Stratum and Substratum Functors}
	\label{1593572468}
	
	In this section, we construct the stratum and substratum functors as endofunctors of $\GR_{\mathcal{P}}(\mathcal{A})$. Their restrictions to the corresponding subcategories of semicompatible objects take values in the subcategories of compatible objects. These constructions apply torsion-free quotients and torsion subobjects componentwise, using the torsion pairs determined by mutation. In terms of the associated sheaves, these torsion pairs are obtained by evaluating $\mathcal{G}_{\Gamma}$ on the open subsets selected by a dual stratification map, or $\mathcal{G}_{\Gamma}^{\mathrm{op}}$ on the closed subsets selected by a stratification map.
	
	\subsection{Stratum and Substratum Constructions}
	
	Fix a dual configuration $(\theta, \Gamma)$, where $\Gamma = \{(\mathcal{T}_j, \mathcal{F}_j)\}_{j \in \mathcal{P}}$, and write
	$$
	\mu^*_{\theta}(\Gamma)
	=
	\{(\overline{\mathcal{T}_j}, \overline{\mathcal{F}_j})\}_{j \in \mathcal{P}}.
	$$
	For each $k \in \mathcal{P}$, the torsion-free class at index $k$ is
	$$
	\overline{\mathcal{F}_k}
	=
	\mathcal{G}_{\Gamma}(\theta(k))
	=
	\bigcap\limits_{l \in \theta(k)} \mathcal{F}_l.
	$$
	Let $\mathfrak{F}_k: \GR_{\mathcal{P}}(\mathcal{A}) \longrightarrow \mathcal{A}$ send a graded object $M_{\bullet} = (M_j)_{j \in \mathcal{P}}$ to the torsion-free quotient of $M_k$ with respect to $(\overline{\mathcal{T}_k}, \overline{\mathcal{F}_k})$. For a morphism $f_{\bullet} = (f_j)_{j \in \mathcal{P}}: M_{\bullet} \longrightarrow M'_{\bullet}$, the morphism $\mathfrak{F}_k(f_{\bullet})$ is induced by $f_k$ on these torsion-free quotients.
	
	Similarly, fix a configuration $(\delta, \Gamma)$ and write
	$$
	\mu_{\delta}(\Gamma)
	=
	\{(\overline{\mathcal{T}_j}, \overline{\mathcal{F}_j})\}_{j \in \mathcal{P}}.
	$$
	For each $k \in \mathcal{P}$, the torsion class at index $k$ is
	$$
	\overline{\mathcal{T}_k}
	=
	\mathcal{G}_{\Gamma}^{\mathrm{op}}(\delta(k))
	=
	\bigcap\limits_{l \in \delta(k)} \mathcal{T}_l,
	$$
	where $\delta(k)$ is viewed as an open subset of $\mathcal{P}^{\mathrm{op}}$. Let $\mathfrak{T}_k: \GR_{\mathcal{P}}(\mathcal{A}) \longrightarrow \mathcal{A}$ send $M_{\bullet} = (M_j)_{j \in \mathcal{P}}$ to the torsion subobject of $M_k$ with respect to $(\overline{\mathcal{T}_k}, \overline{\mathcal{F}_k})$. For a morphism $f_{\bullet} = (f_j)_{j \in \mathcal{P}}: M_{\bullet} \longrightarrow M'_{\bullet}$, the morphism $\mathfrak{T}_k(f_{\bullet})$ is induced by $f_k$ on these torsion subobjects.
	
	\begin{deff}
		Let $(\delta, \Gamma)$ be a configuration and $(\theta, \Gamma)$ be a dual configuration.
		
		The {\bfseries stratum functor}\index{stratum functor|textbf}
		$$
		\mathfrak{F}: \GR_{\mathcal{P}}(\mathcal{A})
		\longrightarrow
		\GR_{\mathcal{P}}(\mathcal{A})
		$$
		is defined componentwise by
		$$
		\mathfrak{F}(M_{\bullet})
		=
		(\mathfrak{F}_k(M_{\bullet}))_{k \in \mathcal{P}},
		\qquad
		\mathfrak{F}(f_{\bullet})
		=
		(\mathfrak{F}_k(f_{\bullet}))_{k \in \mathcal{P}}.
		$$
		
		Similarly, the {\bfseries substratum functor}\index{substratum functor|textbf}
		$$
		\mathfrak{T}: \GR_{\mathcal{P}}(\mathcal{A})
		\longrightarrow
		\GR_{\mathcal{P}}(\mathcal{A})
		$$
		is defined componentwise by
		$$
		\mathfrak{T}(M_{\bullet})
		=
		(\mathfrak{T}_k(M_{\bullet}))_{k \in \mathcal{P}},
		\qquad
		\mathfrak{T}(f_{\bullet})
		=
		(\mathfrak{T}_k(f_{\bullet}))_{k \in \mathcal{P}}.
		$$
	\end{deff}
	
	\begin{obs}
		The stratum and substratum functors depend on the chosen dual configuration and configuration, respectively. We suppress this dependence in the notation. When several configurations are under consideration, we shall specify the {\bfseries stratum functor with respect to $\boldsymbol{(\theta, \Gamma)}$}\index{stratum functor!stratum functor with respect to $(\theta, \Gamma)$|textbf} or the {\bfseries substratum functor with respect to $\boldsymbol{(\delta, \Gamma)}$}\index{substratum functor!substratum functor with respect to $(\delta, \Gamma)$|textbf}. We also use the same symbols for their restrictions, specifying the domain and codomain when necessary.
	\end{obs}
	
	Functoriality follows from the componentwise construction. The following lemma shows that these functors restrict to
	$$
	\mathfrak{F}: \mathcal{M}_{\theta}(\Gamma)
	\longrightarrow
	\mathcal{M}_{\theta}^{*}(\Gamma)
	\quad\text{and}\quad
	\mathfrak{T}: \mathcal{N}_{\delta}(\Gamma)
	\longrightarrow
	\mathcal{N}_{\delta}^{*}(\Gamma),
	$$
	and characterizes the semicompatible objects preserved up to isomorphism.
	
	\begin{lema}\label{lesma126}
		Let $(\delta, \Gamma)$ be a configuration, $(\theta, \Gamma)$ be a dual configuration, and $M_{\bullet} = (M_k)_{k \in \mathcal{P}} \in \GR_{\mathcal{P}}(\mathcal{A})$. The following statements hold:
		\begin{enumerate}
			\item If $M_{\bullet} \in \mathcal{M}_{\theta}(\Gamma)$, then $\mathfrak{F}(M_{\bullet}) \in \mathcal{M}_{\theta}^{*}(\Gamma)$. Under this assumption, $\mathfrak{F}(M_{\bullet}) \cong M_{\bullet}$ if and only if $M_{\bullet} \in \mathcal{M}_{\theta}^{*}(\Gamma)$.
			
			\item If $M_{\bullet} \in \mathcal{N}_{\delta}(\Gamma)$, then $\mathfrak{T}(M_{\bullet}) \in \mathcal{N}_{\delta}^{*}(\Gamma)$. Under this assumption, $\mathfrak{T}(M_{\bullet}) \cong M_{\bullet}$ if and only if $M_{\bullet} \in \mathcal{N}_{\delta}^{*}(\Gamma)$.
		\end{enumerate}
	\end{lema}
	
	\begin{proof}
		We prove (1); statement (2) follows by duality. Let $M_{\bullet} \in \mathcal{M}_{\theta}(\Gamma)$. The assertions hold immediately for $M_{\bullet} = 0_{\bullet}$, so assume that $M_{\bullet} \neq 0_{\bullet}$. Write
		$$
		\Gamma = \{(\mathcal{T}_k, \mathcal{F}_k)\}_{k \in \mathcal{P}}
		\quad \text{and} \quad
		\mu^*_{\theta}(\Gamma)
		=
		\{(\overline{\mathcal{T}_k}, \overline{\mathcal{F}_k})\}_{k \in \mathcal{P}}.
		$$
		
		For each $k \in \mathcal{P}$, let $t^+_k(M_k)$ denote the torsion subobject of $M_k$ with respect to $(\overline{\mathcal{T}_k}, \overline{\mathcal{F}_k})$. There is a canonical short exact sequence
		$$
		0 \longrightarrow t^+_k(M_k)
		\longrightarrow M_k
		\longrightarrow \mathfrak{F}_k(M_{\bullet})
		\longrightarrow 0.
		$$
		Since $M_k \notin \overline{\mathcal{T}_k}$, the quotient $\mathfrak{F}_k(M_{\bullet})$ is non-zero. Moreover, $M_k \in \mathcal{T}_k$, so closure of $\mathcal{T}_k$ under quotients gives
		$\mathfrak{F}_k(M_{\bullet}) \in \mathcal{T}_k$.
		By construction,
		$$
		\mathfrak{F}_k(M_{\bullet})
		\in
		\overline{\mathcal{F}_k}
		=
		\mathcal{G}_{\Gamma}(\theta(k)).
		$$
		Being non-zero, this object cannot also belong to $\overline{\mathcal{T}_k}$. Thus, $\mathfrak{F}(M_{\bullet}) \in \mathcal{M}_{\theta}^{*}(\Gamma)$.
		
		If $\mathfrak{F}(M_{\bullet}) \cong M_{\bullet}$, then $M_{\bullet} \in \mathcal{M}_{\theta}^{*}(\Gamma)$ because this subcategory is closed under isomorphisms. Conversely, if $M_{\bullet} \in \mathcal{M}_{\theta}^{*}(\Gamma)$, then $M_k \in \overline{\mathcal{F}_k}$ for every $k \in \mathcal{P}$. Hence, each canonical morphism
		$M_k \longrightarrow \mathfrak{F}_k(M_{\bullet})$
		is an isomorphism, and these morphisms give an isomorphism
		$M_{\bullet} \longrightarrow \mathfrak{F}(M_{\bullet})$.
	\end{proof}
	
	\begin{obs}
		If the dual stratification map is constantly empty, that is, $\theta = \delta_{\varnothing}^{*}$, then
		$$
		\overline{\mathcal{F}_k}
		=
		\mathcal{G}_{\Gamma}(\varnothing)
		=
		\mathcal{A}
		\quad \text{for every } k \in \mathcal{P}.
		$$
		Thus, the canonical morphisms
		$M_{\bullet} \longrightarrow \mathfrak{F}(M_{\bullet})$
		define a natural isomorphism from the identity functor to $\mathfrak{F}$ on $\GR_{\mathcal{P}}(\mathcal{A})$. In particular, $\mathcal{M}_{\theta}(\Gamma) = \mathcal{M}_{\theta}^{*}(\Gamma)$.
		
		Dually, if $\delta = \delta_{\varnothing}$, then
		$$
		\overline{\mathcal{T}_k}
		=
		\mathcal{G}_{\Gamma}^{\mathrm{op}}(\varnothing)
		=
		\mathcal{A}
		\quad \text{for every } k \in \mathcal{P}.
		$$
		Hence, the canonical morphisms
		$\mathfrak{T}(M_{\bullet}) \longrightarrow M_{\bullet}$
		define a natural isomorphism from $\mathfrak{T}$ to the identity functor on $\GR_{\mathcal{P}}(\mathcal{A})$. In particular, $\mathcal{N}_{\delta}(\Gamma) = \mathcal{N}_{\delta}^{*}(\Gamma)$.
	\end{obs}
	
	\begin{cor}\label{cor1}
		Let $(\delta, \Gamma)$ be a configuration, $(\theta, \Gamma)$ be a dual configuration, and $M_{\bullet} = (M_k)_{k \in \mathcal{P}} \in \GR_{\mathcal{P}}(\mathcal{A})$ with $M_{\bullet} \neq 0_{\bullet}$.
		\begin{enumerate}
			\item If $M_{\bullet} \in \mathcal{M}_{\theta}(\Gamma)$, then, for every $k \in \mathcal{P}$:
			\begin{enumerate}
				\item[a.] $\mathfrak{F}_k(M_{\bullet}) \neq 0$.
				\item[b.] $\mathfrak{F}_k(M_{\bullet}) \in \mathcal{T}_j$ if $j \in \mathrm{F}_k$.
				\item[c.] $\mathfrak{F}_k(M_{\bullet}) \in \mathcal{F}_j$ if $j \in \theta(k)$.
			\end{enumerate}
			
			\item If $M_{\bullet} \in \mathcal{N}_{\delta}(\Gamma)$, then, for every $k \in \mathcal{P}$:
			\begin{enumerate}
				\item[a'.] $\mathfrak{T}_k(M_{\bullet}) \neq 0$.
				\item[b'.] $\mathfrak{T}_k(M_{\bullet}) \in \mathcal{F}_j$ if $j \in \mathrm{U}_k$.
				\item[c'.] $\mathfrak{T}_k(M_{\bullet}) \in \mathcal{T}_j$ if $j \in \delta(k)$.
			\end{enumerate}
		\end{enumerate}
	\end{cor}
	
	\begin{proof}
		(1) By Lemma \ref{lesma126}, the object $\mathfrak{F}_k(M_{\bullet})$ is non-zero and belongs to both $\mathcal{T}_k$ and
		$$
		\overline{\mathcal{F}_k}
		=
		\mathcal{G}_{\Gamma}(\theta(k))
		=
		\bigcap\limits_{l \in \theta(k)} \mathcal{F}_l.
		$$
		This proves (a) and (c). If $j \in \mathrm{F}_k$, then $j \leq k$ in $\mathcal{P}$, so $\mathcal{T}_k \subseteq \mathcal{T}_j$, proving (b).
		
		(2) Similarly, $\mathfrak{T}_k(M_{\bullet})$ is non-zero and belongs to both $\mathcal{F}_k$ and
		$$
		\overline{\mathcal{T}_k}
		=
		\mathcal{G}_{\Gamma}^{\mathrm{op}}(\delta(k))
		=
		\bigcap\limits_{l \in \delta(k)} \mathcal{T}_l.
		$$
		This proves (a') and (c'). If $j \in \mathrm{U}_k$, then $k \leq j$ in $\mathcal{P}$, so $\mathcal{F}_k \subseteq \mathcal{F}_j$, proving (b').
	\end{proof}
	
	Since $\mathcal{A}$ is abelian, $\GR_{\mathcal{P}}(\mathcal{A})$ is also abelian, with kernels and cokernels computed componentwise. Thus, a sequence in $\GR_{\mathcal{P}}(\mathcal{A})$ is exact if and only if its component at each $k \in \mathcal{P}$ is exact in $\mathcal{A}$.
	
	The stratum and substratum functors have complementary constructions arising from the same torsion decompositions: the reject records the torsion subobject removed by the stratum functor, while the coreject records the torsion-free quotient by the substratum.
	
	\begin{deff}
		Let $(\theta, \Gamma)$ be a dual configuration and write
		$$
		\mu_{\theta}^{*}(\Gamma)
		=
		\{(\overline{\mathcal{T}_k}, \overline{\mathcal{F}_k})\}_{k \in \mathcal{P}},
		\qquad
		\overline{\mathcal{F}_k}
		=
		\mathcal{G}_{\Gamma}(\theta(k)).
		$$
		For $M_{\bullet} = (M_k)_{k \in \mathcal{P}} \in \GR_{\mathcal{P}}(\mathcal{A})$, let $\mathfrak{R}_k(M_{\bullet})$ be the torsion subobject of $M_k$ with respect to $(\overline{\mathcal{T}_k}, \overline{\mathcal{F}_k})$. We define the {\bfseries reject functor}\index{reject functor|textbf}
		$$
		\mathfrak{R}: \GR_{\mathcal{P}}(\mathcal{A})
		\longrightarrow
		\GR_{\mathcal{P}}(\mathcal{A})
		$$
		by
		$$
		\mathfrak{R}(M_{\bullet})
		:=
		(\mathfrak{R}_k(M_{\bullet}))_{k \in \mathcal{P}}.
		$$
		Its action on morphisms is induced componentwise by the corresponding torsion functors. We call $\mathfrak{R}(M_{\bullet})$ the {\bfseries reject of $\boldsymbol{M_{\bullet}}$ with respect to $\boldsymbol{(\theta, \Gamma)}$}\index{reject functor!reject functor with respect to $(\theta, \Gamma)$|textbf}.
		
		Dually, let $(\delta, \Gamma)$ be a configuration and write
		$$
		\mu_{\delta}(\Gamma)
		=
		\{(\overline{\mathcal{T}_k}, \overline{\mathcal{F}_k})\}_{k \in \mathcal{P}},
		\qquad
		\overline{\mathcal{T}_k}
		=
		\mathcal{G}_{\Gamma}^{\mathrm{op}}(\delta(k)).
		$$
		For $N_{\bullet} = (N_k)_{k \in \mathcal{P}} \in \GR_{\mathcal{P}}(\mathcal{A})$, let $\mathfrak{C}_k(N_{\bullet})$ be the torsion-free quotient of $N_k$ with respect to $(\overline{\mathcal{T}_k}, \overline{\mathcal{F}_k})$. We define the {\bfseries coreject functor}\index{reject functor|textbf}
		$$
		\mathfrak{C}: \GR_{\mathcal{P}}(\mathcal{A})
		\longrightarrow
		\GR_{\mathcal{P}}(\mathcal{A})
		$$
		by
		$$
		\mathfrak{C}(N_{\bullet})
		:=
		(\mathfrak{C}_k(N_{\bullet}))_{k \in \mathcal{P}}.
		$$
		Its action on morphisms is induced componentwise by the corresponding torsion-free functors. We call $\mathfrak{C}(N_{\bullet})$ the {\bfseries coreject of $\boldsymbol{N_{\bullet}}$ with respect to $\boldsymbol{(\delta, \Gamma)}$}\index{coreject functor!coreject functor with respect to $(\delta, \Gamma)$|textbf}.
	\end{deff}
	
	For $M_{\bullet},N_{\bullet} \in \GR_{\mathcal{P}}(\mathcal{A})$, the canonical torsion sequences give
	$$
	0 \longrightarrow \mathfrak{R}_k(M_{\bullet})
	\longrightarrow M_k
	\longrightarrow \mathfrak{F}_k(M_{\bullet})
	\longrightarrow 0
	$$
	and
	$$
	0 \longrightarrow \mathfrak{T}_k(N_{\bullet})
	\longrightarrow N_k
	\longrightarrow \mathfrak{C}_k(N_{\bullet})
	\longrightarrow 0
	$$
	for every $k \in \mathcal{P}$. These assemble into short exact sequences in $\GR_{\mathcal{P}}(\mathcal{A})$,
	$$
	0 \longrightarrow \mathfrak{R}(M_{\bullet})
	\longrightarrow M_{\bullet}
	\longrightarrow \mathfrak{F}(M_{\bullet})
	\longrightarrow 0
	$$
	and
	$$
	0 \longrightarrow \mathfrak{T}(N_{\bullet})
	\longrightarrow N_{\bullet}
	\longrightarrow \mathfrak{C}(N_{\bullet})
	\longrightarrow 0,
	$$
	natural in $M_{\bullet}$ and $N_{\bullet}$, respectively. Here, $\mathfrak{F}$ and $\mathfrak{R}$ are taken with respect to $(\theta,\Gamma)$, whereas $\mathfrak{T}$ and $\mathfrak{C}$ are taken with respect to $(\delta,\Gamma)$.
	
	The reject and coreject of a non-zero semicompatible object need not be proper graded objects, since some of their components may vanish. For $M_{\bullet} \in \mathcal{M}_{\theta}(\Gamma)$ and $N_{\bullet} \in \mathcal{N}_{\delta}(\Gamma)$, we have
	$$
	\mathfrak{R}(M_{\bullet}) = 0_{\bullet}
	\quad \Longleftrightarrow \quad
	M_{\bullet} \in \mathcal{M}_{\theta}^{*}(\Gamma),
	$$
	and
	$$
	\mathfrak{C}(N_{\bullet}) = 0_{\bullet}
	\quad \Longleftrightarrow \quad
	N_{\bullet} \in \mathcal{N}_{\delta}^{*}(\Gamma).
	$$
	Indeed, the torsion subobject of $M_k$ vanishes precisely when $M_k \in \overline{\mathcal{F}_k}$, and the torsion-free quotient of $N_k$ vanishes precisely when $N_k \in \overline{\mathcal{T}_k}$.
	
	In particular, if $\theta = \delta_{\varnothing}^{*}$, then $\mathfrak{R}$ is naturally isomorphic to the zero functor on $\GR_{\mathcal{P}}(\mathcal{A})$, since $\mathcal{G}_{\Gamma}(\varnothing)=\mathcal{A}$. Dually, if $\delta = \delta_{\varnothing}$, then $\mathfrak{C}$ is naturally isomorphic to the zero functor on $\GR_{\mathcal{P}}(\mathcal{A})$, since $\mathcal{G}_{\Gamma}^{\mathrm{op}}(\varnothing)=\mathcal{A}$. As with the stratum and substratum functors, we suppress the dependence of $\mathfrak{R}$ and $\mathfrak{C}$ on the chosen configurations.
	
	\subsection{Universal Properties and Comparisons}
	
	Recall that epimorphisms and monomorphisms in $\GR_{\mathcal{P}}(\mathcal{A})$ are computed componentwise. Thus, a graded object $M'_{\bullet} = (M'_k)_{k \in \mathcal{P}}$ is a quotient of $M_{\bullet} = (M_k)_{k \in \mathcal{P}}$ if and only if each $M'_k$ is a quotient of $M_k$ in $\mathcal{A}$. The analogous statement holds for subobjects.
	
	The next proposition describes the universal properties of the restrictions of the stratum and substratum functors, as well as their idempotence and behavior under duality.
	
	\begin{prop}
		Let $(\delta, \Gamma)$ be a configuration and $(\theta, \Gamma)$ be a dual configuration. Let
		$$
		i:\mathcal{M}_{\theta}^{*}(\Gamma)
		\longrightarrow
		\mathcal{M}_{\theta}(\Gamma)
		\quad \text{and} \quad
		j:\mathcal{N}_{\delta}^{*}(\Gamma)
		\longrightarrow
		\mathcal{N}_{\delta}(\Gamma)
		$$
		be the inclusion functors. The following statements hold:
		
		\begin{enumerate}
			\item The restriction of the stratum functor
			$$
			\mathfrak{F}:\mathcal{M}_{\theta}(\Gamma)
			\longrightarrow
			\mathcal{M}_{\theta}^{*}(\Gamma)
			$$
			is left adjoint to $i$. More precisely, for every $M_{\bullet} \in \mathcal{M}_{\theta}(\Gamma)$ and $M'_{\bullet} \in \mathcal{M}_{\theta}^{*}(\Gamma)$, there is an isomorphism
			$$
			\Hom_{\mathcal{M}_{\theta}^{*}(\Gamma)}
			(\mathfrak{F}(M_{\bullet}),M'_{\bullet})
			\cong
			\Hom_{\mathcal{M}_{\theta}(\Gamma)}
			(M_{\bullet},i(M'_{\bullet})),
			$$
			natural in both variables.
			
			Moreover, $\mathfrak{F}(M_{\bullet})$ is the largest quotient of $M_{\bullet}$ belonging to $\mathcal{M}_{\theta}^{*}(\Gamma)$: every epimorphism from $M_{\bullet}$ to an object of this subcategory factors uniquely through the canonical epimorphism
			$M_{\bullet}\longrightarrow\mathfrak{F}(M_{\bullet})$.
			Here, quotients and epimorphisms are taken in $\GR_{\mathcal{P}}(\mathcal{A})$.

			\item The restriction of the substratum functor
			$$
			\mathfrak{T}:\mathcal{N}_{\delta}(\Gamma)
			\longrightarrow
			\mathcal{N}_{\delta}^{*}(\Gamma)
			$$
			is right adjoint to $j$. More precisely, for every $N_{\bullet} \in \mathcal{N}_{\delta}(\Gamma)$ and $N'_{\bullet} \in \mathcal{N}_{\delta}^{*}(\Gamma)$, there is an isomorphism
			$$
			\Hom_{\mathcal{N}_{\delta}(\Gamma)}
			(j(N'_{\bullet}),N_{\bullet})
			\cong
			\Hom_{\mathcal{N}_{\delta}^{*}(\Gamma)}
			(N'_{\bullet},\mathfrak{T}(N_{\bullet})),
			$$
			natural in both variables.
			
			Moreover, $\mathfrak{T}(N_{\bullet})$ is the largest subobject of $N_{\bullet}$ belonging to $\mathcal{N}_{\delta}^{*}(\Gamma)$: every monomorphism from an object of this subcategory to $N_{\bullet}$ factors uniquely through the canonical monomorphism
			$\mathfrak{T}(N_{\bullet})\longrightarrow N_{\bullet}$.
			Here, subobjects and monomorphisms are taken in $\GR_{\mathcal{P}}(\mathcal{A})$.
			
			\item The endofunctors $\mathfrak{F}$ and $\mathfrak{T}$ of $\GR_{\mathcal{P}}(\mathcal{A})$ are idempotent up to natural isomorphism:
			$$
			\mathfrak{F}\circ\mathfrak{F} \cong \mathfrak{F}
			\quad \text{and} \quad
			\mathfrak{T}\circ\mathfrak{T} \cong \mathfrak{T}.
			$$
			The same holds for their restrictions viewed as endofunctors of $\mathcal{M}_{\theta}(\Gamma)$ and $\mathcal{N}_{\delta}(\Gamma)$, respectively.
			
			\item For every $M_{\bullet} \in \GR_{\mathcal{P}}(\mathcal{A})$, there is a canonical isomorphism
			$$
			\mathfrak{T}(M^{\mathrm{op}}_{\bullet})
			\cong
			\mathfrak{F}(M_{\bullet})^{\mathrm{op}},
			$$
			where $\mathfrak{F}$ is the stratum functor with respect to
			$(\theta, \Gamma) \in \Rep^*(\mathcal{P}, \mathcal{A})$,
			and $\mathfrak{T}$ is the substratum functor with respect to
			$(\theta,\Gamma^{\mathrm{op}}) \in \Rep(\mathcal{P}^{\mathrm{op}}, \mathcal{A}^{\mathrm{op}})$.
			If $M_{\bullet} \in \mathcal{M}_{\theta}(\Gamma)$, then $M^{\mathrm{op}}_{\bullet} \in \mathcal{N}_{\theta}(\Gamma^{\mathrm{op}})$, so this isomorphism also applies to the corresponding restrictions.
			
			Similarly, for every $N_{\bullet} \in \GR_{\mathcal{P}}(\mathcal{A})$, there is a canonical isomorphism
			$$
			\mathfrak{F}(N^{\mathrm{op}}_{\bullet})
			\cong
			\mathfrak{T}(N_{\bullet})^{\mathrm{op}},
			$$
			where $\mathfrak{T}$ is the substratum functor with respect to
			$(\delta, \Gamma) \in \Rep(\mathcal{P}, \mathcal{A})$,
			and $\mathfrak{F}$ is the stratum functor with respect to
			$(\delta, \Gamma^{\mathrm{op}}) \in \Rep^*(\mathcal{P}^{\mathrm{op}}, \mathcal{A}^{\mathrm{op}})$.
			If $N_{\bullet} \in \mathcal{N}_{\delta}(\Gamma)$, then $N^{\mathrm{op}}_{\bullet} \in \mathcal{M}_{\delta}(\Gamma^{\mathrm{op}})$, so this isomorphism also applies to the corresponding restrictions.
			Both isomorphisms are natural.
		\end{enumerate}
	\end{prop}
	
	\begin{proof}
		(1) Let $M_{\bullet} \in \mathcal{M}_{\theta}(\Gamma)$ and $M'_{\bullet} \in \mathcal{M}_{\theta}^{*}(\Gamma)$, and write
		$$
		\mu^*_{\theta}(\Gamma)
		=
		\{(\overline{\mathcal{T}_k}, \overline{\mathcal{F}_k})\}_{k \in \mathcal{P}}.
		$$
		For each $k \in \mathcal{P}$, consider the canonical short exact sequence
		$$
		0 \longrightarrow \mathfrak{R}_k(M_{\bullet})
		\longrightarrow M_k
		\xrightarrow{q_k} \mathfrak{F}_k(M_{\bullet})
		\longrightarrow 0.
		$$
		Since
		$$
		\mathfrak{R}_k(M_{\bullet}) \in \overline{\mathcal{T}_k}
		\quad \text{and} \quad
		M'_k \in \overline{\mathcal{F}_k}
		=
		\mathcal{G}_{\Gamma}(\theta(k)),
		$$
		we have
		$\Hom_{\mathcal{A}}(\mathfrak{R}_k(M_{\bullet}),M'_k)=0$.
		Applying $\Hom_{\mathcal{A}}(-,M'_k)$ therefore gives an isomorphism
		$$
		\Hom_{\mathcal{A}}(\mathfrak{F}_k(M_{\bullet}),M'_k)
		\longrightarrow
		\Hom_{\mathcal{A}}(M_k,M'_k),
		\qquad
		f_k \longmapsto f_k\circ q_k.
		$$
		Because the subcategories under consideration are full and graded morphisms are defined componentwise, these isomorphisms yield
		$$
		\Hom_{\mathcal{M}_{\theta}^{*}(\Gamma)}
		(\mathfrak{F}(M_{\bullet}),M'_{\bullet})
		\cong
		\Hom_{\mathcal{M}_{\theta}(\Gamma)}
		(M_{\bullet},i(M'_{\bullet})).
		$$
		The correspondence is natural in both variables: it is given by composition with the canonical quotient morphisms, which are themselves natural. Hence, the restriction of $\mathfrak{F}$ is left adjoint to $i$.
		
		By Lemma \ref{lesma126}, $\mathfrak{F}(M_{\bullet})$ belongs to $\mathcal{M}_{\theta}^{*}(\Gamma)$, and the morphisms $q_k$ assemble into an epimorphism
		$$
		q_{\bullet}:M_{\bullet}\longrightarrow\mathfrak{F}(M_{\bullet})
		$$
		in $\GR_{\mathcal{P}}(\mathcal{A})$. If
		$e_{\bullet}:M_{\bullet}\longrightarrow M''_{\bullet}$
		is another epimorphism with $M''_{\bullet} \in \mathcal{M}_{\theta}^{*}(\Gamma)$, the adjunction gives a unique factorization through $q_{\bullet}$. The induced morphism
		$\mathfrak{F}(M_{\bullet})\longrightarrow M''_{\bullet}$
		is an epimorphism because its composite with $q_{\bullet}$ is an epimorphism. Thus, every such quotient is a quotient of $\mathfrak{F}(M_{\bullet})$, proving the maximality assertion.
		
		(2) The proof is dual to that of (1).
		
		(3) For every $M_{\bullet} \in \GR_{\mathcal{P}}(\mathcal{A})$ and every $k \in \mathcal{P}$, the component $\mathfrak{F}_k(M_{\bullet})$ belongs to the torsion-free class determined by the dual mutation. The component is therefore isomorphic to its canonical torsion-free quotient. Consequently, the canonical morphisms
		$$
		\mathfrak{F}(M_{\bullet})
		\longrightarrow
		\mathfrak{F}(\mathfrak{F}(M_{\bullet}))
		$$
		are isomorphisms, natural in $M_{\bullet}$. Thus,
		$$
		\mathfrak{F}\circ\mathfrak{F}\cong\mathfrak{F}.
		$$
		Dually, each component of $\mathfrak{T}(N_{\bullet})$ belongs to the torsion class determined by the mutation. Hence, the canonical morphisms
		$$
		\mathfrak{T}(\mathfrak{T}(N_{\bullet}))
		\longrightarrow
		\mathfrak{T}(N_{\bullet})
		$$
		are isomorphisms, natural in $N_{\bullet}$, giving
		$$
		\mathfrak{T}\circ\mathfrak{T}\cong\mathfrak{T}.
		$$
		By Lemma \ref{lesma126}, these natural isomorphisms also restrict to the corresponding subcategories of semicompatible objects.
		
		(4) Let $M_{\bullet} \in \GR_{\mathcal{P}}(\mathcal{A})$. By Lemma \ref{olx159}, the dual configuration
		$(\theta, \Gamma) \in \Rep^*(\mathcal{P}, \mathcal{A})$
		determines a configuration
		$(\theta, \Gamma^{\mathrm{op}}) \in \Rep(\mathcal{P}^{\mathrm{op}}, \mathcal{A}^{\mathrm{op}})$.
		Write
		$$
		\mu^*_{\theta}(\Gamma)
		=
		\{(\overline{\mathcal{T}_k}, \overline{\mathcal{F}_k})\}_{k \in \mathcal{P}}
		$$
		and
		$$
		\mu_{\theta}(\Gamma^{\mathrm{op}})
		=
		\{(\overline{\mathcal{F}^{\mathrm{op}}_k}, \overline{\mathcal{T}^{\mathrm{op}}_k})\}_{k \in \mathcal{P}^{\mathrm{op}}}.
		$$
		By definition,
		$$
		\left(\overline{\mathcal{F}_k}\right)^{\mathrm{op}}
		=
		\left(\bigcap\limits_{j \in \theta(k)} \mathcal{F}_j\right)^{\mathrm{op}}
		=
		\bigcap\limits_{j \in \theta(k)} \mathcal{F}^{\mathrm{op}}_j
		=
		\overline{\mathcal{F}^{\mathrm{op}}_k}.
		$$
		Taking orthogonals gives the corresponding equality for the other class of each torsion pair. Thus, the torsion pair defining the mutation in $\mathcal{A}^{\mathrm{op}}$ is the opposite of the torsion pair defining the dual mutation in $\mathcal{A}$.
		
		Passing to $\mathcal{A}^{\mathrm{op}}$ turns the canonical torsion-free quotient of $M_k$ into its canonical torsion subobject with respect to the opposite torsion pair. Componentwise, this yields
		$$
		\mathfrak{T}(M^{\mathrm{op}}_{\bullet})
		\cong
		\mathfrak{F}(M_{\bullet})^{\mathrm{op}}.
		$$
		Naturality follows from the functoriality of the torsion decompositions. If $M_{\bullet} \in \mathcal{M}_{\theta}(\Gamma)$, Proposition \ref{duality5} gives
		$M_{\bullet}^{\mathrm{op}} \in \mathcal{N}_{\theta}(\Gamma^{\mathrm{op}})$,
		so the same isomorphism applies to the corresponding restrictions. The other statement follows by duality.
	\end{proof}
	
	The following proposition describes how the stratum and substratum of a graded object vary with the configuration. The comparisons yield canonical quotient maps between strata and canonical inclusions between substrata.
	
	\begin{prop}\label{final}
		Let $\Gamma = \{(\mathcal{T}_k, \mathcal{F}_k)\}_{k \in \mathcal{P}}$ and $\Gamma' = \{(\mathcal{T}'_k, \mathcal{F}'_k)\}_{k \in \mathcal{P}}$ be nested families of torsion pairs in $\mathcal{A}$, and let $M_{\bullet} = (M_k)_{k \in \mathcal{P}} \in \GR_{\mathcal{P}}(\mathcal{A})$.
		\begin{enumerate}
			\item Suppose that $(\theta, \Gamma), (\theta', \Gamma') \in \Rep^*(\mathcal{P}, \mathcal{A})$ and
			$$
			(\theta, \Gamma) \leq (\theta', \Gamma')
			\quad \text{in } \Rep^*(\mathcal{P}, \mathcal{A}).
			$$
			Then there is a canonical epimorphism
			$$
			\mathfrak{F}(M_{\bullet})
			\longrightarrow
			\mathfrak{F}'(M_{\bullet}),
			$$
			natural in $M_{\bullet}$, where $\mathfrak{F}$ and $\mathfrak{F}'$ are the stratum functors associated with $(\theta, \Gamma)$ and $(\theta', \Gamma')$, respectively. In particular, $\mathfrak{F}'(M_{\bullet})$ is a quotient of $\mathfrak{F}(M_{\bullet})$.
			
			\item Suppose that $(\delta, \Gamma), (\delta', \Gamma') \in \Rep(\mathcal{P}, \mathcal{A})$ and
			$$
			(\delta', \Gamma') \leq (\delta, \Gamma)
			\quad \text{in } \Rep(\mathcal{P}, \mathcal{A}).
			$$
			Then there is a canonical monomorphism
			$$
			\mathfrak{T}(M_{\bullet})
			\longrightarrow
			\mathfrak{T}'(M_{\bullet}),
			$$
			natural in $M_{\bullet}$, where $\mathfrak{T}$ and $\mathfrak{T}'$ are the substratum functors associated with $(\delta, \Gamma)$ and $(\delta', \Gamma')$, respectively. In particular, $\mathfrak{T}(M_{\bullet})$ is a subobject of $\mathfrak{T}'(M_{\bullet})$.
		\end{enumerate}
		All morphisms, quotients, and subobjects above are taken in $\GR_{\mathcal{P}}(\mathcal{A})$.
	\end{prop}
	
	\begin{proof}
		(1) Write
		$$
		\mu^*_{\theta}(\Gamma)
		=
		\{(\overline{\mathcal{T}_k}, \overline{\mathcal{F}_k})\}_{k \in \mathcal{P}}
		\quad \text{and} \quad
		\mu^*_{\theta'}(\Gamma')
		=
		\{(\overline{\mathcal{T}'_k}, \overline{\mathcal{F}'_k})\}_{k \in \mathcal{P}}.
		$$
		The assumed inequality in $\Rep^*(\mathcal{P}, \mathcal{A})$ means that
		$$
		\theta' \leq \theta
		\quad \text{in } \Sop^*(\mathcal{P}),
		\qquad
		\Gamma' \leq \Gamma
		\quad \text{in } \NF(\mathcal{P},\mathcal{A}).
		$$
		Equivalently, $\theta(k) \subseteq \theta'(k)$ and $\mathcal{F}'_k \subseteq \mathcal{F}_k$ for every $k \in \mathcal{P}$. Hence,
		$$
		\overline{\mathcal{F}'_k}
		=
		\mathcal{G}_{\Gamma'}(\theta'(k))
		\subseteq
		\mathcal{G}_{\Gamma}(\theta'(k))
		\subseteq
		\mathcal{G}_{\Gamma}(\theta(k))
		=
		\overline{\mathcal{F}_k}.
		$$
		The first inclusion follows from the pointwise inclusions between the torsion-free classes, and the second is a restriction morphism of $\mathcal{G}_{\Gamma}$.
		
		The canonical quotient
		$M_k \longrightarrow \mathfrak{F}'_k(M_{\bullet})$
		therefore has its target in $\overline{\mathcal{F}_k}$. By the universal property of the torsion-free quotient, it factors uniquely as
		$$
		M_k
		\longrightarrow
		\mathfrak{F}_k(M_{\bullet})
		\longrightarrow
		\mathfrak{F}'_k(M_{\bullet}).
		$$
		The second morphism is an epimorphism because the composite is an epimorphism. These morphisms assemble into the asserted canonical epimorphism of graded objects. Its naturality follows from the naturality of the canonical quotient maps and the uniqueness of the factorizations.
		
		(2) Write
		$$
		\mu_{\delta}(\Gamma)
		=
		\{(\overline{\mathcal{T}_k}, \overline{\mathcal{F}_k})\}_{k \in \mathcal{P}}
		\quad \text{and} \quad
		\mu_{\delta'}(\Gamma')
		=
		\{(\overline{\mathcal{T}'_k}, \overline{\mathcal{F}'_k})\}_{k \in \mathcal{P}}.
		$$
		The assumed inequality in $\Rep(\mathcal{P}, \mathcal{A})$ means that
		$$
		\delta' \leq \delta
		\quad \text{in } \Sop(\mathcal{P}),
		\qquad
		\Gamma' \leq \Gamma
		\quad \text{in } \NF(\mathcal{P},\mathcal{A}).
		$$
		Thus, $\delta'(k) \subseteq \delta(k)$ and $\mathcal{T}_k \subseteq \mathcal{T}'_k$ for every $k \in \mathcal{P}$. Consequently,
		$$
		\overline{\mathcal{T}_k}
		=
		\mathcal{G}_{\Gamma}^{\mathrm{op}}(\delta(k))
		\subseteq
		\mathcal{G}_{\Gamma}^{\mathrm{op}}(\delta'(k))
		\subseteq
		\mathcal{G}_{\Gamma'}^{\mathrm{op}}(\delta'(k))
		=
		\overline{\mathcal{T}'_k}.
		$$
		Here, the first inclusion is a restriction morphism of the torsion-valued sheaf on $\mathcal{P}^{\mathrm{op}}$.
		
		Since $\mathfrak{T}_k(M_{\bullet}) \in \overline{\mathcal{T}'_k}$, its canonical inclusion into $M_k$ factors uniquely through the torsion subobject $\mathfrak{T}'_k(M_{\bullet})$:
		$$
		\mathfrak{T}_k(M_{\bullet})
		\longrightarrow
		\mathfrak{T}'_k(M_{\bullet})
		\longrightarrow
		M_k.
		$$
		The first morphism is a monomorphism because the composite is a monomorphism. These morphisms assemble into the asserted canonical monomorphism of graded objects. Its naturality follows from the naturality of the canonical inclusions and the uniqueness of the factorizations.
	\end{proof}
	
	\section{The Category of Stratified Objects}\label{seccc8}
	
	In the preceding sections, graded objects were considered over a fixed Alexandrov space. We now allow the indexing space to vary and organize these objects into a category. An object consists of an Alexandrov space with a non-zero object of $\mathcal{A}$ assigned to each point, and a morphism is a continuous map that preserves these assignments up to isomorphism.
	
	No particular stratification map is included in the data: every proper graded object is allowed, consistently with the fact that it is stratified with respect to the trivial map $\delta_{\varnothing}$. The morphisms record how the indexing spaces and the isomorphism classes of the assigned objects fit together.
	
	We show that configurations and their semicompatible and compatible subspaces vary contravariantly with these objects. We also construct reductions that remove repeated isomorphic objects at equivalent indices without changing the associated configuration spaces up to homeomorphism.
	
	\subsection{Objects and Morphisms}
	
	\begin{deff}
		Let $\Strat(\mathcal{A})$ denote the \textbf{category of stratified objects of $\boldsymbol{\mathcal{A}}$}\index{category of stratified objects of $\mathcal{A}$|textbf}, defined as follows.
		
		An \textbf{object} of $\Strat(\mathcal{A})$ is a pair $(\mathcal{P}, M_\bullet)$, where $\mathcal{P}$ is an Alexandrov space and $M_\bullet$ is a proper $\mathcal{P}$-graded object, that is, $M_{\bullet} = (M_k)_{k \in \mathcal{P}} \in \GR_{\mathcal{P}}(\mathcal{A})$ with $M_k\neq0$ for every $k\in\mathcal{P}$.
		
		A \textbf{morphism} $f:(\mathcal{P}, M_\bullet)\to(\mathcal{Q}, M'_\bullet)$ is specified by a continuous map $f:\mathcal{P}\to\mathcal{Q}$ such that $M_k\cong M'_{f(k)}$ for every $k\in\mathcal{P}$. The isomorphisms between these objects are not part of the data of the morphism.
		
		Given morphisms
		$f:(\mathcal{P},M_\bullet)\to(\mathcal{Q},M'_\bullet)$ and
		$g:(\mathcal{Q},M'_\bullet)\to(\mathcal{Z},M''_\bullet)$,
		their composition is the morphism corresponding to the continuous map
		$g\circ f$. The identity morphism of
		$(\mathcal{P},M_\bullet)$ is the morphism corresponding to
		$\mathrm{id}_{\mathcal{P}}$.
		
	\end{deff}
	
	\begin{obs}
		We use the same notation for a morphism in $\Strat(\mathcal{A})$ and its underlying continuous map. The source and target remain part of the specification of the morphism. Thus, the same continuous map may define distinct morphisms when the graded objects in the source or target differ.
	\end{obs}
	
	By definition,
	$$
	\Hom_{\Strat(\mathcal{A})}((\mathcal{P}, M_\bullet), (\mathcal{Q}, M'_\bullet))
	$$
	is naturally identified with
	$$
	\{\,f\in\Hom_{\Alex}(\mathcal{P},\mathcal{Q}) :
	M_k\cong M'_{f(k)}\text{ for every }k\in\mathcal{P}\,\}
	\subseteq
	\Hom_{\Alex}(\mathcal{P}, \mathcal{Q}).
	$$
	We equip this set with the subspace topology inherited from the Alexandrov topology determined by the pointwise pre-order on $\Hom_{\Alex}(\mathcal{P},\mathcal{Q})$. Its open subsets are therefore closed under arbitrary intersections, even when the Hom-set is empty.
	
	We call a morphism $f:(\mathcal{P}, M_\bullet) \longrightarrow (\mathcal{Q}, M'_\bullet)$ a {\bfseries homeomorphism}\index{category of stratified objects of $\mathcal{A}$!homeomorphism|textbf}, a {\bfseries topological quotient}\index{category of stratified objects of $\mathcal{A}$!topological quotient|textbf}, or a {\bfseries surjective}\index{category of stratified objects of $\mathcal{A}$!surjective|textbf} morphism if its underlying continuous map $f:\mathcal{P} \longrightarrow \mathcal{Q}$ has the corresponding property. Other topological properties are understood in the same way. In particular, a morphism is a homeomorphism if and only if it is an isomorphism in $\Strat(\mathcal{A})$.
	
	The graded objects $M_{\bullet}$ and $M'_{\bullet}$ are isomorphic in $\GR_{\mathcal{P}}(\mathcal{A})$ if and only if the identity map of $\mathcal{P}$ defines a homeomorphism between $(\mathcal{P}, M_{\bullet})$ and $(\mathcal{P}, M'_{\bullet})$. However, the existence of an arbitrary homeomorphism between these pairs does not imply that the graded objects are isomorphic in $\GR_{\mathcal{P}}(\mathcal{A})$, since such a homeomorphism may match the components after reindexing.
	
	\begin{exem}\label{exem83}
		Let $A$ be the algebra from Example \ref{hp}, and consider the following Alexandrov spaces:
		
		
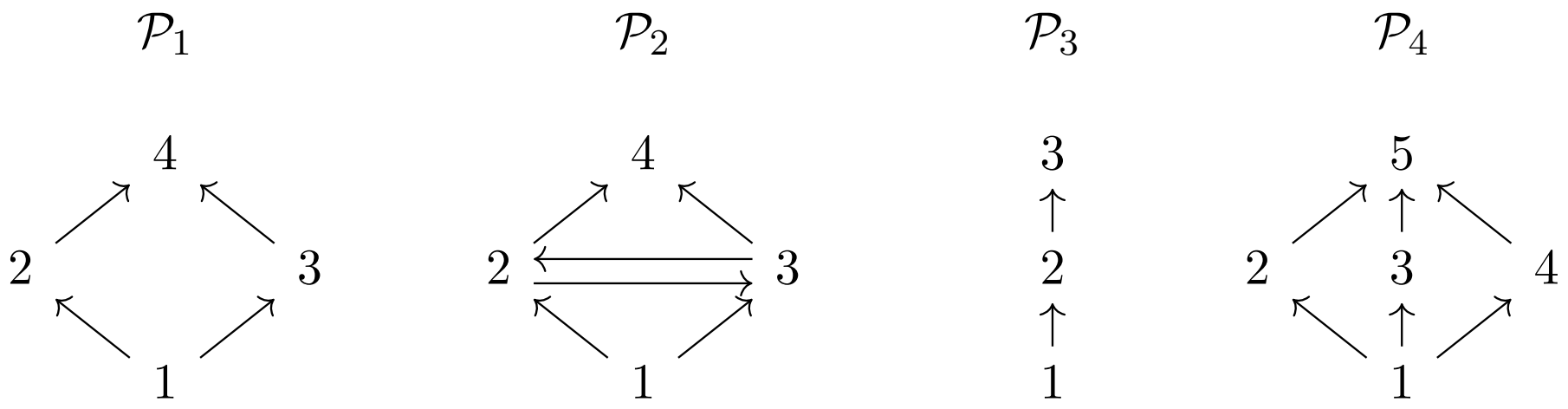
\[\begin{tikzcd}[column sep=small,row sep=small]
			& {\mathcal{P}_1} &&&& {\mathcal{P}_2} &&&& {\mathcal{P}_3} &&& {\mathcal{P}_4} & \\
			& 4 &&&& 4 &&&& 3 &&& 5 \\
			2 && 3 && 2 && 3 &&& 2 && 2 & 3 & 4 \\
			& 1 &&&& 1 &&&& 1 &&& 1
			\arrow[from=3-1, to=2-2]
			\arrow[from=3-3, to=2-2]
			\arrow[from=3-5, to=2-6]
			\arrow[shift right, from=3-5, to=3-7]
			\arrow[from=3-7, to=2-6]
			\arrow[shift right, from=3-7, to=3-5]
			\arrow[from=3-10, to=2-10]
			\arrow[from=3-12, to=2-13]
			\arrow[from=3-13, to=2-13]
			\arrow[from=3-14, to=2-13]
			\arrow[from=4-2, to=3-1]
			\arrow[from=4-2, to=3-3]
			\arrow[from=4-6, to=3-5]
			\arrow[from=4-6, to=3-7]
			\arrow[from=4-10, to=3-10]
			\arrow[from=4-13, to=3-12]
			\arrow[from=4-13, to=3-13]
			\arrow[from=4-13, to=3-14]
		\end{tikzcd}\]
		
		The following diagrams specify proper graded objects indexed by these spaces, respectively. Each is $\delta_S$-stratified, where $\delta_S$ is the specialization map on the corresponding indexing space. As before, the arrows describe the pre-orders on the indexing spaces.
		
		
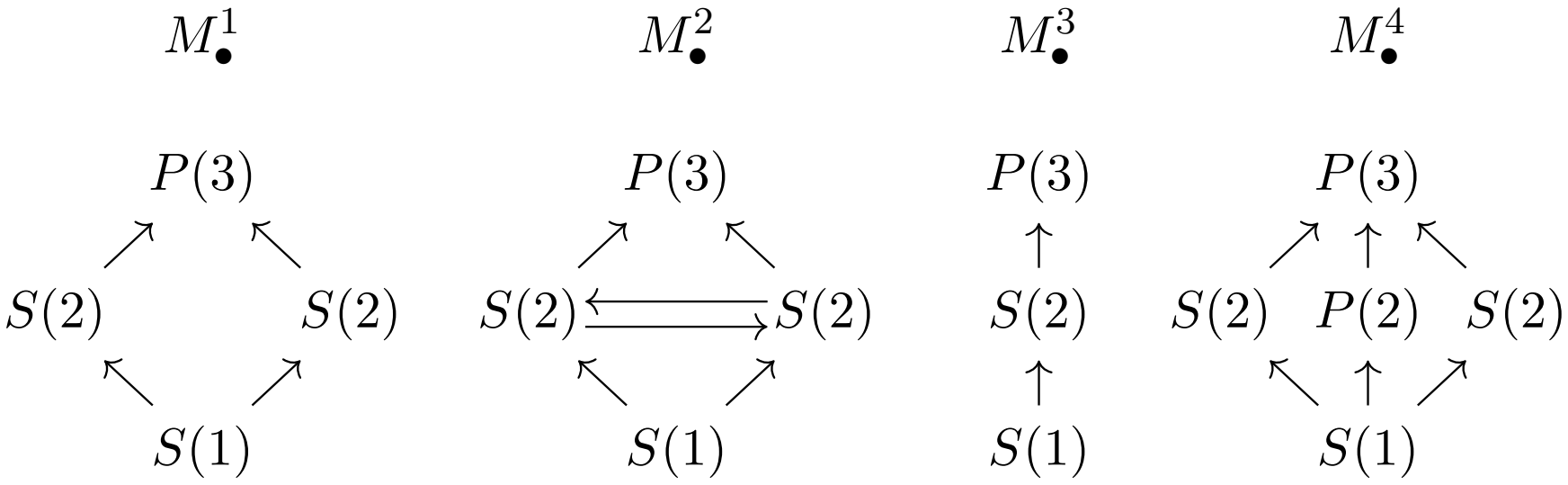
\[\begin{tikzcd}[
			column sep=7pt,
			row sep=small,
			cells={nodes={inner xsep=1pt}}
			]
			& {M_{\bullet}^1} &&&& {M_{\bullet}^2} &&&& {M_{\bullet}^3} &&& {M_{\bullet}^4} & \\
			& {P(3)} &&&& {P(3)} &&&& {P(3)} &&& {P(3)} \\
			{S(2)} && {S(2)} && {S(2)} && {S(2)} &&& {S(2)} && {S(2)} & {P(2)} & {S(2)} \\
			& {S(1)} &&&& {S(1)} &&&& {S(1)} &&& {S(1)}
			\arrow[from=3-1, to=2-2]
			\arrow[from=3-3, to=2-2]
			\arrow[from=3-5, to=2-6]
			\arrow[shift right, from=3-5, to=3-7]
			\arrow[from=3-7, to=2-6]
			\arrow[shift right, from=3-7, to=3-5]
			\arrow[from=3-10, to=2-10]
			\arrow[from=3-12, to=2-13]
			\arrow[from=3-13, to=2-13]
			\arrow[from=3-14, to=2-13]
			\arrow[from=4-2, to=3-1]
			\arrow[from=4-2, to=3-3]
			\arrow[from=4-6, to=3-5]
			\arrow[from=4-6, to=3-7]
			\arrow[from=4-10, to=3-10]
			\arrow[from=4-13, to=3-12]
			\arrow[from=4-13, to=3-13]
			\arrow[from=4-13, to=3-14]
		\end{tikzcd}\]
		
		The following maps define morphisms in $\Strat(\modd A)$:
		
		$$
		\begin{aligned}
			f_1 &: (\mathcal{P}_1, M_{\bullet}^1)
			\longrightarrow (\mathcal{P}_1, M_{\bullet}^1),
			& (f_1(1),f_1(2),f_1(3),f_1(4)) &= (1,3,2,4),\\
			f_2 &: (\mathcal{P}_1, M_{\bullet}^1)
			\longrightarrow (\mathcal{P}_2, M_{\bullet}^2),
			& (f_2(1),f_2(2),f_2(3),f_2(4)) &= (1,2,3,4),\\
			f_3 &: (\mathcal{P}_1, M_{\bullet}^1)
			\longrightarrow (\mathcal{P}_2, M_{\bullet}^2),
			& (f_3(1),f_3(2),f_3(3),f_3(4)) &= (1,3,2,4),\\
			f_4 &: (\mathcal{P}_1, M_{\bullet}^1)
			\longrightarrow (\mathcal{P}_3, M_{\bullet}^3),
			& (f_4(1),f_4(2),f_4(3),f_4(4)) &= (1,2,2,3),\\
			f_5 &: (\mathcal{P}_1, M_{\bullet}^1)
			\longrightarrow (\mathcal{P}_4, M_{\bullet}^4),
			& (f_5(1),f_5(2),f_5(3),f_5(4)) &= (1,2,4,5),\\
			f_6 &: (\mathcal{P}_1, M_{\bullet}^1)
			\longrightarrow (\mathcal{P}_4, M_{\bullet}^4),
			& (f_6(1),f_6(2),f_6(3),f_6(4)) &= (1,4,2,5).
		\end{aligned}
		$$
		
		The map $f_1$ is a nontrivial homeomorphism. Although $f_2$ and $f_3$ are bijective, neither map is a homeomorphism, and neither is a topological quotient. Indeed, $\{2,4\}$ is not open in $\mathcal{P}_2$, whereas
		$$
		f_2^{-1}(\{2,4\})=\{2,4\}
		\quad \text{and} \quad
		f_3^{-1}(\{2,4\})=\{3,4\}
		$$
		are both open in $\mathcal{P}_1$.
		
		The map $f_4$ is a topological quotient: a subset of $\mathcal{P}_3$ has an open preimage under $f_4$ if and only if it is an upper set. The maps $f_5$ and $f_6$ are topological embeddings, since each identifies $\mathcal{P}_1$ with the subspace $\{1,2,4,5\}$ of $\mathcal{P}_4$.
		
		There are exactly two morphisms from $(\mathcal{P}_2, M_{\bullet}^2)$ to $(\mathcal{P}_1, M_{\bullet}^1)$. Both fix $1$ and $4$, and they send the equivalent points $2$ and $3$ either both to $2$ or both to $3$. In contrast, there is no morphism from $(\mathcal{P}_4, M_{\bullet}^4)$ to $(\mathcal{P}_1, M_{\bullet}^1)$, since the component $P(2)$ has no isomorphic counterpart in $M_{\bullet}^1$.
		
		Finally, there are exactly two topological embeddings from $(\mathcal{P}_3, M_{\bullet}^3)$ into $(\mathcal{P}_1, M_{\bullet}^1)$. They send the bottom and top points to $1$ and $4$, respectively, and the middle point to either $2$ or $3$.
	\end{exem}
	
	\subsection{Pullbacks of Configurations}	
	
	We now describe how continuous maps between indexing spaces induce pullbacks of configurations.
	
	Let $f:\mathcal{P} \longrightarrow \mathcal{Q}$ be a morphism in $\Alex$, and let $\Gamma = \{(\mathcal{T}_k, \mathcal{F}_k)\}_{k \in \mathcal{Q}}$ be a nested family of torsion pairs in $\mathcal{A}$. The reindexed family
	$$
	\Gamma^f
	:=
	\{(\mathcal{T}_{f(k)}, \mathcal{F}_{f(k)})\}_{k \in \mathcal{P}}
	$$
	belongs to $\NF(\mathcal{P},\mathcal{A})$. Indeed, if $j \leq k$ in $\mathcal{P}$, then $f(j) \leq f(k)$ in $\mathcal{Q}$, and hence $\mathcal{F}_{f(j)} \subseteq \mathcal{F}_{f(k)}$.
	
	For a stratification map $\delta \in \Sop(\mathcal{Q})$, define
	$$
	\delta^f(k)
	:=
	f^{-1}(\delta(f(k)))
	\quad \text{for every } k \in \mathcal{P}.
	$$
	This is a stratification map on $\mathcal{P}$. To see this, fix $k \in \mathcal{P}$. The subset $\delta^f(k)$ is closed by continuity of $f$, and it does not contain $k$ because $f(k) \notin \delta(f(k))$. Moreover, if $j \leq k$ in $\mathcal{P}$, then $f(j) \leq f(k)$ in $\mathcal{Q}$, so
	$$
	\delta(f(j)) \subseteq \delta(f(k)).
	$$
	Taking inverse images gives $\delta^f(j) \subseteq \delta^f(k)$. Thus, $\delta^f:\mathcal{P}\longrightarrow\Cl(\mathcal{P})$ is continuous.
	
	Similarly, for a dual stratification map $\theta \in \Sop^*(\mathcal{Q})$, define
	$$
	\theta^f(k)
	:=
	f^{-1}(\theta(f(k)))
	\quad \text{for every } k \in \mathcal{P}.
	$$
	Each $\theta^f(k)$ is open and does not contain $k$. If $j \leq k$ in $\mathcal{P}$, then
	$$
	\theta(f(j)) \supseteq \theta(f(k)),
	$$
	and hence $\theta^f(j) \supseteq \theta^f(k)$. This is precisely the condition for continuity of
	$\theta^f:\mathcal{P}\longrightarrow\Op(\mathcal{P})^{\mathrm{op}}$.
	Therefore, $\theta^f \in \Sop^*(\mathcal{P})$.
	
	We define the {\bfseries pullback of configurations along $\boldsymbol{f}$}\index{pullback of configurations along $f$|textbf} by
	\begin{eqnarray*}
		f^*:\Rep(\mathcal{Q}, \mathcal{A}) &\longrightarrow& \Rep(\mathcal{P}, \mathcal{A}),\\
		f^*(\delta, \Gamma) &:=& (\delta^f, \Gamma^f).
	\end{eqnarray*}
	Similarly, we define the {\bfseries pullback of dual configurations along $\boldsymbol{f}$}\index{pullback of configurations along $f$!pullback of dual configurations along $f$|textbf} by
	\begin{eqnarray*}
		f^*:\Rep^*(\mathcal{Q}, \mathcal{A}) &\longrightarrow& \Rep^*(\mathcal{P}, \mathcal{A}),\\
		f^*(\theta, \Gamma) &:=& (\theta^f, \Gamma^f).
	\end{eqnarray*}
	
	The next theorem shows that these pullback maps are continuous and define contravariant functors. It also compares mutation before and after pullback: the resulting nested families satisfy an inequality, which becomes an equality when $f$ is surjective.
	
	\begin{teo}\label{ngiyaphila}
		The following statements hold:
		
		\begin{enumerate}
			\item The assignments
			$$
			\mathcal{P}\longmapsto \Rep^*(\mathcal{P},\mathcal{A})
			$$
			on objects and
			$$
			f\longmapsto \Rep^*(f,\mathcal{A}) = f^*
			$$
			on morphisms define a contravariant functor
			$$
			\Rep^*(-,\mathcal{A}):\Alex\longrightarrow\Alex.
			$$
			
			\item The assignments
			$$
			\mathcal{P}\longmapsto \Rep(\mathcal{P},\mathcal{A})
			$$
			on objects and
			$$
			f\longmapsto \Rep(f,\mathcal{A}) = f^*
			$$
			on morphisms define a contravariant functor
			$$
			\Rep(-,\mathcal{A}):\Alex\longrightarrow\Alex.
			$$
			
			\item Let $f:\mathcal{P}\longrightarrow\mathcal{Q}$ be a continuous map and let $(\theta, \Gamma) \in \Rep^*(\mathcal{Q}, \mathcal{A})$. Then
			$$
			\mu_{\theta}^*(\Gamma)^f
			\leq
			\mu_{\theta^f}^*(\Gamma^f)
			\quad \text{in } \NF(\mathcal{P},\mathcal{A}),
			$$
			where the order is given by pointwise inclusion of torsion-free classes. If $f$ is surjective, then
			$$
			\mu_{\theta^f}^*(\Gamma^f)
			=
			\mu_{\theta}^*(\Gamma)^f.
			$$
			
			\item Let $f:\mathcal{P}\longrightarrow\mathcal{Q}$ be a continuous map and let $(\delta, \Gamma) \in \Rep(\mathcal{Q}, \mathcal{A})$. Then
			$$
			\mu_{\delta^{f}}(\Gamma^f)
			\leq
			\mu_{\delta}(\Gamma)^f
			\quad \text{in } \NF(\mathcal{P},\mathcal{A}).
			$$
			If $f$ is surjective, then
			$$
			\mu_{\delta}(\Gamma)^f
			=
			\mu_{\delta^{f}}(\Gamma^f).
			$$
		\end{enumerate}
	\end{teo}
	
	\begin{proof}
		(1) Pullback along $\mathrm{id}_{\mathcal{P}}$ fixes both the dual stratification map and the nested family. Thus, $\Rep^*(\mathrm{id}_{\mathcal{P}}, \mathcal{A})$ is the identity on $\Rep^*(\mathcal{P}, \mathcal{A})$.
		
		We next prove that the pullback map associated with a continuous map $f:\mathcal{P}\longrightarrow\mathcal{Q}$ is continuous. Suppose that
		$$
		(\theta, \Gamma) \leq (\theta', \Gamma')
		\quad \text{in } \Rep^*(\mathcal{Q}, \mathcal{A}),
		$$
		where
		$$
		\Gamma = \{(\mathcal{T}_j, \mathcal{F}_j)\}_{j \in \mathcal{Q}}
		\quad \text{and} \quad
		\Gamma' = \{(\mathcal{T}'_j, \mathcal{F}'_j)\}_{j \in \mathcal{Q}}.
		$$
		By the product order, this means that
		$$
		\theta' \leq \theta
		\quad \text{in } \Sop^*(\mathcal{Q}),
		\qquad
		\Gamma' \leq \Gamma
		\quad \text{in } \NF(\mathcal{Q},\mathcal{A}).
		$$
		The second inequality gives $\mathcal{F}'_j \subseteq \mathcal{F}_j$ for every $j \in \mathcal{Q}$. In particular,
		$$
		\mathcal{F}'_{f(k)} \subseteq \mathcal{F}_{f(k)}
		\quad \text{for every } k \in \mathcal{P},
		$$
		so $\Gamma'^f \leq \Gamma^f$ in $\NF(\mathcal{P},\mathcal{A})$.
		
		The first inequality gives $\theta(j) \subseteq \theta'(j)$ for every $j \in \mathcal{Q}$. Taking inverse images, we obtain
		$$
		\theta^f(k)
		=
		f^{-1}(\theta(f(k)))
		\subseteq
		f^{-1}(\theta'(f(k)))
		=
		\theta'^f(k).
		$$
		Hence, $\theta'^f \leq \theta^f$ in $\Sop^*(\mathcal{P})$. Together, these inequalities imply
		$$
		f^*(\theta, \Gamma) \leq f^*(\theta', \Gamma')
		\quad \text{in } \Rep^*(\mathcal{P}, \mathcal{A}).
		$$
		Thus, $f^*$ is order-preserving and therefore continuous.
		
		Now let $f:\mathcal{P}\longrightarrow\mathcal{Q}$ and $g:\mathcal{Q}\longrightarrow\mathcal{Z}$ be continuous maps, and let
		$(\theta, \Gamma) \in \Rep^*(\mathcal{Z}, \mathcal{A})$, with
		$\Gamma = \{(\mathcal{T}_l, \mathcal{F}_l)\}_{l \in \mathcal{Z}}$.
		Reindexing gives
		$$
		(\Gamma^g)^f
		=
		\{(\mathcal{T}_{g(f(k))}, \mathcal{F}_{g(f(k))})\}_{k \in \mathcal{P}}
		=
		\Gamma^{g\circ f}.
		$$
		Moreover, for every $k \in \mathcal{P}$,
		\begin{eqnarray*}
			(\theta^g)^f(k)
			&=& f^{-1}(\theta^g(f(k)))\\
			&=& f^{-1}(g^{-1}(\theta(g(f(k)))))\\
			&=& (g\circ f)^{-1}(\theta((g\circ f)(k)))\\
			&=& \theta^{g\circ f}(k).
		\end{eqnarray*}
		Therefore,
		$$
		(g\circ f)^* = f^*\circ g^*.
		$$
		This proves contravariant functoriality.
		
		(2) For ordinary configurations, the inequality
		$$
		(\delta, \Gamma) \leq (\delta', \Gamma')
		\quad \text{in } \Rep(\mathcal{Q}, \mathcal{A})
		$$
		means that $\delta \leq \delta'$ in $\Sop(\mathcal{Q})$ and $\Gamma \leq \Gamma'$ in $\NF(\mathcal{Q},\mathcal{A})$. Taking inverse images and reindexing preserve these inequalities, so the pullback map is continuous. The identity and composition laws follow from the same calculations as in (1), with $\delta$ in place of $\theta$.
		
		(3) Let $(\theta, \Gamma) \in \Rep^*(\mathcal{Q}, \mathcal{A})$, where
		$\Gamma = \{(\mathcal{T}_j, \mathcal{F}_j)\}_{j \in \mathcal{Q}}$.
		Write
		$$
		\mu^*_{\theta}(\Gamma)
		=
		\{(\overline{\mathcal{T}_j}, \overline{\mathcal{F}_j})\}_{j \in \mathcal{Q}}
		$$
		and
		$$
		\mu_{\theta^f}^*(\Gamma^f)
		=
		\{(\overline{\mathcal{T}'_k}, \overline{\mathcal{F}'_k})\}_{k \in \mathcal{P}}.
		$$
		Then
		$$
		\mu^*_{\theta}(\Gamma)^f
		=
		\{(\overline{\mathcal{T}_{f(k)}}, \overline{\mathcal{F}_{f(k)}})\}_{k \in \mathcal{P}}.
		$$
		For each $k \in \mathcal{P}$, the torsion-free classes are
		$$
		\overline{\mathcal{F}_{f(k)}}
		=
		\mathcal{G}_{\Gamma}(\theta(f(k)))
		=
		\bigcap\limits_{j \in \theta(f(k))} \mathcal{F}_j
		$$
		and
		$$
		\overline{\mathcal{F}'_k}
		=
		\mathcal{G}_{\Gamma^f}(\theta^f(k))
		=
		\bigcap\limits_{l \in \theta^f(k)} \mathcal{F}_{f(l)}.
		$$
		Since
		$$
		f(\theta^f(k))
		=
		f(f^{-1}(\theta(f(k))))
		\subseteq
		\theta(f(k)),
		$$
		the latter intersection involves only classes occurring in the former. Hence,
		$$
		\overline{\mathcal{F}_{f(k)}}
		\subseteq
		\overline{\mathcal{F}'_k}
		\quad \text{for every } k \in \mathcal{P}.
		$$
		By the order on nested families, this gives
		$$
		\mu_{\theta}^*(\Gamma)^f
		\leq
		\mu_{\theta^f}^*(\Gamma^f)
		\quad \text{in } \NF(\mathcal{P},\mathcal{A}).
		$$
		
		If $f$ is surjective, then $f(\theta^f(k)) = \theta(f(k))$, so the two intersections coincide for every $k \in \mathcal{P}$. Since a torsion pair is determined by its torsion-free class, the resulting nested families are equal.
		
		(4) Write
		$$
		\mu_{\delta}(\Gamma)
		=
		\{(\overline{\mathcal{T}_j}, \overline{\mathcal{F}_j})\}_{j \in \mathcal{Q}}
		$$
		and
		$$
		\mu_{\delta^f}(\Gamma^f)
		=
		\{(\overline{\mathcal{T}'_k}, \overline{\mathcal{F}'_k})\}_{k \in \mathcal{P}}.
		$$
		For every $k \in \mathcal{P}$,
		$$
		\overline{\mathcal{T}_{f(k)}}
		=
		\mathcal{G}_{\Gamma}^{\mathrm{op}}(\delta(f(k)))
		=
		\bigcap\limits_{j \in \delta(f(k))} \mathcal{T}_j
		$$
		and
		$$
		\overline{\mathcal{T}'_k}
		=
		\mathcal{G}_{\Gamma^f}^{\mathrm{op}}(\delta^f(k))
		=
		\bigcap\limits_{l \in \delta^f(k)} \mathcal{T}_{f(l)}.
		$$
		As in (3), the inclusion $f(\delta^f(k)) \subseteq \delta(f(k))$ gives
		$$
		\overline{\mathcal{T}_{f(k)}}
		\subseteq
		\overline{\mathcal{T}'_k}.
		$$
		Since the order on nested families is opposite to pointwise inclusion of their torsion classes, we obtain
		$$
		\mu_{\delta^f}(\Gamma^f)
		\leq
		\mu_{\delta}(\Gamma)^f
		\quad \text{in } \NF(\mathcal{P},\mathcal{A}).
		$$
		If $f$ is surjective, the intersections coincide, and the resulting nested families are equal.
	\end{proof}
	
	\begin{cor}
		Let $\mathcal{P}$ and $\mathcal{Q}$ be Alexandrov spaces. If $f:\mathcal{P}\longrightarrow\mathcal{Q}$ is a homeomorphism, then the pullback maps
		$$
		f^*:\Rep(\mathcal{Q}, \mathcal{A})
		\longrightarrow
		\Rep(\mathcal{P}, \mathcal{A})
		$$
		and
		$$
		f^*:\Rep^*(\mathcal{Q}, \mathcal{A})
		\longrightarrow
		\Rep^*(\mathcal{P}, \mathcal{A})
		$$
		are homeomorphisms. The component maps
		$$
		(-)^f:\NF(\mathcal{Q},\mathcal{A})
		\longrightarrow
		\NF(\mathcal{P},\mathcal{A})
		\quad \text{and} \quad
		(-)^f:\Sop(\mathcal{Q})
		\longrightarrow
		\Sop(\mathcal{P})
		$$
		are also homeomorphisms.
	\end{cor}
	
	\begin{proof}
		Let $g=f^{-1}:\mathcal{Q}\longrightarrow\mathcal{P}$. By contravariant functoriality,
		$$
		g^*\circ f^*
		=
		(f\circ g)^*
		=
		(\mathrm{id}_{\mathcal{Q}})^*
		$$
		and
		$$
		f^*\circ g^*
		=
		(g\circ f)^*
		=
		(\mathrm{id}_{\mathcal{P}})^*.
		$$
		Thus, $f^*$ and $g^*$ are mutually inverse continuous maps on both configuration spaces.
		
		The component maps on nested families and stratification maps likewise preserve their respective orders and have inverses given by pullback along $g$. Hence, they are homeomorphisms.
	\end{proof}
	
	There is a forgetful functor
	$$
	I:\Strat(\mathcal{A})\longrightarrow\Alex
	$$
	that sends $(\mathcal{P}, M_{\bullet})$ to $\mathcal{P}$ and each morphism
	$f:(\mathcal{P}, M_{\bullet})\longrightarrow(\mathcal{Q}, M'_{\bullet})$
	to its underlying continuous map $f:\mathcal{P}\longrightarrow\mathcal{Q}$.
	This functor is faithful, since morphisms with fixed source and target are determined by their underlying continuous maps.
	
	Composing the contravariant configuration functors with $I$ gives contravariant functors
	$$
	\Rep(-,\mathcal{A}):\Strat(\mathcal{A})\longrightarrow\Alex
	\quad \text{and} \quad
	\Rep^*(-,\mathcal{A}):\Strat(\mathcal{A})\longrightarrow\Alex,
	$$
	for which we retain the same notation. They assign to $(\mathcal{P}, M_{\bullet})$ the spaces $\Rep(\mathcal{P},\mathcal{A})$ and $\Rep^*(\mathcal{P},\mathcal{A})$, respectively, and act on morphisms by pullback along the underlying continuous maps.
	
	\begin{teo}
		Let $f:(\mathcal{P}, M_\bullet)\longrightarrow(\mathcal{Q}, M'_\bullet)$ be a morphism in $\Strat(\mathcal{A})$ whose underlying continuous map is surjective. Let $(\delta, \Gamma) \in \Rep(\mathcal{Q},\mathcal{A})$ and $(\theta, \Gamma) \in \Rep^*(\mathcal{Q},\mathcal{A})$. The following statements hold:
		
		\begin{enumerate}
			\item If $M'_{\bullet} \in \mathcal{M}_{\theta}(\Gamma)$, then
			$M_{\bullet} \in \mathcal{M}_{\theta^f}(\Gamma^f)$, and the same underlying continuous map defines a morphism
			$$
			f:(\mathcal{P}, \mathfrak{F}(M_{\bullet}))
			\longrightarrow
			(\mathcal{Q}, \mathfrak{F}'(M'_{\bullet}))
			$$
			in $\Strat(\mathcal{A})$. Here, $\mathfrak{F}$ and $\mathfrak{F}'$ are the stratum functors associated with $(\theta^f, \Gamma^f)$ and $(\theta, \Gamma)$, respectively.
			
			\item If $M'_{\bullet} \in \mathcal{N}_{\delta}(\Gamma)$, then
			$M_{\bullet} \in \mathcal{N}_{\delta^f}(\Gamma^f)$, and the same underlying continuous map defines a morphism
			$$
			f:(\mathcal{P}, \mathfrak{T}(M_{\bullet}))
			\longrightarrow
			(\mathcal{Q}, \mathfrak{T}'(M'_{\bullet}))
			$$
			in $\Strat(\mathcal{A})$. Here, $\mathfrak{T}$ and $\mathfrak{T}'$ are the substratum functors associated with $(\delta^f, \Gamma^f)$ and $(\delta, \Gamma)$, respectively.
		\end{enumerate}
		
		In either case, if the original morphism is a homeomorphism, then so is the induced morphism.
	\end{teo}
	
	\begin{proof}
		(1) Write
		$$
		\Gamma
		=
		\{(\mathcal{T}_j, \mathcal{F}_j)\}_{j \in \mathcal{Q}},
		\qquad
		\mu^*_{\theta}(\Gamma)
		=
		\{(\overline{\mathcal{T}_j}, \overline{\mathcal{F}_j})\}_{j \in \mathcal{Q}},
		$$
		and
		$$
		\mu_{\theta^f}^*(\Gamma^f)
		=
		\{(\overline{\mathcal{T}'_k}, \overline{\mathcal{F}'_k})\}_{k \in \mathcal{P}}.
		$$
		Since $f$ is surjective, Theorem \ref{ngiyaphila} gives
		$$
		\mu_{\theta^f}^*(\Gamma^f)
		=
		\mu_{\theta}^*(\Gamma)^f.
		$$
		Thus, for every $k \in \mathcal{P}$,
		$$
		(\overline{\mathcal{T}'_k}, \overline{\mathcal{F}'_k})
		=
		(\overline{\mathcal{T}_{f(k)}}, \overline{\mathcal{F}_{f(k)}}).
		$$
		In terms of the associated sheaves, the equality of torsion-free classes is
		$$
		\mathcal{G}_{\Gamma^f}(\theta^f(k))
		=
		\mathcal{G}_{\Gamma}(\theta(f(k))).
		$$
		
		By the definition of a morphism in $\Strat(\mathcal{A})$,
		$M_k \cong M'_{f(k)}$ for every $k \in \mathcal{P}$. Since
		$M'_{\bullet} \in \mathcal{M}_{\theta}(\Gamma)$ and $M'_{\bullet}$ is proper, we have
		$$
		M'_{f(k)} \neq 0,
		\qquad
		M'_{f(k)} \in \mathcal{T}_{f(k)},
		\qquad
		M'_{f(k)} \notin \overline{\mathcal{T}_{f(k)}}.
		$$
		These conditions are preserved under isomorphism. Together with the equality of the mutated torsion pairs, they imply
		$M_{\bullet} \in \mathcal{M}_{\theta^f}(\Gamma^f)$.
		
		The objects $\mathfrak{F}_k(M_{\bullet})$ and
		$\mathfrak{F}'_{f(k)}(M'_{\bullet})$ are therefore the torsion-free quotients of isomorphic objects with respect to the same torsion pair. Functoriality of the torsion-free quotient gives
		$$
		\mathfrak{F}_k(M_{\bullet})
		\cong
		\mathfrak{F}'_{f(k)}(M'_{\bullet})
		\quad \text{for every } k \in \mathcal{P}.
		$$
		By Lemma \ref{lesma126}, both resulting graded objects are proper. Hence, the underlying map $f$ defines the asserted morphism in $\Strat(\mathcal{A})$.
		
		(2) The proof is dual, using the equality
		$$
		\mu_{\delta^f}(\Gamma^f)
		=
		\mu_{\delta}(\Gamma)^f
		$$
		and the functoriality of torsion subobjects.
		
		In both cases, the induced morphism has the same underlying continuous map as the original morphism. It is therefore a homeomorphism whenever the original morphism is a homeomorphism.
	\end{proof}
	
	\subsection{Semicompatibility and Compatibility under Pullback}
	
	We next show that pullback preserves semicompatibility and compatibility along arbitrary morphisms in $\Strat(\mathcal{A})$, without a surjectivity assumption. Consequently, the assignments
	$$
	(\mathcal{P},M_{\bullet}) \longmapsto \mathbf{M}(M_{\bullet})
	\quad \text{and} \quad
	(\mathcal{P},M_{\bullet}) \longmapsto \mathbf{M}^*(M_{\bullet})
	$$
	define contravariant subfunctors of $\Rep^*(-,\mathcal{A})$. The analogous assignments involving $\mathbf{N}(M_{\bullet})$ and $\mathbf{N}^*(M_{\bullet})$ define contravariant subfunctors of $\Rep(-,\mathcal{A})$.
	
	\begin{teo}\label{thisisfor}
		There are contravariant functors
		$$
		\mathbf{M}(-),\ \mathbf{M}^{*}(-),\
		\mathbf{N}(-),\ \mathbf{N}^{*}(-):
		\Strat(\mathcal{A})\longrightarrow\Alex
		$$
		that assign to each object $(\mathcal{P},M_{\bullet})$ the spaces
		$$
		\mathbf{M}(M_{\bullet}),\quad
		\mathbf{M}^{*}(M_{\bullet}),\quad
		\mathbf{N}(M_{\bullet}),\quad
		\mathbf{N}^{*}(M_{\bullet}),
		$$
		respectively, and to each morphism
		$f:(\mathcal{P},M_{\bullet})\longrightarrow(\mathcal{Q},M'_{\bullet})$
		the corresponding restrictions of the pullback map $f^*$.
		
		More precisely, the following statements hold:
		\begin{enumerate}
			\item Pullback of dual configurations restricts to continuous maps
			$$
			f^*:\mathbf{M}(M'_{\bullet})\longrightarrow\mathbf{M}(M_{\bullet})
			\quad \text{and} \quad
			f^*:\mathbf{M}^{*}(M'_{\bullet})\longrightarrow\mathbf{M}^{*}(M_{\bullet}).
			$$
			The inclusions define subfunctors
			$$
			\mathbf{M}^{*}(-)
			\hookrightarrow
			\mathbf{M}(-)
			\hookrightarrow
			\Rep^*(-,\mathcal{A}).
			$$
			
			\item Pullback of configurations restricts to continuous maps
			$$
			f^*:\mathbf{N}(M'_{\bullet})\longrightarrow\mathbf{N}(M_{\bullet})
			\quad \text{and} \quad
			f^*:\mathbf{N}^{*}(M'_{\bullet})\longrightarrow\mathbf{N}^{*}(M_{\bullet}).
			$$
			The inclusions define subfunctors
			$$
			\mathbf{N}^{*}(-)
			\hookrightarrow
			\mathbf{N}(-)
			\hookrightarrow
			\Rep(-,\mathcal{A}).
			$$
		\end{enumerate}
	\end{teo}
	
	\begin{proof}
		(1) Let $f:(\mathcal{P},M_{\bullet})\longrightarrow(\mathcal{Q},M'_{\bullet})$ be a morphism in $\Strat(\mathcal{A})$. Then $M_k\cong M'_{f(k)}$ for every $k\in\mathcal{P}$.
		
		Consider $(\theta,\Gamma)\in\mathbf{M}(M'_{\bullet})$, and write
		$$
		\Gamma=\{(\mathcal{T}_j,\mathcal{F}_j)\}_{j\in\mathcal{Q}},
		\qquad
		\mu^*_{\theta}(\Gamma)
		=
		\{(\overline{\mathcal{T}_j},\overline{\mathcal{F}_j})\}_{j\in\mathcal{Q}},
		$$
		and
		$$
		\mu^*_{\theta^f}(\Gamma^f)
		=
		\{(\widehat{\mathcal{T}}_k,\widehat{\mathcal{F}}_k)\}_{k\in\mathcal{P}}.
		$$
		By Theorem \ref{ngiyaphila}(3),
		$$
		\mu^*_{\theta}(\Gamma)^f
		\leq
		\mu^*_{\theta^f}(\Gamma^f)
		\quad \text{in } \NF(\mathcal{P},\mathcal{A}).
		$$
		Since this order is defined by pointwise inclusion of torsion-free classes, the inequality means that
		$$
		\overline{\mathcal{F}_{f(k)}}\subseteq\widehat{\mathcal{F}}_k
		\quad \text{for every } k\in\mathcal{P},
		$$
		or, equivalently,
		$$
		\widehat{\mathcal{T}}_k\subseteq\overline{\mathcal{T}_{f(k)}}
		\quad \text{for every } k\in\mathcal{P}.
		$$
		
		Since $M'_{\bullet}\in\mathcal{M}_{\theta}(\Gamma)$ and $M'_{\bullet}$ is proper, we have
		$M'_{f(k)}\in\mathcal{T}_{f(k)}$ and
		$M'_{f(k)}\notin\overline{\mathcal{T}_{f(k)}}$.
		Using $M_k\cong M'_{f(k)}$, we obtain
		$$
		M_k\in\mathcal{T}_{f(k)}
		\quad \text{and} \quad
		M_k\notin\widehat{\mathcal{T}}_k
		$$
		for every $k\in\mathcal{P}$. Since $M_{\bullet}$ is proper, these conditions show that
		$M_{\bullet}\in\mathcal{M}_{\theta^f}(\Gamma^f)$.
		Thus,
		$$
		f^*(\theta,\Gamma)
		=
		(\theta^f,\Gamma^f)
		\in
		\mathbf{M}(M_{\bullet}).
		$$
		
		If, in addition, $(\theta,\Gamma)\in\mathbf{M}^{*}(M'_{\bullet})$, then
		$M'_{f(k)}\in\overline{\mathcal{F}_{f(k)}}$ for every $k\in\mathcal{P}$. Consequently,
		$$
		M_k\in\overline{\mathcal{F}_{f(k)}}\subseteq\widehat{\mathcal{F}}_k,
		$$
		so $M_{\bullet}\in\mathcal{M}_{\theta^f}^{*}(\Gamma^f)$. Therefore,
		$$
		f^*(\theta,\Gamma)\in\mathbf{M}^{*}(M_{\bullet}).
		$$
		This proves that both restrictions are well defined.
		
		The restricted maps are continuous because the spaces carry the subspace topologies and the ambient pullback map is continuous. The identities
		$$
		(\mathrm{id}_{\mathcal{P}})^*=\mathrm{id}
		\quad \text{and} \quad
		(g\circ f)^*=f^*\circ g^*
		$$
		are inherited from $\Rep^*(-,\mathcal{A})$. Moreover, the spaces $\mathbf{M}^{*}(M_{\bullet})$ and $\mathbf{M}(M_{\bullet})$ are non-empty by Proposition \ref{tkajasf}. Hence, these assignments define contravariant functors with values in $\Alex$.
		
		Finally, the inclusions
		$$
		\mathbf{M}^{*}(M_{\bullet})
		\hookrightarrow
		\mathbf{M}(M_{\bullet})
		\hookrightarrow
		\Rep^*(\mathcal{P},\mathcal{A})
		$$
		commute with pullback, since all the maps are restrictions of the same ambient map. They therefore define natural transformations whose components are subspace inclusions, proving the subfunctor assertions.
		
		(2) For configurations, Theorem \ref{ngiyaphila}(4) gives
		$$
		\mu_{\delta^f}(\Gamma^f)
		\leq
		\mu_{\delta}(\Gamma)^f
		\quad \text{in } \NF(\mathcal{P},\mathcal{A}).
		$$
		Writing
		$$
		\mu_{\delta}(\Gamma)
		=
		\{(\overline{\mathcal{T}_j},\overline{\mathcal{F}_j})\}_{j\in\mathcal{Q}},
		\qquad
		\mu_{\delta^f}(\Gamma^f)
		=
		\{(\widehat{\mathcal{T}}_k,\widehat{\mathcal{F}}_k)\}_{k\in\mathcal{P}},
		$$
		we obtain
		$$
		\widehat{\mathcal{F}}_k
		\subseteq
		\overline{\mathcal{F}_{f(k)}}
		\quad \text{and} \quad
		\overline{\mathcal{T}_{f(k)}}
		\subseteq
		\widehat{\mathcal{T}}_k
		\quad \text{for every } k\in\mathcal{P}.
		$$
		If $M'_{\bullet}\in\mathcal{N}_{\delta}(\Gamma)$, then
		$$
		M_k\in\mathcal{F}_{f(k)}
		\quad \text{and} \quad
		M_k\notin\widehat{\mathcal{F}}_k,
		$$
		so $M_{\bullet}\in\mathcal{N}_{\delta^f}(\Gamma^f)$.
		If $M'_{\bullet}\in\mathcal{N}_{\delta}^{*}(\Gamma)$, we also have
		$$
		M_k\in\overline{\mathcal{T}_{f(k)}}\subseteq\widehat{\mathcal{T}}_k,
		$$
		which gives $M_{\bullet}\in\mathcal{N}_{\delta^f}^{*}(\Gamma^f)$.
		The continuity, functoriality, and naturality assertions follow as in (1), using $\Rep(-,\mathcal{A})$. The spaces involved are again non-empty.
	\end{proof}
	
	\subsection{Reductions of Stratified Objects}
	
	We now remove repetitions of isomorphic objects at equivalent indices. This construction identifies two indices only when they are equivalent in the specialization pre-order and carry isomorphic objects.
	
	Let $M_{\bullet} = (M_k)_{k \in \mathcal{P}}$ be a proper graded object. For each $k \in \mathcal{P}$, set
	$$
	[k]
	:=
	\{j \in \mathcal{P} \mid j \sim k \text{ and } M_j \cong M_k\},
	$$
	and let
	$$
	\mathcal{P}' := \{[k] \mid k \in \mathcal{P}\}.
	$$
	Equip $\mathcal{P}'$ with the pre-order defined by
	$$
	[j] \leq [k]
	\quad \Longleftrightarrow \quad
	j \leq k \text{ in } \mathcal{P},
	$$
	and with its associated Alexandrov topology. As verified below, this is the quotient topology induced by the map
	$$
	q:\mathcal{P}\longrightarrow\mathcal{P}',
	\qquad
	q(k)=[k].
	$$
	
	Choose a section $f:\mathcal{P}'\longrightarrow\mathcal{P}$ of $q$, so that $f([k])\in[k]$ for every $[k]\in\mathcal{P}'$, and define
	$$
	M'_{\bullet}=(M'_{[k]})_{[k]\in\mathcal{P}'},
	\qquad
	M'_{[k]}:=M_{f([k])}.
	$$
	Such a section exists by the axiom of choice. We call $(\mathcal{P}',M'_{\bullet})$ a \textbf{reduction} of $M_{\bullet}$\index{graded object!reduction of $M_{\bullet}$|textbf}.
	
	The space $\mathcal{P}'$ need not be $T_0$: equivalent indices carrying non-isomorphic objects remain distinct. In Example~\ref{exem83}, $M_{\bullet}^{2}$ is not reduced, and $M_{\bullet}^{3}$ is a reduction of $M_{\bullet}^{2}$. The object $M_{\bullet}^{1}$ is reduced because its two isomorphic components occur at inequivalent indices. The object $M_{\bullet}^{5}$ shown below is also reduced because its two distinct equivalent indices carry the non-isomorphic modules $P(2)$ and $S(2)$.
	
	
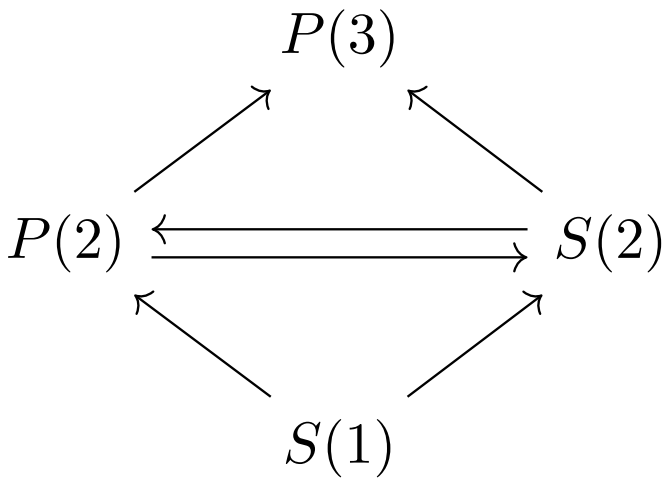
\[\begin{tikzcd}[column sep=scriptsize]
		& {M^5_{\bullet}} & \\
		& {P(3)} \\
		{P(2)} && {S(2)} \\
		& {S(1)}
		\arrow[from=3-1, to=2-2]
		\arrow[shift right, from=3-1, to=3-3]
		\arrow[from=3-3, to=2-2]
		\arrow[shift right, from=3-3, to=3-1]
		\arrow[from=4-2, to=3-1]
		\arrow[from=4-2, to=3-3]
	\end{tikzcd}\]
	
	The next proposition shows that the resulting graded object is reduced, that the reduction is independent, up to homeomorphism, of the chosen section, and that it preserves the configuration spaces and their semicompatible and compatible subspaces.
	
	\begin{prop}
		Let $\mathcal{P}$ be an Alexandrov space, and let $M_{\bullet} = (M_k)_{k \in \mathcal{P}}$ be a proper graded object. Let $(\mathcal{P}',M'_{\bullet})$ be a reduction of $M_{\bullet}$, with canonical topological quotient
		$$
		q:(\mathcal{P},M_{\bullet})
		\longrightarrow
		(\mathcal{P}',M'_{\bullet}).
		$$
		The following statements hold:
		\begin{enumerate}
			\item The graded object $M'_{\bullet}$ is reduced. Moreover, any two reductions of $M_{\bullet}$ are homeomorphic in $\Strat(\mathcal{A})$.
			
			\item Pullback along $q$ induces homeomorphisms
			$$
			\Rep(\mathcal{P}',\mathcal{A})
			\cong
			\Rep(\mathcal{P},\mathcal{A}),
			\qquad
			\Rep^*(\mathcal{P}',\mathcal{A})
			\cong
			\Rep^*(\mathcal{P},\mathcal{A}),
			$$
			which restrict to homeomorphisms
			$$
			\mathbf{M}(M'_{\bullet})
			\cong
			\mathbf{M}(M_{\bullet}),
			\qquad
			\mathbf{N}(M'_{\bullet})
			\cong
			\mathbf{N}(M_{\bullet}),
			$$
			and
			$$
			\mathbf{M}^{*}(M'_{\bullet})
			\cong
			\mathbf{M}^{*}(M_{\bullet}),
			\qquad
			\mathbf{N}^{*}(M'_{\bullet})
			\cong
			\mathbf{N}^{*}(M_{\bullet}).
			$$
		\end{enumerate}
	\end{prop}
	
	\begin{proof}
		Let $f:\mathcal{P}'\longrightarrow\mathcal{P}$ be the section used to define $M'_{\bullet}$. The pre-order on $\mathcal{P}'$ is well defined because representatives of the same class are equivalent in $\mathcal{P}$. The map $q$ is order-preserving and hence continuous. The section $f$ is also continuous: if $[j]\leq[k]$ in $\mathcal{P}'$, then
		$$
		f([j])\sim j\leq k\sim f([k])
		\quad \text{in } \mathcal{P},
		$$
		so $f([j])\leq f([k])$.
		
		We have
		$$
		q\circ f=\mathrm{id}_{\mathcal{P}'}
		\quad \text{and} \quad
		f(q(k))\sim k
		\quad \text{for every } k\in\mathcal{P}.
		$$
		Since $q$ is continuous and has a continuous section, it is a topological quotient. Indeed, if $q^{-1}(U)$ is open in $\mathcal{P}$, then
		$U=f^{-1}(q^{-1}(U))$ is open in $\mathcal{P}'$.
		
		Moreover, $M_k\cong M'_{q(k)}$ for every $k\in\mathcal{P}$, and
		$M'_{[k]}=M_{f([k])}$ for every $[k]\in\mathcal{P}'$. Thus, both
		$$
		q:(\mathcal{P},M_{\bullet})
		\longrightarrow
		(\mathcal{P}',M'_{\bullet})
		\quad \text{and} \quad
		f:(\mathcal{P}',M'_{\bullet})
		\longrightarrow
		(\mathcal{P},M_{\bullet})
		$$
		are morphisms in $\Strat(\mathcal{A})$.
		
		(1) Suppose that $[j]\sim[k]$ in $\mathcal{P}'$ and that $M'_{[j]}\cong M'_{[k]}$. Then
		$f([j])\sim f([k])$ in $\mathcal{P}$ and
		$M_{f([j])}\cong M_{f([k])}$. By the definition of the classes,
		$$
		[j]=[f([j])]=[f([k])]=[k].
		$$
		Therefore, $M'_{\bullet}$ is reduced.
		
		If another section $g$ of $q$ defines a reduction $M''_{\bullet}$, then
		$$
		M'_{[k]}
		=
		M_{f([k])}
		\cong
		M_{g([k])}
		=
		M''_{[k]}
		$$
		for every $[k]\in\mathcal{P}'$. Hence, the identity map of $\mathcal{P}'$ defines a homeomorphism
		$$
		(\mathcal{P}',M'_{\bullet})
		\longrightarrow
		(\mathcal{P}',M''_{\bullet})
		$$
		in $\Strat(\mathcal{A})$.
		
		(2) Set $h:=f\circ q$. We first show that pullback along $h$ is the identity on both configuration spaces over $\mathcal{P}$.
		
		Let $\Gamma=\{(\mathcal{T}_k,\mathcal{F}_k)\}_{k\in\mathcal{P}}$ be a nested family. Since $h(k)\sim k$ in $\mathcal{P}$, the nesting condition gives
		$$
		\mathcal{T}_{h(k)}=\mathcal{T}_k
		\quad \text{and} \quad
		\mathcal{F}_{h(k)}=\mathcal{F}_k
		$$
		for every $k\in\mathcal{P}$. Thus, $\Gamma^h=\Gamma$.
		
		Now let $\delta\in\Sop(\mathcal{P})$. Since $h(k)\sim k$ and $\delta$ is order-preserving with values in the poset $\Cl(\mathcal{P})$, we have
		$\delta(h(k))=\delta(k)$.
		Every closed subset of $\mathcal{P}$ is a union of equivalence classes for $\sim$. Consequently, $h^{-1}(C)=C$ for every closed subset $C$, and
		$$
		\delta^h(k)
		=
		h^{-1}(\delta(h(k)))
		=
		h^{-1}(\delta(k))
		=
		\delta(k).
		$$
		The same argument applies to a dual stratification map $\theta\in\Sop^*(\mathcal{P})$, since open subsets are also unions of equivalence classes. Thus, $\theta^h=\theta$, proving that $h^*$ is the identity on both configuration spaces.
		
		By Theorem \ref{ngiyaphila}, the pullback maps $q^*$ and $f^*$ are continuous. On each of the configuration spaces over $\mathcal{P}'$, we have
		$$
		f^*\circ q^*
		=
		(q\circ f)^*
		=
		\mathrm{id}.
		$$
		On each of the configuration spaces over $\mathcal{P}$, we have
		$$
		q^*\circ f^*
		=
		(f\circ q)^*
		=
		h^*
		=
		\mathrm{id}.
		$$
		Hence, $q^*$ and $f^*$ are mutually inverse homeomorphisms.
		
		Finally, both $q$ and $f$ are morphisms in $\Strat(\mathcal{A})$. By Theorem \ref{thisisfor}, their pullback maps restrict to continuous maps between the corresponding spaces of semicompatible and compatible configurations. The two composition identities remain valid on these subspaces. Therefore, the restricted maps are also mutually inverse homeomorphisms.
	\end{proof}
	
	\section{Construction of Homological Systems via Torsion Theory}\label{seccc9}
	
	In this section, we extend the connection between stratifying systems and torsion theory established in \cite{ref013} to homological systems indexed by pre-ordered sets. We first show how morphisms and reductions in the category of stratified objects give rise to homological systems. We then use nested families of torsion pairs to construct pre-homological systems from strata and substrata, and show that every pre-homological system arises from both constructions. We also give applications to $\tau$-rigid modules.
	
	From this section onward, we assume that $\mathcal{A}$ is a skeletally small, Hom-finite, $\Bbbk$-linear abelian length category over an algebraically closed field $\Bbbk$. In particular, $\mathcal{A}$ is a Krull--Schmidt category.
	
	\subsection{Pre-Homological Systems}
	
	Homological systems were introduced by O. Mendoza, C. S\'aenz, and C. Xi in \cite{ref025} as a framework for studying collections of modules with homological properties analogous to those of standard modules. They generalize stratifying systems by allowing the indexing set to be pre-ordered rather than totally ordered. The theory was subsequently developed by R. Bautista, E. P\'erez, and L. Salmer\'on in \cite{ref026,ref027}.
	
	We extend the notion of a homological system to abelian length categories, allowing arbitrary pre-ordered indexing sets as in \cite[Definition 3.1]{ref025}, rather than restricting ourselves to the finite case considered in \cite[Definition 1.1]{ref027}. We also introduce pre-homological systems, in which the objects need not be indecomposable or pairwise non-isomorphic.
	
	\begin{deff}
		Let $(\mathcal{P}, \leq)$ be a pre-ordered set, and let $\delta_M \in \Sop(\mathcal{P})$ be the total stratification map. A {\bfseries pre-homological system} in $\mathcal{A}$ is a triple $(\Delta, \mathcal{P}, \leq)$, where $\Delta = \{\Delta(k)\}_{k \in \mathcal{P}}$ is a family of non-zero objects in $\mathcal{A}$ satisfying the following conditions for all $k,j \in \mathcal{P}$:
		\begin{enumerate}
			\item $\Hom_{\mathcal{A}}(\Delta(k), \Delta(j)) = 0$ if $j \in \delta_M(k)$.
			\item $\Ext_{\mathcal{A}}^{1}(\Delta(k), \Delta(j)) = 0$ if $j \in \mathrm{G}_k^{\mathrm{C}}$.
		\end{enumerate}
		If, in addition, the objects $\Delta(k)$ are indecomposable and pairwise non-isomorphic, then $(\Delta, \mathcal{P}, \leq)$ is called a {\bfseries homological system}\index{homological system|textbf}\index{homological system!pre-homological system|textbf}.
	\end{deff}
	
	A homological system indexed by a totally ordered set is called a {\bfseries stratifying system}. When the indexing set is finite and $\mathcal{A}=\modd A$, this recovers Definition \ref{SS}, after identifying the indexing set with $\mathbb{I}_n$ by the unique order-preserving bijection, where $n$ is its cardinality.
	
	We express the orthogonality conditions using $j \in \delta_M(k)$ and $j \in \mathrm{G}_k^{\mathrm{C}}$ rather than the equivalent conditions $k \nleq j$ and $k \nless j$ in $\mathcal{P}$, respectively, to emphasize their topological interpretation. For each $k \in \mathcal{P}$, the Hom- and Ext-vanishing conditions are imposed on the closed subsets $\delta_M(k)$ and $\mathrm{G}_k^{\mathrm{C}}$, respectively. We write $\Delta = \{\Delta(k)\}_{k \in \mathcal{P}}$ for a pre-homological system whenever the indexing pre-order is clear from the context.
	
	We now associate a graded object with each indexed family.
	
	\begin{deff}\label{deff3134}
		Let $\Delta = \{\Delta(k)\}_{k \in \mathcal{P}}$ be a family of non-zero objects in $\mathcal{A}$. We call the object $M^{\Delta}_{\bullet} := (\Delta(k))_{k \in \mathcal{P}}\in \GR_{\mathcal{P}}(\mathcal{A})$ the {\bfseries characteristic object of $\boldsymbol \Delta$}\index{characteristic object|textbf}.
	\end{deff}
	
	A family $\Delta = \{\Delta(k)\}_{k \in \mathcal{P}}$ of non-zero objects in $\mathcal{A}$ is a pre-homological system if and only if its characteristic object $M^{\Delta}_{\bullet}$ is a $\delta_M$-stratified object satisfying $\Ext_{\mathcal{A}}^{1}(\Delta(k), \Delta(j)) = 0$ whenever $j \in \mathrm{G}_k^{\mathrm{C}}$. No reducedness condition is imposed at this stage: isomorphic objects may occur at distinct but equivalent indices.
	
	We shall use the category $\Strat(\mathcal{A})$ and the reduction construction developed in Section \ref{seccc8} to obtain homological systems from pre-homological systems. For this purpose, we first associate with each pre-homological system a proper graded object whose components are indecomposable.
	
	Let $\Delta = \{\Delta(k)\}_{k \in \mathcal{P}}$ be a pre-homological system in $\mathcal{A}$. Recall that $S$ denotes the set of objects of the fixed small skeleton $\mathcal{S}$ of $\mathcal{A}$. Consider the set
	$$
	\mathcal{P}_{\Delta}
	:=
	\{(k,X) \in \mathcal{P}\times S \mid
	X \text{ is indecomposable and } X\vert\Delta(k)\},
	$$
	equipped with the pre-order defined by
	$$
	(k,X) \leqt (j,Y)
	\quad\Longleftrightarrow\quad
	k \leq j \text{ in } \mathcal{P}.
	$$
	
	Since $\mathcal{A}$ is a Krull--Schmidt category and each $\Delta(k)$ is non-zero, the projection
	$$
	p_{\Delta}:\mathcal{P}_{\Delta}\longrightarrow\mathcal{P},
	\qquad
	(k,X)\longmapsto k,
	$$
	is surjective. Moreover, it preserves and reflects the pre-orders and hence induces an order isomorphism
	$$
	\overline{\mathcal{P}_{\Delta}}
	\cong
	\overline{\mathcal{P}}.
	$$
	
	Define the proper graded object
	$$
	\widehat{M}^{\Delta}_{\bullet}
	:=
	(\widehat{M}^{\Delta}_{(k,X)})_{(k,X)\in\mathcal{P}_{\Delta}},
	\qquad
	\widehat{M}^{\Delta}_{(k,X)}:=X.
	$$
	In this way, we obtain an object
	$$
	(\mathcal{P}_{\Delta},\widehat{M}^{\Delta}_{\bullet})
	\in\Strat(\mathcal{A}).
	$$
	
	The resulting graded object need not be reduced, since isomorphic indecomposable objects may occur as direct summands of $\Delta(k)$ and $\Delta(j)$ for distinct equivalent indices $k$ and $j$.
	
	\begin{exem}
		Let $A=\Bbbk Q/J^2$ be the algebra from Example \ref{hp}, and let $\mathcal{P}_2$ be the space from Example \ref{exem83}, with $1<2\sim 3<4$. Consider the indexed family $\Delta = \{\Delta(k)\}_{k \in \mathcal{P}_2}$, where
		$$
		\Delta(1)=S(1),\quad
		\Delta(2)=P(2)^{\oplus 2}\oplus P(3),\quad
		\Delta(3)=P(2),\quad
		\Delta(4)=S(3).
		$$
		For the Hom condition, there are no non-zero morphisms from $P(2)$, $P(3)$, or $S(3)$ to $S(1)$, or from $S(3)$ to either $P(2)$ or $P(3)$. Since $\Ext_A^1(\Delta(i),\Delta(j))=0$ for all $i,j$, the Ext condition also holds, and $\Delta$ is a pre-homological system in $\modd A$.
		
		The two copies of $P(2)$ in $\Delta(2)$ give a single point $(2,P(2))$ of $\mathcal{P}_{\Delta}$. Thus, the points lying over the equivalent indices $2$ and $3$ are
		$$
		(2,P(2)),\qquad (2,P(3)),\qquad (3,P(2)).
		$$
		These three points are equivalent. The following diagrams show the associated graded object and its reduction, with the three points listed above appearing from left to right in the middle row of the first diagram:
		$$
		
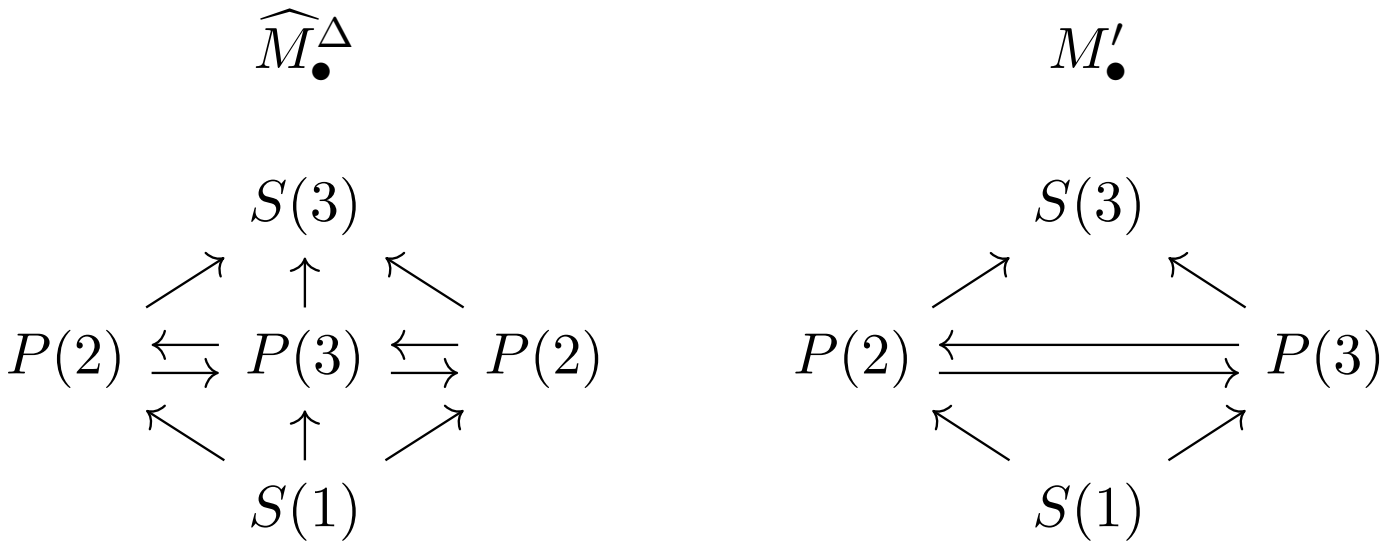
\begin{tikzcd}[column sep=small,row sep=small]
			& {\widehat{M}^{\Delta}_{\bullet}} &&&& {M'_{\bullet}} & \\
			& {S(3)} &&&& {S(3)} & \\
			{P(2)} & {P(3)} & {P(2)} && {P(2)} && {P(3)} \\
			& {S(1)} &&&& {S(1)} &
			\arrow[from=3-1, to=2-2]
			\arrow[from=3-2, to=2-2]
			\arrow[from=3-3, to=2-2]
			\arrow[shift right, from=3-1, to=3-2]
			\arrow[shift right, from=3-2, to=3-1]
			\arrow[shift right, from=3-2, to=3-3]
			\arrow[shift right, from=3-3, to=3-2]
			\arrow[from=4-2, to=3-1]
			\arrow[from=4-2, to=3-2]
			\arrow[from=4-2, to=3-3]
			\arrow[from=3-5, to=2-6]
			\arrow[from=3-7, to=2-6]
			\arrow[shift right, from=3-5, to=3-7]
			\arrow[shift right, from=3-7, to=3-5]
			\arrow[from=4-6, to=3-5]
			\arrow[from=4-6, to=3-7]
		\end{tikzcd}
		$$
		The reduction identifies $(2,P(2))$ and $(3,P(2))$. The point $(2,P(3))$ remains distinct since $P(3)\ncong P(2)$. In particular, the reduced object still has two distinct equivalent indices.
	\end{exem}
	
	The graded object $\widehat{M}^{\Delta}_{\bullet}$ inherits the orthogonality conditions of $\Delta$. More precisely, let $x=(k,X)$ and $y=(j,Y)$ be elements of $\mathcal{P}_{\Delta}$. If $x\npreceq y$, then $k\nleq j$ in $\mathcal{P}$, so
	$$
	\Hom_{\mathcal{A}}
	(\widehat{M}^{\Delta}_{x},\widehat{M}^{\Delta}_{y})
	=
	\Hom_{\mathcal{A}}(X,Y)=0.
	$$
	Similarly, if $x\nprec y$, then $k\nless j$ in $\mathcal{P}$, and hence
	$$
	\Ext_{\mathcal{A}}^{1}
	(\widehat{M}^{\Delta}_{x},\widehat{M}^{\Delta}_{y})
	=
	\Ext_{\mathcal{A}}^{1}(X,Y)=0.
	$$
	Both assertions follow because the corresponding vanishing conditions for $\Delta(k)$ and $\Delta(j)$ pass to direct summands.
	
	In particular, $\widehat{M}^{\Delta}_{\bullet}$ is a $\delta_M$-stratified object with respect to the total stratification map on $\mathcal{P}_{\Delta}$.
	
	The following theorem shows how homological systems can be obtained from morphisms into $(\mathcal{P}_{\Delta},\widehat{M}^{\Delta}_{\bullet})$.
	
	\begin{teo}\label{homological-systems-reduction}
		Let $\Delta = \{\Delta(k)\}_{k \in \mathcal{P}}$ be a pre-homological system in $\mathcal{A}$, and let
		$(\mathcal{P}_{\Delta},\widehat{M}^{\Delta}_{\bullet})$
		be the object of $\Strat(\mathcal{A})$ constructed above. Suppose that there exists a morphism
		$$
		f:(\mathcal{Q},M_{\bullet})
		\longrightarrow
		(\mathcal{P}_{\Delta},\widehat{M}^{\Delta}_{\bullet})
		$$
		in $\Strat(\mathcal{A})$ whose underlying continuous map reflects the pre-orders, that is,
		$$
		f(k)\leqt f(j)
		\quad\Longrightarrow\quad
		k\leq j
		$$
		for all $k,j\in\mathcal{Q}$.
		
		Let $(\mathcal{Q}',M'_{\bullet})$ and $(\mathcal{R},N_{\bullet})$ be reductions of $M_{\bullet}$ and $\widehat{M}^{\Delta}_{\bullet}$, respectively. Then the following statements hold:
		
		\begin{enumerate}
			\item $M'_{\bullet}$ is the characteristic object of a homological system in $\mathcal{A}$ indexed by $\mathcal{Q}'$.
			
			\item The morphism $f$ induces a unique topological embedding
			$$
			f':(\mathcal{Q}',M'_{\bullet})
			\longrightarrow
			(\mathcal{R},N_{\bullet})
			$$
			in $\Strat(\mathcal{A})$ making the following diagram commute:
			\[
			\begin{tikzcd}
				(\mathcal{Q},M_{\bullet})
				\arrow[r,"f"]
				\arrow[d,"q"']
				&
				(\mathcal{P}_{\Delta},\widehat{M}^{\Delta}_{\bullet})
				\arrow[d,"r"]
				\\
				(\mathcal{Q}',M'_{\bullet})
				\arrow[r,"f'"']
				&
				(\mathcal{R},N_{\bullet}),
			\end{tikzcd}
			\]
			where $q$ and $r$ are the canonical topological quotients associated with the respective reductions.
		\end{enumerate}
	\end{teo}
	
	\begin{proof}
		Since $f$ is a morphism in $\Strat(\mathcal{A})$ and its underlying continuous map reflects the pre-orders, we have
		$$
		M_k\cong\widehat{M}^{\Delta}_{f(k)}
		$$
		and
		$$
		k\leq j
		\quad\Longleftrightarrow\quad
		f(k)\leqt f(j)
		$$
		for all $k,j\in\mathcal{Q}$. In particular,
		$$
		k\sim j
		\quad\Longleftrightarrow\quad
		f(k)\sim f(j).
		$$
		
		(1) The components of $M_{\bullet}$ are non-zero and indecomposable, since they are isomorphic to components of $\widehat{M}^{\Delta}_{\bullet}$. Moreover, if $k\nleq j$, then $f(k)\npreceq f(j)$, and therefore
		$$
		\Hom_{\mathcal{A}}(M_k,M_j)
		\cong
		\Hom_{\mathcal{A}}
		(\widehat{M}^{\Delta}_{f(k)},
		\widehat{M}^{\Delta}_{f(j)})
		=0.
		$$
		Similarly, if $k\nless j$, then $f(k)\nprec f(j)$, so
		$$
		\Ext_{\mathcal{A}}^{1}(M_k,M_j)
		\cong
		\Ext_{\mathcal{A}}^{1}
		(\widehat{M}^{\Delta}_{f(k)},
		\widehat{M}^{\Delta}_{f(j)})
		=0.
		$$
		Consequently, $M_{\bullet}$ is the characteristic object of a pre-homological system whose components are indecomposable.
		
		Let $q:\mathcal{Q}\longrightarrow\mathcal{Q}'$ be the canonical topological quotient associated with the reduction. By construction,
		$$
		M'_{[k]}\cong M_k
		$$
		and
		$$
		[k]\leq[j]
		\quad\Longleftrightarrow\quad
		k\leq j
		$$
		for all $k,j\in\mathcal{Q}$. Thus, the components of $M'_{\bullet}$ are also non-zero and indecomposable, and satisfy the same Hom- and Ext-vanishing conditions with respect to the pre-order on $\mathcal{Q}'$.
		
		Furthermore, since $M'_{\bullet}$ is $\delta_M$-stratified, components attached to non-equivalent indices cannot be isomorphic. Since $M'_{\bullet}$ is reduced, components attached to distinct equivalent indices cannot be isomorphic either. Hence, its components are pairwise non-isomorphic.
		
		It follows that the family
		$$
		\Delta'
		:=
		\{\Delta'(x):=M'_x\}_{x\in\mathcal{Q}'}
		$$
		is a homological system whose characteristic object is $M'_{\bullet}$.
		
		(2) By the definition of the reductions, for all $k,j\in\mathcal{Q}$, we have
		$$
		\begin{aligned}
			q(k)=q(j)
			&\Longleftrightarrow
			k\sim j \text{ and } M_k\cong M_j\\
			&\Longleftrightarrow
			f(k)\sim f(j) \text{ and }
			\widehat{M}^{\Delta}_{f(k)}
			\cong
			\widehat{M}^{\Delta}_{f(j)}\\
			&\Longleftrightarrow
			r(f(k))=r(f(j)).
		\end{aligned}
		$$
		Consequently, the assignment
		$$
		f':\mathcal{Q}'\longrightarrow\mathcal{R},
		\qquad
		f'(q(k)):=r(f(k)),
		$$
		defines an injective map satisfying $f'\circ q=r\circ f$.
		
		Moreover, since the canonical topological quotients associated with reductions preserve and reflect the pre-orders, we have
		$$
		\begin{aligned}
			q(k)\leq q(j)
			&\Longleftrightarrow k\leq j\\
			&\Longleftrightarrow f(k)\leqt f(j)\\
			&\Longleftrightarrow r(f(k))\leq r(f(j))\\
			&\Longleftrightarrow f'(q(k))\leq f'(q(j)),
		\end{aligned}
		$$
		where the comparisons are taken in the corresponding indexing spaces. Thus, $f'$ is a topological embedding.
		
		Finally, for every $k\in\mathcal{Q}$, we have
		$$
		M'_{q(k)}
		\cong M_k
		\cong \widehat{M}^{\Delta}_{f(k)}
		\cong N_{r(f(k))}
		=
		N_{f'(q(k))}.
		$$
		Hence, $f'$ defines a morphism in $\Strat(\mathcal{A})$. Its uniqueness follows from the surjectivity of $q$.
	\end{proof}
	
	The hypothesis that the underlying continuous map of $f$ reflects the pre-orders is equivalent to requiring that the induced map
	$$
	\bar{f}:
	\overline{\mathcal{Q}}
	\longrightarrow
	\overline{\mathcal{P}_{\Delta}}
	$$
	be a topological embedding.
	
	In particular, applying Theorem \ref{homological-systems-reduction} to the identity morphism of $(\mathcal{P}_{\Delta},\widehat{M}^{\Delta}_{\bullet})$, we conclude that every reduction of $\widehat{M}^{\Delta}_{\bullet}$ is the characteristic object of a homological system. Since reductions preserve the $T_0$-quotient of the indexing space up to homeomorphism and $\overline{\mathcal{P}_{\Delta}}\cong\overline{\mathcal{P}}$, this construction produces a homological system without changing the partially ordered set of equivalence classes of indices.
	
	If $\Delta$ is already a homological system, then the projection $p_{\Delta}$ is bijective, since each $\Delta(k)$ is indecomposable. As it preserves and reflects the pre-orders, and $\widehat{M}^{\Delta}_{(k,X)}=X\cong\Delta(k)$ for every $(k,X)\in\mathcal{P}_{\Delta}$, it defines a homeomorphism
	$$
	p_{\Delta}:
	(\mathcal{P}_{\Delta},\widehat{M}^{\Delta}_{\bullet})
	\longrightarrow
	(\mathcal{P},M^{\Delta}_{\bullet})
	$$
	in $\Strat(\mathcal{A})$.
	
	\subsection{Pre-Homological Systems and Nested Families of Torsion Pairs}
	
	We now return to the characteristic object of the original pre-homological system and obtain the following consequence of Theorem \ref{galo2}.
	
	\begin{cor}\label{nestedfamilyinducedbystrat2}
		Let $\Delta = \{\Delta(k)\}_{k \in \mathcal{P}}$ be a pre-homological system in $\mathcal{A}$, and let $M_{\bullet}^{\Delta}$ be its characteristic object. Then $M_{\bullet}^{\Delta}$ T-induces a nested family $\Gamma$ and F-induces a distinct nested family $\Gamma'$, both indexed by $\mathcal{P}$, such that $M^{\Delta}_{\bullet}$ belongs to both $\mathcal{M}_{\delta_M^*}^{*}(\Gamma)$ and $\mathcal{N}_{\delta_M}^{*}(\Gamma')$.
	\end{cor}
	
	\begin{proof}
		The characteristic object $M_{\bullet}^{\Delta}$ is $\delta_M$-stratified, so the assertion follows from Theorem \ref{galo2}.
	\end{proof}
	
	A nested family of torsion pairs assigns the same torsion pair to equivalent indices. This does not imply that the objects attached to those indices are isomorphic. The following example shows that distinct objects in a homological system may satisfy a stronger form of indistinguishability: no torsion class contains exactly one of them.

	\begin{exem}
		Assume that $\Bbbk$ is an algebraically closed field of characteristic zero. Let $R$ be the finite-dimensional commutative local $\mathbb{Q}$-algebra of \cite[Theorem 2.1]{ref048}. To obtain an example over an algebraically closed field, as required by our definition, we set $A=\Bbbk\otimes_{\mathbb{Q}}R$. By extension of scalars, $A$ is local with residue field $\Bbbk$ and two-dimensional socle, and $\Ext_A^1(D({}_AA),A_A)=0$. In particular, $A$ is not self-injective.
		
		Let $\mathcal P=\{1,2\}$ with $1\leq 2$ and $2\leq 1$, and set $\Delta(1)=A_A$ and $\Delta(2)=D({}_AA)$. These modules are indecomposable and non-isomorphic. Since the indices are equivalent, the Hom condition is automatic. The remaining $\Ext^1$ groups vanish by projectivity of $\Delta(1)$ and injectivity of $\Delta(2)$. Thus, $\Delta=\{\Delta(1),\Delta(2)\}$ is a homological system in $\modd A$ indexed by $\mathcal P$.
		
		Every non-zero torsion class in $\modd A$ contains the unique simple module as a quotient of one of its objects and hence contains every module by extension closure. Thus, no torsion class, and consequently no nested family of torsion pairs, distinguishes $\Delta(1)$ from $\Delta(2)$.
	\end{exem}
	
	The construction in Theorem \ref{galo2}, applied to the characteristic object of a pre-homological system, yields a nested family whose torsion-free classes distinguish non-equivalent indices. More precisely, the associated continuous map induces a topological embedding of the $T_0$-quotient of the indexing space into the space of torsion-free classes.
	
	In \cite{ref036}, H. Treffinger constructed stratifying systems of infinite size in module categories over $n$-representation infinite algebras. Recall that a finite-dimensional algebra is called {\bfseries $\boldsymbol{\tau}$-tilting finite} if it has only finitely many isomorphism classes of basic $\tau$-tilting modules. The following theorem shows that the $T_0$-quotient of the indexing space of a pre-homological system over a $\tau$-tilting finite algebra is necessarily finite.
	
	\begin{teo}
		Let $\Delta = \{\Delta(k)\}_{k \in \mathcal{P}}$ be a pre-homological system in $\mathcal{A}$, and let $\Gamma = \{(\mathcal{T}_k,\mathcal{F}_k)\}_{k \in \mathcal{P}}$ be the nested family T-induced by its characteristic object. Then the map
		$$
		\begin{array}{rcl}
			\overline{\mathcal{P}} & \longrightarrow & \torf(\mathcal{A})\\
			\bar{k} & \longmapsto & \mathcal{F}_k
		\end{array}
		$$
		is a topological embedding.
		
		In particular, if $\mathcal{A} = \modd A$ for some $\tau$-tilting finite algebra $A$, then
		$$
		|\overline{\mathcal{P}}| \leq |\torf(\modd A)| < \infty.
		$$
		Consequently, every stratifying system in $\modd A$ is finite.
	\end{teo}
	
	\begin{proof}
		By construction, the torsion-free classes of $\Gamma$ are given by
		$$
		\mathcal{F}_k := \{\Delta(l) \mid k \leq l\}^{\bot}
		\qquad \text{for every } k \in \mathcal{P}.
		$$
		Since $\Gamma$ is a nested family, equivalent indices correspond to the same torsion-free class. Thus, the displayed map is well-defined.
		
		We shall show that, for all $j,k \in \mathcal{P}$,
		$$
		j \leq k \quad \Longleftrightarrow \quad \mathcal{F}_j \subseteq \mathcal{F}_k.
		$$
		The forward implication follows from the nesting condition. Conversely, suppose that $j \nleq k$. If $j \leq l$ in $\mathcal{P}$, then $l \nleq k$, since otherwise $j \leq l \leq k$, a contradiction. The Hom-vanishing condition for $\Delta$ therefore gives
		$$
		\Hom_{\mathcal{A}}(\Delta(l),\Delta(k)) = 0.
		$$
		Thus, $\Delta(k) \in \mathcal{F}_j$. On the other hand, $\Delta(k) \notin \mathcal{F}_k$, since its identity morphism is non-zero. Hence, $\mathcal{F}_j \nsubseteq \mathcal{F}_k$.
		
		Consequently, for all $\bar{j},\bar{k} \in \overline{\mathcal{P}}$, we have
		$$
		\bar{j} \leq \bar{k} \quad \Longleftrightarrow \quad \mathcal{F}_j \subseteq \mathcal{F}_k.
		$$
		In particular, the displayed map is injective and identifies the partial order on $\overline{\mathcal{P}}$ with the partial order induced by inclusion on its image. Therefore, it is a topological embedding.
		
		Now, suppose that $\mathcal{A} = \modd A$ for some $\tau$-tilting finite algebra $A$. By \cite[Theorem 3.8]{ref003}, the set $\tors(\modd A)$ is finite. The bijection between torsion classes and torsion-free classes shows that $\torf(\modd A)$ is also finite. Consequently,
		$$
		|\overline{\mathcal{P}}| \leq |\torf(\modd A)| < \infty.
		$$
		Finally, if $\Delta$ is a stratifying system, then $\mathcal{P}$ is totally ordered and hence $\mathcal{P} = \overline{\mathcal{P}}$ up to homeomorphism. Thus, $|\mathcal{P}| < \infty$, so $\Delta$ is finite.
	\end{proof}
	
	\subsection{Construction of Pre-Homological Systems}
	We now extend the construction in \cite[Theorem 4.9]{ref013} to pre-homological systems indexed by arbitrary Alexandrov spaces. We give sufficient conditions for strata and substrata to form such systems and show that every pre-homological system can be recovered by these constructions. When the $T_0$ quotient of the indexing space is totally ordered, the sufficient conditions simplify, yielding an application to $\tau$-rigid modules.
	
	\begin{teo}\label{teoprincipal}
		Let $\mathcal{P}$ be an Alexandrov space, let $\Gamma = \{(\mathcal{T}_k, \mathcal{F}_k)\}_{k \in \mathcal{P}}$ be a nested family of torsion pairs in $\mathcal{A}$, and let $\delta_M$ be the total stratification map. The following statements hold:
		
		\begin{enumerate}
			\item Suppose that $M_{\bullet} = (M_k)_{k \in \mathcal{P}}$ is a non-zero object of $\mathcal{M}_{\delta_M^*}(\Gamma)$ satisfying
			$$
			\Ext_{\mathcal{A}}^{1}(M_k,\mathfrak{F}_j(M_{\bullet})) = 0
			\qquad \text{whenever } j \in \mathrm{G}_k^{\mathrm{C}},
			$$
			and that
			$$
			\Hom_{\mathcal{A}}(\mathfrak{R}_k(M_{\bullet}),\mathfrak{F}_j(M_{\bullet})) = 0
			\qquad \text{whenever } j \in \mathrm{G}_k^{\mathrm{C}}.
			$$
			Then
			$$
			\Delta = \{\mathfrak{F}_k(M_{\bullet})\}_{k \in \mathcal{P}}
			$$
			is a pre-homological system in $\mathcal{A}$.
			
			\item Suppose that $N_{\bullet} = (N_k)_{k \in \mathcal{P}}$ is a non-zero object of $\mathcal{N}_{\delta_M}(\Gamma)$ satisfying
			$$
			\Ext_{\mathcal{A}}^{1}(\mathfrak{T}_k(N_{\bullet}),N_j) = 0
			\qquad \text{whenever } j \in \mathrm{G}_k^{\mathrm{C}},
			$$
			and that
			$$
			\Hom_{\mathcal{A}}(\mathfrak{T}_k(N_{\bullet}),\mathfrak{C}_j(N_{\bullet})) = 0
			\qquad \text{whenever } j \in \mathrm{G}_k^{\mathrm{C}}.
			$$
			Then
			$$
			\Delta' = \{\mathfrak{T}_k(N_{\bullet})\}_{k \in \mathcal{P}}
			$$
			is a pre-homological system in $\mathcal{A}$.
		\end{enumerate}
		
		Here, $\mathfrak{F}$ and $\mathfrak{R}$ are taken with respect to $(\delta_M^*,\Gamma)$, whereas $\mathfrak{T}$ and $\mathfrak{C}$ are taken with respect to $(\delta_M,\Gamma)$.
	\end{teo}
	
	\begin{proof}
		We prove (1); the proof of (2) is dual. Write $\Delta(k) := \mathfrak{F}_k(M_{\bullet})$ for every $k \in \mathcal{P}$ and set
		$$
		\mu_{\delta_M^*}^{*}(\Gamma)
		=
		\{(\overline{\mathcal{T}_k},\overline{\mathcal{F}_k})\}_{k \in \mathcal{P}}.
		$$
		By Lemma \ref{lesma126}, each $\Delta(k)$ is non-zero and belongs to $\mathcal{T}_k \cap \overline{\mathcal{F}_k}$.
		
		We first verify the Hom-vanishing condition. Let $j \in \delta_M(k)$. By the definition of $\delta_M^*$, we have $k \in \delta_M^*(j)$. Recall that $\overline{\mathcal{F}_j}$ is the value of the sheaf $\mathcal{G}_{\Gamma}$ on the open subset $\delta_M^*(j)$. Thus,
		$$
		\Delta(j) \in \overline{\mathcal{F}_j}
		=
		\bigcap\limits_{l \in \delta_M^*(j)} \mathcal{F}_l
		\subseteq \mathcal{F}_k.
		$$
		Since $\Delta(k) \in \mathcal{T}_k$, it follows that
		$$
		\Hom_{\mathcal{A}}(\Delta(k),\Delta(j)) = 0.
		$$
		
		Now let $j \in \mathrm{G}_k^{\mathrm{C}}$, equivalently, $k \nless j$ in $\mathcal{P}$. Consider the canonical short exact sequence
		$$
		0 \longrightarrow \mathfrak{R}_k(M_{\bullet})
		\longrightarrow M_k
		\longrightarrow \Delta(k)
		\longrightarrow 0.
		$$
		Applying $\Hom_{\mathcal{A}}(-,\Delta(j))$ gives the exact sequence
		$$
		\Hom_{\mathcal{A}}(\mathfrak{R}_k(M_{\bullet}),\Delta(j))
		\longrightarrow
		\Ext_{\mathcal{A}}^{1}(\Delta(k),\Delta(j))
		\longrightarrow
		\Ext_{\mathcal{A}}^{1}(M_k,\Delta(j)).
		$$
		The first and last terms vanish by hypothesis. Therefore,
		$$
		\Ext_{\mathcal{A}}^{1}(\Delta(k),\Delta(j)) = 0.
		$$
		Thus, $\Delta$ is a pre-homological system.
	\end{proof}
	The following example illustrates Theorem \ref{teoprincipal} for a pre-order with both equivalent and incomparable indices. We compute the strata of the indecomposable projective modules and obtain a homological system.
	
	\begin{exem}\label{ex:diamond-projective-strata}
		Let $A=\Bbbk Q$, where $Q$ is the quiver
		$$
		\begin{tikzcd}[column sep=small]
			1 \arrow[r] & 2 \arrow[r] & 5 \arrow[r] & 4 & 3 \arrow[l]
		\end{tikzcd}
		$$
		and regard $A$-modules as representations of $Q$ with linear maps in the direction of the arrows. For each vertex $i$, let $S(i)$ denote the corresponding simple module, $P(i)$ its projective cover, and $I(i)$ its injective envelope. With the vertices in the order shown above, let $X$, $Y$, and $Z$ be the following representations:
		$$
		\begin{tikzcd}[column sep=small,row sep=small]
			X\colon & 0 \arrow[r] & \Bbbk \arrow[r,"\mathrm{id}"] & \Bbbk \arrow[r,"\mathrm{id}"] & \Bbbk & \Bbbk \arrow[l,"\mathrm{id}"'] \\
			Y\colon & 0 \arrow[r] & 0 \arrow[r] & \Bbbk \arrow[r,"\mathrm{id}"] & \Bbbk & \Bbbk \arrow[l,"\mathrm{id}"'] \\
			Z\colon & 0 \arrow[r] & \Bbbk \arrow[r,"\mathrm{id}"] & \Bbbk \arrow[r] & 0 & 0 \arrow[l]
		\end{tikzcd}
		$$
		The Auslander--Reiten quiver of $A$ is given by the following diagram, where solid arrows represent irreducible morphisms and dashed arrows indicate the Auslander--Reiten translation:
		$$
		
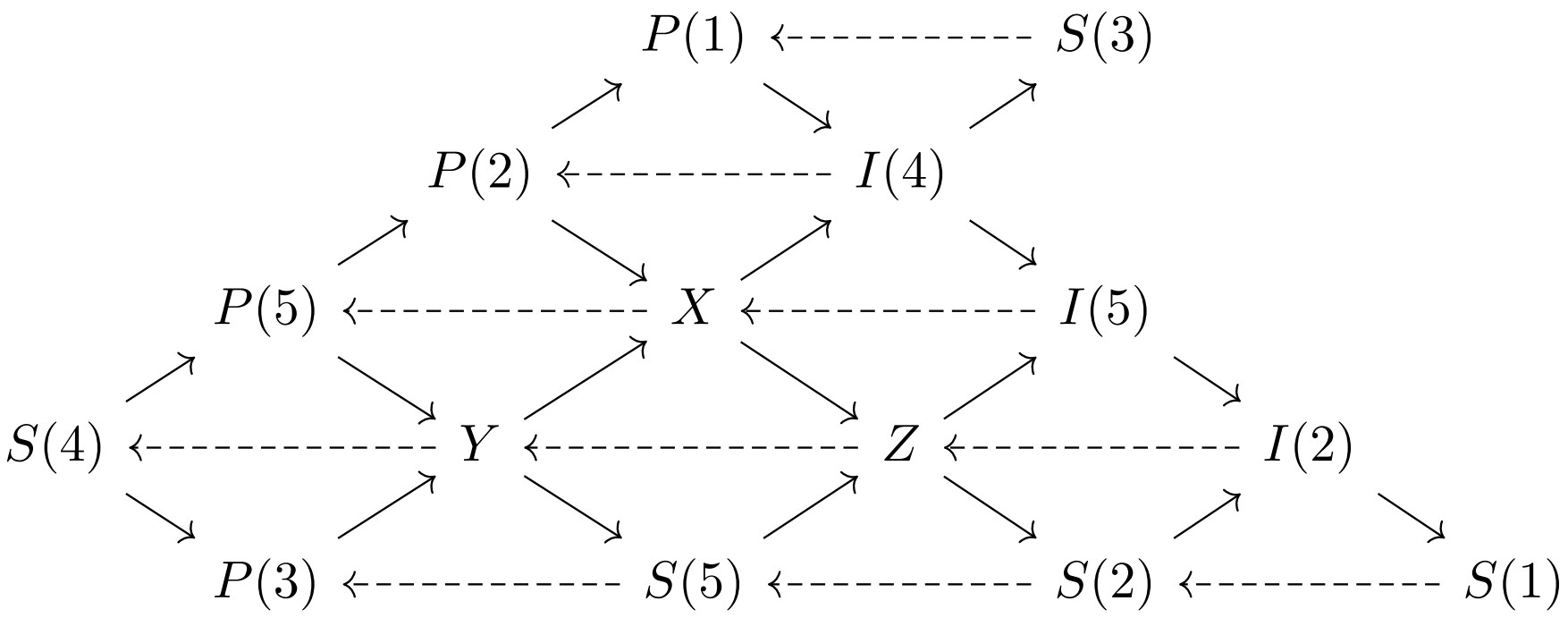
\begin{tikzcd}[column sep=small,row sep=small]
			&&& {P(1)} \arrow[dr]
			&& {S(3)} \arrow[dashed,ll] \\
			&& {P(2)} \arrow[ur] \arrow[dr]
			&& {I(4)} \arrow[ur] \arrow[dr] \arrow[dashed,ll] \\
			& {P(5)} \arrow[ur] \arrow[dr]
			&& {X} \arrow[ur] \arrow[dr] \arrow[dashed,ll]
			&& {I(5)} \arrow[dr] \arrow[dashed,ll] \\
			{S(4)} \arrow[ur] \arrow[dr]
			&& {Y} \arrow[ur] \arrow[dr] \arrow[dashed,ll]
			&& {Z} \arrow[ur] \arrow[dr] \arrow[dashed,ll]
			&& {I(2)} \arrow[dr] \arrow[dashed,ll] \\
			& {P(3)} \arrow[ur]
			&& {S(5)} \arrow[ur] \arrow[dashed,ll]
			&& {S(2)} \arrow[ur] \arrow[dashed,ll]
			&& {S(1)} \arrow[dashed,ll]
		\end{tikzcd}
		$$
		
		Let $\mathcal P=\{1,2,3,4,5\}$ have the pre-order generated by
		$$
		1<2<4,\qquad 1<3<4,\qquad 2\sim5.
		$$
		Consider the family $\Gamma=\{(\mathcal T_k,\mathcal F_k)\}_{k\in\mathcal P}$ given by
		$$
		\begin{array}{c|c|c}
			k & \mathcal T_k & \mathcal F_k\\ \hline
			1
			& \modd A
			& \add 0\\
			2,5
			& \Fac(P(2)\oplus P(5)\oplus P(4))
			& \Fac(S(1)\oplus S(3))\\
			3
			& \Fac(P(3)\oplus P(4))
			& \Fac(I(5)\oplus Z\oplus S(5))\\
			4
			& \Fac(P(4))
			& \Fac(I(5)\oplus Z\oplus S(5)\oplus S(3)).
		\end{array}
		$$
		For each $k$, the torsion class $\mathcal T_k$ is generated by the projectives $P(i)$ with $i\in\mathrm U_k$.
		
		We apply Theorem \ref{teoprincipal} (1) to $M_{\bullet}=(P(k))_{k\in\mathcal P}$. Since $\overline{\mathcal F_k}=\bigcap\limits_{l\nleq k}\mathcal F_l$, the mutated family $\mu_{\delta_M^*}^{*}(\Gamma) = \{(\overline{\mathcal{T}_k},\overline{\mathcal{F}_k})\}_{k \in \mathcal{P}}$ is given by
		$$
		\begin{array}{c|c|c}
			k & \overline{\mathcal T_k} & \overline{\mathcal F_k}\\ \hline
			1
			& \Fac(P(2)\oplus P(3)\oplus P(4)\oplus P(5))
			& \add S(1)\\
			2,5
			& \Fac(P(3)\oplus P(4))
			& \Fac(I(5)\oplus Z\oplus S(5))\\
			3
			& \Fac(P(2)\oplus P(5)\oplus P(4))
			& \Fac(S(1)\oplus S(3))\\
			4
			& \add 0
			& \modd A.
		\end{array}
		$$
		For each $k$, the stratum $\mathfrak F_k(M_{\bullet})$ is the largest quotient of $P(k)$ belonging to $\overline{\mathcal F_k}$. Writing $\Delta(k)=\mathfrak F_k(M_{\bullet})$, we obtain the following canonical short exact sequences
		$$
		0\longrightarrow\mathfrak R_k(M_{\bullet})
		\longrightarrow P(k)
		\longrightarrow\Delta(k)
		\longrightarrow0,
		$$
		with terms given by
		$$
		\begin{array}{c|c|c|c}
			k & \mathfrak R_k(M_{\bullet}) & P(k) & \Delta(k)\\ \hline
			1 & P(2) & P(1) & S(1)\\
			2 & S(4) & P(2) & Z\\
			5 & S(4) & P(5) & S(5)\\
			3 & S(4) & P(3) & S(3)\\
			4 & 0    & P(4) & S(4).
		\end{array}
		$$
		In particular, at the equivalent indices $2$ and $5$, the same torsion-free quotient functor sends $P(2)$ to $Z$ and $P(5)$ to $S(5)$. Since $P(k)\in\mathcal T_k$ and $\Delta(k)\neq0$ for every $k$, we have $M_{\bullet}\in\mathcal M_{\delta_M^*}(\Gamma)$.
		
		It remains to verify the two vanishing conditions of Theorem \ref{teoprincipal} (1). Projectivity gives $\Ext_A^1(P(k),\Delta(j))=0$ for all $k,j\in\mathcal P$. For the Hom condition, the only non-zero kernels in the table are $P(2)$ and $S(4)=P(4)$. Among the strata, only $\Delta(2)=Z$ has a non-zero component at vertex $2$, and only $\Delta(4)=S(4)$ has a non-zero component at vertex $4$. Hence $\Hom_A(\mathfrak R_k(M_{\bullet}),\Delta(j))$ is non-zero precisely for
		$$
		(k,j)\in\{(1,2),(2,4),(5,4),(3,4)\}.
		$$
		In each case $k<j$, so Theorem \ref{teoprincipal} (1) gives a pre-homological system $\Delta$. Since its members are indecomposable and pairwise non-isomorphic, $\Delta$ is a homological system. The existence of a non-zero morphism $\Delta(5)\longrightarrow \Delta(2)$ is consistent with the Hom-vanishing condition, since $5\sim2$.
	\end{exem}
	
	When the $T_0$ quotient of the indexing space is totally ordered, the additional Hom-vanishing conditions in Theorem \ref{teoprincipal} hold automatically.
	
	\begin{cor}\label{totalorderconstruction}
		Let $\mathcal{P}$ be an Alexandrov space such that $\overline{\mathcal{P}}$ is totally ordered, and let $\Gamma$ be a nested family of torsion pairs in $\mathcal{A}$ indexed by $\mathcal{P}$. The following statements hold:
		\begin{enumerate}
			\item If $M_{\bullet} = (M_k)_{k \in \mathcal{P}}$ is a non-zero object of $\mathcal{M}_{\delta_M^*}(\Gamma)$ satisfying
			$$
			\Ext_{\mathcal{A}}^{1}(M_k,\mathfrak{F}_j(M_{\bullet})) = 0
			\qquad \text{whenever } j \in \mathrm{G}_k^{\mathrm{C}},
			$$
			then
			$$
			\Hom_{\mathcal{A}}(\mathfrak{R}_k(M_{\bullet}),\mathfrak{F}_j(M_{\bullet})) = 0
			\qquad \text{whenever } j \in \mathrm{G}_k^{\mathrm{C}}.
			$$
			Consequently, $\{\mathfrak{F}_k(M_{\bullet})\}_{k \in \mathcal{P}}$ is a pre-homological system in $\mathcal{A}$.
			
			\item If $N_{\bullet} = (N_k)_{k \in \mathcal{P}}$ is a non-zero object of $\mathcal{N}_{\delta_M}(\Gamma)$ satisfying
			$$
			\Ext_{\mathcal{A}}^{1}(\mathfrak{T}_k(N_{\bullet}),N_j) = 0
			\qquad \text{whenever } j \in \mathrm{G}_k^{\mathrm{C}},
			$$
			then
			$$
			\Hom_{\mathcal{A}}(\mathfrak{T}_k(N_{\bullet}),\mathfrak{C}_j(N_{\bullet})) = 0
			\qquad \text{whenever } j \in \mathrm{G}_k^{\mathrm{C}}.
			$$
			Consequently, $\{\mathfrak{T}_k(N_{\bullet})\}_{k \in \mathcal{P}}$ is a pre-homological system in $\mathcal{A}$.
		\end{enumerate}
	\end{cor}
	
	\begin{proof}
		We prove (1); the proof of (2) is dual. Write
		$$
		\mu_{\delta_M^*}^{*}(\Gamma)
		=
		\{(\overline{\mathcal{T}_k},\overline{\mathcal{F}_k})\}_{k \in \mathcal{P}}.
		$$
		Let $j \in \mathrm{G}_k^{\mathrm{C}}$. Then $k \nless j$ in $\mathcal{P}$, or equivalently, $\bar{k} \nless \bar{j}$ in $\overline{\mathcal{P}}$. Since $\overline{\mathcal{P}}$ is totally ordered, we obtain $\bar{j} \leq \bar{k}$ in $\overline{\mathcal{P}}$, and hence $j \leq k$ in $\mathcal{P}$.
		
		The mutated family $\mu_{\delta_M^*}^{*}(\Gamma)$ is nested, so
		$$
		\mathfrak{R}_k(M_{\bullet}) \in \overline{\mathcal{T}_k}
		\subseteq \overline{\mathcal{T}_j},
		\qquad
		\mathfrak{F}_j(M_{\bullet}) \in \overline{\mathcal{F}_j}.
		$$
		The required Hom-vanishing follows from the torsion pair $(\overline{\mathcal{T}_j},\overline{\mathcal{F}_j})$. Theorem \ref{teoprincipal} now gives the conclusion.
	\end{proof}
	
	The proof of Corollary \ref{totalorderconstruction} shows that the additional Hom-vanishing conditions in Theorem \ref{teoprincipal} hold whenever $j \leq k$ in $\mathcal{P}$, even if $\overline{\mathcal{P}}$ is not totally ordered. Thus, these conditions need only be verified for incomparable indices. The following example shows that they cannot be omitted in general.
	
	\begin{exem}\label{ex:reject-vanishing}
		Let $A = \Bbbk Q$, where $Q$ is the quiver
		$$
		1 \longleftarrow 2.
		$$
		Let $\mathcal{P} = \{1,2\}$ be the discrete Alexandrov space and consider the proper graded object
		$$
		M_{\bullet} = (P(1),P(2)).
		$$
		The nested family $\Gamma = \{(\mathcal{T}_k,\mathcal{F}_k)\}_{k \in \mathcal{P}}$ T-induced by $M_{\bullet}$ is given by
		$$
		\mathcal{T}_k = \Fac(P(k))
		\quad \text{and} \quad
		\mathcal{F}_k = P(k)^{\bot}
		$$
		for every $k \in \mathcal{P}$.
		
		Since $\delta_M^*(1) = \{2\}$ and $\delta_M^*(2) = \{1\}$, the dual mutation $\mu_{\delta_M^*}^{*}(\Gamma)$ interchanges the two torsion pairs. Note that
		$$
		P(1) \in \mathcal{T}_1 \setminus \mathcal{T}_2
		\quad \text{and} \quad
		P(2) \in \mathcal{T}_2 \setminus \mathcal{T}_1.
		$$
		Thus, $M_{\bullet} \in \mathcal{M}_{\delta_M^*}(\Gamma)$, and we have
		$$
		\begin{array}{ll}
			\mathfrak{F}_1(M_{\bullet}) \cong S(1), &
			\mathfrak{R}_1(M_{\bullet}) = 0, \\
			\mathfrak{F}_2(M_{\bullet}) \cong S(2), &
			\mathfrak{R}_2(M_{\bullet}) \cong S(1).
		\end{array}
		$$
		
		Since both components of $M_{\bullet}$ are projective, we have
		$$
		\Ext_A^1(M_k,\mathfrak{F}_j(M_{\bullet})) = 0
		$$
		for all $k,j \in \mathcal{P}$. However,
		$$
		\Ext_A^1(\mathfrak{F}_2(M_{\bullet}),\mathfrak{F}_1(M_{\bullet}))
		\cong \Ext_A^1(S(2),S(1))
		\cong \Bbbk.
		$$
		Hence, $\{\mathfrak{F}_k(M_{\bullet})\}_{k \in \mathcal{P}}$ is not a pre-homological system. Moreover,
		$$
		\Hom_A(\mathfrak{R}_2(M_{\bullet}),\mathfrak{F}_1(M_{\bullet}))
		\cong \End_A(S(1))
		\cong \Bbbk.
		$$
		This shows that the additional Hom-vanishing condition in Theorem \ref{teoprincipal} (1) cannot be omitted in general.
	\end{exem}
	
	The following corollary extends \cite[Corollary 5.4]{ref013} to finite Alexandrov spaces whose $T_0$ quotients are totally ordered.
	
	\begin{cor}
		Let $\mathcal{P}$ be a finite Alexandrov space such that $\overline{\mathcal{P}}$ is totally ordered. Let $M$ be a non-zero basic $\tau$-rigid $A$-module with a decomposition
		$$
		M = \bigoplus_{k \in \mathcal{P}} M_k
		$$
		into non-zero modules satisfying
		$$
		M_k \notin \Fac\left(\bigoplus_{k < j} M_j\right)
		\qquad \text{for every } k \in \mathcal{P}.
		$$
		Here and below, comparisons between indices are taken in $\mathcal{P}$. Set $M_{\bullet} := (M_k)_{k \in \mathcal{P}}$ and let $\delta_M$ be the total stratification map.
		
		Then $M_{\bullet}$ T-induces the nested family
		$$
		\Gamma =
		\left\{
		\left(
		\Fac\left(\bigoplus_{k \leq j} M_j\right),
		\left(\bigoplus_{k \leq j} M_j\right)^{\bot}
		\right)
		\right\}_{k \in \mathcal{P}},
		$$
		and $M_{\bullet} \in \mathcal{M}_{\delta_M^*}(\Gamma)$ satisfies
		$$
		\Ext_A^1(M_k,\mathfrak{F}_j(M_{\bullet})) = 0
		\qquad \text{whenever } j \in \mathrm{G}_k^{\mathrm{C}}.
		$$
		
		For each $k \in \mathcal{P}$, set
		$$
		V_k := \bigoplus_{k < j} M_j,
		$$
		and let $f_k^{+}$ denote the torsion-free functor associated with the torsion pair $(\Fac(V_k), V_k^{\bot})$. Then
		$$
		\Delta = \{\Delta(k) := f_k^{+}(M_k)\}_{k \in \mathcal{P}}
		$$
		is a pre-homological system in $\modd A$. If, in addition, each $M_k$ is indecomposable and $\Delta(k) \not\cong \Delta(l)$ whenever $k \sim l$ and $k \neq l$, then $\Delta$ is a homological system.
	\end{cor}
	
	\begin{proof}
		Every direct summand $V$ of $M$ is $\tau$-rigid, so $\Fac(V)$ is a torsion class. Consequently,
		$$
		\mathsf{T}(\{M_j \mid k \leq j\})
		=
		\Fac\left(\bigoplus_{k \leq j} M_j\right).
		$$
		If $i \leq k$ in $\mathcal{P}$, then every index $j$ satisfying $k \leq j$ also satisfies $i \leq j$. Thus, the torsion class indexed by $k$ is contained in the one indexed by $i$. It follows that $\Gamma$ is the nested family T-induced by $M_{\bullet}$.
		
		Since $\overline{\mathcal{P}}$ is totally ordered, we have
		$$
		\delta_M^*(k) = \{j \in \mathcal{P} \mid k < j\}.
		$$
		Write $\Gamma = \{(\mathcal{T}_k,\mathcal{F}_k)\}_{k \in \mathcal{P}}$ and
		$$
		\mu_{\delta_M^*}^{*}(\Gamma)
		=
		\{(\overline{\mathcal{T}_k},\overline{\mathcal{F}_k})\}_{k \in \mathcal{P}}.
		$$
		The class $\overline{\mathcal{F}_k}$ is the value of the sheaf $\mathcal{G}_{\Gamma}$ on the open subset $\delta_M^*(k)$. The corresponding torsion class is
		$$
		\overline{\mathcal{T}_k}
		=
		\mathsf{T}\left(\bigcup_{k < j}\mathcal{T}_j\right)
		=
		\Fac(V_k).
		$$
		Indeed, if $k < j$ and $j \leq l$ in $\mathcal{P}$, then $k < l$. Hence, $\mathcal{T}_j \subseteq \Fac(V_k)$ whenever $k < j$. Conversely, every summand $M_j$ occurring in the definition of $V_k$ belongs to $\mathcal{T}_j$. Since $\Fac(V_k)$ is a torsion class, these observations give the asserted equality. The equality also holds when there is no $j > k$, in which case both sides are $\add 0$. Therefore,
		$$
		\overline{\mathcal{F}_k} = V_k^{\bot}
		\qquad \text{and} \qquad
		\mathfrak{F}_k(M_{\bullet}) = f_k^{+}(M_k).
		$$
		
		By assumption, $M_k \notin \Fac(V_k) = \overline{\mathcal{T}_k}$, while $M_k$ is non-zero and belongs to $\mathcal{T}_k$. Thus,
		$$
		M_{\bullet} \in \mathcal{M}_{\delta_M^*}(\Gamma).
		$$
		
		Since $M$ is $\tau$-rigid, it is Ext-projective in $\Fac(M)$, as is each direct summand $M_k$; see \cite[Proposition 2.2]{ref013}. Moreover, $\mathfrak{F}_j(M_{\bullet})$ is a quotient of $M_j$ and therefore belongs to $\Fac(M)$. Consequently,
		$$
		\Ext_A^1(M_k,\mathfrak{F}_j(M_{\bullet})) = 0
		\qquad \text{for all } k,j \in \mathcal{P}.
		$$
		Corollary \ref{totalorderconstruction} therefore shows that $\Delta$ is a pre-homological system.
		
		Finally, suppose that each $M_k$ is indecomposable. Since $M_k \oplus V_k$ is $\tau$-rigid and $M_k \notin \Fac(V_k)$, \cite[Lemma 2.4]{ref013} implies that $\Delta(k)$ is non-zero and indecomposable. The Hom-vanishing condition prevents objects at non-equivalent indices from being isomorphic. Together with the assumed non-isomorphism at distinct equivalent indices, this shows that $\Delta$ is a homological system.
	\end{proof}
	
	The dual statement for $\tau^{-}$-rigid modules and substrata follows by duality.
	
	We now establish a converse to Theorem \ref{teoprincipal}: every pre-homological system can be obtained by the stratum construction in that theorem. The following result extends \cite[Theorem 4.10]{ref013}.
	
	\begin{teo}
		Let $\Delta = \{\Delta(k)\}_{k \in \mathcal{P}}$ be a pre-homological system in $\mathcal{A}$. Then the following statements hold:
		\begin{enumerate}
			\item There exist a nested family $\Gamma$ indexed by $\mathcal{P}$ and a non-zero object $M_{\bullet} = (M_k)_{k \in \mathcal{P}} \in \mathcal{M}_{\delta_M^*}(\Gamma)$ satisfying
			$$
			\Ext_{\mathcal{A}}^{1}(M_k,\mathfrak{F}_j(M_{\bullet})) = 0
			\qquad \text{whenever } j \in \mathrm{G}_k^{\mathrm{C}},
			$$
			such that
			$$
			\Delta(k) \cong \mathfrak{F}_k(M_{\bullet})
			\qquad \text{for every } k \in \mathcal{P},
			$$
			and
			$$
			\Hom_{\mathcal{A}}(\mathfrak{R}_k(M_{\bullet}),\mathfrak{F}_j(M_{\bullet})) = 0
			\qquad \text{whenever } j \in \mathrm{G}_k^{\mathrm{C}}.
			$$
			
			\item There exist a nested family $\Gamma'$ indexed by $\mathcal{P}$ and a non-zero object $N_{\bullet} = (N_k)_{k \in \mathcal{P}} \in \mathcal{N}_{\delta_M}(\Gamma')$ satisfying
			$$
			\Ext_{\mathcal{A}}^{1}(\mathfrak{T}_k(N_{\bullet}),N_j) = 0
			\qquad \text{whenever } j \in \mathrm{G}_k^{\mathrm{C}},
			$$
			such that
			$$
			\Delta(k) \cong \mathfrak{T}_k(N_{\bullet})
			\qquad \text{for every } k \in \mathcal{P},
			$$
			and
			$$
			\Hom_{\mathcal{A}}(\mathfrak{T}_k(N_{\bullet}),\mathfrak{C}_j(N_{\bullet})) = 0
			\qquad \text{whenever } j \in \mathrm{G}_k^{\mathrm{C}}.
			$$
		\end{enumerate}
		In both cases, the graded object may be chosen to be the characteristic object $M_{\bullet}^{\Delta}$.
	\end{teo}
	
	\begin{proof}
		We prove (1); the proof of (2) is dual. Set $M_{\bullet} := M_{\bullet}^{\Delta}$. Since $M_{\bullet}$ is $\delta_M$-stratified, Theorem \ref{galo2} shows that it T-induces the nested family
		$$
		\Gamma =
		\{(\mathsf{T}(\{\Delta(j) \mid k \leq j\}),\{\Delta(j) \mid k \leq j\}^{\bot})\}_{k \in \mathcal{P}},
		$$
		and that $M_{\bullet} \in \mathcal{M}_{\delta_M^*}^{*}(\Gamma)$. Here, the comparisons $k \leq j$ are taken in $\mathcal{P}$. Since $M_{\bullet}$ is compatible with $(\delta_M^*,\Gamma)$, its canonical torsion-free quotients are isomorphisms. Consequently,
		$$
		\mathfrak{F}_k(M_{\bullet}) \cong \Delta(k)
		\qquad \text{and} \qquad
		\mathfrak{R}_k(M_{\bullet}) = 0
		$$
		for every $k \in \mathcal{P}$.
		
		Since $\Delta$ is a pre-homological system, we have
		$$
		\Ext_{\mathcal{A}}^{1}(M_k,\mathfrak{F}_j(M_{\bullet}))
		\cong
		\Ext_{\mathcal{A}}^{1}(\Delta(k),\Delta(j))
		=
		0
		\qquad \text{whenever } j \in \mathrm{G}_k^{\mathrm{C}}.
		$$
		The required Hom-vanishing follows from $\mathfrak{R}(M_{\bullet}) = 0_{\bullet}$.
	\end{proof}
	
	\section{Filtered Categories Associated with Homological Systems}\label{subsec:filtered-objects}
	
	Let $\Delta$ be a homological system. We study how a compatible nested family of torsion pairs determines subcategories of $\mathcal F(\Delta)$ by intersecting its torsion and torsion-free classes with $\mathcal F(\Delta)$. We show that exact equivalences identifying the indexed systems preserve these intersections and describe their inclusion relations in terms of the indexing space.
	
	In \cite{ref025}, O. Mendoza, C. S\'aenz, and C. Xi showed that every finite homological system $\Delta$ in $\modd A$ gives rise to a pre-standardly stratified algebra $B$ with standard modules $\Delta'$ and an exact equivalence
	$$
	\mathcal F(\Delta)\simeq\mathcal F(\Delta').
	$$
	Here, the categories of filtered modules carry the exact structures inherited from $\modd A$ and $\modd B$, respectively. This equivalence allows the filtered category of a homological system to be studied through standard modules over another algebra.
	
	We use the projective version of this construction, obtained by applying \cite[Propositions 3.13 and 3.15]{ref025} to the homological system induced by the standard duality $D$ on the opposite algebra, with the reversed pre-order. By \cite[Theorem 3.12 and Corollary 3.19]{ref025}, the category $\mathcal F(\Delta)$ has only finitely many isomorphism classes of indecomposable Ext-projective objects. Let $W$ be the direct sum of one representative of each such class. With our convention of working with right modules, set $B:=\End_A(W)$. Note that $B$ need not be connected.
	
	The functor $\Phi:=\Hom_A(W,-)$, with the right $B$-action given by precomposition, restricts to an exact equivalence
	$$
	\Phi:\mathcal F(\Delta)\longrightarrow\mathcal F(\Delta'),
	$$
	where $\Delta'(k)=\Phi(\Delta(k))$.
	
	We have shown that a homological system induces nested families of torsion pairs in its ambient category. It is therefore natural to ask which parts of this torsion-theoretic information are preserved by an equivalence between filtered categories. Although $\Hom_A(W,-)$ is defined on all of $\modd A$, the equivalence above concerns only the filtered categories. An ambient torsion class containing a filtered module may also contain quotients outside the filtered category, and an ambient torsion-free class may contain subobjects outside it. Such objects are not part of the equivalence under consideration.
	
	We therefore study the intersections of ambient torsion and torsion-free classes with the filtered category. These intersections record which filtered objects belong to each class, together with the inclusion relations between the resulting subcategories. Arbitrary ambient torsion classes need not give corresponding intersections under an exact equivalence. For nested families compatible with the indexed homological systems, however, the intersections are determined by the systems and the order on their indices. Consequently, they are preserved by exact equivalences identifying the indexed systems.
	
	The associated sheaves extend this description from individual indices to closed and open subsets of the indexing space. Under the respective compatibility conditions, closed subsets determine intersections of torsion classes, while open subsets determine intersections of torsion-free classes. For finite intersections, the inclusion relations between the resulting subcategories recover the Hoare and Smyth orders on finite antichains of the quotient indexing space. Thus, these orders describe precisely the inclusion relations between the resulting intersections with the filtered category.
	
	We first illustrate why arbitrary ambient torsion classes cannot be transported in this way. We then return to homological systems in the standing setting of $\mathcal A$ and prove the assertions above under the corresponding compatibility conditions. 
	
	\begin{exem}\label{ex:ambient-torsion-traces}
		Let $A=\Bbbk Q$, where $Q$ is the quiver
		$$
		1\longleftarrow2.
		$$
		Write $P_A(i)$ and $S_A(i)$ for the indecomposable projective and simple modules at vertex $i$, respectively. 
		
		First consider the one-element stratifying system $\Theta=\{P_A(2)\}$. Since $P_A(2)$ is projective and $\End_A(P_A(2))\cong \Bbbk$, we have
		$$
		\mathcal F(\Theta)=\add P_A(2),
		\qquad
		\Hom_A(P_A(2),-):\mathcal F(\Theta)\xrightarrow{\sim}\modd \Bbbk.
		$$
		Every torsion class $\mathcal T$ in $\modd A$ containing $P_A(2)$ also contains its simple top $S_A(2)$. Thus, $\mathcal T$ contains at least two non-isomorphic indecomposable modules, whereas $\modd \Bbbk$ has only one up to isomorphism. Nevertheless,
		$$
		S_A(2)\notin\mathcal F(\Theta),
		\qquad
		\mathcal T\cap\mathcal F(\Theta)=\add P_A(2),
		$$
		and this intersection corresponds to $\modd \Bbbk$. The ambient torsion class therefore contains information outside the filtered category.
		
		A larger stratifying system over the same algebra shows that even the realization of a subcategory as an intersection with an ambient torsion class need not be preserved. The family
		$$
		\Delta=\{\Delta(1):=P_A(2),\ \Delta(2):=S_A(2)\},
		$$
		indexed by $\{1,2\}$ with $1<2$, is a stratifying system, since
		$$
		\Hom_A(S_A(2),P_A(2))=0
		$$
		and
		$$
		\Ext_A^1(P_A(2)\oplus S_A(2),P_A(2)\oplus S_A(2))=0.
		$$
		Consequently, every $\Delta$-filtration splits, so
		$$
		\mathcal F(\Delta)=\add(P_A(2)\oplus S_A(2)).
		$$
		Every object of this category is therefore Ext-projective in $\mathcal F(\Delta)$.
		
		Set
		$$
		W:=P_A(2)\oplus S_A(2),
		\qquad
		B:=\End_A(W).
		$$
		Since
		$$
		\End_A(P_A(2))\cong \Bbbk,
		\qquad
		\End_A(S_A(2))\cong \Bbbk,
		$$
		and
		$$
		\Hom_A(P_A(2),S_A(2))\cong \Bbbk,
		\qquad
		\Hom_A(S_A(2),P_A(2))=0,
		$$
		the algebra $B$ is isomorphic to $A$ after a suitable labeling of its vertices. With this labeling, the equivalence $\Phi=\Hom_A(W,-)$ satisfies
		$$
		\Phi(P_A(2))\cong P_B(1),
		\qquad
		\Phi(S_A(2))\cong P_B(2).
		$$
		Thus, the corresponding standard system is
		$$
		\Delta'=\{\Delta'(1):=P_B(1),\ \Delta'(2):=P_B(2)\},
		$$
		and
		$$
		\mathcal F(\Delta')=\add(P_B(1)\oplus P_B(2)).
		$$
		
		Every torsion class in $\modd A$ containing $P_A(2)$ also contains $S_A(2)$, since the latter is a quotient of the former. In contrast,
		$$
		\mathcal{T}':=\add P_B(1)
		$$
		is a torsion class in $\modd B$ containing $\Phi(P_A(2))$ but not $\Phi(S_A(2))$: the module $P_B(1)$ is simple and projective.
		
		In particular, there is no torsion class $\mathcal T$ in $\modd A$ such that
		$$
		\Phi(\mathcal T\cap\mathcal F(\Delta))
		=
		\mathcal{T}'\cap\mathcal F(\Delta'),
		$$
		where the image is understood up to isomorphism. Such an equality would force $P_A(2)\in\mathcal T$ and $S_A(2)\notin\mathcal T$.
		
		Moreover, the torsion class $\add S_A(2)$ is contained in $\mathcal F(\Delta)$, but its image under $\Phi$ is $\add P_B(2)$, which is not a torsion class in $\modd B$: it does not contain the quotient $S_B(2)$ of $P_B(2)$.
	\end{exem}
	
	For nested families compatible with the homological systems, both the torsion and torsion-free intersections are determined by the indexed systems. The following theorem identifies these intersections. 
	
	\begin{teo}\label{prop:compatible-torsion-intersections}
		Let $\Delta=\{\Delta(k)\}_{k\in\mathcal P}$ be a homological system in $\mathcal A$, let $\Gamma=\{(\mathcal T_k,\mathcal F_k)\}_{k\in\mathcal P}$ be a nested family of torsion pairs, and let $\delta_M$ be the total stratification map on $\mathcal P$. Then the following statements hold:
		\begin{enumerate}
			\item If $M^\Delta_\bullet\in\mathcal M_{\delta_M^*}^{*}(\Gamma)$, then, for every $k\in\mathcal P$,
			$$
			\begin{aligned}
				\mathcal T_k\cap\mathcal F(\Delta)
				&=\mathcal F(\{\Delta(i)\mid i\in\mathrm U_k\}),\\
				\mathcal F_k\cap\mathcal F(\Delta)
				&=\mathcal F(\{\Delta(i)\mid i\notin\mathrm U_k\}).
			\end{aligned}
			$$
			
			\item If $M^\Delta_\bullet\in\mathcal N_{\delta_M}^{*}(\Gamma)$, then, for every $k\in\mathcal P$,
			$$
			\begin{aligned}
				\mathcal T_k\cap\mathcal F(\Delta)
				&=\mathcal F(\{\Delta(i)\mid i\notin\mathrm F_k\}),\\
				\mathcal F_k\cap\mathcal F(\Delta)
				&=\mathcal F(\{\Delta(i)\mid i\in\mathrm F_k\}).
			\end{aligned}
			$$
		\end{enumerate}
	\end{teo}
	
	\begin{proof}
		We first establish a general observation. Let $U\subseteq\mathcal P$ be an upper subset and put $D=\mathcal P\setminus U$. Suppose that $(\mathcal T,\mathcal F)$ is a torsion pair such that
		$$
		\Delta(i)\in\mathcal T\quad\text{for }i\in U,
		\qquad
		\Delta(j)\in\mathcal F\quad\text{for }j\in D.
		$$
		We claim that
		$$
		\begin{aligned}
			\mathcal T\cap\mathcal F(\Delta)
			&=\mathcal F(\{\Delta(i)\mid i\in U\}),\\
			\mathcal F\cap\mathcal F(\Delta)
			&=\mathcal F(\{\Delta(j)\mid j\in D\}).
		\end{aligned}
		$$
		
		If $i\in U$ and $j\in D$, then $i\not\leq j$. The homological-system axioms therefore give
		$$
		\Ext^1_{\mathcal A}(\Delta(i),\Delta(j))=0.
		$$
		Induction on filtration length yields
		$$
		\Ext^1_{\mathcal A}(\Delta(i),L)=0
		$$
		for every $i\in U$ and every $L\in\mathcal F(\{\Delta(j)\mid j\in D\})$.
		
		We show that every $N\in\mathcal F(\Delta)$ admits a short exact sequence
		$$
		0\longrightarrow N_U\longrightarrow N\longrightarrow N_D\longrightarrow0
		$$
		with
		$$
		\begin{aligned}
			N_U&\in\mathcal F(\{\Delta(i)\mid i\in U\}),\\
			N_D&\in\mathcal F(\{\Delta(j)\mid j\in D\}).
		\end{aligned}
		$$
		We argue by induction on the length of a $\Delta$-filtration. The assertion holds for $N=0$. For the induction step, choose a short exact sequence
		$$
		0\longrightarrow L\longrightarrow N\longrightarrow\Delta(k)\longrightarrow0
		$$
		and a sequence
		$$
		0\longrightarrow L_U\longrightarrow L\longrightarrow L_D\longrightarrow0
		$$
		provided by induction. If $k\in D$, take $N_U=L_U$ and $N_D=N/L_U$. If $k\in U$, the sequence
		$$
		0\longrightarrow L_D\longrightarrow N/L_U
		\longrightarrow\Delta(k)\longrightarrow0
		$$
		splits. Choose a retraction $r:N/L_U\longrightarrow L_D$ of the inclusion $L_D\longrightarrow N/L_U$, and let $q:N\longrightarrow N/L_U$ be the quotient map. Set $N_U=\ker(r\circ q)$ and $N_D=L_D$. Since $r\circ q$ is an epimorphism, $N/N_U\cong L_D$, and $q$ induces a short exact sequence
		$$
		0\longrightarrow L_U\longrightarrow N_U\longrightarrow\ker r\longrightarrow0,
		$$
		where $\ker r\cong\Delta(k)$ by the splitting. Since $\mathcal T$ and $\mathcal F$ are closed under extensions, $N_U\in\mathcal T$ and $N_D\in\mathcal F$. Thus, the sequence constructed above is the canonical torsion sequence of $N$. In particular, $N\in\mathcal T$ if and only if $N_D=0$, and $N\in\mathcal F$ if and only if $N_U=0$. Together with the filtrations of $N_U$ and $N_D$, this proves the claim.
		
		(1) Write
		$$
		\mu_{\delta_M^*}^{*}(\Gamma)
		=
		\{(\overline{\mathcal T_i},\overline{\mathcal F_i})\}_{i\in\mathcal P}.
		$$
		Compatibility gives
		$$
		\Delta(i)\in\mathcal T_i\cap\overline{\mathcal F_i},
		\qquad
		\overline{\mathcal F_i}
		=
		\bigcap_{j\not\leq i}\mathcal F_j.
		$$
		Fix $k\in\mathcal P$. If $i\in\mathrm U_k$, then $k\leq i$, so
		$$
		\Delta(i)\in\mathcal T_i\subseteq\mathcal T_k.
		$$
		If $i\notin\mathrm U_k$, then $k\not\leq i$, so
		$$
		\Delta(i)\in\overline{\mathcal F_i}\subseteq\mathcal F_k.
		$$
		Apply the claim with $U=\mathrm U_k$.
		
		(2) The proof follows by duality.
		
	\end{proof}
	
	Thus, these intersections are independent of the choice of a compatible nested family, provided that the same compatibility condition is used. They are also preserved by exact equivalences identifying the indexed homological systems.
	
	\begin{teo}\label{teo:equivalence-torsion-intersections}
		Let $\Delta=\{\Delta(k)\}_{k\in\mathcal P}$ and $\Delta'=\{\Delta'(l)\}_{l\in\mathcal P'}$ be homological systems in $\mathcal A$ and $\mathcal A'$, respectively. Suppose that there exist a homeomorphism $h:\mathcal P\longrightarrow\mathcal P'$ and an exact equivalence
		$$
		\Phi:\mathcal F(\Delta)\longrightarrow\mathcal F(\Delta')
		$$
		such that $\Phi(\Delta(k))\cong\Delta'(h(k))$ for every $k\in\mathcal P$.
		
		Let $\Gamma=\{(\mathcal T_k,\mathcal F_k)\}_{k\in\mathcal P}$ and $\Gamma'=\{(\mathcal T'_l,\mathcal F'_l)\}_{l\in\mathcal P'}$ be nested families in $\mathcal A$ and $\mathcal A'$, respectively, and let $\delta_M$ and $\delta'_M$ be the total stratification maps on $\mathcal P$ and $\mathcal P'$, respectively. Assume that either
		$$
		M^\Delta_\bullet\in\mathcal M_{\delta_M^*}^{*}(\Gamma)
		\qquad\text{and}\qquad
		M^{\Delta'}_\bullet\in\mathcal M_{(\delta'_M)^*}^{*}(\Gamma'),
		$$
		or
		$$
		M^\Delta_\bullet\in\mathcal N_{\delta_M}^{*}(\Gamma)
		\qquad\text{and}\qquad
		M^{\Delta'}_\bullet\in\mathcal N_{\delta'_M}^{*}(\Gamma').
		$$
		Then, for every $k\in\mathcal P$,
		$$
		\begin{aligned}
			\Phi(\mathcal T_k\cap\mathcal F(\Delta))
			&=\mathcal T'_{h(k)}\cap\mathcal F(\Delta'),\\
			\Phi(\mathcal F_k\cap\mathcal F(\Delta))
			&=\mathcal F'_{h(k)}\cap\mathcal F(\Delta'),
		\end{aligned}
		$$
		where images are understood up to isomorphism.
	\end{teo}
	
	\begin{proof}
		Applying $\Phi$ and an exact quasi-inverse to filtrations gives
		$$
		\Phi\bigl(\mathcal F(\{\Delta(i)\mid i\in J\})\bigr)
		=
		\mathcal F(\{\Delta'(h(i))\mid i\in J\})
		$$
		for every $J\subseteq\mathcal P$. Since $h$ preserves and reflects the pre-orders,
		$$
		h(\mathrm U_k)=\mathrm U_{h(k)},
		\qquad
		h(\mathrm F_k)=\mathrm F_{h(k)}.
		$$
		The assertions follow from Theorem \ref{prop:compatible-torsion-intersections}.
	\end{proof}
	
	The same compatibility conditions determine the intersections of the sheaf values with the filtered category. Closed subsets index intersections of torsion classes, while open subsets index intersections of torsion-free classes.
	
	\begin{cor}\label{cor:compatible-sheaf-values}
		Let $\Delta=\{\Delta(k)\}_{k\in\mathcal P}$ be a homological system in $\mathcal A$, let $\Gamma=\{(\mathcal T_k,\mathcal F_k)\}_{k\in\mathcal P}$ be a nested family of torsion pairs, and let $\delta_M$ be the total stratification map on $\mathcal P$. Then the following statements hold:
		\begin{enumerate}
			\item Suppose that $M^\Delta_\bullet\in\mathcal M_{\delta_M^*}^{*}(\Gamma)$. For every open subset $U\subseteq\mathcal P$, set
			$$
			\mathcal F_U
			:=
			\mathcal G_\Gamma(U)
			=
			\bigcap_{k\in U}\mathcal F_k.
			$$
			Then
			$$
			\begin{aligned}
				{}^\bot\mathcal F_U\cap\mathcal F(\Delta)
				&=\mathcal F(\{\Delta(i)\mid i\in U\}),\\
				\mathcal F_U\cap\mathcal F(\Delta)
				&=\mathcal F(\{\Delta(i)\mid i\notin U\}).
			\end{aligned}
			$$
			
			\item Suppose that $M^\Delta_\bullet\in\mathcal N_{\delta_M}^{*}(\Gamma)$. For every closed subset $F\subseteq\mathcal P$, set
			$$
			\mathcal T_F
			:=
			\mathcal G_\Gamma^{\mathrm{op}}(F)
			=
			\bigcap_{k\in F}\mathcal T_k.
			$$
			Then
			$$
			\begin{aligned}
				\mathcal T_F\cap\mathcal F(\Delta)
				&=\mathcal F(\{\Delta(i)\mid i\notin F\}),\\
				\mathcal T_F^\bot\cap\mathcal F(\Delta)
				&=\mathcal F(\{\Delta(i)\mid i\in F\}).
			\end{aligned}
			$$
		\end{enumerate}
		Here, a closed subset of $\mathcal P$ is viewed as an open subset of $\mathcal P^{\mathrm{op}}$ when evaluating $\mathcal G_\Gamma^{\mathrm{op}}$.
	\end{cor}
	
	\begin{proof}
		(1) If $i\notin U$ and $k\in U$, then $k\not\leq i$, since $U$ is open. By compatibility, $\Delta(i)\in\mathcal F_k$. Hence,
		$$
		\Delta(i)\in\mathcal F_U
		\qquad\text{for }i\notin U.
		$$
		If $i\in U$, then $\mathcal F_U\subseteq\mathcal F_i$, so
		$$
		\Delta(i)\in\mathcal T_i\subseteq{}^\bot\mathcal F_U.
		$$
		
		Apply the general observation in the proof of Theorem \ref{prop:compatible-torsion-intersections} to the torsion pair $({}^\bot\mathcal F_U,\mathcal F_U)$ and the upper subset $U$.
		
		(2) The statement follows from the dual argument.
		
	\end{proof}
	
	Compatibility therefore determines the intersections of all these sheaf values with $\mathcal F(\Delta)$, not only those indexed by individual points. Under the hypotheses of Theorem \ref{teo:equivalence-torsion-intersections}, the corresponding intersections for $F$ and $h(F)$, or for $U$ and $h(U)$, are preserved by the exact equivalence. This does not identify the ambient sheaf values themselves.

	The order relations between these intersections can also be recovered from the indexed system. For finite intersections, the relevant orders are the Hoare and Smyth orders. We use their finite-subset versions, including the empty subset, and equip the resulting posets with their Alexandrov topologies.
	
	\begin{deff}\label{def:finite-hoare-smyth}
		Let $\pi:\mathcal P\longrightarrow\overline{\mathcal P}$ be the quotient map. For $E\subseteq\overline{\mathcal P}$, write
		$$
		{\downarrow}E:=\{x\in\overline{\mathcal P}\mid x\leq e\text{ for some }e\in E\},$$ 
		$$
		{\uparrow}E:=\{x\in\overline{\mathcal P}\mid e\leq x\text{ for some }e\in E\}.
		$$
		The {\bfseries finite Hoare space of $\boldsymbol{\overline{\mathcal P}}$}\index{Hoare space|textbf}, denoted by $\mathcal H_{\mathrm{fin}}(\overline{\mathcal P})$, is the set of finite antichains in $\overline{\mathcal P}$, including $\varnothing$, with the order
		$$
		E\leq_{\mathrm H}F
		\quad\Longleftrightarrow\quad
		{\downarrow}E\subseteq{\downarrow}F.
		$$
		The {\bfseries finite Smyth space of $\boldsymbol{\overline{\mathcal P}}$}\index{Smyth space|textbf}, denoted by $\mathcal S_{\mathrm{fin}}(\overline{\mathcal P})$, has the same underlying set, with the order
		$$
		E\leq_{\mathrm S}F
		\quad\Longleftrightarrow\quad
		{\uparrow}E\supseteq{\uparrow}F.
		$$
		Both spaces carry the Alexandrov topology determined by their respective orders.
	\end{deff}
	
	These are the $T_0$ quotients of the finite subsets of $\overline{\mathcal P}$ with the Hoare and Smyth pre-orders, respectively; see \cite[Proposition 11.1.1]{ref045} for the descriptions of these pre-orders by downward and upward closures. More explicitly, a finite subset $J$ has the same downward closure as $\max J$ and the same upward closure as $\min J$. Each finite antichain is the set of maximal elements of its downward closure and the set of minimal elements of its upward closure. Consequently, these representatives are unique, and both displayed relations are partial orders. The empty antichain is the least element of $\mathcal H_{\mathrm{fin}}(\overline{\mathcal P})$ and the greatest element of $\mathcal S_{\mathrm{fin}}(\overline{\mathcal P})$.
	
	For a finite antichain $E$, set
	$$
	\mathrm{F}_E:=\pi^{-1}({\downarrow}E),
	\qquad
	\mathrm{U}_E:=\pi^{-1}({\uparrow}E).
	$$
	Thus, $\mathrm{F}_E$ is closed and $\mathrm{U}_E$ is open in $\mathcal P$. Retaining the notation of Corollary \ref{cor:compatible-sheaf-values}, put
	$$
	\mathcal T_{\mathrm{F}_E}:=\mathcal G_\Gamma^{\mathrm{op}}(\mathrm{F}_E),
	\qquad
	\mathcal F_{\mathrm{U}_E}:=\mathcal G_\Gamma(\mathrm{U}_E).
	$$
	For each $e\in E$, choose $k_e\in\mathcal P$ with $\pi(k_e)=e$. The nesting condition gives
	$$
	\mathcal T_{\mathrm{F}_E}=\bigcap_{e\in E}\mathcal T_{k_e},
	\qquad
	\mathcal F_{\mathrm{U}_E}=\bigcap_{e\in E}\mathcal F_{k_e}.
	$$
	For example, if $k\in \mathrm{F}_E$, then $k\leq k_e$ for some $e\in E$, so $\mathcal T_{k_e}\subseteq\mathcal T_k$; the reverse inclusion between the intersections follows because each $k_e$ belongs to $\mathrm{F}_E$. The argument for $\mathrm{U}_E$ is analogous. These expressions are independent of the representatives. Both empty intersections are $\mathcal A$.
	
	\begin{teo}\label{teo:hoare-smyth-intersections}
		Let $\Delta=\{\Delta(k)\}_{k\in\mathcal P}$ be a homological system in $\mathcal A$, let $\Gamma=\{(\mathcal T_k,\mathcal F_k)\}_{k\in\mathcal P}$ be a nested family of torsion pairs, and let $\delta_M$ be the total stratification map on $\mathcal P$.
		\begin{enumerate}
			\item Suppose that $M^\Delta_\bullet\in\mathcal M_{\delta_M^*}^{*}(\Gamma)$. For every $E\in\mathcal S_{\mathrm{fin}}(\overline{\mathcal P})$,
			$$
			\begin{aligned}
				{}^{\bot}\mathcal F_{\mathrm U_E}\cap\mathcal F(\Delta)
				&=\mathcal F(\{\Delta(i)\mid i\in\mathrm U_E\}),\\
				\mathcal F_{\mathrm U_E}\cap\mathcal F(\Delta)
				&=\mathcal F(\{\Delta(i)\mid i\notin\mathrm U_E\}).
			\end{aligned}
			$$
			For any $E,F\in\mathcal S_{\mathrm{fin}}(\overline{\mathcal P})$, the following conditions are equivalent:
			$$
			\begin{aligned}
				E\leq_{\mathrm S}F
				&\quad\Longleftrightarrow\quad
				\mathcal F_{\mathrm U_E}\cap\mathcal F(\Delta)
				\subseteq\mathcal F_{\mathrm U_F}\cap\mathcal F(\Delta)\\
				&\quad\Longleftrightarrow\quad
				{}^{\bot}\mathcal F_{\mathrm U_F}\cap\mathcal F(\Delta)
				\subseteq{}^{\bot}\mathcal F_{\mathrm U_E}\cap\mathcal F(\Delta).
			\end{aligned}
			$$
			Consequently, $E\mapsto\mathcal F_{\mathrm U_E}\cap\mathcal F(\Delta)$ is an order isomorphism onto the collection
			$$
			\left\{
			\left(\bigcap_{k\in J}\mathcal F_k\right)\cap\mathcal F(\Delta)
			\ \middle|\ J\subseteq\mathcal P\text{ finite}
			\right\},
			$$
			ordered by inclusion. The assignment $E\mapsto{}^{\bot}\mathcal F_{\mathrm U_E}\cap\mathcal F(\Delta)$ is an order anti-isomorphism onto its image.
			
			\item Suppose that $M^\Delta_\bullet\in\mathcal N_{\delta_M}^{*}(\Gamma)$. For every $E\in\mathcal H_{\mathrm{fin}}(\overline{\mathcal P})$,
			$$
			\begin{aligned}
				\mathcal T_{\mathrm F_E}\cap\mathcal F(\Delta)
				&=\mathcal F(\{\Delta(i)\mid i\notin\mathrm F_E\}),\\
				\mathcal T_{\mathrm F_E}^{\bot}\cap\mathcal F(\Delta)
				&=\mathcal F(\{\Delta(i)\mid i\in\mathrm F_E\}).
			\end{aligned}
			$$
			For any $E,F\in\mathcal H_{\mathrm{fin}}(\overline{\mathcal P})$, the following conditions are equivalent:
			$$
			\begin{aligned}
				E\leq_{\mathrm H}F
				&\quad\Longleftrightarrow\quad
				\mathcal T_{\mathrm F_F}\cap\mathcal F(\Delta)
				\subseteq\mathcal T_{\mathrm F_E}\cap\mathcal F(\Delta)\\
				&\quad\Longleftrightarrow\quad
				\mathcal T_{\mathrm F_E}^{\bot}\cap\mathcal F(\Delta)
				\subseteq\mathcal T_{\mathrm F_F}^{\bot}\cap\mathcal F(\Delta).
			\end{aligned}
			$$
			Consequently, $E\mapsto\mathcal T_{\mathrm F_E}\cap\mathcal F(\Delta)$ is an order anti-isomorphism onto the collection
			$$
			\left\{
			\left(\bigcap_{k\in J}\mathcal T_k\right)\cap\mathcal F(\Delta)
			\ \middle|\ J\subseteq\mathcal P\text{ finite}
			\right\},
			$$
			ordered by inclusion. The assignment $E\mapsto\mathcal T_{\mathrm F_E}^{\bot}\cap\mathcal F(\Delta)$ is an order isomorphism onto its image.
		\end{enumerate}
		In particular, let $\Gamma'=\{(\mathcal T'_k,\mathcal F'_k)\}_{k\in\mathcal P}$ be another nested family. If
		$$
		M^\Delta_\bullet\in
		\mathcal M_{\delta_M^*}^{*}(\Gamma)
		\cap
		\mathcal M_{\delta_M^*}^{*}(\Gamma'),
		$$
		then, for every $E\in\mathcal S_{\mathrm{fin}}(\overline{\mathcal P})$,
		$$
		\begin{aligned}
			\mathcal F_{\mathrm U_E}\cap\mathcal F(\Delta)
			&=\mathcal F'_{\mathrm U_E}\cap\mathcal F(\Delta),\\
			{}^{\bot}\mathcal F_{\mathrm U_E}\cap\mathcal F(\Delta)
			&={}^{\bot}\mathcal F'_{\mathrm U_E}\cap\mathcal F(\Delta).
		\end{aligned}
		$$
		Dually, if
		$$
		M^\Delta_\bullet\in
		\mathcal N_{\delta_M}^{*}(\Gamma)
		\cap
		\mathcal N_{\delta_M}^{*}(\Gamma'),
		$$
		then, for every $E\in\mathcal H_{\mathrm{fin}}(\overline{\mathcal P})$,
		$$
		\begin{aligned}
			\mathcal T_{\mathrm F_E}\cap\mathcal F(\Delta)
			&=\mathcal T'_{\mathrm F_E}\cap\mathcal F(\Delta),\\
			\mathcal T_{\mathrm F_E}^{\bot}\cap\mathcal F(\Delta)
			&=(\mathcal T'_{\mathrm F_E})^{\bot}\cap\mathcal F(\Delta).
		\end{aligned}
		$$
	\end{teo}
	
	\begin{proof}
		(1) Corollary \ref{cor:compatible-sheaf-values} gives the filtration formulas. Since each $\Delta(i)$ is non-zero and
		$$
		{}^{\bot}\mathcal F_{\mathrm U_E}\cap\mathcal F_{\mathrm U_E}
		=\add0,
		$$
		these formulas imply
		$$
		\begin{aligned}
			\Delta(i)\in{}^{\bot}\mathcal F_{\mathrm U_E}
			&\quad\Longleftrightarrow\quad i\in\mathrm U_E,\\
			\Delta(i)\in\mathcal F_{\mathrm U_E}
			&\quad\Longleftrightarrow\quad i\notin\mathrm U_E.
		\end{aligned}
		$$
		
		If $E\leq_{\mathrm S}F$, then $\mathrm U_E\supseteq\mathrm U_F$, and the filtration formulas give both asserted inclusions. Conversely, suppose that
		$$
		\mathcal F_{\mathrm U_E}\cap\mathcal F(\Delta)
		\subseteq\mathcal F_{\mathrm U_F}\cap\mathcal F(\Delta).
		$$
		If $i\in\mathrm U_F\setminus\mathrm U_E$, the membership criteria give
		$$
		\Delta(i)\in\mathcal F_{\mathrm U_E}\cap\mathcal F(\Delta),
		\qquad
		\Delta(i)\notin\mathcal F_{\mathrm U_F},
		$$
		a contradiction. Hence, $\mathrm U_E\supseteq\mathrm U_F$, or equivalently $E\leq_{\mathrm S}F$. Likewise, the inclusion of the torsion intersections implies $\mathrm U_F\subseteq\mathrm U_E$ by the first membership criterion.
		
		These equivalences prove order reflection and injectivity. For surjectivity onto the stated collection, let $J\subseteq\mathcal P$ be finite and take $E=\min\pi(J)$. Then
		$$
		\mathrm U_E=\bigcup_{k\in J}\mathrm U_k,
		\qquad
		\mathcal F_{\mathrm U_E}=\bigcap_{k\in J}\mathcal F_k.
		$$
		Conversely, choosing one representative in $\mathcal P$ of each element of a finite antichain gives such a subset $J$. This includes $J=\varnothing$.
		
		(2) The proof is dual.
		
		The final assertions follow from the filtration formulas, whose right-hand sides do not depend on the nested family.
	\end{proof}
	
	The theorem identifies the order on the intersections themselves, rather than merely providing an order-preserving parametrization. Equipped with their Alexandrov topologies, the collections of torsion-free intersections are homeomorphic to the corresponding finite Hoare or Smyth space. The collections of torsion intersections are homeomorphic to the opposite spaces. These assertions concern the topology induced by inclusion on the collections of subcategories; no additional topology on the objects of $\mathcal F(\Delta)$ is introduced.
	
	The empty antichain is retained in both constructions. In the Hoare case, it gives the torsion pair $(\mathcal A,\add0)$ and the intersections $(\mathcal F(\Delta),\add0)$. In the Smyth case, it gives $(\add0,\mathcal A)$ and the intersections $(\add0,\mathcal F(\Delta))$.
	
	For an infinite indexing space, finite antichains describe finite intersections of the original classes. Arbitrary closed or open subsets may require infinitely many generators. Corollary \ref{cor:compatible-sheaf-values} still applies to them, and the membership criteria in the proof above remain valid. Consequently, all closed subsets are recovered from the corresponding torsion-free intersections, ordered by inclusion, while all open subsets, ordered by reverse inclusion, are recovered from the corresponding torsion-free intersections in the other compatibility case. If $\overline{\mathcal P}$ is finite, every closed subset is generated by its maximal elements and every open subset by its minimal elements, so the finite Hoare and Smyth spaces describe all these sheaf-value intersections.
	
	\begin{cor}\label{cor:hoare-smyth-equivalence}
		Under the hypotheses of Theorem \ref{teo:equivalence-torsion-intersections}, let $\overline h:\overline{\mathcal P}\longrightarrow\overline{\mathcal P'}$ be the order isomorphism induced by $h$. Then $E\mapsto\overline h(E)$ induces homeomorphisms between the corresponding finite Hoare spaces and between the corresponding finite Smyth spaces. Moreover:
		\begin{enumerate}
			\item If $M^\Delta_\bullet\in\mathcal M_{\delta_M^*}^{*}(\Gamma)$ and $M^{\Delta'}_\bullet\in\mathcal M_{(\delta'_M)^*}^{*}(\Gamma')$, then, for every finite antichain $E\subseteq\overline{\mathcal P}$,
			$$
			\begin{aligned}
				\Phi({}^{\bot}\mathcal F_{\mathrm{U}_E}\cap\mathcal F(\Delta))
				&={}^{\bot}\mathcal F'_{\mathrm{U}'_{\overline h(E)}}\cap\mathcal F(\Delta'),\\
				\Phi(\mathcal F_{\mathrm{U}_E}\cap\mathcal F(\Delta))
				&=\mathcal F'_{\mathrm{U}'_{\overline h(E)}}\cap\mathcal F(\Delta').
			\end{aligned}
			$$
			
			\item If $M^\Delta_\bullet\in\mathcal N_{\delta_M}^{*}(\Gamma)$ and $M^{\Delta'}_\bullet\in\mathcal N_{\delta'_M}^{*}(\Gamma')$, then, for every finite antichain $E\subseteq\overline{\mathcal P}$,
			$$
			\begin{aligned}
				\Phi(\mathcal T_{\mathrm{F}_E}\cap\mathcal F(\Delta))
				&=\mathcal T'_{\mathrm{F}'_{\overline h(E)}}\cap\mathcal F(\Delta'),\\
				\Phi(\mathcal T_{\mathrm{F}_E}^{\bot}\cap\mathcal F(\Delta))
				&=(\mathcal T'_{\mathrm{F}'_{\overline h(E)}})^\bot\cap\mathcal F(\Delta').
			\end{aligned}
			$$
		\end{enumerate}
	\end{cor}
	
	\begin{proof}
		The order isomorphism $\overline h$ preserves both downward and upward closures, so it preserves and reflects the Hoare and Smyth orders. Moreover,
		$$
		h(\mathrm{U}_E)=\mathrm{U}'_{\overline h(E)},
		\qquad
		h(\mathrm{F}_E)=\mathrm{F}'_{\overline h(E)}.
		$$
		Applying $\Phi$ and an exact quasi-inverse to filtrations gives
		$$
		\Phi\bigl(\mathcal F(\{\Delta(i)\mid i\in J\})\bigr)
		=\mathcal F(\{\Delta'(h(i))\mid i\in J\})
		$$
		for every $J\subseteq\mathcal P$. The assertions now follow from the four filtration formulas in Theorem \ref{teo:hoare-smyth-intersections}.
	\end{proof}
	
	Thus, the finite Hoare and Smyth spaces describe the inclusion relations between the intersections arising from compatible nested families. Exact equivalences identifying the indexed systems preserve this description, even when the ambient torsion classes are not transported by the equivalence. The following example makes these correspondences explicit.

	\begin{exem}\label{ex:diamond-filtration-regions}
		Let $\Delta$ be the homological system in $\mathcal A=\modd A$ constructed in Example \ref{ex:diamond-projective-strata}. Recall that
		$$
		\Delta(1)=S(1),\quad
		\Delta(2)=Z,\quad
		\Delta(3)=S(3),\quad
		\Delta(4)=S(4),\quad
		\Delta(5)=S(5),
		$$
		and that the pre-order on $\mathcal P=\{1,2,3,4,5\}$ is generated by
		$$
		1<2<4,\qquad 1<3<4,\qquad 2\sim5.
		$$
		Let $\Gamma=\{(\mathcal T_k,\mathcal F_k)\}_{k\in\mathcal P}$ be a nested family such that
		$$
		M^\Delta_\bullet\in\mathcal M_{\delta_M^*}^{*}(\Gamma).
		$$
		Since $2\sim5$, we have
		$$
		(\mathcal T_2,\mathcal F_2)=(\mathcal T_5,\mathcal F_5).
		$$
		
		By Theorem \ref{prop:compatible-torsion-intersections}, the intersection of $\mathcal T_k$ with $\mathcal F(\Delta)$ is determined by the indices in $\mathrm U_k$, and the intersection of $\mathcal F_k$ with $\mathcal F(\Delta)$ is determined by the indices outside $\mathrm U_k$. Explicitly,
		$$
		\begin{array}{c|c|c}
			k & \mathcal T_k\cap\mathcal F(\Delta)
			& \mathcal F_k\cap\mathcal F(\Delta)\\ \hline
			1
			& \mathcal F(\Delta)
			& \add0\\
			2,5
			& \mathcal F(\{\Delta(2),\Delta(4),\Delta(5)\})
			& \mathcal F(\{\Delta(1),\Delta(3)\})\\
			3
			& \mathcal F(\{\Delta(3),\Delta(4)\})
			& \mathcal F(\{\Delta(1),\Delta(2),\Delta(5)\})\\
			4
			& \mathcal F(\{\Delta(4)\})
			& \mathcal F(\{\Delta(1),\Delta(2),\Delta(3),\Delta(5)\}).
		\end{array}
		$$
		
		Consider the open subset
		$$
		U:=\mathrm U_2\cup\mathrm U_3=\{2,3,4,5\}.
		$$
		The sheaf condition gives
		$$
		\mathcal G_\Gamma(U)
		=
		\mathcal G_\Gamma(\mathrm U_2)\cap\mathcal G_\Gamma(\mathrm U_3)
		=
		\mathcal F_2\cap\mathcal F_3.
		$$
		Its left orthogonal is $\mathcal T_2\vee\mathcal T_3 = \mathsf{T}(\mathcal T_2\cup\mathcal T_3)$, where the join is taken in $\tors(\mathcal A)$. Since $\mathcal P\setminus U=\{1\}$, Corollary \ref{cor:compatible-sheaf-values} yields
		$$
		\begin{aligned}
			(\mathcal F_2\cap\mathcal F_3)\cap\mathcal F(\Delta)
			&=\mathcal F(\{\Delta(1)\}),\\
			(\mathcal T_2\vee\mathcal T_3)\cap\mathcal F(\Delta)
			&=\mathcal F(\{\Delta(2),\Delta(3),\Delta(4),\Delta(5)\}).
		\end{aligned}
		$$
		
		Figure \ref{fig:torsion-diamond-intersection} illustrates the inclusions and intersections forced by compatibility for this indexing space. For the particular family in Example \ref{ex:diamond-projective-strata}, the table there gives $\mathcal F_1=\add 0$ and $\mathcal F_2=\add(S(1)\oplus S(3))\subseteq\mathcal F(\Delta)$, since $S(1)=\Delta(1)$ and $S(3)=\Delta(3)$. The strict inclusions and the incomparability of $\mathcal F_2$ and $\mathcal F_3$ can be seen from the following objects:
		$$
		\begin{aligned}
			\Delta(1)
			&\in(\mathcal F_2\cap\mathcal F_3)\setminus\mathcal F_1,\\
			\Delta(3)
			&\in\mathcal F_2\setminus\mathcal F_3,\\
			\Delta(2),\Delta(5)
			&\in\mathcal F_3\setminus\mathcal F_2,\\
			\Delta(2)\oplus\Delta(3)
			&\in\mathcal F_4\setminus(\mathcal F_2\cup\mathcal F_3),\\
			\Delta(4)
			&\in\mathcal F(\Delta)\setminus\mathcal F_4.
		\end{aligned}
		$$
		The assertion about the direct sum follows since torsion-free classes are closed under finite direct sums and direct summands. This object also belongs to $\mathcal T_2\vee\mathcal T_3$, since $\Delta(2)\in\mathcal T_2$ and $\Delta(3)\in\mathcal T_3$.
		
		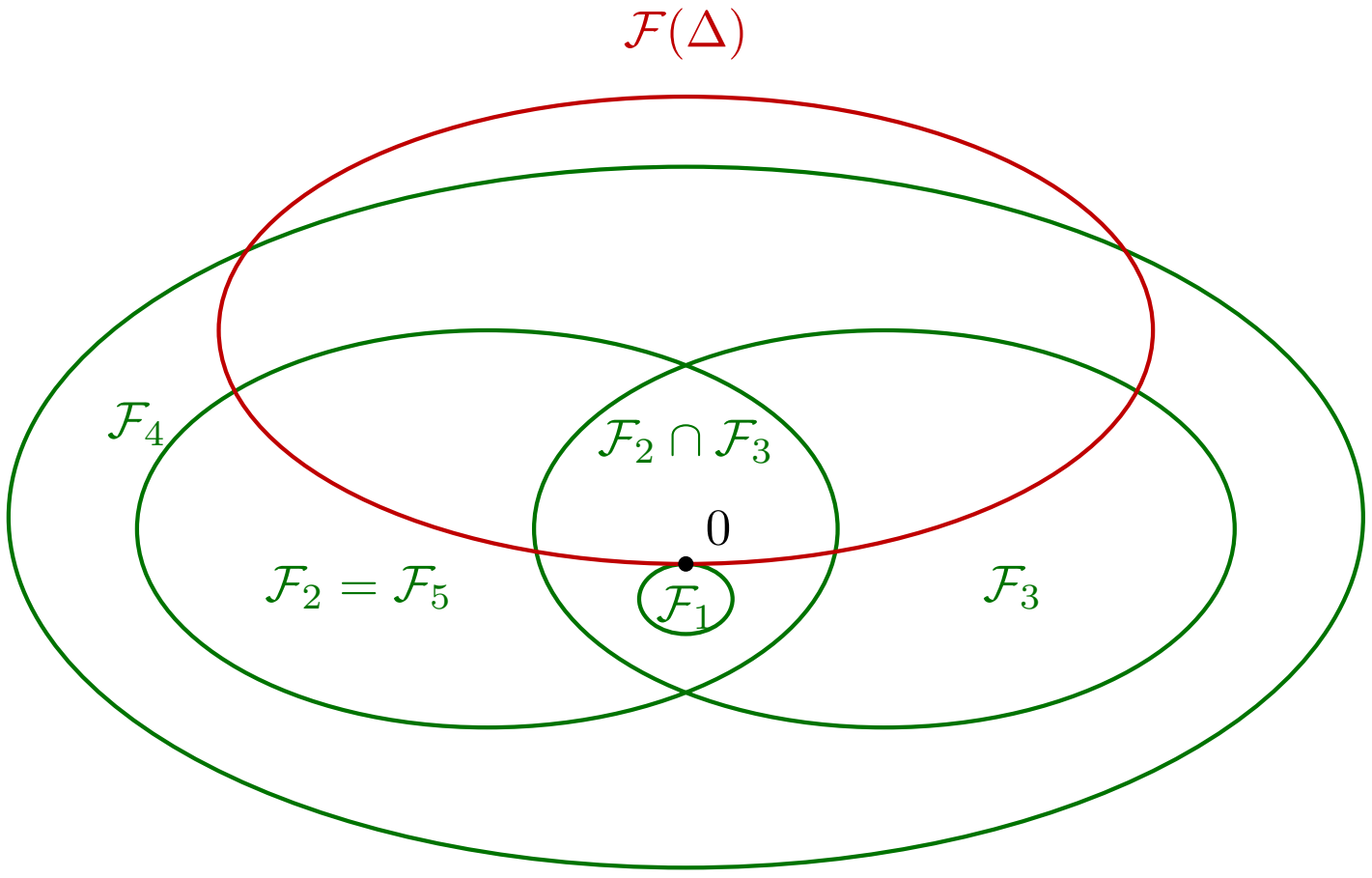
\begin{figure}[htbp]
			\centering
			\begin{tikzpicture}[x=.8cm,y=.8cm,font=\small]
				\draw[green!45!black,thick] (6,3.5) ellipse (5.8 and 3);
				\draw[green!45!black,thick] (4.3,3.4) ellipse (3 and 1.7);
				\draw[green!45!black,thick] (7.7,3.4) ellipse (3 and 1.7);
				\draw[green!45!black,thick] (6,2.8) ellipse (.4 and .3);
				\draw[red!75!black,thick] (6,5.1) ellipse (4 and 2);
				
				\node[text=green!45!black] at (1.3,4.3)
				{$\mathcal F_4$};
				\node[text=green!45!black] at (3.2,2.9)
				{$\mathcal F_2=\mathcal F_5$};
				\node[text=green!45!black] at (8.8,2.9)
				{$\mathcal F_3$};
				\node[text=green!45!black] at (6,4.15)
				{$\mathcal F_2\cap\mathcal F_3$};
				\node[text=green!45!black] at (6,2.73)
				{$\mathcal F_1$};
				\node[text=red!75!black,anchor=south] at (6,7.25)
				{$\mathcal F(\Delta)$};
				
				\fill (6,3.1) circle (1.5pt);
				\node[above right] at (6,3.1) {$0$};
			\end{tikzpicture}
			\caption{Schematic diagram for the chosen indexing space. The green curves represent the torsion-free classes and the red curve represents $\mathcal F(\Delta)$. The common part of $\mathcal F_2$, $\mathcal F_3$, and $\mathcal F(\Delta)$ is $\mathcal F(\{\Delta(1)\})$, and $\mathcal F_1\cap\mathcal F(\Delta)=\add 0$. Regions outside the red curve may contain no objects.}
			\label{fig:torsion-diamond-intersection}
		\end{figure}
		
		Let $\pi:\mathcal P\longrightarrow\overline{\mathcal P}$ be the quotient map. The classes of the quotient are
		$$
		\overline1=\{1\},\qquad
		\overline2=\{2,5\},\qquad
		\overline3=\{3\},\qquad
		\overline4=\{4\}.
		$$
		For each antichain $E$ in $\overline{\mathcal P}$, let $\mathrm U_E$ be the inverse image under $\pi$ of the upward closure of $E$. The six antichains and their corresponding sheaf values are
		$$
		\begin{array}{c|c|c}
			E & \mathrm U_E & \mathcal G_\Gamma(\mathrm U_E)\\ \hline
			\{\overline1\}              & \mathcal P      & \mathcal F_1\\
			\{\overline2,\overline3\}   & \{2,3,4,5\}     & \mathcal F_2\cap\mathcal F_3\\
			\{\overline2\}              & \{2,4,5\}       & \mathcal F_2=\mathcal F_5\\
			\{\overline3\}              & \{3,4\}         & \mathcal F_3\\
			\{\overline4\}              & \{4\}           & \mathcal F_4\\
			\varnothing                 & \varnothing     & \mathcal A.
		\end{array}
		$$
		In particular, the empty antichain corresponds to the torsion pair $(\add0,\mathcal A)$.
		
		The Smyth order is given by reverse inclusion of upward closures. Thus, if $E\leq_{\mathrm S}D$, then $\mathrm U_D\subseteq\mathrm U_E$ and
		$$
		\mathcal G_\Gamma(\mathrm U_E)\subseteq\mathcal G_\Gamma(\mathrm U_D).
		$$
		The objects listed above distinguish the six sheaf values and show that $\mathcal F_2$ and $\mathcal F_3$ are incomparable even after intersection with $\mathcal F(\Delta)$. Hence the same order is obtained from the ambient torsion-free classes and from their intersections with the filtered category, as in Theorem \ref{teo:hoare-smyth-intersections}.
		
		\begin{figure}[htbp]
			\centering
			\begin{minipage}{.23\linewidth}
				\centering
				$\overline{\mathcal P}$\par\medskip
				$\begin{tikzcd}[row sep=small,column sep=small]
					& \overline4 & \\
					\overline2\arrow[ur] && \overline3\arrow[ul] \\
					& \overline1\arrow[ul]\arrow[ur] &
				\end{tikzcd}$
			\end{minipage}
			\hfill
			\begin{minipage}{.35\linewidth}
				\centering
				$\mathcal S_{\mathrm{fin}}(\overline{\mathcal P})$\par\medskip
				$\begin{tikzcd}[row sep=small,column sep=small]
					& \varnothing & \\
					& \{\overline4\}\arrow[u] & \\
					\{\overline2\}\arrow[ur] && \{\overline3\}\arrow[ul] \\
					& \{\overline2,\overline3\}\arrow[ul]\arrow[ur] & \\
					& \{\overline1\}\arrow[u] &
				\end{tikzcd}$
			\end{minipage}
			\hfill
			\begin{minipage}{.35\linewidth}
				\centering
				Torsion-free classes\par\medskip
				$\begin{tikzcd}[row sep=small,column sep=small]
					& \mathcal A & \\
					& \mathcal F_4\arrow[u] & \\
					\mathcal F_2\arrow[ur] && \mathcal F_3\arrow[ul] \\
					& \mathcal F_2\cap\mathcal F_3\arrow[ul]\arrow[ur] & \\
					& \mathcal F_1\arrow[u] &
				\end{tikzcd}$
			\end{minipage}
			\caption{The quotient indexing space, its finite antichains in the Smyth order, and the corresponding torsion-free classes ordered by inclusion. The middle and right posets are order isomorphic. The arrows on the right represent cover relations within the displayed subposet of $\torf(\mathcal A)$.}
			\label{fig:diamond-supports}
		\end{figure}
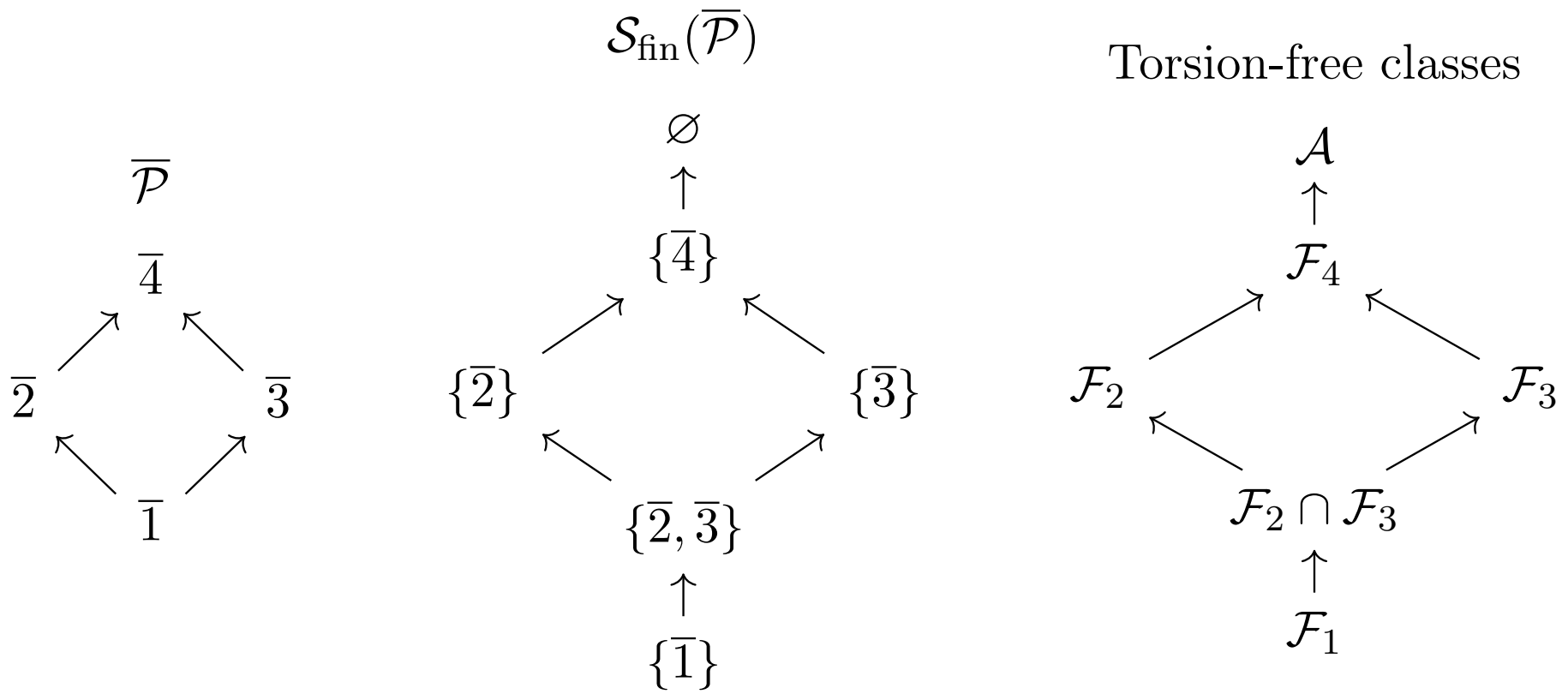
		
		The two-element antichain $\{\overline2,\overline3\}$ accounts for the additional torsion-free class $\mathcal F_2\cap\mathcal F_3$ in Figure \ref{fig:diamond-supports}. When $\overline{\mathcal P}$ is totally ordered, every non-empty finite antichain is a singleton, and every non-empty finite intersection of torsion-free classes in the nested family is already one of those classes.
	\end{exem}

	\section{Finite Homological Systems and Torsion Theory}\label{seccc10}
	
	In \cite{ref031}, O. Mendoza and H. Treffinger proved that every non-zero basic $\tau$-rigid module $M$ induces a stratifying system of size $t=\vert M\vert$. Since $\vert M\vert\leq\vert A_A\vert$, the size of any system obtained by this construction is bounded by the number of isomorphism classes of simple $A$-modules. Stratifying systems over general finite-dimensional algebras may exceed this bound. Over hereditary algebras, every stratifying system arises from this construction: this follows by specializing the bijection stated by A. Buan, M. Kaipel, and H. Terland \cite[Theorem 2.14]{ref033} and identifying $\tau$-exceptional sequences with exceptional sequences \cite{ref030}. We first show that the defining sequences of the projective and injective systems associated with a finite homological system can be realized as canonical torsion sequences. We then use the projective case to give a direct proof of the hereditary result.
	
	\subsection{Torsion Pairs Associated with Finite Homological Systems}
	
	We begin by showing that applying the stratum functor to the modules in a projective system associated with a finite homological system recovers the underlying homological system. We give two nested families of torsion pairs that realize this construction and compare them in the order on $\NF(P,\modd A)$.
	
	\begin{teo}\label{propprop}
		Let $\Delta=\{\Delta(j)\}_{j\in P}$ be a homological system in $\modd A$ indexed by a finite pre-ordered set $P$, and let $\mathbb{W}=\{W(j)\}_{j\in P}$ be a projective system associated with $\Delta$. Set $W_{\bullet}=(W(j))_{j\in P}$, and let $\delta_M$ be the total stratification map on $P$. Then the following statements hold:
		\begin{enumerate}
			\item $\Gamma = \{({}^{\bot}(\bigoplus\limits_{k\nleq j}\Delta(j)), \mathsf{F}(\bigoplus\limits_{k\nleq j}\Delta(j)))\}_{k \in P}$ is a nested family of torsion pairs.
			
			\item $W_{\bullet} \in \mathcal{M}_{\delta_M^*}(\Gamma)$ and induces $\Delta$ as a quotient; more precisely, $\mathfrak{F}_k(W_{\bullet}) \cong \Delta(k)$ for every $k \in P$, where $\mathfrak{F}$ is the stratum functor associated with $(\delta_M^*,\Gamma)$.
			
			\item $\Gamma' = \{(\mathsf{T}(\bigoplus\limits_{j \geq k} W(j)), (\bigoplus\limits_{j \geq k} W(j))^{\bot})\}_{k \in P}$ is a nested family of torsion pairs.
			
			\item $W_{\bullet} \in \mathcal{M}_{\delta_M^*}(\Gamma')$ and induces $\Delta$ as a quotient; more precisely, $\mathfrak{F}'_k(W_{\bullet}) \cong \Delta(k)$ for every $k \in P$, where $\mathfrak{F}'$ is the stratum functor associated with $(\delta_M^*,\Gamma')$.
			
			\item $\Gamma' = \{(\mathsf{T}(\bigoplus\limits_{j \geq k} \Delta(j)), (\bigoplus\limits_{j \geq k} \Delta(j))^{\bot})\}_{k \in P}$.
			
			\item $\Gamma \leq \Gamma'$ in $\NF(P,\modd A)$.
		\end{enumerate}
	\end{teo}
	
	\begin{proof}
		Write
		$$
		\mathcal{T}_k = {}^{\bot}(\bigoplus\limits_{k\nleq j}\Delta(j)),
		\qquad
		\mathcal{F}_k = \mathsf{F}(\bigoplus\limits_{k\nleq j}\Delta(j)),
		$$
		and
		$$
		\mathcal{T}'_k = \mathsf{T}(\bigoplus\limits_{j \geq k} W(j)),
		\qquad
		\mathcal{F}'_k = (\bigoplus\limits_{j \geq k} W(j))^{\bot}.
		$$
		All comparisons between indices below are taken in $P$.
		
		(1) If $k\leq l$, then $\{j\in P\mid k\nleq j\}\subseteq\{j\in P\mid l\nleq j\}$, so $\mathcal{F}_k\subseteq\mathcal{F}_l$. Thus, $\Gamma$ is a nested family of torsion pairs.
		
		(2) Write
		$$
		\mu_{\delta_M^*}^{*}(\Gamma)
		=
		\{(\overline{\mathcal{T}_k},\overline{\mathcal{F}_k})\}_{k \in P}.
		$$
		The torsion-free class $\overline{\mathcal{F}_k}$ is the value of the sheaf $\mathcal{G}_{\Gamma}$ on the open subset $\delta_M^*(k)$. Since $\delta_M^*(k)=\{j\in P\mid j\nleq k\}$, we have
		$$
		\overline{\mathcal{F}_k}=\bigcap_{j\nleq k}\mathcal{F}_j.
		$$
		For every $j\nleq k$, the module $\Delta(k)$ is one of the generators of $\mathcal{F}_j$. Thus, $\Delta(k)\in\overline{\mathcal{F}_k}$.
		
		Consider the defining short exact sequence
		$$
		0 \longrightarrow K(k) \longrightarrow W(k) \longrightarrow \Delta(k) \longrightarrow 0.
		$$
		The module $K(k)$ is filtered by $\{\Delta(j)\mid j>k\}$. For each $j>k$, the Hom-vanishing condition for $\Delta$ gives $\Delta(j)\in\mathcal{T}_j$. Since $j\nleq k$, we have $\overline{\mathcal{F}_k}\subseteq\mathcal{F}_j$, and hence $\mathcal{T}_j\subseteq\overline{\mathcal{T}_k}$. Thus, $K(k)\in\overline{\mathcal{T}_k}$, and the displayed sequence is isomorphic to the canonical torsion sequence of $W(k)$ with respect to $(\overline{\mathcal{T}_k},\overline{\mathcal{F}_k})$.
		
		Since $W(k)$ is filtered by $\{\Delta(j)\mid j\geq k\}$, the Hom-vanishing condition for $\Delta$ gives $W(k)\in\mathcal{T}_k$. Since its torsion-free quotient $\Delta(k)$ is non-zero, $W(k)\notin\overline{\mathcal{T}_k}$. Consequently,
		$$
		W_{\bullet} \in \mathcal{M}_{\delta_M^*}(\Gamma)
		\qquad \text{and} \qquad
		\mathfrak{F}_k(W_{\bullet}) \cong \Delta(k).
		$$
		
		(3) Similarly, if $k\leq l$, then $\mathcal{T}'_k\supseteq\mathcal{T}'_l$, so $\Gamma'$ is a nested family of torsion pairs.
		
		(4) Write
		$$
		\mu_{\delta_M^*}^{*}(\Gamma')
		=
		\{(\overline{\mathcal{T}'_k},\overline{\mathcal{F}'_k})\}_{k\in P}.
		$$
		As in (2), we have
		$$
		\overline{\mathcal{F}'_k}=\bigcap_{j\nleq k}\mathcal{F}'_j.
		$$
		For each $j>k$, the module $\Delta(j)$ is a quotient of $W(j)$ and therefore belongs to $\mathcal{T}'_j\subseteq\overline{\mathcal{T}'_k}$. Since $K(k)$ is filtered by these modules, $K(k)\in\overline{\mathcal{T}'_k}$.
		
		Furthermore, if $j\nleq k$ and $l\geq j$, then every $i\geq l$ satisfies $i\nleq k$. Since $W(l)$ is filtered by $\{\Delta(i)\mid i\geq l\}$, the Hom-vanishing condition for $\Delta$ gives
		$$
		\Hom_A(\bigoplus\limits_{l\geq j}W(l),\Delta(k))=0
		\qquad\text{whenever }j\nleq k.
		$$
		Thus, $\Delta(k)\in\overline{\mathcal{F}'_k}$. The defining sequence of $W(k)$ is therefore isomorphic to its canonical torsion sequence for the corresponding pair in $\mu_{\delta_M^*}^{*}(\Gamma')$. Since $W(k)\in\mathcal{T}'_k$ and $\Delta(k)\neq 0$, we conclude that
		$$
		W_{\bullet} \in \mathcal{M}_{\delta_M^*}(\Gamma')
		\qquad \text{and} \qquad
		\mathfrak{F}'_k(W_{\bullet}) \cong \Delta(k).
		$$
		
		(5) Since $\Delta(j)$ is a quotient of $W(j)$ for every $j\in P$, we have
		$$
		\mathsf{T}(\bigoplus\limits_{j \geq k}\Delta(j))
		\subseteq
		\mathsf{T}(\bigoplus\limits_{j \geq k}W(j)).
		$$
		Conversely, each $W(j)$ is filtered by $\{\Delta(l) \mid l \geq j\}$. Since torsion classes are closed under extensions, every $W(j)$ with $j \geq k$ belongs to $\mathsf{T}(\bigoplus\limits_{l \geq k}\Delta(l))$. Therefore,
		$$
		\mathsf{T}(\bigoplus\limits_{j \geq k}W(j))
		=
		\mathsf{T}(\bigoplus\limits_{j \geq k}\Delta(j)).
		$$
		The corresponding torsion-free classes also coincide, proving (5).
		
		(6) If $j\geq k$ and $k\nleq i$, then $j\nleq i$, so $\Hom_A(\Delta(j),\Delta(i))=0$. Hence, every $\Delta(j)$ with $j\geq k$ belongs to $\mathcal{T}_k$. By (5), we obtain $\mathcal{T}'_k\subseteq\mathcal{T}_k$, or equivalently, $\mathcal{F}_k\subseteq\mathcal{F}'_k$, for every $k\in P$. Thus, $\Gamma\leq\Gamma'$ in $\NF(P,\modd A)$.
	\end{proof}
	
	When $P$ is totally ordered, the condition $k\nleq j$ is equivalent to $j<k$, so the first family is determined by the strict initial segments of $P$.
	
	The proof of Theorem \ref{propprop} shows that the defining short exact sequences of the projective system associated with $\Delta$ are isomorphic to the canonical torsion sequences associated with both dual mutations $\mu_{\delta_M^*}^{*}(\Gamma)$ and $\mu_{\delta_M^*}^{*}(\Gamma')$. Although the corresponding torsion pairs need not coincide, they determine the same torsion subobject and torsion-free quotient of each $W(k)$, up to the canonical identifications.
	
	For completeness, we state the dual of Theorem \ref{propprop}.
	
	\begin{teo}\label{propprop2}
		Let $\Delta=\{\Delta(j)\}_{j\in P}$ be a homological system in $\modd A$ indexed by a finite pre-ordered set $P$, and let $\mathbb{Y}=\{Y(j)\}_{j\in P}$ be an injective system associated with $\Delta$. Set $Y_{\bullet}=(Y(j))_{j\in P}$, and let $\delta_M$ be the total stratification map on $P$. Then the following statements hold:
		\begin{enumerate}
			\item $\Gamma = \{(\mathsf{T}(\bigoplus\limits_{j\nleq k}\Delta(j)), (\bigoplus\limits_{j\nleq k}\Delta(j))^{\bot})\}_{k\in P}$ is a nested family of torsion pairs.
			
			\item $Y_{\bullet} \in \mathcal{N}_{\delta_M}(\Gamma)$ and induces $\Delta$ as a subobject; more precisely, $\mathfrak{T}_k(Y_{\bullet}) \cong \Delta(k)$ for every $k\in P$, where $\mathfrak{T}$ is the substratum functor associated with $(\delta_M,\Gamma)$.
			
			\item $\Gamma' = \{({}^{\bot}(\bigoplus\limits_{j \leq k} Y(j)), \mathsf{F}(\bigoplus\limits_{j \leq k} Y(j)))\}_{k\in P}$ is a nested family of torsion pairs.
			
			\item $Y_{\bullet} \in \mathcal{N}_{\delta_M}(\Gamma')$ and induces $\Delta$ as a subobject; more precisely, $\mathfrak{T}'_k(Y_{\bullet}) \cong \Delta(k)$ for every $k\in P$, where $\mathfrak{T}'$ is the substratum functor associated with $(\delta_M,\Gamma')$.
			
			\item $\Gamma' = \{({}^{\bot}(\bigoplus\limits_{j \leq k} \Delta(j)), \mathsf{F}(\bigoplus\limits_{j \leq k} \Delta(j)))\}_{k\in P}$.
			
			\item $\Gamma' \leq \Gamma$ in $\NF(P,\modd A)$.
		\end{enumerate}
	\end{teo}
	
	\begin{proof}
		This follows by duality from Theorem \ref{propprop}, using the opposite category and the reversed pre-order on $P$. In particular, the inclusion of torsion-free classes in (6) is
		$$
		\mathsf{F}(\bigoplus\limits_{i \leq k}\Delta(i))
		\subseteq
		(\bigoplus\limits_{j\nleq k}\Delta(j))^{\bot}.
		$$
		If $i\leq k$ and $j\nleq k$, then $j\nleq i$, so $\Hom_A(\Delta(j),\Delta(i))=0$. Thus, $\mathcal{F}'_k\subseteq\mathcal{F}_k$ for every $k\in P$, which gives the stated comparison in $\NF(P,\modd A)$.
	\end{proof}
	
	\subsection{Stratifying Systems over Hereditary Algebras}
	For the next theorem, recall that a stratifying system $\Delta_M$ is called an $M$-standard system if it is obtained from a TF-admissible decomposition $M = M_1 \bigoplus \cdots \bigoplus M_t$ of a $\tau$-rigid module through the nested family
	$$
	\Gamma = \{(\Fac(\bigoplus\limits_{j \geq k} M_j), (\bigoplus\limits_{j \geq k} M_j)^{\bot})\}_{k \in \mathbb{I}_t}.
	$$
	More precisely, its characteristic object is isomorphic to the stratum of $(M_k)_{k \in \mathbb{I}_t}$ with respect to $(\delta_M^*,\Gamma)$, where $\delta_M$ denotes the total stratification map on $\mathbb{I}_t$. Note that the size of any stratifying system over a hereditary algebra is bounded above by $\vert A_A \vert$. Otherwise, by restricting such a system to a subset of $\vert A_A \vert+1$ indices endowed with the induced order, we would obtain a finite stratifying system whose size contradicts Proposition \ref{cor} and Lemma \ref{tilting}. In particular, every stratifying system over a hereditary algebra is finite.
	
	\begin{teo}\label{part1}
		Let $A = \Bbbk Q$ be a hereditary algebra. Then every stratifying system $(\Theta, \leq)$ is an $M$-standard system for some $\tau$-rigid $A$-module $M$.
	\end{teo}
	
	\begin{proof}
		Let $(\Theta, \leq)$ be a stratifying system of size $t$. By Proposition \ref{cor}, there exists a family $\mathbb{W} = \{W(j)\}_{j \in \mathbb{I}_t}$ such that $(\Theta, \mathbb{W}, \leq)$ is an Ext-projective stratifying system. By Lemma \ref{tilting}, $W := \bigoplus\limits_{j=1}^{t} W(j)$ is a basic partial tilting module and hence is $\tau$-rigid. Moreover, Theorem \ref{propprop} gives
		$$
		\mathfrak{F}'_k(W_{\bullet}) \cong \Theta(k)
		\qquad \text{for every } k \in \mathbb{I}_t,
		$$
		where $W_{\bullet} := (W(k))_{k \in \mathbb{I}_t}$ and $\mathfrak{F}'$ is the stratum functor associated with $(\delta_M^*,\Gamma')$, with
		$$
		\Gamma' = \{(\mathsf{T}(\bigoplus\limits_{j \geq k} W(j)), (\bigoplus\limits_{j \geq k} W(j))^{\bot})\}_{k \in \mathbb{I}_t}.
		$$
		
		Each $\bigoplus\limits_{j \geq k} W(j)$ is a direct summand of $W$ and is therefore $\tau$-rigid. By Proposition \ref{rigidoextproj}, its class of factor modules is a torsion class. Consequently,
		$$
		\Fac(\bigoplus\limits_{j \geq k} W(j))
		=
		\mathsf{T}(\bigoplus\limits_{j \geq k} W(j)).
		$$
		
		Finally, the decomposition of $W$ is TF-admissible. Indeed, every $W(j)$ with $j>k$ is filtered by $\{\Theta(l) \mid l>k\}$. The Hom-vanishing condition for $\Theta$ gives
		$$
		\Hom_A(\bigoplus\limits_{j>k}W(j),\Theta(k))=0.
		$$
		If $W(k)$ belonged to $\Fac(\bigoplus\limits_{j>k}W(j))$, an epimorphism from a finite direct sum of copies of $\bigoplus\limits_{j>k}W(j)$ onto $W(k)$, followed by the defining epimorphism $W(k)\longrightarrow\Theta(k)$, would contradict this vanishing. Since $\Theta(k)\neq0$, we obtain
		$$
		W(k) \notin \Fac(\bigoplus\limits_{j>k}W(j)).
		$$
		Thus, $(\Theta,\leq)$ is a $W$-standard system.
	\end{proof}
	
	Over a hereditary algebra, the following conditions are equivalent for an $A$-module $T$ \cite{ref002}:
	\begin{enumerate}
		\item $T$ is a partial tilting module.
		\item $T$ is a partial cotilting module.
		\item $T$ is a $\tau$-rigid module.
		\item $T$ is a $\tau^{-}$-rigid module.
	\end{enumerate}
	In particular, if $\vert T \vert = \vert A_A \vert$, then the following conditions are equivalent:
	\begin{enumerate}
		\item $T$ is a tilting module.
		\item $T$ is a cotilting module.
		\item $T$ is a $\tau$-tilting module.
		\item $T$ is a $\tau^{-}$-tilting module.
	\end{enumerate}
	
	The property established in Theorem \ref{part1} does not characterize hereditary algebras. Indeed, let $A = \Bbbk[x]/(x^2)$. Its only indecomposable modules, up to isomorphism, are $A_A$ and the simple module $S=A/(x)$. The non-split exact sequence
	$$
	0\longrightarrow S\longrightarrow A_A\longrightarrow S\longrightarrow0
	$$
	shows that $\Ext_A^1(S,S)\neq0$, so $S$ cannot occur in a stratifying system. Thus, up to isomorphism, the unique stratifying system is $\Theta=\{A_A\}$. It is induced by the $\tau$-rigid module $A_A$, although $A$ is not hereditary.

	We next ask whether inequivalent TF-admissible decompositions of $\tau$-rigid modules yield distinct stratifying systems under the Mendoza--Treffinger construction. We first specify the notion of equivalence used here.
	
	\begin{deff}
		Let $A$ be a finite-dimensional algebra such that $\vert A_A \vert = n$. For each $1 \leq t \leq n$, let $\overline{\mathcal{C}_A^t}$ denote the class of ordered $t$-tuples $$(M_1, M_2, \cdots, M_t)$$ satisfying the following conditions:
		\begin{enumerate}
			\item $M_k$ is an indecomposable $A$-module for every $k \in \mathbb{I}_t$.
			\item $M := \bigoplus\limits_{k=1}^{t} M_k$ is a $\tau$-rigid $A$-module.
			\item $M_k \notin \Fac(\bigoplus\limits_{j>k} M_j)$ for every $k \in \mathbb{I}_t$.
		\end{enumerate}
		We say that $(M_1, M_2, \cdots, M_t)$ and $(N_1, N_2, \cdots, N_t)$ in $\overline{\mathcal{C}_A^t}$ are {\bfseries equivalent}, and write $(M_1, M_2, \cdots, M_t) \sim (N_1, N_2, \cdots, N_t)$, if $M_k \cong N_k$ for every $k \in \mathbb{I}_t$. We denote the resulting set of equivalence classes by $\mathcal{C}_A^t = \overline{\mathcal{C}_A^t}/\sim$. As in our earlier size conventions, this set is realized by taking the components in a fixed small skeleton of $\modd A$.
	\end{deff}
	
	Condition (3) ensures that the modules $M_k$ are pairwise non-isomorphic, so their direct sum is basic.
	
	We say that two TF-admissible decompositions
	$$
	M_1 \bigoplus \cdots \bigoplus M_t
	\quad \hbox{and} \quad
	N_1 \bigoplus \cdots \bigoplus N_t
	$$
	of $\tau$-rigid modules $M$ and $N$, respectively, are equivalent if
	$$
	(M_1,\cdots, M_t) \sim (N_1,\cdots, N_t).
	$$
	Thus, equivalence preserves the position of each summand. In particular, equivalent decompositions satisfy $M \cong N$.
	
	An $M$-standard system, with its given order, determines, up to componentwise isomorphism, the TF-admissible decomposition from which it arises. This is the injectivity statement in the bijection between TF-ordered $\tau$-rigid modules and unsigned $\tau$-exceptional sequences formulated by A. Buan, M. Kaipel, and H. Terland \cite[Theorem 2.14]{ref033}, based on \cite[Theorem 5.4]{ref030} and \cite[Theorem 5.1]{ref031}. We give a direct reconstruction using the torsion classes generated by the successive final segments of the system. The argument does not require $A$ to be hereditary.
	
	\begin{teo}\label{reconstrucao}
		Let $A$ be a finite-dimensional algebra, and suppose that $\Delta_M = \{\Theta(j)\}_{j \in \mathbb{I}_t}$ is an $M$-standard system. Then $\Delta_M$, with its given order, uniquely determines the TF-admissible decomposition $M = M_1 \bigoplus \cdots \bigoplus M_t$ up to componentwise isomorphism.
	\end{teo}
	
	\begin{proof}
		Suppose that $\Delta_M = \{\Theta(1), \cdots, \Theta(t)\}$ is induced by a TF-admissible decomposition $M = M_1 \bigoplus M_2 \bigoplus \cdots \bigoplus M_t$ of a basic $\tau$-rigid module. We recover the isomorphism class of each $M_k$ from the ordered system $\Delta_M$.
		
		First, $M_t \cong \Theta(t)$. For every $k \in \mathbb{I}_t$, define
		$$
		\mathcal{T}_k = \mathsf{T}(\bigoplus\limits_{j=k}^{t}\Theta(j)).
		$$
		By Proposition \ref{abcabc},
		$$
		\mathcal{T}_k = \Fac(\bigoplus\limits_{j=k}^{t} M_j).
		$$
		In particular, each $\mathcal{T}_k$ is functorially finite and is determined by $\Delta_M$.
		
		Fix $k<t$. There is a unique basic support $\tau$-tilting module $T$, up to isomorphism, such that $\mathcal{T}_k = \Fac(T)$. Its indecomposable summands represent all isomorphism classes of indecomposable Ext-projective modules in $\mathcal{T}_k$. Since $\bigoplus\limits_{j=k}^{t} M_j$ is $\tau$-rigid and generates $\mathcal{T}_k$, each of its summands is Ext-projective in $\mathcal{T}_k$. Hence, up to isomorphism,
		$$
		T = \bigoplus\limits_{j=k}^{t} M_j \bigoplus M'
		$$
		for some $M'$, possibly zero.
		
		Since $\Theta(k)$ belongs to $\mathcal{T}_k$ and is right orthogonal to $\mathcal{T}_{k+1}$, its non-zero identity morphism shows that $\Theta(k)\notin\mathcal{T}_{k+1}$. Thus, $\mathcal{T}_{k+1} \subsetneq \mathcal{T}_k$. Theorem \ref{agua} provides a basic support $\tau$-tilting module $N$, obtained from $T$ by mutation, such that
		$$
		\mathcal{T}_{k+1} \subseteq \Fac(N) \subsetneq \mathcal{T}_k.
		$$
		Let $(T,P)$ be the basic support $\tau$-tilting pair associated with $T$. If the mutation occurred at an indecomposable summand of $P$, then $T$ would be a direct summand of $N$. Consequently, we would have
		$$
		\mathcal{T}_k = \Fac(T) \subseteq \Fac(N),
		$$
		a contradiction. Thus, the mutation occurs at an indecomposable summand $X$ of $T$. We show that any mutation satisfying the above inclusions must occur at a summand isomorphic to $M_k$.
		
		If $X \vert M'$, then every $M_j$ with $j \geq k$ remains a direct summand of $N$. Consequently,
		$$
		\mathcal{T}_k
		=
		\Fac(\bigoplus\limits_{j=k}^{t} M_j)
		\subseteq
		\Fac(N),
		$$
		contradicting the strict inclusion above.
		
		If $X \cong M_i$ for some $i>k$, then $M_k$ remains a direct summand of $N$. Moreover,
		$$
		\bigoplus\limits_{j=k+1}^{t} M_j
		\in
		\mathcal{T}_{k+1}
		\subseteq
		\Fac(N).
		$$
		Thus, every summand of $\bigoplus\limits_{j=k}^{t} M_j$ belongs to $\Fac(N)$. Since $\Fac(N)$ is a torsion class, this again gives $\mathcal{T}_k \subseteq \Fac(N)$, a contradiction.
		
		Therefore, $X \cong M_k$. This characterizes $M_k$ as the unique indecomposable summand of $T$ whose mutation yields a torsion class containing $\mathcal{T}_{k+1}$ and properly contained in $\mathcal{T}_k$. Both classes, and hence the isomorphism class of $T$, are determined by $\Delta_M$. Therefore, the isomorphism class of $M_k$ is also determined by $\Delta_M$. Together with $M_t \cong \Theta(t)$, this recovers the entire ordered decomposition.
	\end{proof}
	
	\begin{cor}\label{part2}
		Let $M = M_1 \bigoplus \cdots \bigoplus M_t$ and $N = N_1 \bigoplus \cdots \bigoplus N_t$ be TF-admissible decompositions of basic $\tau$-rigid modules. If $M_k \not\cong N_k$ for some $k \in \mathbb{I}_t$, then the associated standard systems $\Delta_M$ and $\Delta_N$ are not componentwise isomorphic.
	\end{cor}
	
	\begin{proof}
		If the associated standard systems were componentwise isomorphic, Theorem \ref{reconstrucao} would imply that the two TF-admissible decompositions are equivalent, contradicting the hypothesis.
	\end{proof}
	
	{\edr Combining the existence result for hereditary algebras with the reconstruction theorem recovers the hereditary case of the bijection stated by A. Buan, M. Kaipel, and H. Terland \cite[Theorem 2.14]{ref033}. We state it in terms of stratifying systems and TF-admissible decompositions.}
	
	\begin{teo}
		Let $A$ be a hereditary algebra and let $1 \leq t \leq \vert A_A \vert$. The assignment sending a TF-admissible decomposition to its associated standard system induces a bijection between $\mathcal{C}_A^t$ and the set of stratifying systems of size $t$, considered up to componentwise isomorphism.
	\end{teo}
	
	\begin{proof}
		The assignment is well defined because componentwise isomorphisms preserve the associated torsion pairs and their torsion-free quotients. It is surjective by Theorem \ref{part1} and injective by Corollary \ref{part2}.
	\end{proof}
	
	Since stratifying systems over hereditary algebras coincide with exceptional sequences, this bijection also identifies $\mathcal{C}_A^t$ with the set of exceptional sequences of length $t$, considered up to componentwise isomorphism.
	
	\section{Homological Systems Indexed by Arbitrary Pre-Ordered Sets}\label{seccc11}
	
	We conclude the paper with a realization theorem for homological systems. Stratifying systems indexed by arbitrary totally ordered sets were studied in \cite{ref013}. The framework developed here allows homological systems to be indexed by arbitrary pre-ordered sets. We show that every such indexing set can be realized by a complete family of simple objects in a Hom-finite abelian length category. Every object of this category is filtered by the resulting system, and the non-vanishing of $\Ext^1$ between its members records precisely the strict comparisons between their indices.
	
	\begin{teo}
		Let $(\mathcal{P},\leq)$ be a pre-ordered set. There exists a $\Bbbk$-linear, Hom-finite, skeletally small abelian length category $\mathcal{A}_{\mathcal{P}}$ together with a homological system
		$$
		\Delta = \{\Delta(k)\}_{k \in \mathcal{P}}
		$$
		such that $\Delta$ is a complete family of pairwise non-isomorphic simple objects of $\mathcal{A}_{\mathcal{P}}$ and
		$$
		\mathcal{F}(\Delta)=\mathcal{A}_{\mathcal{P}}.
		$$
		Moreover,
		$$
		\Ext_{\mathcal{A}_{\mathcal{P}}}^{1}(\Delta(k),\Delta(j))
		\cong
		\begin{cases}
			\Bbbk, & \text{if } k<j,\\
			0, & \text{otherwise}.
		\end{cases}
		$$
	\end{teo}
	
	\begin{proof}
		Let $Q$ be the quiver with vertex set $\mathcal{P}$ and exactly one arrow $k\longrightarrow j$ for each pair $k<j$. Let $\mathcal{A}_{\mathcal{P}}$ be the category of $\Bbbk$-linear representations of $Q$ of finite total dimension, with no relations imposed. For each $k\in\mathcal{P}$, let $\Delta(k)$ be the simple representation supported at $k$.
		
		For a finite subset $S\subseteq\mathcal{P}$, let $Q_S$ be the full subquiver on $S$. Since the arrows follow the strict order, $Q_S$ is finite and acyclic, so its path algebra $\Bbbk Q_S$ is finite-dimensional. Extension by zero identifies the finite-dimensional representations of $Q_S$ with the full subcategory of $\mathcal{A}_{\mathcal{P}}$ consisting of representations supported on $S$. Since exactness is computed at each vertex, this subcategory is closed under subobjects, quotients, and extensions. Thus, for any two objects of $\mathcal{A}_{\mathcal{P}}$, both $\Hom$ and $\Ext^1$ can be computed over $\Bbbk Q_S$ by taking $S$ to be the union of their supports.
		
		It follows that $\mathcal{A}_{\mathcal{P}}$ is a $\Bbbk$-linear, Hom-finite abelian length category. It is skeletally small since the finite subsets of $\mathcal{P}$ form a set and each $\Bbbk Q_S$ has a skeletally small category of finite-dimensional modules. The simple representations of each $Q_S$ are precisely its vertex simples. Hence $\Delta$ is a complete family of pairwise non-isomorphic simple objects, and $\mathcal{F}(\Delta)=\mathcal{A}_{\mathcal{P}}$.
		
		Finally, taking $S=\{k,j\}$, the dimension of $\Ext^1_{\mathcal{A}_{\mathcal{P}}}(\Delta(k),\Delta(j))$ is the number of arrows from $k$ to $j$ in $Q_S$. This gives the stated formula. Since distinct vertex simples have no non-zero morphisms between them, $\Delta$ is a homological system indexed by $(\mathcal{P},\leq)$.
	\end{proof}
	
	In particular, every totally ordered set occurs as the indexing set of a stratifying system whose category of filtered objects is the entire ambient category. Thus, the construction yields homological systems, and even stratifying systems, of arbitrary cardinality.
	
	In \cite[Theorem 3.12 and Corollary 3.19]{ref025}, O. Mendoza, C. S\'aenz, and C. Xi proved that every finite homological system in $\modd A$ admits an associated projective system. We extend the relevant definition to our setting.
	
	\begin{deff}
		Let $\Delta = \{\Delta(k)\}_{k \in \mathcal{P}}$ be a homological system in $\mathcal{A}$. An object $X \in \mathcal{F}(\Delta)$ is called {\bfseries $\boldsymbol{\Delta}$-projective} if
		$$
		\Ext_{\mathcal{A}}^{1}(X,L)=0
		\qquad \text{for every } L \in \mathcal{F}(\Delta).
		$$
		A {\bfseries projective system associated with $\boldsymbol{\Delta}$}\index{homological system!projective system|textbf} is a family $\mathbb{X} = \{X(k)\}_{k \in \mathcal{P}}$ of indecomposable $\Delta$-projective objects such that, for every $k \in \mathcal{P}$, there is a short exact sequence
		$$
		0\longrightarrow U(k)\longrightarrow X(k)\longrightarrow\Delta(k)\longrightarrow0
		$$
		with
		$$
		U(k)\in\mathcal{F}(\{\Delta(j)\mid k<j\}).
		$$
		We call $(\Delta,\mathbb{X},\mathcal{P},\leq)$ a {\bfseries $\boldsymbol{\Delta}$-projective system}.
	\end{deff}
	
	An associated projective system need not exist for an infinite homological system. In fact, its category of filtered objects may have no non-zero Ext-projective objects, as the following example shows.
	
	\begin{exem}
		Let $Q$ be the quiver with vertex set $\mathbb{Z}$ and arrows $n\longrightarrow n+1$ for all $n\in\mathbb{Z}$. Let $\mathcal{A}$ be the category of $\Bbbk$-linear representations of $Q$ of finite total dimension. As in the proof of the theorem above, morphisms and extensions between any two objects can be computed over the path algebra of the full subquiver on any finite interval containing their supports. In particular, $\mathcal{A}$ is a $\Bbbk$-linear, Hom-finite, skeletally small abelian length category, and the vertex simples $\Delta(n)$ form a complete family of pairwise non-isomorphic simple objects.
		
		Thus, $\mathcal{F}(\Delta)=\mathcal{A}$. Moreover, the arrow formula for extensions between vertex simples gives
		$$
		\Ext_{\mathcal{A}}^{1}(\Delta(n),\Delta(m))
		\cong
		\begin{cases}
			\Bbbk, & \text{if } m=n+1,\\
			0, & \text{otherwise}.
		\end{cases}
		$$
		Hence $\Delta=\{\Delta(n)\}_{n\in\mathbb{Z}}$ is a stratifying system indexed by $\mathbb{Z}$ with its usual order.
		
		Let $V\in\mathcal{A}$ be non-zero, and let $a$ and $b$ be the least and greatest vertices in its support, respectively. Consider the full subquiver on $[a-1,b+1]$. Since $\Delta(a-1)$ and $\Delta(b+1)$ are supported outside the support of $V$, the corresponding $\Hom$ spaces vanish. It is straightforward to verify that
		$$
		\dim_{\Bbbk}\Ext_{\mathcal{A}}^{1}(V,\Delta(b+1))=\dim_{\Bbbk}V_b,
		\qquad
		\dim_{\Bbbk}\Ext_{\mathcal{A}}^{1}(\Delta(a-1),V)=\dim_{\Bbbk}V_a.
		$$
		In the first case, an extension class is uniquely determined by the map $V_b\longrightarrow\Bbbk$ along $b\longrightarrow b+1$, and every such map occurs. Dually, in the second case, extension classes correspond to the linear maps $\Bbbk\longrightarrow V_a$ along $a-1\longrightarrow a$.
		
		Both dimensions are positive. Hence $\mathcal{F}(\Delta)=\mathcal{A}$ has no non-zero Ext-projective or Ext-injective objects. In particular, $\Delta$ admits no associated projective system.
	\end{exem}

	\begin{funding}
		The first author acknowledges financial support from DMAT-UFPR and
		FAPESP (grant 2025/17376-0). The second author acknowledges partial
		support from FAPESP (grant 2018/23690-6 and Thematic Project
		2024/14914-9) and CNPq (grant 310651/2022-0). The first and second
		authors also acknowledge support from CNPq Universal Grant
		405540/2023-0. The third author acknowledges a doctoral fellowship
		from CAPES. This study was financed in part by the Coordena\c{c}\~ao
		de Aperfei\c{c}oamento de Pessoal de N\'ivel Superior - Brasil
		(CAPES) -- Finance Code 001.
	\end{funding}
	\bibliographystyle{mminimumeric}
	\bibliography{bibliografia}
	
	\clearpage
	\section*{List of Notation}
	\phantomsection
	\addcontentsline{toc}{section}{List of Notation}
	
	The notation is grouped by subject. References indicate the sections
	in which it is introduced. Throughout, $\mathcal{A}$ denotes a
	skeletally small abelian length category, and $\mathcal{P}$ denotes
	a non-empty Alexandrov space.
	
	\begingroup
	\small
	\renewcommand{\arraystretch}{1.15}
	\setlength{\LTleft}{0pt}
	\setlength{\LTright}{0pt}
	
	\begin{longtable}{@{}
			>{\raggedright\arraybackslash}p{0.26\textwidth}
			>{\raggedright\arraybackslash}p{0.53\textwidth}
			>{\raggedright\arraybackslash}p{\dimexpr0.21\textwidth-4\tabcolsep\relax}
			@{}}
		
		\hline
		{\bfseries Notation} &
		{\bfseries Meaning} &
		{\bfseries Location} \\
		\hline
		\endfirsthead
		
		\multicolumn{3}{@{}l@{}}{\itshape List of Notation (continued)}\\[4pt]
		\hline
		{\bfseries Notation} &
		{\bfseries Meaning} &
		{\bfseries Location} \\
		\hline
		\endhead
		
		\hline
		\multicolumn{3}{r@{}}{\itshape Continued on the next page}\\
		\endfoot
		
		\hline
		\endlastfoot
		
		\multicolumn{3}{@{}l@{}}{
			\bfseries Categories, objects, and torsion theory
		}\\[6pt]
		
		$\mathcal{A}$ &
		The ambient skeletally small abelian length category. &
		\S\ref{seccc2} \\[4pt]
		
		$\Bbbk$ &
		The ground field; algebraically closed in the standing
		conventions for finite-dimensional algebras. &
		\S\ref{seccc2} \\[4pt]
		
		$A$ &
		A finite-dimensional, basic, connected $\Bbbk$-algebra,
		unless otherwise stated. &
		\S\ref{seccc2} \\[4pt]
		
		$\modd A$ &
		The category of finitely generated right $A$-modules. &
		\S\ref{seccc2} \\[4pt]
		
		$\mathcal{A}^{\mathrm{op}}$ &
		The opposite category of $\mathcal{A}$. &
		\S\ref{seccc4} \\[4pt]
		
		$\Hom_{\mathcal{A}}(X,Y)$ &
		The group of morphisms from $X$ to $Y$. &
		\S\ref{seccc2} \\[4pt]
		
		$\Ext_{\mathcal{A}}^1(X,Y)$ &
		The Yoneda extension group of $X$ by $Y$. &
		\S\ref{seccc2} \\[4pt]
		
		$\End_A(M)$ &
		The endomorphism algebra of the $A$-module $M$. &
		\S\ref{seccc2} \\[4pt]
		
		$\mathbb{I}_n$ &
		The set $\{1,\ldots,n\}$ with its natural order. &
		\S\ref{seccc2} \\[4pt]
		
		$X\vert M$ &
		$X$ is isomorphic to a direct summand of $M$. &
		\S\ref{seccc2} \\[4pt]
		
		$\vert M\vert$ &
		The number of isomorphism classes of indecomposable
		direct summands of $M$. &
		\S\ref{seccc2} \\[4pt]
		
		$\add(\mathcal{C})$ &
		The full subcategory of direct summands of finite direct
		sums of objects of $\mathcal{C}$. &
		\S\ref{seccc2} \\[4pt]
		
		$\add M$ &
		The additive closure of the single object $M$. &
		\S\ref{seccc2} \\[4pt]
		
		$\add 0$ &
		The full subcategory of zero objects. &
		\S\ref{seccc2} \\[4pt]
		
		$\Fac(M)$ &
		The full subcategory of quotients of finite direct sums
		of copies of $M$. &
		\S\ref{seccc2} \\[4pt]
		
		$\Sub(M)$ &
		The full subcategory of subobjects of finite direct sums
		of copies of $M$. &
		\S\ref{seccc2} \\[4pt]
		
		$\mathcal{F}(\mathcal{C})$ &
		The full subcategory of objects admitting a finite
		$\mathcal{C}$-filtration, including the zero object. &
		\S\ref{seccc2} \\[4pt]
		
		$\mathcal{C}^{\bot}$ &
		The right Hom-orthogonal of $\mathcal{C}$:
		objects $X$ such that $\Hom_{\mathcal{A}}(C,X)=0$
		for every $C\in\mathcal{C}$. &
		\S\ref{seccc2} \\[4pt]
		
		${}^{\bot}\mathcal{C}$ &
		The left Hom-orthogonal of $\mathcal{C}$:
		objects $X$ such that $\Hom_{\mathcal{A}}(X,C)=0$
		for every $C\in\mathcal{C}$. &
		\S\ref{seccc2} \\[4pt]
		
		$M^{\bot}$, ${}^{\bot}M$ &
		The right and left Hom-orthogonals of the single object $M$. &
		\S\ref{seccc2} \\[4pt]
		
		$(\mathcal{T},\mathcal{F})$ &
		A torsion pair, with torsion class $\mathcal{T}$ and
		torsion-free class $\mathcal{F}$. &
		\S\ref{seccc2} \\[4pt]
		
		$t$, $f$ &
		The torsion and torsion-free functors associated with
		a torsion pair. &
		\S\ref{seccc2} \\[4pt]
		
		$\mathsf{T}(\mathcal{C})$ &
		The smallest torsion class containing $\mathcal{C}$;
		equal to ${}^{\bot}(\mathcal{C}^{\bot})$. &
		\S\ref{seccc2} \\[4pt]
		
		$\mathsf{F}(\mathcal{C})$ &
		The smallest torsion-free class containing $\mathcal{C}$;
		equal to $({}^{\bot}\mathcal{C})^{\bot}$. &
		\S\ref{seccc2} \\[4pt]
		
		$\mathsf{T}(M)$, $\mathsf{F}(M)$ &
		The torsion class and torsion-free class generated by $M$. &
		\S\ref{seccc2} \\[4pt]
		
		$\tau$, $\tau^{-}$ &
		The Auslander--Reiten translations. &
		\S\ref{seccc2} \\[4pt]
		
		$D$ &
		The standard duality $\Hom_{\Bbbk}(-,\Bbbk)$. &
		\S\ref{seccc2} \\[4pt]
		
		$\mathrm{s}\tau\text{-}\mathrm{tilt}\,A$ &
		The set of isomorphism classes of basic support
		$\tau$-tilting $A$-modules. &
		\S\ref{seccc2} \\[4pt]

		$(\Theta,\mathbb{Y},\leq)$ &
		An Ext-injective stratifying system, where
		$\mathbb{Y}=\{Y(j)\}_{j\in\mathbb{I}_t}$. &
		\S\ref{seccc10} \\[8pt]
		
		\multicolumn{3}{@{}l@{}}{
			\bfseries Pre-orders and Alexandrov spaces
		}\\[6pt]
		
		$\Preord$ &
		The category of non-empty pre-ordered sets and monotone maps. &
		\S\ref{nayeon} \\[4pt]
		
		$\Top$ &
		The category of topological spaces and continuous maps. &
		\S\ref{nayeon} \\[4pt]
		
		$\Alex$ &
		The category of non-empty Alexandrov spaces and continuous maps. &
		\S\ref{nayeon} \\[4pt]
		
		$\leq$ &
		The specialization pre-order, or the corresponding
		pre-order on an indexing set. &
		\S\ref{nayeon} \\[4pt]
		
		$j\sim k$ &
		Equivalence in a pre-order: $j\leq k$ and $k\leq j$. &
		\S\ref{nayeon} \\[4pt]
		
		$j<k$ &
		Strict comparison: $j\leq k$ and $j\nsim k$. &
		\S\ref{nayeon} \\[4pt]
		
		$[x,y]$ &
		For $x\leq y$, the interval $\{z\in\mathcal{P}\mid x\leq z\leq y\}$
		with the induced pre-order. &
		\S\ref{nayeon} \\[4pt]
		
		$\bar{k}$ &
		The equivalence class of $k$ under $\sim$. &
		\S\ref{nayeon} \\[4pt]
		
		$\overline{\mathcal{P}}$ &
		The partially ordered quotient $\mathcal{P}/\sim$,
		equivalently the $T_0$-quotient of $\mathcal{P}$. &
		\S\ref{nayeon} \\[4pt]
		
		$\pi_{\mathcal{P}}$ &
		The canonical quotient map
		$\mathcal{P}\longrightarrow\overline{\mathcal{P}}$. &
		\S\ref{nayeon} \\[4pt]
		
		$\mathcal{P}^{\mathrm{op}}$ &
		The Alexandrov space associated with the opposite
		pre-order on $\mathcal{P}$. &
		\S\ref{nayeon} \\[4pt]
		
		$\bigvee S$, $\bigwedge S$ &
		The supremum and infimum of a subset $S$ of a poset,
		when they exist. &
		\S\ref{nayeon} \\[4pt]
		
		$\mathrm{U}_k$ &
		The smallest open neighborhood of $k$:
		$\{j\in\mathcal{P}\mid k\leq j\}$. &
		\S\ref{nayeon} \\[4pt]
		
		$\mathrm{G}_k$ &
		The set of proper generalizations of $k$:
		$\{j\in\mathcal{P}\mid k<j\}$. &
		\S\ref{nayeon} \\[4pt]
		
		$\mathrm{F}_k$ &
		The closure of $\{k\}$:
		$\{j\in\mathcal{P}\mid j\leq k\}$. &
		\S\ref{nayeon} \\[4pt]
		
		$\mathrm{S}_k$ &
		The set of proper specializations of $k$:
		$\{j\in\mathcal{P}\mid j<k\}$. &
		\S\ref{nayeon} \\[4pt]
		
		$\Hom_{\Alex}(\mathcal{P},\mathcal{Q})$ &
		The space of continuous maps, equipped with the
		Alexandrov topology of the pointwise pre-order. &
		\S\ref{nayeon} \\[4pt]
		
		$\Op(\mathcal{P})$ &
		The complete lattice of open subsets of $\mathcal{P}$,
		ordered by inclusion. &
		\S\ref{seccc5} \\[4pt]
		
		$\Cl(\mathcal{P})$ &
		The complete lattice of closed subsets of $\mathcal{P}$,
		ordered by inclusion. &
		\S\ref{seccc5} \\[4pt]
		
		$(-)^{\mathrm{C}}$ &
		Complement in the ambient indexing space. &
		\S\ref{seccc5} \\[8pt]

		\multicolumn{3}{@{}l@{}}{
			\bfseries Nested families and sheaves
		}\\[6pt]
		
		$\mathcal{S}$, $S$ &
		A fixed small skeleton of $\mathcal{A}$ and its set
		of objects $S=\operatorname{Ob}(\mathcal{S})$. &
		\S\ref{seccc4} \\[4pt]
		
		$S_{\mathcal{C}}$ &
		The subset of $S$ representing an isomorphism-closed
		full subcategory $\mathcal{C}$. &
		\S\ref{seccc4} \\[4pt]
		
		$\tors(\mathcal{A})$ &
		The complete lattice of torsion classes,
		viewed as an Alexandrov space under inclusion. &
		\S\ref{seccc4} \\[4pt]
		
		$\torf(\mathcal{A})$ &
		The complete lattice of torsion-free classes,
		viewed as an Alexandrov space under inclusion. &
		\S\ref{seccc4} \\[4pt]
		
		$\Tors(\mathcal{A})$ &
		The category of torsion sets with inclusions as morphisms. &
		\S\ref{seccc4} \\[4pt]
		
		$\Torf(\mathcal{A})$ &
		The category of torsion-free sets with inclusions as morphisms. &
		\S\ref{seccc4} \\[4pt]
		
		$\Gamma$ &
		A nested family
		$\{(\mathcal{T}_k,\mathcal{F}_k)\}_{k\in\mathcal{P}}$. &
		\S\ref{seccc4} \\[4pt]
		
		$t_k$, $f_k$ &
		The torsion and torsion-free functors at index $k$
		of a nested family. &
		\S\ref{seccc4} \\[4pt]
		
		$\NF(\mathcal{P},\mathcal{A})$ &
		The space of nested families indexed by $\mathcal{P}$,
		ordered by pointwise inclusion of torsion-free classes. &
		\S\ref{seccc4} \\[4pt]
		
		$\Gamma\leq\Gamma'$ &
		$\mathcal{F}_k\subseteq\mathcal{F}'_k$ for every $k$;
		$\Gamma$ is coarser than $\Gamma'$. &
		\S\ref{seccc4} \\[4pt]
		
		$\Gamma_f$ &
		The nested family associated with a continuous map
		$f:\mathcal{P}\longrightarrow\torf(\mathcal{A})$;
		also used for the torsion-class version of this correspondence. &
		\S\ref{seccc4} \\[4pt]
		
		$f_{\Gamma}$ &
		The map $k\mapsto\mathcal{F}_k$ associated with $\Gamma$;
		in the torsion-class version, the map $k\mapsto\mathcal{T}_k$
		on $\mathcal{P}^{\mathrm{op}}$. &
		\S\ref{seccc4} \\[4pt]
		
		$\Phi$, $\Phi_{op}$ &
		The homeomorphisms identifying continuous maps with
		nested families, using torsion-free classes and
		torsion classes, respectively. &
		\S\ref{seccc4} \\[4pt]
		
		$\mathbf{O}(\mathcal{P})$ &
		The category of open subsets of $\mathcal{P}$,
		with inclusions as morphisms. &
		\S\ref{seccc4} \\[4pt]
		
		$\Sh(\mathcal{P},\mathcal{A})$ &
		The space of sheaves on $\mathcal{P}$ with values in
		$\Torf(\mathcal{A})$, ordered pointwise by inclusion. &
		\S\ref{seccc4} \\[4pt]
		
		$\Sh^{\mathrm{op}}(\mathcal{P},\mathcal{A})$ &
		The space of sheaves on $\mathcal{P}$ with values in
		$\Tors(\mathcal{A})$; the superscript does not denote
		the opposite order on $\Sh(\mathcal{P},\mathcal{A})$. &
		\S\ref{seccc4} \\[4pt]
		
		$\mathcal{G}_{\Gamma}$ &
		The torsion-free-valued sheaf on $\mathcal{P}$ given by
		$\mathcal{G}_{\Gamma}(U)=\bigcap_{k\in U}\mathcal{F}_k$. &
		\S\ref{seccc4} \\[4pt]
		
		$\mathcal{G}_{\Gamma}^{\mathrm{op}}$ &
		The torsion-valued sheaf on $\mathcal{P}^{\mathrm{op}}$
		given by
		$\mathcal{G}_{\Gamma}^{\mathrm{op}}(V)
		=\bigcap_{k\in V}\mathcal{T}_k$. &
		\S\ref{seccc4} \\[4pt]
		
		$\res_U^V$ &
		The restriction morphism from sections over $V$ to
		sections over $U$, for $U\subseteq V$. &
		\S\ref{seccc4} \\[4pt]
		
		$\Xi$ &
		The correspondence $\Gamma\mapsto\mathcal{G}_{\Gamma}$
		between nested families and torsion-free-valued sheaves. &
		\S\ref{seccc4} \\[4pt]
		
		$\Gamma^{\mathrm{op}}$ &
		The nested family in $\mathcal{A}^{\mathrm{op}}$ indexed
		by $\mathcal{P}^{\mathrm{op}}$, obtained by replacing
		$(\mathcal{T}_k,\mathcal{F}_k)$ with
		$(\mathcal{F}_k^{\mathrm{op}},\mathcal{T}_k^{\mathrm{op}})$. &
		\S\ref{seccc4} \\[8pt]
		
		\multicolumn{3}{@{}l@{}}{
			\bfseries Stratification maps, configurations, and mutations
		}\\[6pt]
		
		$\delta$ &
		A stratification map
		$\mathcal{P}\longrightarrow\Cl(\mathcal{P})$. &
		\S\ref{seccc5} \\[4pt]
		
		$\theta$ &
		A dual stratification map
		$\mathcal{P}\longrightarrow\Op(\mathcal{P})^{\mathrm{op}}$. &
		\S\ref{seccc5} \\[4pt]
		
		$\Sop(\mathcal{P})$ &
		The space of stratification maps,
		ordered by pointwise inclusion. &
		\S\ref{seccc5} \\[4pt]
		
		$\Sop^*(\mathcal{P})$ &
		The space of dual stratification maps,
		ordered by reverse pointwise inclusion. &
		\S\ref{seccc5} \\[4pt]
		
		$\delta^*$, $\theta^*$ &
		The dual maps obtained by transposing the membership relation:
		$\delta^*(k)=\{l\mid k\in\delta(l)\}$ and
		$\theta^*(k)=\{l\mid k\in\theta(l)\}$. &
		\S\ref{seccc5} \\[4pt]
		
		$\delta_{\varnothing}$ &
		The trivial stratification map,
		$\delta_{\varnothing}(k)=\varnothing$. &
		\S\ref{seccc5} \\[4pt]
		
		$\delta_S$ &
		The specialization map, $\delta_S(k)=\mathrm{S}_k$. &
		\S\ref{seccc5} \\[4pt]
		
		$\delta_M$ &
		The total stratification map,
		$\delta_M(k)=\mathrm{U}_k^{\mathrm{C}}$. &
		\S\ref{seccc5} \\[4pt]
		
		$\delta_{\varnothing}^*$ &
		The trivial dual stratification map,
		$\delta_{\varnothing}^*(k)=\varnothing$. &
		\S\ref{seccc5} \\[4pt]
		
		$\delta_S^*$ &
		The dual specialization map,
		$\delta_S^*(k)=\mathrm{G}_k$. &
		\S\ref{seccc5} \\[4pt]
		
		$\delta_M^*$ &
		The dual of the total stratification map,
		$\delta_M^*(k)=\mathrm{F}_k^{\mathrm{C}}$. &
		\S\ref{seccc5} \\[4pt]
		
		$\delta_I$ &
		The stratification map associated with a chain $I$:
		$\delta_I(k)=\bigcup_{l\in I,\ l<k}\mathrm{F}_l$. &
		\S\ref{seccc5} \\[4pt]
		
		$\theta_I$ &
		The dual stratification map associated with a chain $I$:
		$\theta_I(k)=\bigcup_{l\in I,\ k<l}\mathrm{U}_l$. &
		\S\ref{seccc5} \\[4pt]
		
		$\Rep(\mathcal{P},\mathcal{A})$ &
		The configuration space
		$\Sop(\mathcal{P})\times\NF(\mathcal{P},\mathcal{A})$. &
		\S\ref{seccc5} \\[4pt]
		
		$\Rep^*(\mathcal{P},\mathcal{A})$ &
		The dual configuration space, the product of
		$\Sop^*(\mathcal{P})^{\mathrm{op}}$ and
		$\NF(\mathcal{P},\mathcal{A})^{\mathrm{op}}$. &
		\S\ref{seccc5} \\[4pt]
		
		$\mu$, $\mu_{\delta}(\Gamma)$ &
		The mutation map and the mutation of $\Gamma$ through $\delta$. &
		\S\ref{seccc5} \\[4pt]
		
		$\mu^*$, $\mu_{\theta}^*(\Gamma)$ &
		The dual mutation map and the dual mutation of $\Gamma$
		through $\theta$. &
		\S\ref{seccc5} \\[4pt]
		
		$\overline{\mathcal{T}_k}$,
		$\overline{\mathcal{F}_k}$ &
		The torsion and torsion-free classes at index $k$
		in the mutation or dual mutation under consideration. &
		\S\ref{seccc5} \\[4pt]
		
		$\mathcal{F}_M$ &
		The torsion-free class $M^{\bot}$ associated with
		a support $\tau$-tilting module $M$. &
		\S\ref{seccc5} \\[4pt]
		
		$\pNF(\mathcal{P},\mathcal{A})$ &
		The subspace of proper configurations. &
		\S\ref{123654789} \\[4pt]
		
		$\pNF^*(\mathcal{P},\mathcal{A})$ &
		The subspace of proper dual configurations. &
		\S\ref{123654789} \\[8pt]
		
		\multicolumn{3}{@{}l@{}}{
			\bfseries Graded objects and compatibility
		}\\[6pt]
		
		$\GR_X(\mathcal{A})$ &
		The category of $X$-graded objects of $\mathcal{A}$,
		with componentwise morphisms. &
		\S\ref{123654789} \\[4pt]
		
		$M_{\bullet}$ &
		A graded object $(M_k)_{k\in\mathcal{P}}$. &
		\S\ref{123654789} \\[4pt]
		
		$0_{\bullet}$ &
		The zero graded object. &
		\S\ref{123654789} \\[4pt]
		
		$M_{\bullet}^{\mathrm{op}}$ &
		The same family of objects, viewed in
		$\mathcal{A}^{\mathrm{op}}$ and indexed by
		$\mathcal{P}^{\mathrm{op}}$. &
		\S\ref{123654789} \\[4pt]
		
		$\mathcal{M}_{\theta}(\Gamma)$ &
		The category of graded objects semicompatible with
		the dual configuration $(\theta,\Gamma)$,
		including $0_{\bullet}$. &
		\S\ref{123654789} \\[4pt]
		
		$\mathcal{M}_{\theta}^{*}(\Gamma)$ &
		The full subcategory of objects compatible with
		$(\theta,\Gamma)$. &
		\S\ref{123654789} \\[4pt]
		
		$\mathcal{N}_{\delta}(\Gamma)$ &
		The category of graded objects semicompatible with
		the configuration $(\delta,\Gamma)$,
		including $0_{\bullet}$. &
		\S\ref{123654789} \\[4pt]
		
		$\mathcal{N}_{\delta}^{*}(\Gamma)$ &
		The full subcategory of objects compatible with
		$(\delta,\Gamma)$. &
		\S\ref{123654789} \\[4pt]
		
		$\mathbf{M}(M_{\bullet})$ &
		The space of dual configurations with which
		$M_{\bullet}$ is semicompatible. &
		\S\ref{123654789} \\[4pt]
		
		$\mathbf{M}^{*}(M_{\bullet})$ &
		The subspace of dual configurations with which
		$M_{\bullet}$ is compatible. &
		\S\ref{123654789} \\[4pt]
		
		$\mathbf{N}(M_{\bullet})$ &
		The space of configurations with which
		$M_{\bullet}$ is semicompatible. &
		\S\ref{123654789} \\[4pt]
		
		$\mathbf{N}^{*}(M_{\bullet})$ &
		The subspace of configurations with which
		$M_{\bullet}$ is compatible. &
		\S\ref{123654789} \\[4pt]
		
		$\Gamma_{\delta}^{-}$ &
		The least nested family, with respect to the order on
		$\NF(\mathcal{P},\mathcal{A})$, compatible with
		$M_{\bullet}$ through the dual stratification map $\delta^*$. &
		\S\ref{123654789} \\[4pt]
		
		$\Gamma_{\delta}^{+}$ &
		The greatest nested family, with respect to the order on
		$\NF(\mathcal{P},\mathcal{A})$, compatible with
		$M_{\bullet}$ through the stratification map $\delta$. &
		\S\ref{123654789} \\[4pt]
		
		$\delta(M_{\bullet})$ &
		The space of stratification maps $\delta$ for which
		$M_{\bullet}$ is a $\delta$-stratified object. &
		\S\ref{123654789} \\[4pt]
		
		$\delta_{\max}$ &
		The greatest element of $\delta(M_{\bullet})$,
		depending on the graded object $M_{\bullet}$. &
		\S\ref{123654789} \\[8pt]
		
		\multicolumn{3}{@{}l@{}}{
			\bfseries Stratum and substratum constructions
		}\\[6pt]
		
		$\mathfrak{F}$ &
		The stratum functor associated with a dual configuration:
		the componentwise torsion-free quotient for its dual mutation. &
		\S\ref{1593572468} \\[4pt]
		
		$\mathfrak{F}_k$ &
		The $k$th component of the stratum functor. &
		\S\ref{1593572468} \\[4pt]
		
		$\mathfrak{R}$ &
		The reject functor associated with a dual configuration;
		it fits into the canonical sequence
		$0\to\mathfrak{R}(M_{\bullet})\to M_{\bullet}
		\to\mathfrak{F}(M_{\bullet})\to0$. &
		\S\ref{1593572468} \\[4pt]
		
		$\mathfrak{R}_k$ &
		The $k$th component of the reject functor. &
		\S\ref{1593572468} \\[4pt]
		
		$\mathfrak{T}$ &
		The substratum functor associated with a configuration:
		the componentwise torsion subobject for its mutation. &
		\S\ref{1593572468} \\[4pt]
		
		$\mathfrak{T}_k$ &
		The $k$th component of the substratum functor. &
		\S\ref{1593572468} \\[4pt]
		
		$\mathfrak{C}$ &
		The coreject functor associated with a configuration;
		it fits into the canonical sequence
		$0\to\mathfrak{T}(M_{\bullet})\to M_{\bullet}
		\to\mathfrak{C}(M_{\bullet})\to0$. &
		\S\ref{1593572468} \\[4pt]
		
		$\mathfrak{C}_k$ &
		The $k$th component of the coreject functor. &
		\S\ref{1593572468} \\[8pt]
		
		\multicolumn{3}{@{}l@{}}{
			\bfseries Stratified objects and pullbacks
		}\\[6pt]
		
		$\Strat(\mathcal{A})$ &
		The category of pairs $(\mathcal{P},M_{\bullet})$ with
		$M_{\bullet}$ proper; morphisms are continuous maps
		preserving components up to isomorphism. &
		\S\ref{seccc8} \\[4pt]
		
		$\Gamma^f$ &
		The family obtained by reindexing $\Gamma$ along $f$;
		its torsion pair at $k$ is
		$(\mathcal{T}_{f(k)},\mathcal{F}_{f(k)})$. &
		\S\ref{seccc8} \\[4pt]
		
		$\delta^f$ &
		The pullback stratification map:
		$\delta^f(k)=f^{-1}(\delta(f(k)))$. &
		\S\ref{seccc8} \\[4pt]
		
		$\theta^f$ &
		The pullback dual stratification map:
		$\theta^f(k)=f^{-1}(\theta(f(k)))$. &
		\S\ref{seccc8} \\[4pt]
		
		$f^*$ &
		Pullback of configurations or dual configurations
		along a continuous map $f$. &
		\S\ref{seccc8} \\[4pt]
		
		$\Rep(-,\mathcal{A})$ &
		The contravariant configuration functor on $\Alex$,
		with pullback as its action on morphisms. &
		\S\ref{seccc8} \\[4pt]
		
		$\Rep^*(-,\mathcal{A})$ &
		The contravariant dual configuration functor on $\Alex$. &
		\S\ref{seccc8} \\[4pt]
		
		$[k]$ &
		For a fixed graded object $M_{\bullet}$, the set
		$\{j\mid j\sim k,\ M_j\cong M_k\}$ used in its reduction. &
		\S\ref{seccc8} \\[4pt]
		
		$(\mathcal{P}',M'_{\bullet})$ &
		A reduction of $(\mathcal{P},M_{\bullet})$, obtained
		by identifying equivalent indices carrying isomorphic objects. &
		\S\ref{seccc8} \\[8pt]
		
		\multicolumn{3}{@{}l@{}}{
			\bfseries Homological and stratifying systems
		}\\[6pt]
		
		$(\Theta,\leq)$ &
		A stratifying system, with
		$\Theta=\{\Theta(j)\}_{j\in\mathbb{I}_n}$. &
		\S\ref{seccc2} \\[4pt]
		
		$(\Theta,\mathbb{W},\leq)$ &
		An Ext-projective stratifying system, where
		$\mathbb{W}=\{W(j)\}_{j\in\mathbb{I}_n}$. &
		\S\ref{seccc2} \\[4pt]
		
		$(\mathcal{X},\leq)$ &
		An exceptional sequence. &
		\S\ref{seccc2} \\[4pt]
		
		$\Delta_M$ &
		The $M$-standard system associated with a specified
		TF-admissible decomposition of a basic $\tau$-rigid module $M$. &
		\S\ref{seccc2} \\[4pt]
		
		$(\Delta,\mathcal{P},\leq)$ &
		A pre-homological or homological system, with
		$\Delta=\{\Delta(k)\}_{k\in\mathcal{P}}$. &
		\S\ref{seccc9} \\[4pt]
		
		$M_{\bullet}^{\Delta}$ &
		The characteristic graded object
		$(\Delta(k))_{k\in\mathcal{P}}$ of $\Delta$. &
		\S\ref{seccc9} \\[4pt]
		
		$\mathcal{P}_{\Delta}$ &
		The indexing space of indecomposable direct summands
		of the objects of a pre-homological system $\Delta$. &
		\S\ref{seccc9} \\[4pt]
		
		$p_{\Delta}$ &
		The canonical projection
		$\mathcal{P}_{\Delta}\longrightarrow\mathcal{P}$,
		given by $(k,X)\mapsto k$. &
		\S\ref{seccc9} \\[4pt]
		
		$\widehat{M}^{\Delta}_{\bullet}$ &
		The proper graded object indexed by $\mathcal{P}_{\Delta}$,
		with $\widehat{M}^{\Delta}_{(k,X)}=X$. &
		\S\ref{seccc9} \\[4pt]
		
		$\overline{\mathcal{C}_A^t}$ &
		The class of ordered $t$-tuples of indecomposable modules
		whose direct sum is $\tau$-rigid and whose order
		is TF-admissible. &
		\S\ref{seccc10} \\[4pt]
		
		$\mathcal{C}_A^t$ &
		The set of equivalence classes in
		$\overline{\mathcal{C}_A^t}$ under componentwise isomorphism. &
		\S\ref{seccc10} \\[4pt]
		
		$\mathcal{A}_{\mathcal{P}}$ &
		The abelian length category realizing a homological
		system indexed by the prescribed pre-ordered set
		$\mathcal{P}$. &
		\S\ref{seccc11} \\[4pt]
		
		$(\Delta,\mathbb{X},\mathcal{P},\leq)$ &
		A $\Delta$-projective system, with associated family
		$\mathbb{X}=\{X(k)\}_{k\in\mathcal{P}}$. &
		\S\ref{seccc11} \\[8pt]
		
		\multicolumn{3}{l}{\bfseries Filtered objects and torsion intersections}\\
		
		$\mathcal F(\Delta)$
		&
		The category of $\Delta$-filtered objects.
		&
		\S\ref{subsec:filtered-objects}
		\\
		
		${\downarrow}E,\ {\uparrow}E$
		&
		The downward and upward closures of $E$ in $\overline{\mathcal P}$.
		&
		\S\ref{subsec:filtered-objects}
		\\
		
		$\leq_{\mathrm H},\ \leq_{\mathrm S}$
		&
		The Hoare and Smyth orders on finite antichains, given by inclusion of downward closures and reverse inclusion of upward closures, respectively.
		&
		\S\ref{subsec:filtered-objects}
		\\
		
		$\mathcal H_{\mathrm{fin}}(\overline{\mathcal P})$
		&
		The finite antichains of $\overline{\mathcal P}$, including the empty antichain, equipped with the Hoare order and its Alexandrov topology.
		&
		\S\ref{subsec:filtered-objects}
		\\
		
		$\mathcal S_{\mathrm{fin}}(\overline{\mathcal P})$
		&
		The finite antichains of $\overline{\mathcal P}$, including the empty antichain, equipped with the Smyth order and its Alexandrov topology.
		&
		\S\ref{subsec:filtered-objects}
		\\
		
		$\mathrm{F}_E,\ \mathrm{U}_E$
		&
		The subsets $\pi^{-1}({\downarrow}E)$ and $\pi^{-1}({\uparrow}E)$ of $\mathcal P$, respectively.
		&
		\S\ref{subsec:filtered-objects}
		\\
		
		$\mathcal T_F$
		&
		The torsion class $\mathcal G_\Gamma^{\mathrm{op}}(F)=\bigcap_{k\in F}\mathcal T_k$, for a closed subset $F\subseteq\mathcal P$.
		&
		\S\ref{subsec:filtered-objects}
		\\
		
		$\mathcal F_U$
		&
		The torsion-free class $\mathcal G_\Gamma(U)=\bigcap_{k\in U}\mathcal F_k$, for an open subset $U\subseteq\mathcal P$.
		&
		\S\ref{subsec:filtered-objects}
		\\
		
	\end{longtable}
	\endgroup
	
	\printindex
\end{document}